\documentclass[11pt]{amsart}

\usepackage[
textwidth=14.5cm,
textheight=22.5cm,
centering
]{geometry}

\usepackage[T1]{fontenc}
\usepackage{lmodern}
\usepackage{microtype}
\usepackage{xcolor}
\usepackage{bbold}

\usepackage{amsmath,amssymb,mathtools,amsfonts}
\usepackage{mathrsfs}
\usepackage{bm}

\usepackage{amsthm}

\usepackage{enumitem}

\usepackage{graphicx}
\usepackage{tikz} 

\usepackage{placeins}

\usepackage{mdframed}

\usepackage[
    colorlinks=true,
    linkcolor=blue,
    citecolor=blue,
    urlcolor=blue
]{hyperref}
\usepackage[capitalize,noabbrev]{cleveref}

\newtheorem{theorem}{Theorem}[section]
\newtheorem{lemma}[theorem]{Lemma}
\newtheorem{proposition}[theorem]{Proposition}
\newtheorem{prop}{Proposition}

\newtheorem{corollary}[theorem]{Corollary}

\theoremstyle{definition}
\newtheorem{definition}[theorem]{Definition}
\newtheorem{example}[theorem]{Example}
\newtheorem{excon}[theorem]{Example/Construction}

\newtheorem*{notation}{Notation}

\theoremstyle{remark}
\newtheorem{remark}[theorem]{Remark}

\numberwithin{equation}{section}

\newtheoremstyle{custom}
{\topsep}{\topsep} 
{\normalfont}  
{} 
{\bfseries} 
{.} 
{4pt} 
{\thmnote{#3}} 

\theoremstyle{custom}
\newtheorem{custom}{Custom}

\newenvironment{ftheo}
  {\begin{mdframed}[
  innerleftmargin=5pt,
  innerrightmargin=5pt,
  innertopmargin=0pt,
  innerbottommargin=4pt,
  skipabove=5pt,
  skipbelow=5pt
  ]
  \begin{theorem}}
  {\end{theorem}\end{mdframed}}
\newcommand\id{\text{\normalfont id}}
\newcommand\tr{\text{Tr}}
\newcommand\Chi{\raisebox{0.1cm}{\scalebox{1.3}{$\chi$}}}
\newcommand\abs[1]{\vert #1 \vert}
\newcommand\Abs[1]{\left\vert #1 \right\vert}
\newcommand\ABS[1]{\Big\vert #1 \Big\vert}
\newcommand\norm[2]{\Vert #1 \Vert_{#2}}

\newcommand\ceil[1]{\left\lceil #1 \right\rceil}
\newcommand\floor[1]{\left\lfloor #1 \right\rfloor}
\newcommand\D{\text{d}}
\newcommand\supp{\text{supp}\,}
\newcommand\sgn{\,\text{\normalfont sign}\,}
\newcommand\diam{\text{diam}}
\newcommand\Morse{\text{\normalfont Morse}\hspace{0.03cm}}
\newcommand\RE{\text{Re}}
\newcommand\IM{\text{Im}}
\newcommand\im{\text{im}\,}
\newcommand\ind{\text{ind}}
\newcommand\INT{\text{\normalfont int}}
\newcommand\spn{\text{span}}
\newcommand\Hess{\text{\normalfont Hess}\,}
\newcommand\link{\text{\normalfont link}}
\newcommand\Link{\text{\normalfont Link}}
\newcommand\bra[1]{\big\langle #1 \big\vert}
\newcommand\ket[1]{\big\vert #1 \big \rangle}
\newcommand\length{\text{length}}
\newcommand\const{\text{const}}

\newcommand\dist{\text{dist}}
\newcommand\I{\,\normalfont\textbf{I}\hspace{0.02cm}}
\newcommand\II{\,\normalfont\textbf{II}\hspace{0.02cm}}
\newcommand\III{\,\normalfont\textbf{III}\hspace{0.02cm}}
\newcommand\oacos{\frac{\overline{\arccos}}{\pi}}

\newcommand\circreflex{\hspace{0.1cm}\rotatebox{90}{\hspace{-0.1cm}$\circlearrowright$}}
\newcommand\wind{\text{wind}}

\newcommand\diag{\text{diag}}

\newcommand\Mas{\text{Mas}}

\title{A Poincaré-Birkhoff theorem for non-convex billiard tables}
\author{Tobias Witt}
\address{Lehrstuhl für Geometrie und Analysis, RWTH Aachen University, Pontdriesch 10-12, D-52062 Aachen, Germany}
\email{witt@mathga.rwth-aachen.de}
\date{November 30, 2026}



\begin{document}

\begin{abstract}
    Consider a disk-like billiard table with smooth, possibly non-convex boundary, admitting an intersecting pair of 2-bounce orbits A and B. Under a sharp condition on the lengths and endpoint curvatures of A and B, we prove the existence of $\infty$-many primitive periodic orbits with prescribed linkings and quadratic growth in the number of bounce points. For elliptic billiard tables, these are distinct from the orbits predicted by the classical Poincaré-Birkhoff theorem. 
    The proof builds on a generalization of the Morse index that ties the billiard geometry and holomorphic curve methods from symplectic field theory in a sharp quantitative way.
\end{abstract}
\maketitle
\section{Main result}\label{Sec-IntroMainResult}
We use quantitative index estimates and holomorphic curve methods to prove a Poincaré-Birkhoff type multiplicity theorem for possibly non-convex billiard tables. Our approach approximates the billiard dynamics by Reeb flows and uses precise index control to import techniques from symplectic field theory (SFT).
We study Birkhoff billiards in a disk-like, possibly non-convex domain with smooth boundary. A particle moves along straight lines in the interior and undergoes specular reflection at the boundary. To any 2-bounce orbit $\mathcal O$ connecting points $p_1,p_2 \in \partial \Omega$, we associate an \textit{asymptotic reduced rotation number} $\theta_{\mathcal O}\in [0,1]$ that depends only on the scale-invariant combinations $\kappa_1 L$, $\kappa_2L$ of the length $L=\dist(p_1,p_2)$ with the curvatures $\kappa_{1,2} =\kappa(p_{1,2})$ of $\partial \Omega$ at the endpoints $p_{1,2}$. 
\begin{ftheo}\label{Thm-Main}
Let $\Omega\subset \mathbb R^2$ be disk-like, possibly non-convex billiard table with smooth boundary. Suppose $\Omega$ admits an intersecting pair of 2-bounce orbits A and B without boundary tangencies. 
    Then for any coprime $(p,q)\in\mathbb N\times \mathbb N$ satisfying
    \begin{equation*}
        \frac{p}{q}>\theta_A +\frac{3}{N}\,,
        \hspace{0.8cm}
        \frac{q}{p}> \theta_B + \frac{3}{N}\,,
        \hspace{0.8cm}
        p,q>N
        \hspace{0.5cm}
        \text{with a suitable $N>0$,}
    \end{equation*}
    there exists a periodic billiard orbit $\mathcal Q=\mathcal Q_{(p,q)}$ linking $p$ times with A and $q$ times with B. This orbit has at most $2(p+q)$ bounce points and length $\lesssim \sqrt{p^2+q^2}$.
\end{ftheo}
\begin{figure}
    \centering
    \resizebox{\linewidth}{!}{
    \includegraphics{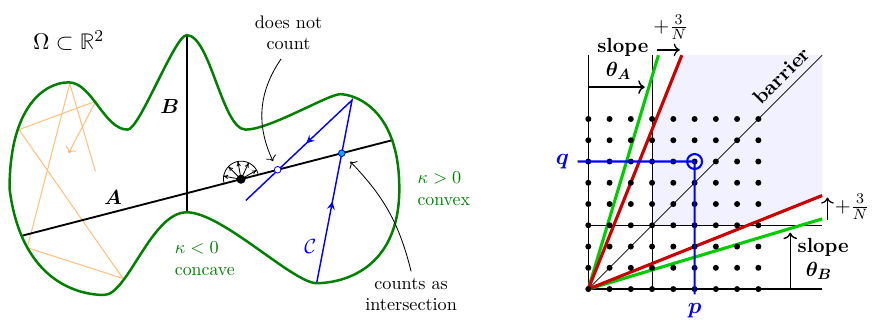}
    }
    \caption{A typical billiard orbit will not close up within $M$ reflections. Theorem \ref{Thm-Main}, however, predicts $\infty$-many periodic orbits distinguished by their linkings with the 2-bounce orbits A and B. These orbits correspond to coprime points $(p,q)$ in a cone spanned by the characteristic numbers $\theta_{A,B}$. Their number grows quadratically in the number of reflections.}
    \label{fig:MainTheorem}
\end{figure}
\subsection{Significance}
The following five aspects of Theorem \ref{Thm-Main} are discussed in more detail in Section \ref{SuperSec-Discussion}:
\begin{description}
    \item[Dynamical Consequences]  A billiard table with $\theta_A\theta_B<1$ admits $\infty$-many distinct periodic orbits, whose number grows asymptotically quadratic in the number of bounce points and therefore the length.
    \item[Wide applicability] $\theta_{\mathcal O}$ depends only on local data of the 2-bounce orbit $\mathcal O$, namely its length and endpoint curvatures. Symmetry assumptions are not required and $\Omega$ can be wildly non-convex.
    \item[Sharpness] On a circular table, a periodic orbit has the same linking with every 2-bounce orbit. Indeed, $\theta_A=\theta_B=1$, so Theorem \ref{Thm-Main} does not produce orbits with coprime $(p,q)$. For an ellipse with short axis $B$ and long axis $A$,  $\theta_B<\theta_A=1$, so Theorem \ref{Thm-Main} yields $\infty$-many orbits distinguished by $(p,q)$.
    \item[Novelty in the convex case]  For an ellipse, all $(p,q)$-orbits from Theorem \ref{Thm-Main} have rotation number $\frac{1}{2}$. The classical Poincaré-Birkhoff theorem predicts only $2$ orbits per rotation number.
    \item[Bridge to SFT]  Index conditions from holomorphic curves and symplectic field theory combine with our billiard analysis in a sharp quantitative way. See \eqref{Eq-HeuristicNonCollapsing}.
\end{description}

\begin{figure}
    \centering
   \resizebox{\linewidth}{!}{
   \includegraphics{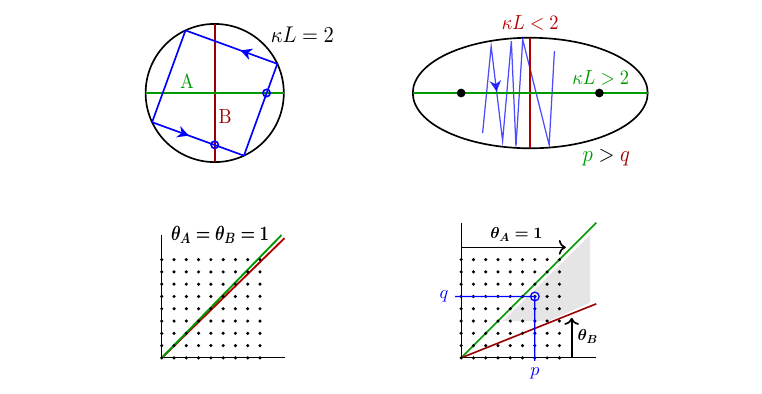}
   }
    \caption{Illustrating the sharpness of Theorem \ref{Thm-Main}. In a circle, coprime linkings $(p,q)$ are impossible. For an ellipse, the cone from Figure \ref{fig:MainTheorem} opens up, producing $\infty$-many periodic orbits of rotation number $\frac{1}{2}$.}
    \label{fig:EllipseCircle}
\end{figure}

\subsection{Quantitative fine-structure}
The numbers $\theta_{\mathcal O}$ are computed in terms of the table geometry, but carry information about the billiard-approximating Reeb flows. Explicitly, 
\begin{equation}\label{Eq-Theta}
    \theta_{\mathcal O}= \oacos \left(\sgn\Big(1-\frac{\kappa_1+\kappa_2}{2}L\Big)\,\sqrt{\Big[(1-\kappa_1 L)(1-\kappa_2L)\Big]^+}\;\right)
\end{equation}
where $\oacos(x)$ equals $1$ for $x\leq -1$, $\frac{1}{\pi}\hspace{0.05cm}\arccos(x)$ for $x\in[-1,1]$ and $0$ for $x\geq 1$.
For $\kappa_1=\kappa_2=\kappa$, this simplifies to 
\begin{equation*}
    \theta_{\mathcal O}= \oacos \big(1-\kappa\hspace{0.01cm} L\big)
    =\begin{tikzpicture}[yscale=0.5,xscale=0.6,baseline=(current bounding box.center)]
        \draw[->,opacity=0.7,line width=0.7pt] (-3.5,0)--(4,0)node[below,scale=0.8]{$x$};
        \draw[line width=0.7pt] (-1,0.15)--(-1,-0.15)node[below,scale=0.9,xscale=0.9]{$-1$};
        \draw[line width=0.7pt] (1,0.15)--(1,-0.15)node[below,scale=0.9,xscale=0.9]{$+1$};
        \draw[densely dotted,orange] (1,2)--(1,0);
        \draw[densely dotted,orange] (-0.2,2)--(-0.2,0);
        \draw[->,orange!80!black,line width=0.8pt] (1,1.7)--node[above,yshift=0.1cm,scale=0.9,xscale=0.9]{$1-\kappa L$}(-0.2,1.7);
        \draw[line width=1pt,blue] (-3,2)--node[above,scale=0.8]{$1$}(-1,2) plot[domain=-90:90,samples=100] ({sin \x},{1-\x/90}) 
        (1,0)--node[above,scale=0.8]{$0$}(3,0);
        \node[scale=0.9,xscale=0.9, blue!80!black] at (3.2,2) {$\bm{\frac{1}{\pi}\, \overline{\arccos}(x)}$};
    \end{tikzpicture}
    \,.
\end{equation*}
Note that $\theta_{\mathcal O}$ is determined by the second derivatives of $\partial \Omega$ at the endpoints $p_{1}$ and $p_2$, so Theorem \ref{Thm-Main} does not require any symmetry assumption on $\Omega$ and applies also to non-convex billiard tables, for which classical methods do not apply.

\subsection{Ingredients for the proof}
As a key ingredient, we use the following result on quadratic growth of Reeb orbits in the presence of a Hopf link:

\begin{theorem}[Hryniewicz-Momin-Salomão \cite{HMS}]\label{Thm-HMS}
    Let $\alpha=\mathfrak f\alpha_0$ be a positive rescaling of the standard contact form on $S^3$ for which the standard Hopf link $L_0\sqcup L_1$ is realized as a pair of Reeb orbits with reduced rotation numbers $\theta_0, \theta_1 \in [0,1]$. Then for any pair of coprime integers $(p,q)$ with $\theta_0 < \frac{p}{q}<\theta_1^{-1}$ there exists a closed Reeb orbit $\gamma_{(p,q)}$ linking $p$ times with $L_0$ and $q$ times with $L_1$.
\end{theorem}

However, we are faced with billiard-specific challenges.
Adopting the \textit{penalization method} of Benci-Giannoni \cite{BenciGia} and Albers-Mazzucchelli \cite{AM}, we approximate the billiard dynamics by Reeb flows on contact-type energy hypersurfaces $\Sigma_\zeta=H_\zeta^{-1}(E)$ of mechanical Hamiltonians 
$H_\zeta(q,p)=\frac{1}{2}\abs{p}^2+ f_\zeta(\tilde U)$. The pair of 2-bounce orbits A and B lifts to a Hopf link of Reeb orbits in $\Sigma_\zeta\cong S^3$. Conversely, any sequence of Reeb orbits $\gamma(t)=(q(t),p(t))$ with bounded action and index yields a limiting billiard orbit in $\Omega$.\\[0.2cm]
\begin{figure}
    \centering
    \resizebox{\linewidth}{!}{
    \includegraphics{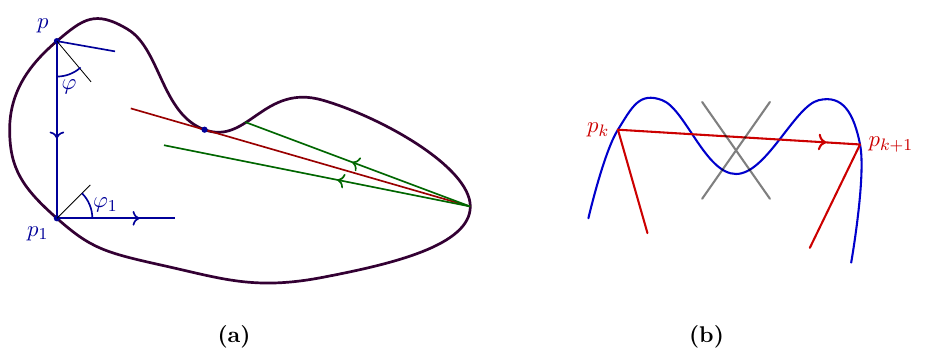}
    }
    \caption{Results about convex billiards are typically based on the continuity of the billiard map or variational techniques. For non-convex tables, the billiard map becomes discontinuous (a), and critical points of the length functional may no longer represent actual billiard orbits (b).}
    \label{fig:BilliardMap}
\end{figure}
The proof of Theorem \ref{Thm-Main} builds on three independent ingredients:
\begin{enumerate}[label=\textbf{\arabic*.}]
    \item An interpretation of the Morse index of a periodic orbit $q(t)\in \mathbb R^2$ as counting the negative energy eigenstates of a \textbf{stationary Schrödinger equation} 
    \begin{equation*}
        [-\partial_t^2+V]\hspace{0.03cm}\Psi =E \hspace{0.03cm}\Psi 
        \hspace{1cm}
        V=-\nabla^2 f_\zeta(\tilde U)\big\vert_{q(t)} \hspace{0.15cm},
    \end{equation*}
    its invariance properties under deformations of the Schrödinger potential $V$,
    convergence to a singular limiting potential of delta peaks, and computations using monodromy matrices $M\in SL(2,\mathbb R)$.
    \item Precise estimates, to subleading order in $\zeta$, of the \textbf{interaction time} between the billiard ball and the mechanical potential $f_\zeta(\tilde U)$. 
    \item A refinement of the \textbf{neck stretching} procedure from \cite{HMS} to account for the Conley-Zehnder indices of the orbits $\gamma_{(p,q)}$. In a global trivialization, these will be given as
    \begin{equation}\label{Eq-CZpq}
        CZ(\gamma_{(p,q)})=2\,(p+q)\,.
    \end{equation}
\end{enumerate}
Ingredient \textbf{1} allows us to prove:
\begin{prop}\label{prop:A}
    The reduced rotation number of the canonical lifts of a 2-bounce orbit~$\mathcal O$  satisfies 
    $\lim_{\zeta\rightarrow 0}\hspace{0.02cm} \theta\hspace{0.01cm}(\mathcal O_\zeta)= \theta_{\mathcal O}$ with $\theta_{\mathcal O}$ from \eqref{Eq-Theta}.
\end{prop}\label{prop:B}
Conversely, the combination of ingredients \textbf{1} and \textbf{2} yields:
\begin{prop}
    For orbits $q_\zeta$ converging to the k-fold cover of a 2-bounce orbit $\mathcal O$, \\ one has \hspace{0cm}
    $Morse(q_\zeta)\leq 2k \cdot [\theta_{\mathcal O} +1 +0^+]+2$.
\end{prop}
By the index bound \eqref{Eq-CZpq}, the $(p,q)$-orbits from Theorem \ref{Thm-HMS} converge to a billiard orbit $\mathcal Q$. To ensure that $\mathcal Q$ is not a multiple cover of one of the 2-bounce orbits A or B, and therefore has well-defined linking with both, we combine \textbf{3} and Proposition B. This yields the following \textbf{non-collapsing argument}, here ignoring constant index shifts to be accounted for by the cutoff factor $N$: 
Suppose by contradiction that $\mathcal Q=A^k$. Then $k=\link(\mathcal Q,B)=q$ yields
\begin{equation}\label{Eq-NonCollapsing}
    2q\cdot \Big[\frac{p}{q}+1\Big]=CZ(\gamma_{(p,q)})\leq 2q \cdot \big[\theta_{A} +1 +0^+\big]
\end{equation}
in contradiction to $\frac{p}{q}> \theta_A$. 
The left hand side in \eqref{Eq-NonCollapsing} comes from holomorphic curves and SFT, whereas the right hand side knows only about billiards. Both worlds tie together miraculously.

\begin{figure}
    \centering
    \resizebox{\linewidth}{!}{
    \includegraphics{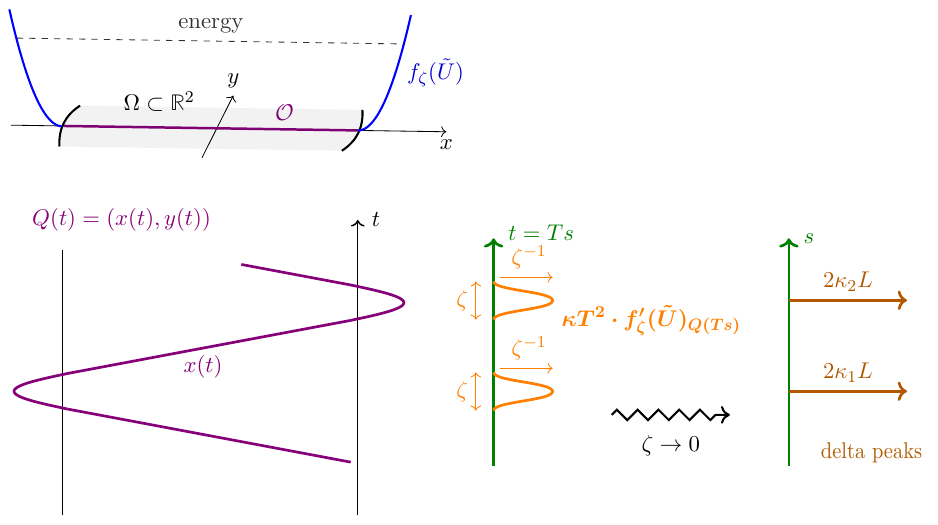}
    }
    \caption{Illustrating the canonical lifts $(x(t),y(t)\equiv 0)$ of a 2-bounce orbit $\mathcal O$ to the billiard approximating system with mechanical potential $f_\zeta(\tilde U)$. In the limit $\zeta\rightarrow 0$, the $y$-component of the Hessian $\nabla^2 f_\zeta(\tilde U)$ converges to a sum of delta peaks, explaining the fine-structure of the Morse index in terms of the geometric data $\kappa_{1,2}L$.}
    \label{fig:PeakConvergence}
\end{figure}

\section{Discussion of the result}\label{SuperSec-Discussion}
\subsection{Linking and dynamical consequences}
Theorem \ref{Thm-Main} distinguishes billiard orbits $\mathcal Q$ by their geometric linking.
The linking number $\link(\mathcal Q,\mathcal O)$ of $\mathcal Q$ with a tangency-free 2-bounce orbit $\mathcal O$ is defined as follows: 
Pick an orientation on $\mathcal Q$. With $\mathcal O$ dividing the table $\Omega \setminus \mathcal O = I \sqcup II$ into two halves, $\link(\mathcal Q,\mathcal O)$ is the number of intersections where $\mathcal Q$ passes from $I$ to $II$, i.e., $\frac{1}{2}$ times the total number of intersections. It is allowed for $\mathcal Q$ and $\mathcal O$ to share a bounce point in $\partial \Omega$, see §\ref{Sec-Linking}.\\[0.1cm]
As the linkings $(p,q)$ in Theorem \ref{Thm-Main} are coprime, $\mathcal Q=\mathcal Q_{(p,q)}$ cannot be the multiple cover of another billiard orbit. Hence:
\begin{corollary}
    If $\theta_A$ and $\theta_B$ are not both equal to $1$, then $\Omega$ has $\infty$-many distinct periodic orbits.
\end{corollary}
Counting coprime pairs $(p,q)$ as in \cite{Albach-S2} Lemma 2.4, we infer from Theorem \ref{Thm-Main} the following quadratic growth estimate:
\begin{corollary}\label{Cor-QuadGrowth}
$ P_{bounce}(M) :=
        \# \{ \text{closed billiard orbits with at most $\floor{M}$ bounce points}\}$\\
grows like
    \begin{equation}\label{Eq-QuadGrowth}
        \liminf_{M\rightarrow \infty} \,\frac{\log(P_{bounce}(M))}{\log(M)} \geq 2 \,.
    \end{equation}
\end{corollary}
Since every billiard orbit satisfies
\begin{equation*}
    \length \leq \diam(\Omega)\cdot \# \{\text{bounce points}\}\,,
\end{equation*}
Corollary \ref{Cor-QuadGrowth} is stronger than a growth estimate in terms of the length: \\
For
$P_{length}(L) := \#\{\text{billiard orbits of length $\leq L$}\}$
we get 
\begin{equation*}
    P_{length}(L) \;\geq\; P_{bounce}\left(\frac{L}{\diam(\Omega)}\right)\;\geq\, \left[\frac{L}{\diam(\Omega)}\right]^{2-0^+}
\end{equation*}
as a result of \eqref{Eq-QuadGrowth}. 

\subsection{Sharpness of Theorem \ref{Thm-Main}}
Consider the family of ellipses
\begin{equation*}
    a\in[1,\infty)\longmapsto 
    \Omega_a =\left\{ (x,y)\in \mathbb R^2 \,\bigg\vert\; \frac{x^2}{a^2}+y^2 <1\right\}
\end{equation*}
with 2-bounce orbits A and B along the major and minor axes, respectively. 
For the circle $a=1$, every periodic orbit has equal linking with A and B. In fact, $\theta_A=\theta_B=1$, so the admissible cone in Figure \ref{fig:EllipseCircle} collapses along the diagonal.
For $a>1$, however, $\theta_B<\theta_B=1$. The cone opens up and Theorem \ref{Thm-Main} guarantess $\infty$-many periodic orbits distinguished by their coprime linkings $(p,q)$.
These belong to the family of orbits with hyperbolic caustics, intersecting A between the focal points of the ellipse: Unlike orbits with elliptic caustics, they have different linking numbers with A and B (\cite{FierobeKaloshinSorrentino-Lectures}, \cite{Stachel-Ellipse}).

\subsection{Comparison with the classical Poincaré-Birkhoff theorem}
We compare Theorem \ref{Thm-Main} to the classical Poincaré-Birkhoff theorem, in the case where $\Omega$ is strictly convex. For strictly convex tables, there exist at least two 2-bounce orbits A,B, and any pair of 2-bounce orbits has to intersect.
Theorem \ref{Thm-Main} applies whenever the length and endpoint curvatures of A and B put us in the \textit{non-resonant} case $\theta_A\,\theta_B<1$. \\[0.2cm]
The classical Poincaré-Birkhoff theorem distinguishes orbits by their \textit{number of bounce points} $n$ and \textit{winding number} $m$. The winding number replaces each billiard ray by the corresponding counterclockwise segment along $\partial \Omega$ and records the number of full turns.
\begin{theorem}[Poincaré-Birkhoff \cite{Poincare-LastThm, Birkhoff1913, Birkhoff-BilliardPaper}, cf.\ \cite{KatokHasselblatt} Thm.~9.3.7, \cite{FierobeKaloshinSorrentino-Lectures} Thm.~1.1]\label{Thm-PB}
    For any coprime $(m,n)$ with $\frac{m}{n}$ in the twist interval $(0,1)$, there exist two billiard orbits of period $n$ and winding $m$.
\end{theorem}

\begin{figure}
    \centering
    \resizebox{\linewidth}{!}{
    \includegraphics{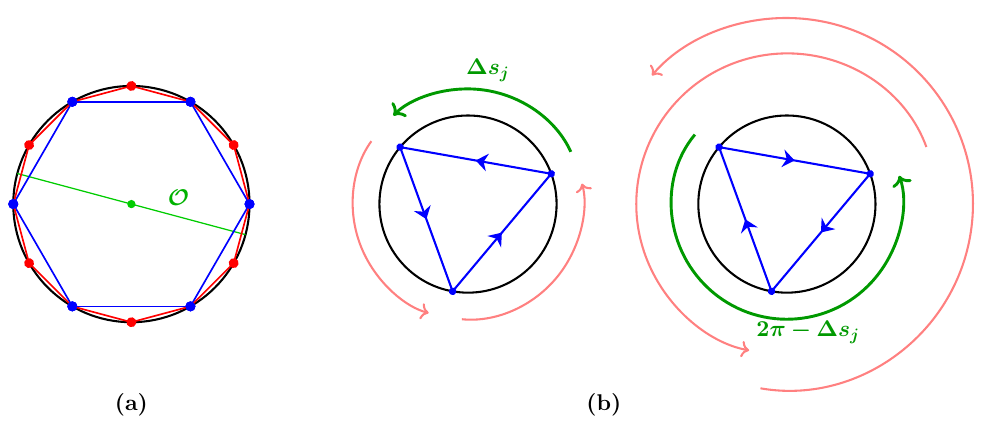}
    }
    \caption{(a) The period can get arbitrarily large, even if the linking with any 2-bounce orbit stays the same. (b) Reversing the orientation of a periodic orbit preserves its linkings with 2-bounce orbits. The winding number $m=\frac{1}{2\pi}\sum_{j=1}^n \Delta s_j$, however, transforms as $m\mapsto n-m$.}
    \label{fig:LinkingBounceWinding}
\end{figure}

Theorems \ref{Thm-Main} and \ref{Thm-PB} are mutually independent, even for strictly convex tables:\\
\textit{1.} Figure \ref{fig:LinkingBounceWinding} shows that one cannot determine the period or winding of a billiard orbit from its linkings with 2-bounce orbits. \\
\textit{2.} In our example of the ellipse, all orbits $\mathcal Q_{(p,q)}$ from Theorem \ref{Thm-Main} must have hyperbolic caustics, to allow for different linkings with A and B. Orbits of this type have rotation number $\frac{m}{n}=\frac{1}{2}$. Thus, we obtain $\infty$-many periodic orbits of rotation number $\frac{1}{2}$ whereas the classical Poincaré-Birkhoff theorem only predicts two.\\[0.1cm]
The proof of Theorem \ref{Thm-PB} fails to extend to non-convex tables:
Theorem \ref{Thm-PB} can be proved by finding critical points to the length functional $\mathcal L$ (cf.\ \cite{FierobeKaloshinSorrentino-Lectures}). For a non-convex table, $\mathcal L$ is still well-defined, but its critical points may no longer represent actual billiard orbits. As in Figure \ref{fig:BilliardMap}(b), a line segment may travel through the forbidden region $\mathbb R^2\setminus \bar \Omega$ without leaving an imprint on $\mathcal L$. \\[0.1cm]
By work of Benci-Giannoni \cite{BenciGia}, every smooth billiard table $\Omega\subset \mathbb R^2$ admits a periodic orbit with at most 3 bounce points. Tabachnikov (\cite{Tabachnikov-BookGeometryBilliards} p. 104) provides examples of a billiard table with a 2-bounce, but no 3-bounce orbits, and conversely a billiard table with a 3-bounce, but no 2-bounce orbits. 
For billiard tables that admit an intersecting pair of 2-bounce orbits A and B, our results (Theorem \ref{Thm-Main} and Corollaries) extend the result of Benci-Giannoni to assert the existence of $\infty$-many distinct periodic orbits.

\section{Methods and proof strategy}
\subsection{Basic setup and conceptual background}\label{Subsec-BackgroundSetup}
Inspired by the penalization method of Benci-Giannoni \cite{BenciGia} and Albers-Mazzucchelli \cite{AM}, we approximate the billiard dynamics by Newtonian systems with mechanical potentials $f_\zeta(\tilde U)$, vanishing on the interior of the billiard table and getting steeper as $\zeta\rightarrow 0$. Here $\tilde U\in C^\infty(\mathbb  R^2)$ is a boundary-defining function for $\Omega$. Under mild assumptions on $f_\zeta(\cdot)$ in the limit $\zeta\rightarrow 0$ (see §\ref{Sec-Penalization} and Proposition \ref{Prop-BilliardApprox}), every sequence of Newtonian orbits with bounded period and index admits a subsequence converging to a billiard orbit. The approximating dynamics can be rephrased as a Hamiltonian flow. At fixed energy, our 2-bounce orbits lift to a pair of Hamiltonian orbits $A_\zeta \sqcup B_\zeta$ for given $\zeta$. 
In §\ref{Sec-Reeb} and §\ref{Sec-HopfLink}, we interpret the Hamiltonian dynamics of energy $E$ as a Reeb flow on the standard $S^3$, while identifying $A_\zeta\sqcup B_\zeta$ with the standard Hopf link.
This allows us to apply Theorem \ref{Thm-HMS}, subject to the refinements described below.

\subsection{Background on Robbin-Salamon and Conley-Zehnder indices}
Fix a symplectic trivialization $\tau$ of the contact structure $(\xi=\ker\alpha,\D \alpha)$ along a closed Reeb orbit $\gamma$. Denote by $\Phi(t)\in Sp(\mathbb R^2)$ the trivialization by $\tau$ of the linearized Reeb flow along $\gamma(t)$.
With $\Phi$, we associate the spectral Conley-Zehnder index $CZ_\tau(\gamma)\in \mathbb Z$ (\cite{HWZ-Properties2-EmbeddingControls},\cite{HWZ-GSS}, cf.\ \cite{FvK} §11.2). Its relation to the Robbin-Salamon index $RS(\Phi)\in \frac{1}{2}\mathbb Z$ from \cite{RS-Maslov} is given by
\begin{equation*}
    CZ_\tau(\gamma)= RS(\Phi)-\frac{1}{2}\dim\ker(\Phi(T)-\id),
\end{equation*}
where $\Phi(T)$ is the monodromy matrix after one period
(see \cite{TW-MorseCZ} §2.4). 
Suppose $\tau$ is induced from a global trivialization of $\xi$ and abbreviate $CZ_\tau(\gamma)=CZ(\gamma)$ is this case.
As explained in \cite{TW-MorseCZ}, one can relate 
\begin{equation*}
    CZ(\gamma) = \Morse(q) +  \epsilon ,\hspace{0.2cm} \epsilon\in\{0,1\}
\end{equation*}
to the Morse index of the underlying Newtonian orbit $q$, including for degenerate orbits. In particular, iterations yield the same mean index
\begin{equation*}
    \overline{CZ}(\gamma) = \lim_{n\rightarrow \infty} \frac{CZ(\gamma^n)}{n}
    =\lim_{n\rightarrow \infty}\frac{\Morse (q^n)}{n}=\overline{\Morse}(q)\,.
\end{equation*}
We define the rotation number $\rho(\gamma)=\frac{1}{2}\overline{CZ}(\gamma)$ and the reduced rotation number $\theta(\gamma)=\rho(\gamma)-1$, as used in Theorem \ref{Thm-HMS}.

\subsection{Index computations as a source of decisive information}
To interpret the output of Theorem \ref{Thm-HMS}, we will need the following observation from Sections \ref{SuperSec-SFT} and \ref{Sec-NonCollapsing}:
\begin{proposition}[Index of a (p,q)-orbit]\label{Prop-2(p+q)-INTRO}
\phantom{a}\\
    With respect to a global trivialization of $(\xi,\D\alpha)$, the orbit $\gamma_{(p,q)}$ from Theorem \ref{Thm-HMS} can be chosen to have Conley-Zehnder index
    \begin{equation*}
        CZ(\gamma_{(p,q)})=2(p+q)+ \epsilon,
        \hspace{0.5cm} 
        \epsilon\in 
        \{-2,-1, 0\}\,.
    \end{equation*}
\end{proposition}
The proof combines an analysis of the trivializing frames used by Hryniewicz, Momin and Salomão \cite{HMS} with a refinement of their neck stretching procedure so that in the SFT-limit we obtain Fredholm-regular curves with unique positive ends. \\[0.1cm]
Proposition \ref{Prop-2(p+q)-INTRO} will be important for our non-collapsing proof in §\ref{Sec-NonCollapsing}. First, however, we have to verify that our input satisfies the conditions for Theorem \ref{Thm-HMS}.
For this purpose, we use the following result from §\ref{Sec-CalcMeanIndex}: 
\begin{proposition}[Reduced rotation number of a 2-bounce orbit]\label{Prop-MeanIndexINTRO}\phantom{a}\\
Let $\mathcal O$ be a 2-bounce orbit connecting $p_1,p_2 \in \partial \Omega$. Denote by $L=\dist(p_1,p_2)$ and $\kappa_{1,2}=\kappa(p_{1,2})$ its geometric length and endpoint curvatures, respectively. \\
     Consider the canonical lift $\mathcal O_\zeta$ of $\mathcal O$ to the Hamiltonian system $H_\zeta(q,p)$. \\
     Then in the limit $\zeta\rightarrow 0$, the reduced rotation number of $\mathcal O_\zeta$ will approach
    \begin{equation}\label{Eq-ThetaProp}
       \theta_{\mathcal O}= \lim_{\zeta\rightarrow 0} \theta(\mathcal O_\zeta) = 
        \oacos \left(\sgn\Big(1-\frac{\kappa_1+\kappa_2}{2}L\Big)\,
    \sqrt{\Big[(1-\kappa_1 L)(1-\kappa_2 L)\Big]^+}\;\right) 
    \end{equation}
    recovering the expression from \eqref{Eq-Theta}.
\end{proposition}
This formula has interesting properties. For example if $\kappa_1 L =1$, so that $p_2$ lies at the center of the osculating circle for $p_1\in \partial\Omega$,  $\theta_{\mathcal O}$ is independent of the other curvature $\kappa_2$. Generally, whenever $(1-\kappa_1L)(1-\kappa_2L)\leq 0$, automatically $\theta_{\mathcal O}=\frac{1}{2}$. 

\begin{remark}[Relation to the linearized billiard map]
    Our formula \eqref{Eq-ThetaProp} for the asymptotic reduced rotation number admits an interpretation in terms of the classical billiard map $\mathcal F:\mathbb R/\mathcal L\mathbb Z \times (-1,1)\circreflex\,$, $(l,\eta)\mapsto (l',\eta')$, where $\eta=\cos(\varphi)$ encodes the post-collisional angle and $l$ is an arclength parametrization of $\partial \Omega$. At a 2-bounce orbit, the billiard map alternates between $u_i=(l_i,\eta_i)$, $i=1,2$. Its linearization reads
    \begin{equation*}
    \begin{bmatrix}
        \D l \\ \D \eta
    \end{bmatrix}
    \circ D_{u_1}\mathcal F
    = 
    \underbrace{
    \begin{bmatrix}
        \kappa_1 L -1 & -L \\
        \kappa_1 +\kappa_2 -\kappa_1\kappa_2 L & \kappa_2L-1
    \end{bmatrix}
    }_{=: \,M_1}
    \begin{bmatrix}
        \D l \\\D \eta
    \end{bmatrix}\,.
\end{equation*}
where for the endpoint curvatures $\kappa_i$ at $l_i$ we use opposite sign conventions to \cite{ChernovMarkarian} p.35 Equation (2.26). For 
\begin{equation*}
  \begin{bmatrix}
\D l \\\D \eta    
\end{bmatrix}
\circ D_{u_2}\mathcal F 
=M_2 \begin{bmatrix}
    \D l \\ \D \eta
\end{bmatrix}  
\end{equation*}
we flip the roles of $\kappa_1$ and $\kappa_2$. Equation \eqref{Eq-ThetaProp} becomes
\begin{equation*}
    \theta_{\mathcal O} =
    \oacos \left(\sgn \Big( -\frac{1}{2} \tr\, M_1 \Big) \sqrt{\frac{1}{2}\Big[1+\frac{1}{2}\tr\, M_1M_2\Big]^+} \hspace{0.1cm}\right)
\end{equation*}
and in the case $\kappa_1=\kappa_2=\kappa$, $M_1=M_2=M$,
\begin{equation*}
    \theta_{\mathcal O} = \oacos\left(\frac{1}{2}\tr(M)\right)\,.
\end{equation*}
For $M\sim \diag (e^{i\Theta},e^{-i\Theta})$ elliptic, $\pi\theta_{\mathcal O}$ recovers the principal rotation angle of the classical billiard map.
\end{remark}

\subsection{Introducing the Schrödinger index}
For Proposition \ref{Prop-MeanIndexINTRO}, we compute the Morse indices of all iterates of the canonical lifts using the general framework of Schrödinger indices introduced in §\ref{SuperSec-IntroducingSchroedinger} and §\ref{SuperSec-ComputingSchroedinger}.\\[0.1cm]
The \textbf{Schrödinger index} $\mu(V)\in \mathbb N$ (appearing in two versions $\mu=\mu_\pm$) is a number associated to any loop of symmetric $d\times d$-matrices 
$V\in L^\infty(\mathbb R/\mathbb Z, Sym(\mathbb R^d))$ and counts solutions to the stationary Schrödinger equation 
\begin{equation}\label{Eq-SchrödingerEquation}
    \big[-\partial_t^2+V\big]\Psi =E \hspace{0.02cm}\Psi, 
    \hspace{0.3cm} \Psi\in W^{1,2}(\mathbb R/\mathbb Z, \mathbb R^d)\,,
\end{equation}
of energy $E<0$ for $\mu_-$ and
energy $E\leq 0$ for $\mu_+$.\\[0.1cm]
It has the following immediate properties:
\begin{itemize}[itemsep=0.1cm]
    \item (Monotonicity) $V_1 \leq V_2$ (pointwise a.e. as quadratic forms)\\[0.05cm]
    \phantom{a}\hspace{2.5cm} implies  $\mu(V_1)\geq \mu(V_2)$.
    \item (Splitting) For a block-diagonal $V=V_1\oplus V_2$, \\[0.05cm]
     \phantom{a}\hspace{1.8cm}$\mu(V_1\oplus V_2)=\mu(V_1)+\mu(V_2)$\,.
\end{itemize}
Our definition is inspired by Duistermaat \cite{Dui} who defines the Morse index of a $T$-periodic Newtonian orbit $q(T\bullet):\mathbb R/\mathbb Z\longrightarrow \mathbb R^2$ as the Schrödinger index
\begin{equation*}
    \Morse(q) := \mu_- \left(- T^2 \Hess\big[f_\zeta(\tilde U)\big]\Big\vert_{q(T\bullet)}:\mathbb R/\mathbb Z \longrightarrow Sym(\mathbb R^2)\right)
\end{equation*}
of the Hessian $\Hess\big[f_\zeta(\tilde U)\big]= \nabla^2 f_\zeta(\tilde U) =
\big[\partial_i\partial_j f_\zeta(\tilde U)\big]_{i,j}$ along $q$. \\[0.1cm]
The abstract formulation allows to control $\mu_\pm$ under deformations of $V$, and
extends to singular limits where $V$ is replaced by a sum of delta peaks $\sum \hat V_i\delta (\bullet-s_i)$.\\[0.1cm]
Along a 2-bounce orbit, $-T^2 \Hess[f_\zeta(\tilde U)]_{q(\cdot)}$ splits into a longitudinal contribution, bounded by box potentials, and a transverse contribution approaching the singular potential $-2\kappa_1\,L \delta(\bullet-1)-2\kappa_2L \,\delta(\bullet-2)$. This allows us to compute the asymptotics of the reduced rotation number \eqref{Eq-ThetaProp}.

Our computations of the Schrödinger index are based on the monodromy matrices $M_E(V)\in Sp(\mathbb R^{2d})$, obtained by solving the first order ODE associated with \eqref{Eq-SchrödingerEquation}.
Crucially, $ M_E(V_1\ast V_2) = M_E(V_1)\,M_E(V_2)$
is well-behaved under concatenation of Schrödinger potentials 
\newcommand{\PotentialBlue}[1]{
\begin{scope}[xshift= #1 cm, blue, line width=1pt]
\draw[xscale=0.5]
(0,0) to[out=0, in=180] 
(0.5,-1) to[out=0, in=180] 
(1,-0.6) to[out=0, in=180]
(1.5,-1.2) to[out=0, in=180]
(2,-0.7) to[out=0, in=180]
(2.5,-1) to[out=0, in=180]
(3,0)--(4,0);
\end{scope}
}
\newcommand{\PotentialRed}[1]{
\begin{scope}[xshift= #1 cm, red, line width=1pt]
\draw[xscale=0.5]
(0,0)--(0.1,0) to[out=0, in=180] 
(0.6,-1.2) to[out=0, in=180] 
(1.1,-0.4) to[out=0, in=180]
(1.5,-1) to[out=0, in=180]
(2,-0.6) to[out=0, in=180]
(2.5,-1.3) to[out=0, in=180]
(3,0)--(4,0);
\end{scope}
}
\newcommand\ScaleArrow[2]{
\begin{scope}[xshift= #1 cm,yshift=-1.5cm, line width=0.6pt]
\draw[<-] (-0.1,0)node[below]{$s$}--(#2,0);
\end{scope}
}
\newcommand\BraLeft[1]{
\begin{scope}[xshift=#1 cm, line width=1pt]
\draw[xshift=-0.4cm] (0.1,0.3)--(0,0.3)--(0,-1.9)--(0.1,-1.9);
\end{scope}
}
\newcommand\BraRight[1]{
\begin{scope}[xshift=#1 cm, line width=1pt]
\draw[xshift=0.2cm] (-0.1,0.3)--(0,0.3)--(0,-1.9)--(-0.1,-1.9);
\end{scope}
}
\begin{equation*}
    \begin{tikzpicture}
    \BraLeft{0}
        \PotentialBlue{0}
        \ScaleArrow{0}{2}
        \draw (0.7,0.2) node[scale=1.1, blue]{$\bm{V_1}$};
    \BraRight{2}
    \draw (2.7,-0.8) node[scale=1.6]{$\ast$};
    \BraLeft{3.6}
    \PotentialRed{3.6}
     \ScaleArrow{3.6}{2}
     \draw (4.3,0.2) node[scale=1.1, red]{$\bm{V_2}$};
      \BraRight{5.6}
    \draw (6.3,-0.8) node[scale=1.4]{$=$};
    \begin{scope}[xshift=7.2cm]
        \BraLeft{0}
        \PotentialBlue{0}
        \PotentialRed{2}
        \ScaleArrow{0}{4}
        \BraRight{4}
    \end{scope}
    \end{tikzpicture}
    \hspace{0.3cm}\,.
\end{equation*}
The index of an iterated Schrödinger potential $V^{\ast n}= V\ast ...\ast V$ is given by
\begin{equation*}
    \mu_\pm (V^{\ast n})= \sum_{\substack{E<0 \,\text{resp.}\, E\leq 0}} \dim \ker[M_E(V)^n-\id]\,.
\end{equation*}
For $d=1$, $\mu_\pm(V^{\ast n})$ count the number of $n^{th}$ roots of unity with real part $a(E)=\frac{1}{2}\tr(M_E(V))$, as $E$ goes from $-\infty$ to $0$. This reduces the index computation to a 1-parameter problem, and allows us to analyze all iterations $n$ at once.
\subsection{Asymptotic mean index of a 2-bounce orbit and fine-tuning of parameters}
\label{Subsec-MeanIndexIntro}
In Proposition \ref{Prop-MeanIndexINTRO} we show that the mean index satisfies $\overline{CZ}(\mathcal O_\zeta)\rightarrow2(\theta_{\mathcal O}+1)$.
Since the Hessian of $f_\zeta(\tilde U)$ is block-diagonal along a 2-bounce orbit $\mathcal O$, the index splits into a longitudinal contribution, responsible for the base line $+2$, and a transverse contribution, responsible for the fine structure $+2\hspace{0.02cm}\theta_{\mathcal O}$. These exhibit different scalings in $\zeta\rightarrow 0$. The transverse part converges to a sum of delta distributions $V_{sing}=-2\kappa_1L\hspace{0.05cm}\delta(\bullet-1)-2\kappa_2 L  \hspace{0.05cm}\delta(\bullet-2)$ capturing the local geometry of the table. The longitudinal part, however, is highly sensitive to the construction of $f_\zeta$. It can be bounded by a box-shaped envelope 
\begin{equation*}
    V_{box}\big\vert_{[0,2]}= -\nu^2\hspace{0.05cm} \Chi_{[1-\tau,1]}(\bullet) -\nu^2 \hspace{0.05cm} \Chi_{[2-\tau,2]}(\bullet)
    =\hspace{0.2cm}
    \begin{tikzpicture}[baseline=(current bounding box.center)]
        \begin{scope}[yscale=1.2]
        \draw[line width=1pt, blue] (0,0)--(1.5,0)--(1.5,-0.5)--(2,-0.5)--(2,0)--(3.5,0)--(3.5,-0.5)--(4,-0.5)--(4,0);
        \draw[cyan!80!blue,->] (1.3,-0.1)--node[left,xscale=0.9]{$-\nu^2$}(1.3,-0.5);
        \draw[cyan!80!blue,<->] (1.5,0.15)--node[above]{$\tau$}(2,0.15);
        \draw[line width=0.8pt,->,yshift=-0.8cm] (0,0)--(4.6,0)node[below]{$s$};
        \draw[yshift=-0.8cm] (2,0.1)--(2,-0.1)node[below,scale=0.9]{$1$}
        (4,0.1)--(4,-0.1)node[below,scale=0.9]{$2$};
        \end{scope}
    \end{tikzpicture}
    \hspace{0.3cm}\,.
\end{equation*}
Each box represents a reflection at the boundary, with parameters $\tau\sim \zeta$ and $\nu\sim\zeta^{-1}$. The index is governed by 
\begin{equation*}
    N=\nu \,(1-\tau)\rightarrow \infty, \qquad \phi=\nu \tau =\pi +\delta
\end{equation*}
where $\delta>0$ is a smoothing parameter in the construction of $f_\zeta$. The critical quantity is 
\begin{equation*}
    a_{crit}= \cos \phi -\frac{N}{2}\sin \phi = -\cos \delta +\frac{N}{2}\sin\delta\,.
\end{equation*}
For a mean index contribution of $+2$, we need $a_{crit}\rightarrow -1$, which is only possible if $\delta=o(\zeta)$ decays as a function of $\zeta\rightarrow 0$. 
Moreover, any rescaling $V_{box}\rightarrow (1+\epsilon)V_{box}$ by an arbitrarily small, but fixed $\epsilon>0$, causes the longitudinal contribution to the mean index to jump from $+2$ to $+4$. Thus for $\phi$, we need a sharp leading order $\pi$ and a controlled decay in $\zeta$ of the subleading order $\delta(\zeta)$. Otherwise, we would not be able to control the non-resonance condition $\theta_A\theta_B\neq 1$ required for Theorem \ref{Thm-HMS}.\\[0.1cm]
This sensitivity to both leading and subleading orders is also the main difficulty in proving the asymptotic index bound of Proposition \ref{Prop-AsympIndexBoundINTRO}. We revisit this issue in §\ref{Subsec-C0-convergence}.

\subsection{Asymptotic semi-continuity of the index and non-collapsing}

With the quantitative information of Proposition \ref{Prop-MeanIndexINTRO}, we apply Theorem \ref{Thm-HMS}, together with Proposition \ref{Prop-2(p+q)-INTRO}, to produce Reeb orbits $\gamma_{(p,q)}^\zeta \subset \Sigma_\zeta$ of prescribed linking, bounded action, and bounded index. Therefore, we can extract a limiting billiard orbit $\mathcal Q_{(p,q)}$ in $\bar \Omega$. Its linkings with the 2-bounce orbits A and B are recovered by the following result from Section \ref{Sec-Linking}:
\begin{lemma}[Asymptotic stability of the linking]\label{Lem-LinkingINTRO} \phantom{a}\\
    Suppose $\mathcal Q_{(p,q)}$ is not a cover of A or B. 
    Then for sufficiently small $\zeta=\zeta_n\rightarrow 0$, 
    \begin{equation*}
        \link(\mathcal Q_{(p,q)},A)= \link (\gamma_{(p,q)}^\zeta, A^\zeta)=p
        \hspace{0.3cm} \text{and} \hspace{0.3cm}
        \link(\mathcal Q_{(p,q)},B)= \link (\gamma_{(p,q)}^\zeta, B^\zeta)=q
    \end{equation*}
    agree with the linkings of the approximating Reeb orbits.
\end{lemma}
Hence, the limit orbits $\mathcal Q_{(p,q)}$ are distinguished by their linkings with A and B, which excludes the otherwise dangerous possibility of different orbits $\gamma_{(p,q)}^\zeta$ converging to covers of the same billiard orbit. \\[0.1cm]
For Lemma \ref{Lem-LinkingINTRO}, we need to rule out $\mathcal Q=\mathcal Q_{(p,q)}$ being a cover of A or B. For this, we use the following counterpart to Proposition \ref{Prop-MeanIndexINTRO}:
\begin{proposition}[Asymptotic semi-continuity of the index]\label{Prop-AsympIndexBoundINTRO} \phantom{a}\\
    Suppose that, in the limit $\zeta=\zeta_n\rightarrow 0$, a sequence of Newtonian orbits $q_n$ (coming from Reeb orbits $\gamma_n$) $C^0$-converges to the $k$-fold cover of a 2-bounce orbit $\mathcal O$. Then eventually,
    \begin{equation*}
        CZ(\gamma_n)\hspace{0.1cm}\leq\hspace{0.1cm} \Morse(q_n)+1 
        \hspace{0.1cm}\leq\hspace{0.1cm} 2k\cdot\big[\theta_{\mathcal O}+1 + 0^+\big] +3\,.
    \end{equation*}
\end{proposition}
For the heuristics of our non-collapsing argument, we ignore the index shifts $+3$ from Proposition \ref{Prop-AsympIndexBoundINTRO} and $-2$ from Proposition \ref{Prop-2(p+q)-INTRO}. For the precise proof we refer to Lemma \ref{Lem-NonCollapsing} where these shifts are compensated by our cutoff $p,q>N$. The essence of our argument is as follows:\\[0.1cm]
Suppose by contradiction that $\mathcal Q=A^k$ is a $k$-fold cover of A. Then, substituting $k=\link(\mathcal Q,B)=q$, we get 
\begin{equation}\label{Eq-HeuristicNonCollapsing}
    2 q \cdot\Big[\frac{p}{q}+1\Big] = CZ(\gamma_{(p,q)})\leq 2q\cdot \big[\theta_{A}+1+0^+\big]
\end{equation}
in contradiction to $\frac{p}{q}>\theta_A$. A symmetric argument shows that $\mathcal Q$ cannot be a cover of B either.\\[0.1cm]
The left hand side in \eqref{Eq-HeuristicNonCollapsing} comes from our SFT neck stretching procedure, whereas the right hand side knows only about billiards. Yet, both sides go hand in hand.
\subsection{\texorpdfstring{$C^0$}{C⁰}-convergence and interaction time bounds}\label{Subsec-C0-convergence}
For Proposition \ref{Prop-AsympIndexBoundINTRO}, note that along a Newtonian orbit $C^0$-close to $\mathcal O$, one can diagonalize the Hessian by $C^2$-small rotation. This decomposes the index into a longitudinal and a transverse contribution, at the expense of error terms arising from the time-dependent rotation. 
As before, the transverse contribution converges to a sum of delta peaks, whereas the longitudinal contribution can be bounded by iterations of a box potential.

By a delicate analysis (Proposition \ref{Prop-TimeBound}) of the velocity, both in a stationary and in a comoving frame, we estimate the interaction time between our particle and the potential to subleading order in $\zeta$.
This yields an upper bound on the box width
\begin{equation}\label{Eq-TauBoundINTRO}
    \tau \leq \frac{\zeta}{T}\Big[\pi +\frac{\zeta}{T}\, O_n\Big]
\end{equation}
where $T=T_n$ is the period of $q_n$ and $O_n\rightarrow 0$ decays at an unspecified rate. The main difficulty is that we are dealing with two unrelated scales:
The $\zeta$-scale controlled by our input data $\zeta=\zeta_n\rightarrow 0$ and an uncontrollable $\epsilon$-scale that measures the $C^0$-distance between $q_n$ and the limiting 2-bounce orbit.\\[0.2cm]
The subleading decay in \eqref{Eq-TauBoundINTRO} ensures that the critical quantity $a_{crit}$ from §\ref{Subsec-MeanIndexIntro} converges to $-1$, thereby preserving the required mean index contribution of $+2$. An estimate of the interaction time to leading order would not suffice.

A further difficulty arises from the time-dependent diagonalization of the Hessian. Although the rotation angle is $C^2$-small, its decay rate depends on the uncontrollable distance to the limiting billiard orbit. A direct estimate of the resulting error terms would require a fixed positive rescaling of the longitudinal box potential, destroying the sharp index bound. Our argument in §\ref{Sec-DiagonalizeIndexForm} circumvents this by an integration by parts that transfers all errors to the transverse contribution, where they can be absorbed as a rescaling of the parameters $\kappa_i$ without affecting the required longitudinal estimate.

\section{Organization of the paper}
Section \ref{SuperSec-Billiard} constructs mechanical approximations of the billiard dynamics, interprets them as Reeb flows on a contact $S^3$, and identifies the canonical lifts of two intersecting 2-bounce orbits with the standard Hopf link. We derive delicate interaction time estimates needed for the index computations and verify the asymptotic stability of linking numbers. \\[0.2cm]
Sections \ref{SuperSec-IntroducingSchroedinger} and \ref{SuperSec-ComputingSchroedinger} develop the Schrödinger index and its computational properties. We establish deformation invariance and justify the transfer matrix method. We then calculate the index for box and singular potentials. \\[0.2cm]
These results are combined in Section \ref{Sec-CalcMeanIndex} to obtain the asymptotics of the reduced rotation number for the canonical lifts of 2-bounce orbits.
Section \ref{Sec-AsympSemiCont} establishes an asymptotic upper bound on the Morse index for Newtonian trajectories $C^0$-converging to a given 2-bounce orbit.\\[0.2cm]
Section \ref{SuperSec-SFT} refines the neck stretching procedure of Hryniewicz, Momin, and Salomão to control the Conley-Zehnder indices of the resulting Reeb orbits. 
Section \ref{Sec-NonCollapsing} then combines our index estimates with the holomorphic curve construction into a non-collapsing argument, completing the proof of Theorem \ref{Thm-Main}.\\[0.3cm]
In the appendix, we give a self-contained description of the neck stretching procedure, adapted to our setup and specific choice of almost complex structures.  We also provide computational details for Section \ref{SuperSec-ComputingSchroedinger} and a construction used in Section \ref{SuperSec-Billiard}.

\section*{Acknowledgements}

I would like to thank my doctoral advisor Peter Albers for his support and mentorship, mathematical guidance and encouragement. I am grateful to Richard Siefring for introducing me to the theory of holomorphic curves, to Umberto Hryniewicz for answering my questions on holomorphic curves and Reeb dynamics, and to Alberto Abbondandolo for sharing his knowledge of Morse and Conley-Zehnder indices. I thank Ana Chavez-Caliz and Sergei Tabachnikov for their teaching about billiards, Bernhard Albach for explanations of contact homology in link complements, and Levin Maier for discussions on the penalization method. I thank Tom Stalljohann for suggesting the approach taken in Appendix \ref{App-Schoenflies}, and Lina Deschamps for feedback on an earlier version of the introduction. I have benefited from mathematical conversations with Cengiz Aydin, Stefano Baranzini, Gabriele Benedetti, Johanna Bimmermann, Barney Bramham, Urs Frauenfelder, Connor Jackman, Alexandru Oancea, Felix Schlenk, Beomjun Sohn,  and Otto van Koert. I also greatly benefited from Cortona summer courses by Dan Cristofaro-Gardiner and Richard Hind on neck stretching and ECH, and by Krzysztof Burdzy and Marco Lenci on billiards.\\[0.1cm]
My PhD research at Heidelberg University was funded by the Deutsche Forschungsgemeinschaft (DFG, German Research Foundation) through Research Training Group 2229 "Asymptotic Invariants and Limits of Groups and Spaces" (project number 281869850). Since November 2026, my research at RWTH Aachen has been funded by the DFG through the project "Symplectic Dynamics, Celestial Mechanics and Magnetism" (project number 566804407).

\section*{AI declaration}

The mathematical arguments, results, and proofs are the work of the author. During the preparation of the final manuscript, ChatGPT-6 Astra was used for LaTeX coding assistance, language checking, and editorial feedback on the organization of the manuscript.

\clearpage
\tableofcontents

\section{Approximation of the billiard dynamics}\label{SuperSec-Billiard}
In this first part, we develop the approximation of billiard trajectories by Newtonian systems with steep boundary potentials. We establish a general compactness principle for the approximating orbits, including control of their reflection points by the Morse index. We also construct an explicit choice of boundary-defining function and modulating potentials, and reformulate our mechanical systems in terms of Reeb dynamics. This involves realizing the canonical lifts of our 2-bounce orbits as the standard Hopf link in $S^3$, and a geometric formula for the linking of billiard-approximating orbits. Our discussion culminates in a delicate interaction time bound 
for orbits $C^0$-close to a 2-bounce orbit, with the subleading control in the steepness parameter $\zeta$ needed for sharp Morse index bounds.

\subsection{Encoding the table geometry}\label{Sect-SetupTable}
We construct an explicit boundary-defining function for the billiard table $\Omega$ such that on a tubular neighborhood of $\partial \Omega$
\begin{itemize}
    \item the gradient points along the boundary normal, even for points away from $\partial \Omega$,
    \item the Hessian is diagonalized by the normal and tangential directions to $\partial \Omega$.
\end{itemize}
Let $\Omega \subset \mathbb R^2$ be open and precompact such that $\partial \Omega$ arises as an embedded, counterclockwise oriented and arclength-parametrized curve $\rho  \in C^\infty(\mathbb R/ \mathcal L \mathbb Z, \mathbb R^2)$. Denote by $J_0 = \partial_{x_2} \otimes \D x_1 - \partial_{x_1} \otimes \D x_2$ the standard complex structure on $\mathbb R^2$. Since $\abs{\dot \rho}^2 =1$ is constant, we can express $J_0 \ddot \rho = - \kappa  \dot \rho$ in terms of the curvature $\kappa(l)= - \langle \dot \rho , J_0 \ddot \rho \rangle$. \vspace{0.1cm}\\
With a suitable $h_0>0$, one has coordinates
\begin{align*} 
&\Psi: \mathbb R/ \mathcal L \mathbb Z \times (-3 h_0, 3 h_0) \overset{\sim}{\longrightarrow} \mathcal U' \subset \mathbb R^2 \\[0.1cm]
&\hspace{0.5cm}(l, h)\longmapsto \rho(l) + J_0 \dot  \rho(l) h \,
 \end{align*}
 on a tubular neighborhood $\mathcal U'$ of $\partial \Omega$. Define $\tilde U \circ \Psi (l,h) = \beta(h)$ where $\beta \in C^\infty(\mathbb R)$ is a monotonic function with $\beta(h)=-h$ on $(-h_0,h_0)$ and $\dot \beta (h)=0$ on $\mathbb R \setminus (-2h_0,2h_0)$. Constant extension yields a globally-defined function $\tilde U \in C^\infty(\mathbb R^2)$ with $\Omega = \{\tilde U <0 \}$ and $\abs{\nabla \tilde U}=1$ along $\partial \Omega = \tilde U^{-1}(0)$.
On the smaller neighborhood $\mathcal U = \Psi \big(\mathbb R / \mathcal L \mathbb Z \times (-h_0,h_0)\big)$, we identify $\tilde U=-h$.

\begin{lemma}\label{Lem-ShapeFunction}
    At any $\Psi(l,h) \in \mathcal U$, $\nabla \tilde U\vert_{\Psi(l,h)} =  -J_0 \dot \rho(l)\in \mathbb R^2$ is independent of $h$.  The Hessian reads
\begin{equation*} 
\Hess[\tilde U]\big\vert_{\Psi(l,h)}= \frac{\partial^2 \tilde U}{\partial x_i \partial x_j} \D x_i \otimes \D x_j = \frac{\kappa(l)}{1-\kappa(l)\hspace{0.02cm} h} \hspace{0.05cm}\dot \rho(l) \otimes \dot \rho(l)\,.
\end{equation*}
\end{lemma}

\begin{proof}
By inverting the Jacobian
\begin{equation*}
    \begin{bmatrix} \vspace{-0.3cm} \\
        \partial_l\Psi &\partial_h\Psi\\
        \vspace{-0.3cm}
    \end{bmatrix}
    = 
    \begin{bmatrix}
     \vspace{-0.3cm} \\
        (1-\kappa h)\dot \rho & J_0\dot\rho\\
        \vspace{-0.3cm}
    \end{bmatrix}\,,
\end{equation*}
we obtain
\begin{equation}\label{Eq-dLdH}
    \nabla \tilde U =-\nabla h = -J_0\dot\rho(l),\hspace{0.6cm}
    \nabla l= \frac{\dot \rho}{1-\kappa h}\,.
\end{equation}
Differentiating the first identity, we find
\begin{equation*}
    \nabla^2 \tilde U = -J_0 \ddot\rho \otimes \nabla l =\frac{\kappa}{1-\kappa h}\dot\rho \otimes \dot\rho\,.
\end{equation*}
 \end{proof}
Later, we will use that for a smooth function $f:\mathbb R\longrightarrow \mathbb R$ one can diagonalize
\begin{align*}
    \Hess\big[f(\widetilde U)\big] 
    &= f''(\widetilde U) \ket{\nabla \widetilde U}\bra{\nabla \widetilde U} + f'(\widetilde U) \Hess [\widetilde U] \\[0.1cm]
    &= f''(\widetilde U) \ket{J_0 \dot \rho} \bra{J_0 \dot \rho} +
    \frac{\kappa}{1-\kappa h} f'(\widetilde U) \ket{\dot \rho} \bra{\dot \rho} 
    \\[0.1cm]
    &= 
    \begin{bmatrix}
    \cos \theta & - \sin \theta \\ \sin \theta & \cos \theta    
    \end{bmatrix}
    \begin{bmatrix}
        \frac{\kappa}{1-\kappa h} f'(\widetilde U) & \\ & \hspace{-0.3cm}f''(\widetilde U)
    \end{bmatrix}
    \begin{bmatrix}
    \cos \theta &  \sin \theta \\ - \sin \theta & \cos \theta    
    \end{bmatrix}
\end{align*}
in terms of $\dot \rho =(\cos \theta , \,\sin \theta)$.

\subsection{A general billiard approximation scheme}\label{Sec-Penalization}
Benci-Giannoni \cite{BenciGia} and Albers-Mazzucchelli \cite{AM} proved the existence of a periodic billiard orbit on $\Omega\subset \mathbb R^m$ with smooth boundary $\partial \Omega$ by studying smooth approximating systems with mechanical potentials $V_\epsilon(q)\sim \frac{\epsilon}{\dist(q,\partial \Omega)^2}$, $\epsilon \downarrow0$. See Irie \cite{Irie-BilliardsMorse} for a version on manifolds with boundary. \\
In this section, we isolate the structural properties needed for the compactness argument and formulate an abstract approximation package.
Concretely, we replace
\begin{itemize}[itemsep=0.1cm,leftmargin=0.7cm]
    \item $\dist(q,\partial \Omega)$ by a \textit{defining function} $\tilde U_\infty(q)$ with regular level set $\tilde U_\infty^{-1}(0)=\partial \Omega$,
    \item $\frac{\epsilon}{x^2}$ by a sequence of \textit{modulating functions} $f_n(x)$, $n\in \mathbb N$.
\end{itemize}
We then study point particles moving in mechanical potentials $f_n(\tilde U_n)$ with $\tilde U_n\rightarrow \tilde U_\infty$. In later sections, we consider $\Omega\subset \mathbb R^2$ and take $\tilde U_n=\tilde U_\infty =\tilde U$ to be the defining function from Section \ref{Sect-SetupTable}.

 \begin{definition}
        A billiard approximation package on $\mathbb R^m$ consists of the data $(\widetilde U_\infty, \widetilde U_n, f_n)$ and a choice $E_+$ where
        \begin{enumerate}
            \item $E_+>0$ specifies the energy window,
            \item $\widetilde U_\infty\in C^1(\mathbb R^m,\mathbb R)$ defines the billiard table $\Omega:= \widetilde U_\infty^{-1}(<0)$, in the sense that $\partial \Omega =\widetilde U_\infty^{-1}(0)$ is a regular level set and $\widetilde U_\infty^{-1}(\leq r_0)$ is compact for a suitable choice $r_0>0$,
            \item $\widetilde U_n\in C^\infty(\mathbb R^m,\mathbb R) \rightarrow \tilde U_\infty$ converge in $C^1$ and stay bounded in $C^2$,
            \item the $f_n:\mathbb R\longrightarrow [0,\infty)$ are smooth, non-decreasing functions with
            \begin{itemize}[itemsep=0.1cm]
                \item $f_n\equiv 0$ on $(-\infty,0]$,
                \item $f_n'>0$ on $f_n^{-1}\big((0,E_+)\big)$, and
                \item $\liminf_n f_n(r)>E_+$ at every $r>0$.
            \end{itemize}
             \end{enumerate}
            Moreover, we impose the following technical, but key conditions:
            \begin{enumerate}[label=(\Alph*),itemsep=0.1cm]
            \item \label{Cond-A} There exist a sequence $M(n)\rightarrow \infty$ and a positive function $w(\lambda)>0$ such that for every $\lambda \in (0,E_+)$ we have
    \begin{equation*}
        f_n'\geq w(\lambda)\cdot  M(n)\hspace{0.4cm} \text{on} \hspace{0.2cm}f_n^{-1}\big((\lambda,E_+)\big)\,.
    \end{equation*}
    \item \label{Cond-B} There exists a sequence $N(n)\rightarrow \infty$ such that
    \begin{equation*}
        f_n''\geq N(n)\cdot f_n' \hspace{0.4cm}\text{on}\hspace{0.2cm}f_n^{-1}(<E_+)\,.
    \end{equation*}
        \end{enumerate}
    \end{definition}
    Example \ref{Ex-Modulating} provides a large class of modulating functions $f_n$ satisfying Conditions (A) and (B).\\
    
Under these general assumptions, we obtain the following existence mechanism for periodic billiard orbits:
\begin{proposition}[Billiard approximation scheme] \label{Prop-BilliardApprox}
\hspace{0.1cm}\\
    Let $Q_n:\mathbb R/T_n\mathbb Z \longrightarrow \mathbb R^m$ be a sequence of 
  $T_n$-periodic solutions to 
  \begin{equation}\label{Eq-Newton-Eom}
      \ddot Q_n + \nabla f_n(\widetilde U_n)\vert_{Q_n}=0\,,
  \end{equation}
  subject to bounds $T_n\in(0,T_+)$ and $ E_n \in (0,E_+)$ on the period and energy $E_n=\frac{1}{2}\dot Q_n^2+f_n(\widetilde U_n)$, respectively. Consider the $1$-periodic orbits $q_n(s):=Q_n(T_n s)$. Then a subsequence, also denoted $q_n$, $W^{1,2}$-converges to a continuous limit curve $\mathcal Q:S^1=\mathbb R/\mathbb Z \longrightarrow \bar \Omega$. Moreover, there exists a Radon measure $\mu$ on $S^1$ such that
    \begin{equation*}
      \int_{S^1} h(s)\cdot   T_n^2 f_n'(\widetilde U_n)\big\vert_{q_n(s)} \,\D s  \longrightarrow
        \int_{S^1} h\, \D \mu 
    \end{equation*}
    for any $h\in C^0(S^1,\mathbb R)$. In particular, one has a (possibly strict) inclusion of closed sets $\supp \mu\subset \mathcal Q^{-1}(\partial \Omega)\subset S^1$ and the restriction of $\mathcal Q$ to $S^1\setminus \supp \mu$ consists of straight lines in $\bar \Omega$. At isolated points of $\supp \mu$, $\mathcal Q$ obeys the standard law of billiard reflection, and the number of bounce points is bounded by
    \begin{equation}\label{Eq-SuppMorse}
        \# \supp \mu \leq \liminf_{n\rightarrow \infty} \Morse (Q_n)\,.
    \end{equation}
\end{proposition}
\begin{remark}
    Proposition \ref{Prop-BilliardApprox} shows that any sequence of Newtonian orbits with bounded energy, period, and Morse index will produce a limiting billiard orbit in $\bar \Omega$. The set $\supp \mu$ represents the points in time where $\dot {\mathcal Q}$ changes direction. This can only happen when $\mathcal Q$ collides with the boundary $\partial \Omega$. There can also be tangencies where $\mathcal Q$ touches $\partial \Omega$ but does not change direction. These are not recorded by $\supp \mu$ and therefore cannot be controlled by the Morse index of the $Q_n$.
\end{remark}

\begin{remark}
    For a Benci-Giannoni-type potential $\sim \frac{1}{\dist(x,\partial \Omega)^2}$, Bolle \cite{Bolle} gives abstract bounds between the Morse index of approximating orbits and the Morse index of the limit orbit as a critical point of the length functional. Working with another choice of potentials $f_n(\tilde U)$ as justified by this section, we will obtain concrete Morse index bounds in terms of the table curvatures and compute mean indices efficiently by the method of Schrödinger indices. Recently, Kavle and Offin \cite{Kavle-Offin} studied the Morse indices and stability of periodic billiard orbits using a discrete variational framework, without considering the approximating mechanical systems employed here.
\end{remark}

\begin{proof}[Proof of Proposition \ref{Prop-BilliardApprox}.]
For the compactness statements, we establish an $L^1$-bound on the mechanical force along $Q_n$. By the equation of motion \eqref{Eq-Newton-Eom} and partial integration,
    \begin{align}\label{Eq-PartialIntFprime}
        \int_{\mathbb R/T_n\mathbb Z} f_n'(\widetilde U_n)_{Q_n(t)} \abs{\nabla \widetilde U _n}^2 \,\D t
        &=\int \langle-\ddot Q_n , \nabla \widetilde U_n\rangle \,\D t \nonumber \\
        &=\int \langle \dot Q_n ,\Hess[\widetilde U_n]\dot Q_n\rangle
        \leq 2E_n T_n \norm{\widetilde U_n}{C^2}\,. 
        \end{align}
        Since $\partial \Omega=\tilde U_\infty^{-1}(0)$ is a regular level set in a compact $\tilde U_\infty^{-1}(\leq r_0)$ and $\tilde U_n\rightarrow \tilde U_\infty$ converges in $C^1$, we can fix a neighborhood $\mathcal N$ of $\partial \Omega$ such that $\tilde U_n^{-1}(-d_0,d_0)\subset \mathcal N$ and $d_-<\Abs{\,\nabla \tilde U_n\vert_{\mathcal N}}<d_+$ with constants $d_0,d_\pm >0$.
         For large~$n$, $f_n(\tilde U_n)^{-1}\big((0,E_+)\big)$ will lie in $\mathcal N$, so \eqref{Eq-PartialIntFprime} produces bounds
        \begin{align} \label{Eq-boundFprime}
            \int_{\mathbb R/\mathbb Z} f_n'(\widetilde U_n)_{q_n(s)}\,\D s &=  T_n^{-1} \int_{\mathbb R/T_n\mathbb Z} f_n'(\widetilde U_n)_{Q_n(t)}\,\D t
            \nonumber \\  
            &\leq \frac{T_n^{-1}}{d_-^2} \int f_n'(\widetilde U_n)\abs{\nabla \widetilde U_n}^2 \,\D t \leq \frac{2E_+}{d_-^2}\norm{\widetilde U_n}{C^2}
        \end{align}
        and
        \begin{align}\label{Eq-bound-ddotQ}
            \int_{\mathbb R/\mathbb Z} \abs{\ddot q_n(s)}\,\D s
            &=\int T_n^2 f_n'(\widetilde U_n)\abs{\nabla \widetilde U_n}\,\D s
            \nonumber \\
            &\leq \frac{T_n}{d_-}\int_{\mathbb R/T_n\mathbb Z} f_n'(\widetilde U_n)\abs{\nabla \widetilde U_n}^2\,\D t
            \leq \frac{2E_+ T_+^2}{d_-}\norm{\widetilde U_n}{C^2}\,.
        \end{align}
        Hence the assumed upper bounds on $E_n$, $T_n$ and $\norm{\widetilde U_n}{C^2}$ result in 
        \begin{enumerate}[label= (\roman*), itemsep=0.1cm]
            \item a $W^{2,1}$-bound 
                \begin{equation*}
                    \norm{q_n}{W^{2,1}(\mathbb R / \mathbb Z,\mathbb R^m)}\leq \const <\infty
                \end{equation*}
               from \eqref{Eq-bound-ddotQ} and the fact that $\norm{q_n}{C^1}$ is bounded by energy conservation,
            \item linear functionals 
            \begin{equation*}
                \mathcal I_n:C^0(S^1,\mathbb R) \longrightarrow \mathbb R, 
                \hspace{0.4cm}\mathcal I_n(h)= \int_{S^1} T_n^2\, f_n'(\widetilde U_n)_{q_n(s)}\,h(s) \, \D s
            \end{equation*}
            with $\norm{\mathcal I_n}{\mathcal L(C^0,\mathbb R)}\leq \const < \infty$.
        \end{enumerate}
        By the compact inclusion $W^{2,1}\hookrightarrow W^{1,2}$ (cf.\ \cite{Adams-Sobolev} Thm.\ 6.3), we extract a $W^{1,2}$- and therefore $C^0$-convergent subsequence $q_n \rightarrow \mathcal Q$. The limit satisfies $\mathcal Q( S^1) \subset \bar \Omega$ because any point $p_0=\mathcal Q (s_0) \notin \bar \Omega$ would confine $q_n(s_0)\in B_\epsilon(p_0)\subset \mathbb R^m\setminus \bar \Omega$ to a neighborhood where eventually $f_n(\widetilde U_n)>E_+$.
        On the other hand, (ii), by the theorems of Banach-Alaoglu and Riesz-Markov, allows us to find a Radon measure $\mu$ on $S^1=\mathbb R/\mathbb Z$ and a subsequence so that 
        \begin{equation*}
            \int_{S^1} T_n^2 \, f_n'(\widetilde U_n)_{q_n(s)}\, h(s)\, \D s 
            \longrightarrow
            \int_{S^1} h(s)\,\D \mu 
        \end{equation*}
        for every $h\in C^0(S^1,\mathbb R)$.
        Clearly, $\supp \mu\subset \mathcal Q^{-1}(\partial \Omega)$ because every interior point $\mathcal Q(s_0)\in \Omega$ comes with neighborhoods $I=\overline{B_\delta(s_0)} \subset \mathcal Q^{-1}(\Omega)$ and $B_\epsilon(\mathcal Q(I))\subset \Omega$ such that eventually 
        $q_n(I)\subset \Omega$ and therefore
        \begin{equation*}
            \int h(s)\,\D \mu =\lim_{n\rightarrow \infty} \int T_n^2 \,\underbracket{f_n'(\widetilde U_n)_{q_n(s)}}_{=0} h(s)\, \D s =0
        \end{equation*}
        for every $h$ supported in $I$. Now for any test function $\phi\in C^\infty(S^1,\mathbb R^m)$, the equation of motion yields
        \begin{equation*}
            \int \langle \dot q_n, \dot \phi\rangle = \int T_n^2\, f_n'(\widetilde U_n)\big\langle \nabla \widetilde U_n\big\vert_{q_n(s)}\, ,\phi\big\rangle\,,
        \end{equation*}
       so in the limit $n \rightarrow \infty$ we obtain 
       \begin{equation}\label{Eq-LimitEom}
           \int \langle \dot {\mathcal Q}, \dot \phi \rangle 
           = \int \langle \nabla \widetilde U_\infty \big\vert_{\mathcal Q(s)},\phi\rangle \,\D \mu\,.
       \end{equation} 
       If $\phi$ is supported in the open set $S^1\setminus\supp \mu$, this reduces to 
       $\int \langle \dot{\mathcal Q},\dot\phi\rangle =0$, so $\mathcal Q\big\vert_{S^1\setminus \supp \mu}$ is a collection of straight lines in $\bar \Omega$. These have the same speed $\abs{\dot{\mathcal Q}}$:  We will verify
       \begin{equation}\label{Eq-FtoZero}
           P_n:=\int_{S^1} f_n(\widetilde U_n)\big\vert_{q_n(s)} \D s \longrightarrow 0\,,
       \end{equation}
       so
       \begin{equation*}
           E_n T_n^2 = \frac{1}{\abs{I}}\int_I \left[\frac{1}{2}\abs{\dot q_n}^2 + T_n^2 f_n(\widetilde U_n)_{q_n(s)}\right] \longrightarrow \frac{1}{\abs{I}}\int _I \frac{1}{2} \abs{\dot {\mathcal Q}}^2 \, 
       \end{equation*}
      implies that
       \begin{equation*}
           \mathcal E_\infty = \frac{1}{2}\abs{\dot {\mathcal Q}}^2 = \frac{1}{\abs{I}} \int_I \frac{1}{2} \abs{\dot{\mathcal Q}}^2       \end{equation*}
        is the same on every interval $I\subset S^1 \setminus \supp \mu$. 
        To verify \eqref{Eq-FtoZero}, consider the sets
         \begin{equation*}
            \mathcal N_{n,\lambda} = \Big\{s \in S^1 \,\Big\vert\, f_n(\widetilde U_n)_{q_n(s)} >\lambda \Big\}\,, \hspace{0.4cm}\lambda>0.
        \end{equation*}
        Condition \ref{Cond-A} and the uniform bound \eqref{Eq-boundFprime} imply
        \begin{equation*}
            w(\lambda)M(n)\abs{\mathcal N_{n,\lambda}}
            \leq \int_{S^1} f_n'(\widetilde U_n)_{q_n(s)}\D s \leq C
        \end{equation*}
        for a constant $C>0$. Hence, 
        \begin{equation*}
            \abs{\mathcal N_{n,\lambda}} \leq \frac{C}{w(\lambda)M(n)}\longrightarrow 0.
        \end{equation*}
        By energy conservation, $0\leq f_n(\widetilde U_n(q_n))\leq E_+$, and therefore
        \begin{equation*}
            P_n\leq \lambda + \abs{\mathcal N_{n,\lambda}}\, E_+\,.
        \end{equation*}
        This implies $\limsup P_n \leq \lambda$ and since $\lambda$ was arbitrary, $P_n\rightarrow 0$.
        As explained above, we obtain energy conservation for the limit $\mathcal Q$.
        This allows us to verify the standard Fresnel reflection law:
        At an isolated point $\{s_0\}=\supp \mu \cap B_{2\epsilon}(s_0)$, \eqref{Eq-LimitEom} reduces to 
        \begin{equation*}\label{Eq-reflection}
            \big\langle \dot{\mathcal Q}(s_0+\epsilon)-\dot{\mathcal Q}(s_0-\epsilon),v \big\rangle
            = \lim_{n\rightarrow \infty} \int \langle \dot{\mathcal Q},\dot\phi_n v\rangle =-\mu (\{s_0\}) \big\langle \nabla \tilde U_\infty\vert_{\mathcal Q(s_0)}, v\big\rangle
        \end{equation*}
        for any $v\in \mathbb R^m$ and sequence $\phi_n \in C_c^\infty(B_{2\epsilon}(s_0),\mathbb R^m)$ with $\phi_n(s_0)=-1$ and  $\dot \phi_n \rightarrow \delta(s_0+\epsilon)-\delta(s_0-\epsilon)$. This implies
        \begin{equation*}
            \dot {\mathcal Q}(s_0+0^+)_\|= \dot {\mathcal Q}(s_0-0^+)_\|
        \end{equation*}
        for the component of $\dot {\mathcal Q}$ tangential to $\partial \Omega$.
        The normal component
        \begin{equation*}
            \dot{\mathcal Q}(s_0+0^+)_{\perp} = -\dot{\mathcal Q}(s_0-0^+)_{\perp}
        \end{equation*}
        gets reversed because $\abs{\dot{\mathcal Q}}= \sqrt{\dot{\mathcal Q}_\|^2 +\dot{\mathcal Q}_\perp^2}$ is preserved and $\mathcal Q$ has to stay in $\bar \Omega$. 
        Let us pass to a convergent subsequence $T_n\rightarrow T_\infty$. The non-triviality of $\mathcal Q$ relies on the following observation:
        \begin{lemma}
        (i) $\supp \mu \neq \emptyset$, \hspace{0.2cm}
        (ii) $T_\infty>0$\,.
        \end{lemma}
        \begin{proof}
            (i) If $\supp\mu=\emptyset$, then $\dot {\mathcal Q}=\const$\,. Since $\mathcal Q$ is periodic, we conclude $\dot {\mathcal Q}=0$, so $\mathcal Q(S^1)=\{p_0\}$ is a point. For $p_0\in \partial \Omega$, $q_n$ becomes confined in a neighborhood where the mechanical force $\sim\nabla \tilde U_n$ points in only one direction, contradicting the periodicity of $q_n$. For $p_0\in \Omega$, $q_n$ gets confined to a region where $f_n(\widetilde U_n)\equiv 0$, so that the periodicity enforces $\dot q_n=0$ in contradiction to $E_n>0$.\\
            (ii) Suppose we can find a subsequence $T_n\rightarrow 0$. Then \eqref{Eq-boundFprime} implies
            \begin{equation*}
                \mu(S^1) = \lim_{n\rightarrow \infty} T_n^2\int f_n'(\tilde U_n)_{q_n(s)}\,\D s =0\,,
            \end{equation*}
            contradicting (i).
        \end{proof}
        \noindent
        As we continue the proof of Proposition \ref{Prop-BilliardApprox}, it remains to show that the number of reflection points is bounded by the Morse index as in \eqref{Eq-SuppMorse}. Suppose we can find $k$ distinct points $\{s_1,..., s_k\}$ in $\supp\mu$. Fix bump functions $\chi_1(s),...,\chi_k(s)$ centered around the $s_i$, of disjoint support and with $\chi_i\vert_{B_\epsilon(s_i)}\equiv 1$ for some common $\epsilon>0$. Owing to their disjoint support, the vector fields 
        $\nu_n^i(s):= \chi_i(s)\nabla \tilde U_n\vert_{q_n(s)}$, $i=1,...,k$, are mutually orthogonal with respect to the index form 
        \begin{align*}
            &I_n : W^{1,2}(S^1,\mathbb R^m)\times W^{1,2}(S^1,\mathbb R^m) \longrightarrow \mathbb R \\
            & I_n(\Psi,\Phi)= \int_{S^1} \langle\dot\Psi,\dot\Phi\rangle -\langle \Psi, T_n^2\, \Hess[f_n(\tilde U_n)]_{q_n(s)}\Phi\rangle \,.
        \end{align*}
        We will show $I_n(\nu_n^i,\nu_n^i)\rightarrow -\infty$. Therefore $I_n\vert_{V\times V}$ becomes negative-definite on the $k$-dimensional subspace $V=\bigoplus_i \mathbb R\,\nu_n^i$ and the Morse index
        \begin{equation*}
            \Morse(Q_n)= \sup \big\{ \dim W : W\subset W^{1,2}(S^1,\mathbb R^m), I_n\vert_{W\times W} <0\big\}
        \end{equation*}
        satisfies $k\leq \Morse(Q_n)$ for sufficiently large $n$:
        By Condition \ref{Cond-B}, there exists $N(n)\rightarrow \infty$ such that
            \begin{align*}
        \langle \nu_n^i, \,\Hess[f_n(\widetilde U_n)]_{q_n(s)}\,\nu_n^i \rangle 
        &= \chi_i^2(s) \,\Big[ f_n''(\widetilde U_n) \,\abs{\nabla \widetilde U_n}^4+f_n'(\widetilde U_n) \langle \nabla \widetilde U_n , \Hess[\widetilde U_n] \,\nabla \widetilde U_n \rangle \Big] \\
        &\geq \chi^2_i(s)f_n'(\widetilde U_n)\abs{\nabla \widetilde U_n}^2 \Big[ N(n) d_-^2 - \norm{\Hess[\widetilde U_n]}{\infty}\Big]\,.
    \end{align*}
    Hence, with
    \begin{equation*}
        T_n^2 \int  \chi^2_i(s) f_n'(\widetilde U_n) \abs{\nabla \widetilde U_n}^2 \,\D s \longrightarrow  \int \chi_i^2(s) \abs{\nabla \tilde U_\infty}^2 \,\D\mu \geq\,  \mu(B_\epsilon(s_i))\cdot d_-^2>0
    \end{equation*}
    we see that $-\int \langle \nu_n^i, T_n^2\, \Hess[f_n(\widetilde U_n)]_{q_n(s)}\,\nu_n^i\rangle \, \D s \longrightarrow -\infty$ gets arbitrarily negative. As
    \begin{equation*}
        \frac{1}{2} \int \abs{\dot\nu_n^i}^2 \leq \norm{\tilde U_n}{C^2}^2\cdot \int \abs{\dot\chi(s)}^2  + 2 E_+ T_+^2 
    \end{equation*}
    stays uniformly bounded in the limit $n\rightarrow \infty$, we conclude that indeed $I_n(\nu_n^i, \nu_n^i) \rightarrow -\infty$ for every $i=1,..,k$. 
    This completes the proof of Proposition \ref{Prop-BilliardApprox}. 
\end{proof}
\begin{excon}[A concrete class of modulating functions $f_n$]
\label{Ex-Modulating}\hspace{1cm}\\
    Given a sequence $\zeta_n\rightarrow 0$, we use functions $f_n =F_n\left(\frac{\bullet}{\zeta_n}\right)$ where
    \begin{equation*}
        F_n(x) =\int_0^x F_n'(y)\,\D y , \hspace{0.5cm}
        F_n'(y) = \int_0^y G_n(z)\,\D z
    \end{equation*}
    arises from a pointwise non-decreasing sequence of monotonic functions
    $G_n :\mathbb R\longrightarrow [0,\infty)$ with $G_n\equiv 0$ on $(-\infty,0]$ and $G_n>0$ on $(0,+\infty)$. See Section \ref{Sec-FDelta} for an explicit construction of such an "$F_n=F_{\delta(n)}$". \\[0.1cm]
    Since $G_n\geq \const >0$ is bounded below on any $[+\epsilon,\infty)$, $F_n'$ has to grow at least linearly. Therefore $\lim_{x\rightarrow \infty} F_n(x)=+\infty$ results in $\lim_{n\rightarrow\infty} f_n(r)\geq \lim_{n\rightarrow \infty} F_0(r/\zeta_n) = +\infty$ at every $r>0$. 
    It remains to verify Conditions \ref{Cond-A} and \ref{Cond-B}: At fixed $n$,
    the monotonicity of $F_n'$ and $F_n''$ implies 
    \begin{equation*}
        F_n(x)= \int_0^x F_n'(y)\,\D y \leq x\cdot F_n'(x)\,, \hspace{1cm}
        F_n'(x)= \int_0^x F_n''(y)\,\D y \leq x\cdot F_n''(x)\,.
    \end{equation*}
    Hence,
    \begin{equation*}
        f_n'(x)=\frac{1}{\zeta_n}F_n'\left(\frac{x}{\zeta_n}\right) \geq \frac{1}{\zeta_n}\cdot \frac{1}{x/\zeta_n} F_n\left(\frac{x}{\zeta_n}\right)
        \geq \frac{\lambda}{\zeta_n\, F_n^{-1}(E_+)} 
        \hspace{0.8cm} \text{on\, $f_n^{-1}\big( (\lambda,E_+)\big)$}
    \end{equation*}
    and
    \begin{equation*}
        f_n''(x)=\frac{1}{\zeta_n^2} F_n''\left(\frac{x}{\zeta_n}\right) \geq
        \frac{1}{\zeta_n}\cdot \frac{1}{x/\zeta_n} \cdot \frac{1}{\zeta_n} F_n'\left(\frac{x}{\zeta_n}\right) \geq \frac{f_n'(x)}{\zeta_n\, F_n^{-1}(E_+)}
         \hspace{0.7cm} \text{on\, $f_n^{-1}\big( (0,E_+)\big)$}
    \end{equation*}
    with $\zeta_n\cdot F_n^{-1}(E_+)\longrightarrow 0$.
\end{excon}

\subsection{Relation to Reeb dynamics} \label{Sec-Reeb}
We interpret the mechanical systems from §\ref{Sec-Penalization} as Reeb flows on contact-type energy hypersurfaces. Bounds on action and Conley-Zehnder index of a periodic orbit translate into bounds on period and Morse index, as required by Proposition \ref{Prop-BilliardApprox}.
Specialize to the planar case $\Omega\subset \mathbb R^2$ and retain the boundary-defining function $\tilde U$ from  §\ref{Sect-SetupTable}. 
On $T^\ast \mathbb R^2$, let $\lambda_0=p_i\D q^i$,  $\omega=\D \lambda_0$. By §\ref{Sect-SetupTable}, we can consider the enlarged and compressed billiard tables $\Omega_\pm := \{\tilde U< \pm h_0\}$. Extend $\tilde U$ to a smooth function $\widehat U$ that agrees with $\tilde U$ on $\Omega_+\setminus\Omega_-$ and satifies $\widehat U <-h_0$ on $\Omega_-$, $\widehat U\geq h_0$ on $\mathbb R^2\setminus \Omega_+$. Choose a positive, non-increasing function $\epsilon(y)$, with $\epsilon(y)\equiv \epsilon_0$ constant for $y\geq -h_0$, such that 
\begin{equation*}
    \epsilon(\widehat U)\big\langle p, \Hess[\widehat U]\, p\big\rangle \leq \frac{1}{2}\abs{p}^2 \,.
\end{equation*} 
Further conditions on $\widehat U$ and $\epsilon(\widehat U)$, needed for the Hopf-link identification, will be imposed in §\ref{Sec-HopfLink}. Consider the perturbed Liouville vector field
\begin{equation}\label{Eq-LiouvilleV}
    V= \Big[p_i - \epsilon \, p_j \, \partial_j\partial_i \widehat U - \epsilon'(\widehat U) \langle p,\nabla \widehat U\rangle \partial_i\widehat U \Big]\frac{\partial}{\partial p_i} + 
    \epsilon \, \partial_i \widehat U \frac{\partial}{\partial q^i}
\end{equation}
with $\omega(V,\cdot )= \lambda_0+ \D \big[\epsilon(\widehat U)\langle p,\nabla \widehat U\rangle\big]$. Our assumptions on $\epsilon(\widehat U)$ guarantee
\begin{equation*}
    V\left[\frac{1}{2}\abs{p}^2\right] =
    \abs{p}^2 - \epsilon \langle p,\Hess[\widehat U]  \,p\rangle -\epsilon'(\widehat U)\left[\langle p,\nabla \widehat U\rangle\right]^2 \geq \frac{1}{2} \abs{p}^2 \,.
\end{equation*}
The modulating functions $f_n$ from §\ref{Sec-Penalization} define mechanical Hamiltonians
\begin{equation*}
    H_n(q,p) = \frac{1}{2}\abs{p}^2 + f_n(\widehat U)\,.
\end{equation*}
Consider the energy hypersurfaces $\Sigma_n=H_n^{-1}(E)$ for a fixed $E\in (0,E_+)$.
Then $f_n^{-1}(E)\rightarrow 0$ and eventually $\abs{\nabla \widehat U}=1$ for $f_n(\widehat U)\in (0,E)$. Since $f_n'$ is non-decreasing, $f_n(x)=\int_0^x f_n'(y)\D y \leq xf_n'(x)$. Therefore, eventually
\begin{align}
    V[H_n]\Big\vert_{\Sigma_n} 
    &\geq\, \frac{1}{2}\abs{p}^2 + \epsilon \,f_n'(\widehat U)\abs{\nabla \widehat U}^2 
    \geq\, \frac{1}{2}\abs{p}^2 + f_n(\widehat U)\,\frac{\epsilon_0\, \abs{\nabla \widehat U}^2}{f_n^{-1}(E)} 
    \geq\, H_n(q,p) = E \,. \label{Eq-VBound}
\end{align}
Hence, $V$ is transverse to the hypersurfaces $\Sigma_n$ and induces contact forms $\alpha_{\Sigma_n} = \omega(V,\cdot)\vert_{T\Sigma_n}$. The associated Reeb vector fields $R_n$ satisfy $X_{H_n}=V[H_n]R_n$, where $\omega(X_H,\cdot)=-\D H$. Thus, every closed $\alpha_{\Sigma_n}$-Reeb orbit $\gamma$ of action $\mathcal A$ corresponds to a Hamiltonian orbit of period 
\begin{equation*}\label{Eq-PeriodEstimateReebHamilton}
    T=\int_0^\mathcal A \frac{\D s}{V[H_n]_{\gamma(s)}} \leq \frac{\mathcal A(\gamma)}{E} \,. 
\end{equation*}
The latter corresponds to a periodic solution $q:\mathbb R/\mathbb Z\rightarrow \mathbb R^2$ to Newton's equation 
\begin{equation*}
    \ddot q(s) + T^2 \nabla f_n(\tilde U)\vert_{q(s)}=0\,.
\end{equation*}
Consider the contact structures $\xi_n=\ker \alpha_n$. Using a symplectic bundle isomorphism
\begin{equation*}
    \tau:\mathbb R/\mathcal A\mathbb Z \times \left(\mathbb R^2, 
\begin{bmatrix}
    0 & 1 \\[-0.1cm] -1 \hspace{-0.1cm} & 0 
\end{bmatrix}\right) \overset{\sim}{\longrightarrow} (\gamma^\ast \xi_n , \D \alpha_{\Sigma_n})
\end{equation*}
to trivialize the linearized Reeb flow along $\gamma$, we assign to $\gamma$ its Conley-Zehnder index $CZ_\tau(\gamma)$. With $(q,T)$, we associate the Morse index 
\begin{equation*}
   \Morse(q,T) = \sup \Big\{ \dim W \big\vert \, W\subset \Gamma(q^\ast T\mathbb R^2 ) \text{ subspace with } I\big\vert_{W\times W}<0 \Big\}\,,
\end{equation*}
defined in terms of the index form 
\begin{equation*}
    I(X,Y) = \int_{\mathbb R/\mathbb Z} \langle \dot X, \dot Y\rangle -T^2 \langle X,\Hess[f_n(\tilde U)] Y\rangle \, ,
    \hspace{0.5cm} \text{ $X,Y \in W^{1,2}(\mathbb R/\mathbb Z, \mathbb R^2)$.}
\end{equation*}
From now on, suppose $\tau$ comes from a global trivialization of 
$\xi_n\rightarrow \Sigma_n$ and abbreviate $CZ(\gamma)=CZ_\tau(\gamma)$ in this case\footnote{In our setting, $H_n^{-1}(E)\cong S^3$ ensures the existence of a global trivialization for $\xi$.}. 
As explained in \cite{TW-MorseCZ}, 
\begin{equation*}
    CZ(\gamma)= \Morse(q,T) + \epsilon, \hspace{0.5cm}\epsilon\in\{0,1\} 
\end{equation*}
without any non-degeneracy assumptions.
 A sequence of $\alpha_{\Sigma_n}$-Reeb orbits $\gamma_n$ with bounded action and CZ-index translates to a sequence of Newtonian orbits with bounded period and Morse index, as required to run the billiard approximation scheme of Proposition \ref{Prop-BilliardApprox}.

\subsection{Identification with \texorpdfstring{$S^3$}{S³} and preservation of the Hopf link}\label{Sec-HopfLink}
Suppose $\Omega$ admits two intersecting, tangency-free 2-bounce orbits A and B, with directions $\vec n_A,\vec n_B\in \mathbb R^2\setminus \{0\}$. We construct uniformly controlled contactomorphisms from the standard $S^3$ to the energy hypersurfaces $\Sigma_n$ that identify the standard Hopf link with the canonical lifts of A and B.
Choose coordinates placing the intersection of A and B at the origin. By Appendix \ref{App-Schoenflies}, the extension $\widehat U$ can be chosen to obey the following additional conditions:
\begin{enumerate}
    \item $\widehat U(0)=-c_\infty \ll 0$ is the unique minimum and $\nabla \widehat U \neq 0$ on $\Omega \setminus \{0\}$,
    \item on a small ball $B'=\overline{B_{\sqrt{4\,\rho_\infty}}(0)}\subset \mathbb R^2$, $\widehat U(q)= \frac{1}{2}\abs{q}^2-c_\infty$ \\ and on its complement $\widehat U\big\vert_{\mathbb R^2\setminus B'}>-c_\infty+2\rho_\infty$\,,
    \item along the axes $\vec n= \vec n_A ,\, \vec n_B$ 
    \begin{itemize}
        \item $\nabla \widehat U(t\vec n) \sim \vec n$ is tangential to the axis
        \item $\vec n$ is an eigenvector of $\Hess[\widehat U]_{t\vec n}$
    \end{itemize}
    at every point $t\vec n\in\Omega$, $t\in \mathbb R$. 
\end{enumerate}
Condition (3) ensures that the planes 
    \begin{equation*}
        P_{\vec n}=\{ (q,p)\in \mathbb R^4\,\vert \, q \in \mathbb R \vec n , \, p \in\mathbb R\vec n \} 
        \hspace{0.5cm}\text{for $\vec n = \vec n_A, \,\vec n_B$}\,,
    \end{equation*}
   are invariant under the flow of $V$ from \eqref{Eq-LiouvilleV}.
    Fix $\epsilon=\epsilon(\widehat U)$ with $\epsilon'(\widehat U)\leq 0$,
    \begin{equation*}
        \epsilon(\widehat U)\big\vert_{\{ \widehat U \leq -c_\infty + \rho_\infty\}} = \frac{1}{2} 
        \hspace{0.4cm}\text{and} \hspace{0.4cm}
        \epsilon(\widehat U)\big\vert_{\{\widehat U\geq -c_\infty +2\rho_\infty\}} = \epsilon_0
    \end{equation*}
    so that $\epsilon_0\cdot  \norm{\Hess[\widehat U]}{\infty}<\frac{1}{2}$.
    Then over $\mathcal B:=\{\widehat U\leq -c_\infty+\rho_\infty\}$, \eqref{Eq-LiouvilleV} reduces to the radial Liouville vector field
    \begin{equation*}
        V(q,p)= (1-\epsilon)\,p_i\frac{\partial}{\partial p_i} +\epsilon q^i\frac{\partial}{\partial q^i} 
        = \frac{1}{2}\left[p_i\frac{\partial}{\partial p_i}+q^i \frac{\partial}{\partial q^i}\right]\,.
    \end{equation*}
    Consequently, for
        $\mathcal K = \frac{1}{2}\abs{p}^2 +\widehat U(q)+c_\infty$,
   $\mathcal S_0 := \mathcal K^{-1}(\rho_\infty)$
    is the standard sphere $S^3=\big\{\frac{1}{2}\big[\,\abs{p^2}+\abs{q}^2\big]=\rho_\infty\big\}$ with its standard contact form
    \begin{equation*}
        \alpha_{S^3}:= \omega(V,\cdot)\Big\vert_{T\mathcal S_0} 
        = \frac{1}{2}\big[p_i \,\D q^i-q^i \,\D p_i \big]\Big\vert_{T\mathcal S_0}\,.
    \end{equation*}
    We construct the desired contactomorphisms in two steps, using the Liouville flow and a transverse isotopy of the canonical lifts.\\
    \begin{figure}
        \centering
        \resizebox{\linewidth}{!}{
        \includegraphics{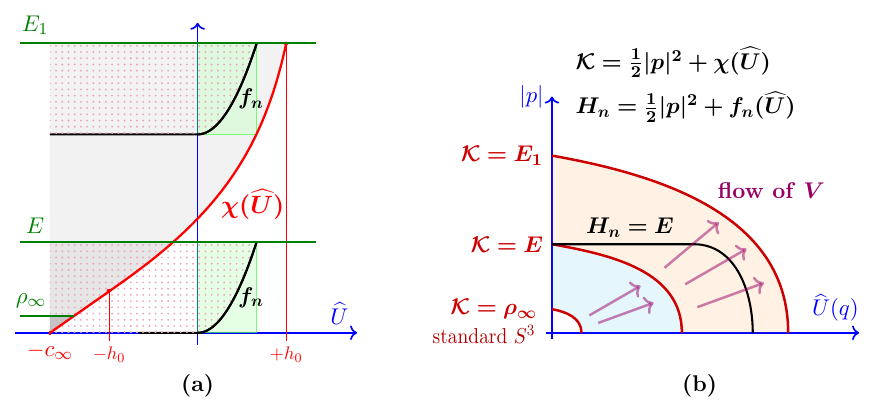}
        }
        \caption{(a) Construction of the auxiliary function $\chi(\hat U)$ relative to the modulating functions $f_n(\widehat U)$ and energy levels $\rho_\infty$, $E$, $E_1$. 
        (b) A Liouville flow-out by \eqref{Eq-LiouvilleV} represents the physical energy hypersurfaces $H_n^{-1}(E)$ as uniformly bounded rescalings of the standard $S^3$.
        }
        \label{fig:FlowOut}
    \end{figure}
    \textit{Step 1:} As in Figure \ref{fig:FlowOut}, fix $E_1>E>\rho_\infty$ and an auxiliary function $\chi = \chi(\widehat U)$ so that
    \begin{itemize}[itemsep=0.1cm]
        \item $\chi''(\widehat U)\geq 0$,
        \item $\chi(\widehat U)=\widehat U+c_\infty$ is linear for $\widehat U\in [-c_\infty,-h_0]$,
        \item for every $n\geq n_0$, $E_1-\chi \geq E-f_n$ and  $\chi \geq f_n$ on $f_n^{-1}((0,E))$
        \item just like the sets $\{x\in \mathbb R^2\,\vert\, \widehat U(x)\hspace{-0.1cm}\in f_n^{-1}(\leq \hspace{-0.1cm}E)\}$, $\{x\in \mathbb R^2\,\vert\, \widehat U(x)\hspace{-0.1cm}\in \chi^{-1}(\leq \hspace{-0.1cm} E_1)\}$ is contained in the enlarged billiard table $ \Omega_+ = \{ \widehat U <h_0 \}$.
    \end{itemize}
    For 
   \begin{equation*}
        \mathcal K(q,p):=\frac{1}{2}\abs{p}^2 + \chi(\widehat U(q)), \hspace{0.3cm}q\in \Omega_+\,,
    \end{equation*}
    there exists a uniform $c>0$ such that $V[\mathcal K]\geq c\,\mathcal K$. Indeed, 
     \begin{align*}
        V[\mathcal K] \geq \frac{1}{2}\abs{p}^2 + \epsilon \,\chi'(\widehat U)
        \abs{\nabla\widehat U}^2
        \geq 
        \begin{cases} \displaystyle
            \frac{1}{2}\abs{p}^2+\frac{1}{2}\abs{q}^2  =\mathcal K
            \hspace{0.4cm} 
            \text{for } q\in \mathcal B=\{\widehat U \leq -c_\infty \hspace{-0.08cm}+\hspace{-0.08cm}\rho_\infty\} \\
            \displaystyle
            \frac{1}{2}\abs{p}^2 + \epsilon_0 \inf_{\Omega_+ \setminus \mathcal B}\abs{\nabla \widehat U}^2 \frac{\chi(\widehat U)}{c_\infty+h_0}
            \hspace{0.5cm}
             \text{for } q \in \Omega_+ \setminus \mathcal B 
             \hspace{0cm}\,.
        \end{cases}
    \end{align*}
    Thus, $V[\mathcal K]>0$ as long as $(q,p)\neq (0,0)$.
    By construction, 
    \begin{equation*}
        \rho_\infty\hspace{0.1cm}<\hspace{0.1cm}E\hspace{0.1cm}\leq\hspace{0.1cm} \mathcal K\big\vert_{H_n^{-1}(E)}\hspace{0.1cm}\leq\hspace{0.1cm} E_1\,.
    \end{equation*}
    By the compactness of $\mathcal K^{-1}([\rho_\infty,E_1])$, the Liouville flow identifies every $\Sigma_n=H_n^{-1}(E)$ with $\mathcal S_0=\mathcal K^{-1}(\rho_\infty)$. The resulting contactomorphisms $\varphi_n:\mathcal S_0\overset{\sim}{\rightarrow}\Sigma_n$ satisfy 
    \begin{equation*}
    \varphi_n^\ast \,\alpha_{\Sigma_n} (x) = e^{t_n(x)}\alpha_{S^3}(x)
    \end{equation*}
    with $0\leq t_n(x)\leq C<\infty$ uniformly bounded.\\[0.1cm]
\textit{Step 2:} The Hamiltonian vector fields
\begin{equation*}
    X_{H_n} = p_i \frac{\partial}{\partial q^i} - f_n'(\widehat U)\,\partial_i\widehat U(q)\frac{\partial}{\partial p_i}
\end{equation*}
preserve the planes $  P_{\vec n}=\{ (q,p)\in \mathbb R^4\,\vert \, q \in \mathbb R \vec n , \, p \in\mathbb R\vec n \}$ for $\vec n = \vec n_A, \,\vec n_B$. Hence, there exist Hamiltonian orbits $\gamma_n^{A,B} = H_n^{-1}(E)\cap P_{\vec n_{A,B}}$ projecting to the axes defined by A and B. We call these the \textit{canonical lifts} of A and B.
Since $V$ preserves $P_{\vec n_{A,B}}$, the contactomorphisms $\varphi_n$ identify $\gamma_n^{A,B}$ with a link $\Gamma_{A,B}=\mathcal S_0 \cap P_{\vec n_{A,B}}$ in the standard $S^3$. Use polar coordinates $z_j =q_j+i\,p_j = r_j \,e^{-i \theta_j},\,j=1,2$ and suppose $\vec n_A=(0,1)$. In the complement of $\Gamma_A=\{z_1=0\}$,
\begin{equation*}
    \alpha_{S^3}\Big\vert_{\mathcal S_0\setminus \Gamma_A =S^1\times D^2} = \frac{1}{2} (2\rho_\infty-r_2^2)\,\D \theta_1 + \frac{p_2\D q_2-q_2 \D p_2}{2}\,,
\end{equation*}
and $\Gamma_B$ is presented as a transverse knot
\begin{equation*}
        \Gamma_B(\theta) = (\theta_1=\theta ,\, z_2 =q_2(0)e^{-i\theta})\in S^1\times D^2 
\end{equation*}
parametrized by $\theta_1$. Now $\Gamma_B^{t}(\theta)= (\theta, t\cdot z_2(\theta))$, $t\in [0,1]$, is an isotopy through transverse knots, ending at the standard Hopf link $\Gamma_A\sqcup \Gamma_B^0=\{z_1=0\}\sqcup\{z_2=0\}$ in $S^3$. By  \cite{GeigesBook} Theorem 2.6.12, we extend $\Gamma_B^t$ to a contact isotopy $\Phi_t : \mathcal S_0 \circreflex$, $t\in[0,1]$, preserving $\xi=\ker \alpha_{S^3}$
and supported away from a neighborhood of $\Gamma_A$, such that $\Phi_1 =\id $, and $\Phi_0 (\Gamma_B)=\Gamma_B^0$. 
By $\Theta_n= \varphi_n\circ \Phi_0^{-1}$, we achieve the following:
\begin{lemma}\label{Lem-HopfLinkIdentification}
    The diffeomorphisms $\Theta_n:\mathcal S_0\overset{\sim}{\longrightarrow} \Sigma_n=H_n^{-1}(E)$ represent
    \begin{equation*}
        \Theta_n^\ast \,\alpha_{\Sigma_n} (x) = \mathfrak f_n(x)\cdot \alpha_{S^3}(x)\,, 
        \hspace{1cm}
        0<c_- <\mathfrak f_n(x)<c_+ \hspace{0.2cm}\forall \,x\in \mathcal S_0
    \end{equation*}
    as bounded rescalings of the standard contact form $\alpha_{S^3}=\frac{1}{2}\left[p_i\D q^i-q^i \D p_i\right]\big\vert_{T\mathcal S_0}$, while identifying the canonical lifts $\gamma_n^{A,B}$ with the standard Hopf link $\mathcal L=\{z_1=0\}\sqcup \{z_2=0\} $ in $\mathcal S_0 =S^3$. In particular, one has $\D \mathfrak f_n(x)\big\vert_\xi=0$ for all $x\in \mathcal L$ because $\mathcal L$ are Reeb orbits for all $\mathfrak f_n\alpha_{S^3}$. \hfill \qed
\end{lemma}
\begin{remark} 
By the classification of tight contact structures and techniques from transverse knot theory (\cite{Eliashberg-DiskFillings}, \cite{Eliashberg-TwentyYears}, \cite{Eliashberg-Knots}, \cite{Etnyre-TorusKnots}, \cite{Etnyre-Survey-LegendTransvers}, \cite{Bennequin-Entrelacements}), one can identify $\xi_n$ with the standard contact structure $\xi_{S^3}$ and $\gamma_n^A$ with $L_1=\{z_1=0\}\times \{\abs{z_2}=1\}\subset \mathbb C^2$. However, a subsequent contact automorphism of $\xi_{S^3}$ pushing $\gamma_n^B$ onto $L_2=\{\abs{z_1}=1\}\times \{z_2=0\}$ need not preserve $L_1$. Therefore, in this section, we resorted to an explicit Liouville flow-out construction. This makes the uniformly bounded rescalings $\mathfrak f_n \alpha_{S^3}$ explicit.
\end{remark}

\subsection{Setup of the auxiliary potentials \texorpdfstring{$F_\delta$}{F(δ)} and elementary escape time estimates} \label{Sec-FDelta}
In this and the next section, we construct an explicit sequence of potentials $f_\zeta(\widetilde U)$ with $\zeta=\zeta_n\rightarrow 0$. First, we introduce auxiliary potentials $F_\delta$ depending on an infinitesimal parameter $\delta>0$: 
As a toy model, consider one-dimensional particles in the potential 
\begin{equation*}
    F(x)= \begin{cases}
        \frac{K}{2}x^2 & x>0 \\
        0& x\leq 0 \,.
    \end{cases}
\end{equation*}
The initial value problem 
\begin{equation*}
    \ddot x +F'(x)=\ddot x + K\, x =0 \hspace{1cm}\dot x(0)=0\,,\; x(0)=\sqrt{2E/K}>0 
\end{equation*}
is solved by $x(t)=\sqrt{2E/K}\cos(\sqrt{K}\,t)$. Irrespective of the energy $E>0$,
the particle reaches $x=0$ after time $t_0=\pi/2\sqrt{K}$. The curvature experienced by $x(t)$ is of box shape $F''(x(t))=K\cdot \chi_{(-\pi/2,\pi/2)}(t)$, reminiscent of the box-type Schrödinger potentials from §\ref{SuperSec-ComputingSchroedinger}. The Morse index is controlled by
\begin{equation*}
    \phi = \sqrt{\max F''(x(t))} \cdot 2\,t_0 = \pi\,,
\end{equation*}
here at the threshold where the index can jump. Therefore, we need delicate estimates on the interaction time between the particle and the walls of the billiard table. See §\ref{Sec-TimeBounds} for details. \\[0.3cm] 
We use a smoothed version $F_\delta$ of the above potential, with a parameter $\delta>0$: Let $\Phi\in C_c^\infty\big((0,1)\big)$, $\Phi\geq 0$, $\int\Phi=1$ be symmetric around $\frac{1}{2}$, and consider $\Phi_\delta(\cdot)=\frac{1}{\delta}\Phi(\frac{\cdot}{\delta})$. Then 
\begin{equation*}
    F_\delta''(x):= \int_{-\infty}^x \Phi_\delta (y) \D y
\end{equation*}
is a smooth monotonic function interpolating between $0$ and $F_\delta''(x)=1$ for $x\geq \delta$. Integration yields smooth monotonic functions
\begin{equation*}
    F_\delta'(x):= \int_{-\infty}^x F_\delta''(y) \D y \hspace{1cm}
    F_\delta(x) := \int_{-\infty}^x F_\delta' (y) \D y
\end{equation*}
such that $F_\delta'(\delta)=\frac{\delta}{2}$, $F_\delta'(x)=x-\frac{\delta}{2}$ for $x\geq \delta$, and $F_\delta(\delta)= O(\delta^2)$.\\[0.1cm]
Moreover, $F_\delta'(0)=F_\delta(0)=0$ and $F_\delta''\leq 1$ imply $F_\delta'(x)\leq \sqrt{2F_\delta(x)}$ for all $x$.
\begin{figure}
    \centering
    \resizebox{\linewidth}{!}{
    \includegraphics{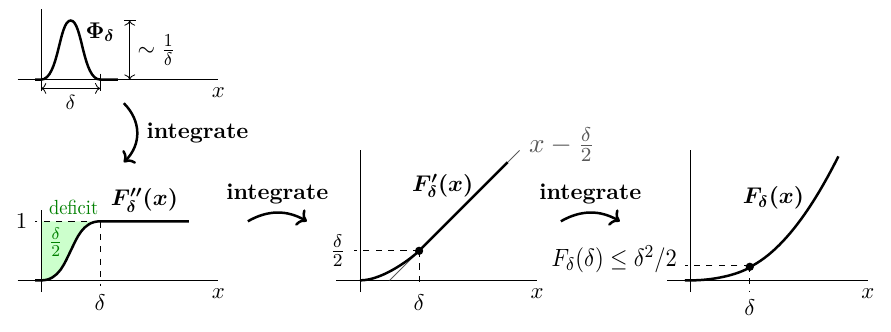}
    }
    \caption{Construction of the smoothened auxiliary potentials $F_\delta(x)$, depending on a parameter $\delta>0$.}
    \label{fig:FDelta}
\end{figure} 
A one-dimensional particle solving $\ddot x+F_\delta'(x)=0$ with initial condition $\dot x(0)=0$ and energy $E=\frac{1}{2}\dot x^2 + F_\delta(x)$ will satisfy $\max F_\delta'(x(t)) = F_\delta'(x(0)) \leq \sqrt{2E}$.
To compute the time $t_0$ by which the particle reaches the flat region at $x=0$, we combine two phases: For $x(t)\geq \delta$, the shifted $y:= x-\delta/2$ solving $\ddot y+y=0$ is given as $y(t)=y(0)\cos(t)$. This extrapolates to $y(\pi/2)=0$, so $\pi/2$ is an upper bound on the time $\bar t_0$ by which $x(\bar t_0)=\delta$. 
As a lower bound, $\bar t_0 = \arccos(\delta/2y(0))\geq \pi/4$ provided $\delta \ll x(0)$. For $x(t)\in [ 0,\delta]$, energy conservation yields a lower bound
\begin{equation*}
    \Abs{\dot x(t)} =\sqrt{2E-2F_\delta(x)}\geq \sqrt{2E-F_\delta(\delta)}\geq \sqrt{E}
\end{equation*}
on the velocity, so we cover the remaining distance in time at most $\Delta t =\delta/\sqrt{E}$. In summary, a particle $x(t)$ starting from rest will reach $x=0$ after time 
\begin{equation}
    t_0 \leq\frac{\pi}{2} + \frac{\delta}{\sqrt{E}} \,. \label{Eq-OneDimTimeBound}
\end{equation}
We call the above solution $x(t)$ the \textit{standard reflection profile} and write
$\bar x(t)=\bar x_\delta(t)=x(t)$ to highlight the dependence on $\delta$.
\begin{lemma}\label{Lem-IntF'}
    Irrespective of the value $\delta>0$, 
    \begin{equation*}
        \underset{(-t_0,t_0)}{\int} F_\delta'(\bar x_\delta(t))\, \D t = 2\cdot \sqrt{2E}\,.
    \end{equation*}
\end{lemma}
\begin{proof}
    By energy conservation, $\dot x(\pm t_0)= \mp \sqrt{2E}$,
    so the equation of motion yields
    \begin{equation*}
        \int_{-t_0}^{t_0} F_\delta'(x(t))\, \D t=  -\int_{-t_0}^{t_0} \ddot x(t)\, \D t= 
        -\dot x(t_0) +\dot x(-t_0) = 2\cdot\sqrt{2E} \,.
    \end{equation*}
\end{proof}

\subsection{The potentials \texorpdfstring{$f_\zeta$}{f(ζ)} and canonical lifts of 2-bounce orbits} 
\label{Sec-CanLift}
Let $\tilde U$ be the boundary-defning function from Section \ref{Sect-SetupTable}.
We study a sequence of mechanical systems with potentials $f_\zeta(\widetilde U)$ indexed by $\zeta=\zeta_n \rightarrow 0$: Tune $\delta:=\zeta^2$ as a function of $\zeta$ and let 
\begin{equation*}
    f_\zeta(x):= F_\delta\left(\frac{x}{\zeta}\right) \,,
\end{equation*}
resulting in $f_\zeta'(x) =\frac{1}{\zeta}F_\delta(\frac{x}{\zeta})$ and $f_\zeta''(x)= \frac{1}{\zeta^2} F_\delta(\frac{x}{\zeta})$, be a rescaling of $F_\delta$ from Section \ref{Sec-FDelta}. 
We study periodic solutions $Q:\mathbb R/T\mathbb Z\rightarrow\mathbb R^2$ to 
\begin{equation}\label{Eq-EOM}
    \ddot Q + f_\zeta' (\tilde U) \nabla \tilde U = 0 \hspace{0.5cm} \text{at a fixed energy}\hspace{0.15cm} E=\frac{1}{2}\dot Q^2 + f_\zeta (\tilde U)\,.
\end{equation}
These correspond to 1-periodic solutions $q(s)=Q(T s)$ of 
 \begin{equation}\label{Eq-EOM-S1}
    \ddot q + T^2 f_\zeta'(\tilde U) \nabla \tilde U =0
    \hspace{0.5cm} \text{with}\hspace{0.15cm}  E  = \frac{\dot q^2}{2 \, T^2} + f_\zeta (\tilde U) \,.
\end{equation}
\begin{figure}
    \centering
   \includegraphics{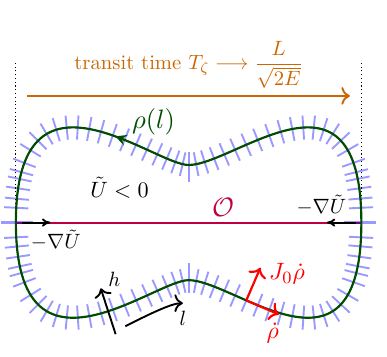}
    \caption{By construction of $\tilde U$, its gradient points along the boundary normals, even for points not on $\partial \Omega$. At fixed energy, one finds orbits of the billiard-approximating system that stay along the axis defined by a 2-bounce orbit $\mathcal O$. The time between reflections approaches the transit time expected from $\mathcal O$. }
    \label{fig:Table2Bounce}
\end{figure}
Suppose our billiard table admits a 2-bounce orbit $\mathcal O:S^1=\mathbb R/\mathbb Z\longrightarrow \overline{\Omega}$ as in Figure \ref{fig:Table2Bounce}. Lemma \ref{Lem-ShapeFunction} ensures that, within the strip $\{ 0<f_\zeta(\widetilde U)\leq E \}$ where $f'_\zeta(\widetilde U)$ is non-vanishing, $\nabla \widetilde U$ stays tangential to the line $\mathbb R\, \mathcal O(S^1)$.
This allows us to study the dynamics along $\mathbb R\, \mathcal O(S^1)$ as a one-dimensional mechanical system. For every $E>0$ and sufficiently small $\zeta>0$, we find a smooth solution to \eqref{Eq-EOM} within $\mathbb R\,\mathcal O(S^1)$, called the \textit{canonical lift} $\mathcal O_{E,\zeta}$ of $\mathcal O$ at $(E,\zeta)$. For an explicit description, fix $E$ and consider the standard reflection profile $\bar x_\delta: \mathbb R\rightarrow \mathbb R$ solving $\ddot{\bar x}_\delta + F_\delta'(\bar x_\delta)=0$ with initial conditions $\dot {\bar x}_\delta(0)=0$ and $F_\delta(\bar x_\delta (0))=E$. 
\begin{figure}
    \centering
    \resizebox{\linewidth}{!}{
    \includegraphics{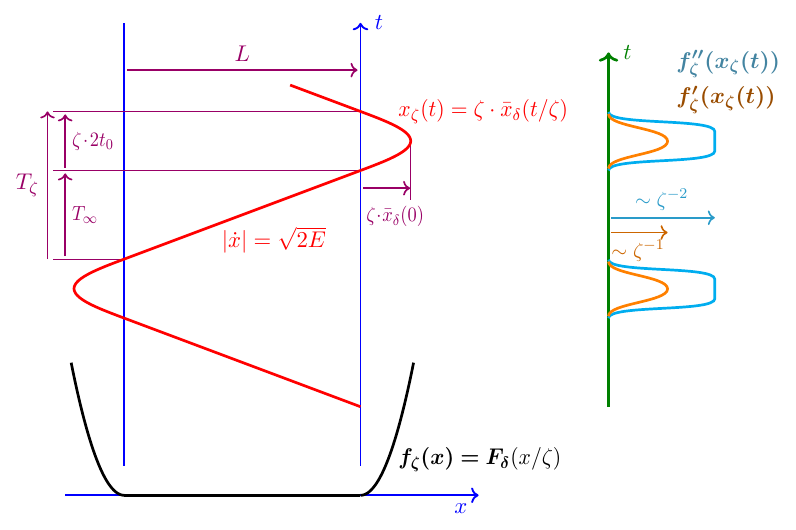}
    }
    \caption{Gluing the rescaled standard reflection profiles $x_\zeta(t)$ produces a one-dimensional solution along the axis defined by a 2-bounce orbit. The construction immediately reveals that the transit time $T_\zeta$ approaches $T_\infty$ as expected from the 2-bounce orbit. The components of $\Hess[f_\zeta(\tilde U)]$ manifest as recurring bumps of width $\sim \zeta$ that grow like $\zeta^{-1}$ and $\zeta^{-2}$, respectively. }
    \label{fig:CanonicalLift}
\end{figure}
Then 
\begin{equation*}
    \textstyle x_\zeta(t):= \zeta \cdot \bar x_\delta\left(\frac{t}{\zeta}\right)
\end{equation*}
solves $\ddot x_\zeta + f_\zeta'(x_\zeta)=0$
with $\dot x_\zeta(0)=0$ and $f_\zeta(x_\zeta(0))= F_\delta(\bar x_\delta(0))=E$. As $\bar x_\delta$ and hence $x_\zeta$ crosses the value $x=0$, they continue as straight lines. As in Figure \ref{fig:CanonicalLift}, we obtain a $2T_\zeta$-periodic solution $Q_\zeta:\mathbb R \rightarrow \mathbb R$ by gluing the two reflection events at the bounce points of $\mathcal O$. In the limit $\zeta\rightarrow 0$,
\begin{equation*}
    T=T_\zeta \longrightarrow  T_\infty=\frac{L}{\sqrt{2E}} \,.
\end{equation*}
where $L$ denotes the endpoint distance of $\mathcal O$. For the Morse index of $Q_\zeta :\mathbb R/T\mathbb Z \rightarrow \mathbb R^2$, we study the profiles 
\begin{align*}
    T^2 f_\zeta''(x_\zeta(Ts))&= \bm{\eta^2}\, F_\delta''\left(\bar x_\delta \left(\bm{\eta}\,s\right)\right), \hspace{0.15cm}
    T^2 f_\zeta'(x_\zeta(Ts)) = \bm{\eta}\; T\hspace{0.01cm}F_\delta'\left(\bar x_\delta \left(\bm{\eta}\,s \right)\right),
    \hspace{0.1cm}
    \text{with $\displaystyle\eta=\frac{T}{\zeta} \rightarrow \infty\,$.}
\end{align*}
Due to their different scaling behavior, we call these the dominant and subdominant contribution, respectively.

\subsection{Bounds on the interaction time}\label{Sec-TimeBounds}
As the main result of this section, Proposition \ref{Prop-TimeBound} bounds the interaction time between our particle and the potential $f_\zeta(\tilde U)$, for orbits $C^0$-close to a given 2-bounce orbit. This translates to an upper bound on the Morse index in Proposition \ref{Prop-AsympSemiCont}. Crucially, we have to control the interaction time up to subleading order in $\zeta$. \\[0.1cm]
For Proposition \ref{Prop-TimeBound}, we use a lemma about harmonic oscillators with time-dependent eigenfrequency and forcing, inspired by \cite{Fiore}:
\begin{lemma}\label{Lem-HarmOscillator}
    Suppose on an interval $I=(a,b)\subset \mathbb R$, $x=(q,p):I\rightarrow \mathbb R^2$ solves Hamilton's equations
    \begin{align*}
        \dot q &= \frac{\partial H}{\partial p}=p \\ 
        \dot p &= -\frac{\partial H}{\partial q} +K(s) = -\Omega^2(s) \,q+ K(s)
    \end{align*}
    for the time-dependent harmonic oscillator $H= \frac{1}{2} \big[ p^2+\Omega^2(s)\,q^2\big]$ \\ 
    where $\Omega :I\longrightarrow (0,\infty)$ and the external forcing $K:I\longrightarrow \mathbb R$ enjoy bounds 
    \begin{equation*}
        \Omega \geq c_1 + c_2+c_3 \hspace{0.8cm} \Abs{\frac{\dot \Omega}{\Omega}} \leq 2 \,c_2 
        \hspace{0.8cm}  K^2(s) \leq c_3^2\cdot 2\,H(q(s),p(s)) 
    \end{equation*}
    with positive constants $c_1, c_2,c_3$. Then
    \begin{equation*}
        \abs{I}=b-a \overset{!}{>} \frac{\pi}{c_1}
    \end{equation*}
    implies the existence of a point $s_0 \in I$ with $\dot q(s_0)=0 $.
\end{lemma}

Lemma \ref{Lem-HarmOscillator} shows that if the time-depedent eigenfrequency of a harmonic oscillator dominates both its rate of variation and the external forcing, then a turning point occurs within uniformly bounded time. We will apply this to the normal velocity during a billiard reflection.

\begin{proof}
    We can assume $x(s)\neq (0,0)$ for all $s\in I$. Rewrite 
    \begin{equation*}
        H= \Omega(s) \, \frac{P^2 +Q^2}{2}
    \end{equation*}
    in new coordinates
    $Q=\sqrt{\Omega(s)} \, q$ and $P=p/\sqrt{\Omega(s)}$.\\ Then $\dot Q =\sqrt{
    \Omega} \, \dot q 
    +\frac{1}{2} \frac{\dot \Omega}{\Omega}\, Q$ and $\dot P = \frac{\dot p}{\sqrt{\Omega}} - \frac{1}{2} \frac{\dot\Omega}{\Omega}\, P$ result in
    \begin{align*}
        P\dot Q - Q\dot P =
        p \, \dot q -  q \,\dot p   + \frac{\dot \Omega}{\Omega} \, PQ &= p \, \frac{\partial H}{\partial p} + q\,\frac{\partial H}{\partial q} +
         \frac{\dot \Omega}{\Omega} \, PQ - K(s)\,q\\
         &= \Omega \cdot[P^2+Q^2] + \frac{\dot \Omega}{\Omega} \,P Q - \frac{K}{\sqrt{\Omega}}Q
    \end{align*}
    where the last equality uses that $H$ is 2-homogeneous.\\
   In polar coordinates $Z=Q+iP = r \,e^{-i\theta}$,
    \begin{align*}
        \dot Z &= [\dot r - i \,r \,\dot \theta]e^{-i\theta} \\
        P \dot Q - Q\dot P &= \IM (Z (\dot Z)^\ast) = r^2 \, \dot\theta \\
        PQ &= \frac{1}{2} \IM(Z^2) = - \frac{r^2}{2} \sin(2\theta)
    \end{align*}
    and therefore
    \begin{align*}
        \dot\theta = \Omega - \frac{1}{2} \, \frac{\dot \Omega}{\Omega}\,\sin(2\theta) 
        - \frac{K}{\sqrt{\Omega}\,r}\cos(\theta) .
    \end{align*}
    \begin{figure}
        \centering
       \includegraphics{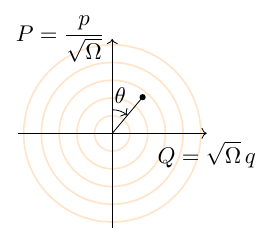}
        \caption{Illustrating the proof of Lemma \ref{Lem-HarmOscillator}. After a time-dependent rescaling of position and momentum, the angular velocity $\dot \theta$ enjoys a uniform lower bound, enforcing intersections with $\{p=0\}$ after a time of order $\pi/\Omega$.}
        \label{fig:HarmonicOscillator}
    \end{figure}
    By the assumed bounds, in particular $\Omega \,r^2 = 2H \geq K^2/c_3^2 $, we conclude
    \begin{equation*}
        \dot\theta \geq c_1 + c_2 +c_3 - c_2 -c_3 =c_1 \,.
    \end{equation*}
    Hence, within time $\Delta s = \pi/c_1$ our solution covers an angle $\Delta \theta \geq \pi$, and $(Q(s),P(s))$ has to intersect the line $\mathcal L = \{ P=0 \}$. Since $\mathcal L$ is identified with the line $\{p=0 \}$, we find $s_0 \in I$ such that $\dot q (s_0) = p(s_0) =0$.
\end{proof}

In the billiard setting, let $q_\infty=\mathcal O^k:\mathbb R/2k\mathbb Z \longrightarrow \overline \Omega$ denote the $k$-fold cover of a 2-bounce orbit $\mathcal O:\mathbb R/2 \mathbb Z \longrightarrow \overline{\Omega}$ with $\mathcal O^{-1}(\partial \Omega)=\{ 0,1\}$ so that, for $j=0,..,2k-1$, $q_\infty$ hits the boundary vertically in $ p_{j \,(\text{mod}2)} = q_\infty(j)$. We assume $\mathcal O^{-1}(\partial \Omega)$ does not contain other points, so there are no tangencies between $\mathcal O$ and $\partial \Omega$.

The following proposition is a key requirement for our Morse index estimates in Section \ref{Sec-AsympSemiCont}. It quantifies the time in the interaction region $f_\zeta(\tilde U)>0$ for orbits $C^0$-close to $\mathcal O$. In addition to the leading order $\frac{\zeta}{T}\pi$ expected from § \ref{Sec-FDelta} and § \ref{Sec-CanLift}, we get a remainder $o(\zeta^2)$.

\begin{proposition}\label{Prop-TimeBound}
    Suppose for $\zeta=\zeta_n\rightarrow 0$, $\delta =\zeta^2$ and a fixed $E>0$, \\ $(q_n,T_n)\in C^\infty(\mathbb R/2k\mathbb Z,\mathbb R^2)\times (0,\infty)$ is a sequence of solutions to 
    \begin{equation*}
        \ddot q_n(s) + T_n^2 \, f_\zeta'(\widetilde U)\nabla \widetilde U\big\vert_{q_n(s)} = 0,  \hspace{0.5cm}
        \frac{1}{2} \left[\frac{\dot q_n}{T_n}\right]^2 + f_\zeta (\widetilde U) = E
    \end{equation*}
    such that $q_n\rightarrow q_\infty= \mathcal O^k$ converges in $C^0(\mathbb R/2k\mathbb Z,\mathbb R^2)$. Then:
    \begin{itemize}[itemsep=0.2cm]
        \item $ T=T_n\rightarrow T_\infty:= \frac{L}{\sqrt{2E}}\,$ where $L=\dist(p_0,p_1)$.
        \item For $j=0,...,2k-1$ one has disjoint intervals $I_{j}(n)=B_{r_{j}(n)}(s_j(n))$ in $\mathbb R/2k\mathbb Z$ such that 
        \begin{enumerate}[label=\textbf{(\roman*)},itemsep=0.15cm,topsep=0.15cm]
            \item eventually $ q_n^{-1}\big(\{f_\zeta(\widetilde U)>0\}\big) = \bigsqcup_{j} I_j(n)$,
            \item $s_j(n)\longrightarrow j$ \hspace{0.1cm} and
            \item $\displaystyle \Abs{I_j(n)} \leq \frac{\zeta}{T}\left[\pi+ \frac{\zeta}{T}\hspace{0.02cm} O_n\right]$ \\[0.1cm]
        \end{enumerate}
        where $ O_n\rightarrow0$ at an unspecified rate depending on $\,\sup_{n'\geq n}\norm{q_{n'}-q_\infty}{C^0}$.
        \item Over each of these intervals, 
        $ \underset{I_j(n)}{\int} T_n f_\zeta'(\widetilde U)_{q_n(s)}\,\D s \rightarrow 2\cdot \sqrt{2E} \,$
        and therefore
        \begin{equation*}
            \underset{I_j(n)}{\int} \frac{\kappa}{1-\kappa h}\Big\vert_{q_n(s)} T_n^2 f_\zeta'(\widetilde U)_{q_n(s)}\,\D s \longrightarrow 2\kappa(p_j) L \,.
        \end{equation*}
    \end{itemize}
\end{proposition}

\begin{proof} \textbf{\textit{Step 1: $C^0$-constraints and the cone condition.}}\\
    We take the iteration $k$ appearing in $q_\infty=\mathcal O^k$ to be fixed and abbreviate $S^1=\mathbb R /2k\mathbb Z$.  Given an arbitrarily small $\eta>0$,  choose
    \begin{itemize}
        \item $\epsilon_0>0$ such that
        \begin{equation*}
             \Abs{\nabla \widetilde U - \nabla \widetilde U(p_j)}<\eta 
             \hspace{0.4cm}
             \text{holds on each $B_{2\epsilon_0}(p_j)$,}
        \end{equation*}
       \item  an arbitrarily small $R\in (0,\frac{1}{3})$ such that
        $ B_R(j) \subset q_\infty^{-1}(B_{\epsilon_0}(p_j))$.
    \end{itemize}
    On $K:=S^1\setminus \bigsqcup B_R(j)$, $\max_{q_\infty(K)} \widetilde U <0$, so we find $\epsilon_1>0$ for which
    \begin{equation*}
        B_{\epsilon_1}(q_\infty(K))\subset \{\widetilde U<0 \}\,.
    \end{equation*}
    This ensures $f_\zeta'(\widetilde U)\equiv 0$ on $B_{\epsilon_1}(q_\infty(K))$.
    Hence, for an orbit $(q_n,T_n)\in C^2(S^1,\mathbb R^2)\times (0,\infty)$ satisfying $\ddot q_n + T_n^2 f_\zeta'(\widetilde U)\nabla \widetilde U\big\vert_{q_n}=0$ and
    \begin{equation*}
        \norm{q_n-q_\infty}{C^0(S^1,\mathbb R^2)}<\epsilon' \hspace{0.3cm} \text{for some $\epsilon'\leq \min \{\epsilon_0,\epsilon_1\}$}\,,
    \end{equation*}
    \begin{enumerate}[label=(\alph*),itemsep=0.1cm]
        \item $q_n\big\vert_K$ consists of straight lines of constant velocities
        \item $q_n(B_R(j))\subset B_{2\epsilon_0}(p_j)$ lies in a region where $\nabla \widetilde U$ has controlled deviation from $\nabla \widetilde U(p_j)$\,.
    \end{enumerate}
    \begin{figure}
        \centering
       \begin{minipage}[b]{0.5\textwidth}\centering
        \vspace{0pt}
           \includegraphics{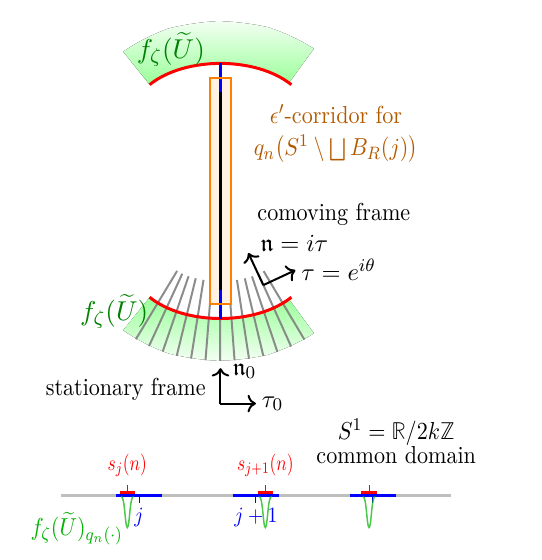}
           \small \textbf{(A)}
       \end{minipage}
       \hfill
       \begin{minipage}[b]{0.46\textwidth}\centering
       \vspace{0pt}
           \includegraphics{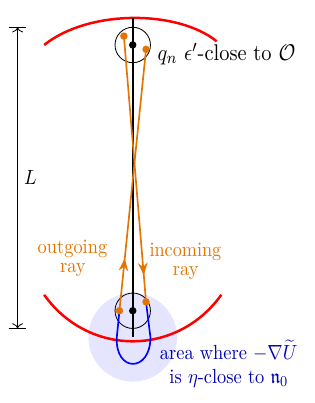}\\[1.8cm]
           \small \textbf{(B)}
       \end{minipage}
        \caption{\textbf{(A)} With $q_n$ confined to an $\epsilon'$-strip around $q_\infty=\mathcal O^k$, its interaction with $f_\zeta(\widetilde U)$ can only happen on intervals $B_R(j)\subset S^1$. Here $R>0$ is taken arbitrarily small by adjusting $\epsilon'$ and $\norm{q_n-q_\infty}{C^0}<\epsilon'$. Step 1 proves that the interaction occurs on a single connected interval $I_j(n)$ within each $B_R(j)$. Steps 2 and 3 transition to a comoving frame to get a quantitative bound on the decay rate of $\abs{I_j(n)}$.
        \textbf{(B)} The restriction of $q_n$ to $S^1\setminus \bigsqcup B_R(j)$ will stay away from $f_\zeta(\widetilde U)$ and therefore consist of straight lines. Now $q_n$ being $C^0$-close to $q_\infty$ allows to control the incoming and outgoing velocities as well as the gradient $\nabla \widetilde U$ at every collision.} 
        \label{fig:2bounceRays}
    \end{figure}
    Focussing on the isolated reflection at $q_\infty(j)=p_j=\rho(l_j)$, choose coordinate axes $\tau_0 = \dot \rho(l_j)$ and $\mathfrak n_0 = J_0 \dot \rho(l_j)= -\nabla\widetilde U(p_j)$ , abbreviate $s_j^\pm = j \pm R$ and denote the constant incoming/outgoing velocities 
    by
    \begin{equation*}
        v^\pm =\dot q_n(s_j^\pm) \hspace{0.8cm} v^\pm_\infty = \dot{q}_\infty (s_j^\pm) \,.
    \end{equation*}
    Then (a) implies
    \begin{equation}
        \Abs{v^\pm -v^\pm_\infty} = \Abs{\frac{(q_n - q_\infty)(s_{j\pm 1}^\mp)- (q_n-q_\infty)(s_j^\pm)}{s_{j\pm 1}^\mp-s_j^\pm}} < 6\,\epsilon'\,,
        \label{Eq-vClose}
    \end{equation}
    so the incoming/outgoing velocities $v^\pm$ get arbitrarily close to $v^\pm_\infty= \pm\,  L \,\mathfrak n_0$. Consequently, $T_n = \frac{\abs{v^\pm}}{\sqrt{2E}}$ converges to $T_\infty= \frac{L}{\sqrt{2E}}$, provided that we fix the energy $ E= \frac{1}{2}\big[\frac{\dot q_n}{T_n}\big]^2 + f_\zeta(\widetilde U)$. Meanwhile (b) implies that for $s\in B_R(j)$ the components $v_\perp = \langle v, \mathfrak n_0\rangle$ and $v_\| =\langle v, \tau_0\rangle$ of the velocity $v(s)=\dot q_n(s)$ evolve according to 
    \begin{align}
        \dot v_\perp &= T_n^2\, f_\zeta'(\widetilde U) \langle -\nabla \widetilde U, \mathfrak n_0\rangle \geq T_n^2 \, f_\zeta'(\widetilde U)[1-\eta] \label{Eq-vPerp}\\[0.1cm]
        \abs{\dot v_\|} &= T_n^2 \, f_\zeta'(\widetilde U)\abs{\langle \nabla \widetilde U,\tau_0\rangle} \;\leq T_n^2\, f_\zeta'(\widetilde U)\cdot \eta \;\leq \frac{\eta}{1-\eta} \,\dot v_\perp  \label{Eq-vPar} \,.
    \end{align}
    The first of these inequalities shows $\dot v_\perp \geq 0$, so $v_\perp(s)$ is non-decreasing. From the second, we infer the 'cone constraint'
    \begin{equation}
        \Abs{v_\|(s)- v_\| (s')}\leq \frac{\eta}{1-\eta}\, \Abs{v_\perp (s)-v_\perp(s')} 
        \hspace{0.8cm} \forall \, s,s'\in B_R(j)\,. \label{Eq-Cone}
    \end{equation}
    \begin{figure}[t]
        \centering
         \begin{minipage}[b]{0.4\textwidth}
            \vspace{0pt}
            \centering
             \includegraphics{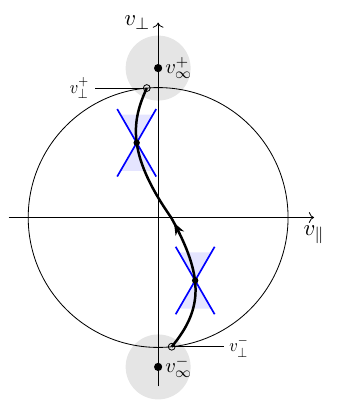}
             \small \textbf{(A)}
        \end{minipage}
        \hfill
        \begin{minipage}[b]{0.29\textwidth}
         \vspace{0pt}
            \centering
           \includegraphics{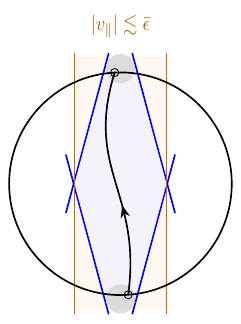}
            \small \textbf{(B)}
    \end{minipage}
    \hfill
    \begin{minipage}[b]{0.29\textwidth}
     \vspace{0pt}
            \centering
            \includegraphics{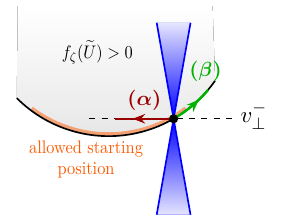}
            \small \textbf{(C)}
    \end{minipage}
    \caption{\textbf{(A)} At a collision, $v=\dot q_n$ arises as the graph of a Lipschitz function $v_\|(v_\perp)$ with arbitrarily small Lipschitz constant $\frac{\eta}{1-\eta}$. \textbf{(B)} This confines $v$ to a strip $\abs{v_\|}<\bar \epsilon$. 
    \textbf{(C)} The cone constraint on $v$ rules out paths like $(\alpha)$ and $(\beta)$. After a similar analysis at the endpoint $v_\perp^+$, one recovers \eqref{Eq-CharacterisationIjn}.}
    \label{fig:Vpath}
    \end{figure}
   Given any width $\bar \epsilon>0$, we can adapt $\eta$ and $\epsilon'$ so that \eqref{Eq-vClose} and \eqref{Eq-Cone} force $v(s)$ into a strip $\abs{v_\|}<\bar\epsilon$ as in Figure \ref{fig:Vpath}B. Since $v_\perp(s)$ is a continuous non-decreasing function connecting $v_\perp^- =v_\perp(s^-_j)$ and $v_\perp^+=v_\perp(s^+_j)$,
    \begin{equation*}
        I_j(n):= v_\perp^{-1}\big((v_\perp^-,v_\perp^+)\big)
    \end{equation*}
    is a connected interval in $B_R(j)$. By energy conservation $E=\frac{v^2}{2T_n^2}+f_\zeta(\widetilde U)\vert_{q_n}$, 
    \begin{equation*}
        q_n^{-1}\big(\{ f_\zeta(\widetilde U)>0\}\big) = \big\{ s\in S^1 \,\big\vert\, \abs{v(s)}<\sqrt{2E}\,T_n \big\}\,.
    \end{equation*}
   Applying the cone constraint \eqref{Eq-Cone} as in Figure \ref{fig:Vpath}C, we conclude 
    \begin{equation}
        I_j(n) = q_n^{-1}\big(\{ f_\zeta(\widetilde U)>0\}\big) \,\cap\, B_R(j) \,:
        \label{Eq-CharacterisationIjn}
    \end{equation}
    The allowed positions of $v^\pm$ and \eqref{Eq-Cone} force $v_\perp^{-1}\big((v_\perp^-,v_\perp^+)\big)\subset \{f_\zeta(\tilde U)>0\}$, ruling out the path $(\beta)$. 
    Conversely, we have $f_\zeta(\tilde U)=0$ for as long as $v_\perp=v_\perp^\pm$, ruling out $(\alpha)$.
    Writing $I_j(n)=B_{r_j(n)}(s_j(n))$, we obtain $s_j(n)\rightarrow j$ by taking $R>0$ arbitrarily small. It remains to bound the decay rate of $r_j(n)$ 
    and to evaluate the integral of $T_n f_\zeta'(\widetilde U)_{q_n(s)}$.
    By the equation of motion, 
    \begin{equation*}
        v^+ -v^- = \underset{I_j(n)}{\int} \ddot q_n(s)\,\D s = - \underset{I_j(n)}{\int} T_n^2 f_\zeta'(\widetilde U)_{q_n(s)} \nabla \widetilde U(q_n(s))\,\D s
    \end{equation*}
    and therefore
    \begin{equation*}
        v_\perp^+-v_\perp^- = \underset{I_j(n)}{\int} T_n^2 f_\zeta'(\widetilde U) \langle -\nabla \widetilde U, \mathfrak n_0\rangle \,\D s \in \underset{I_j(n)}{\int} T_n^2 f_\zeta'(\widetilde U) \,\D s \cdot \Big[1-\eta,1\Big] \,.
    \end{equation*}
     Combined with $v^\pm_\perp /T_n \longrightarrow \pm \sqrt{2E}$, this confirms 
    \begin{equation*}
        \underset{I_j(n)}{\int} T_n f_\zeta'(\widetilde U) \,\D s \longrightarrow 2\cdot\sqrt{2E} \,.
    \end{equation*}\\ For the decay rate we have to work a bit more. \\[0.1cm]
    \textbf{\textit{Step 2: Transition to a comoving frame.}}\\
    Step 1 localized the interaction to a single interval $I_j(n)$. We now pass to a comoving frame, where the normal velocity obeys a harmonic oscillator equation with time-dependent frequency and forcing.
   Continue with a fixed, sufficiently large $n$ and abbreviate $T=T_n$, $\zeta=\zeta_n$ for better readability. We choose coordinate axes $\tau_0=1$ and $\mathfrak n_0=i$ to identify $\mathbb R^2=\mathbb C$ and express our velocities 
    \begin{equation*}
        \dot q_n=v =v_\|+ iv_\perp =(w_\|+ i w_\perp)e^{i\theta}
    \end{equation*}
    in the comoving orthonormal frame $\tau=\dot \rho(l)= e^{i\theta}$, $\mathfrak n= J_0 \dot \rho(l)= i e^{i\theta}$ from Section \ref{Sect-SetupTable}. Comparing 
    \begin{equation*}
        \dot {\mathfrak n} = \partial_s \big[-\nabla \widetilde U\,\big] = - \Hess[\widetilde U]\cdot \dot q_n = \frac{-\kappa}{1-\kappa h} \ket{\tau}\langle \tau, \dot q_n\rangle = \frac{-\kappa\, w_\|}{1-\kappa h}\,e^{i\theta}
    \end{equation*}
    with $\dot {\mathfrak n} = -\dot \theta e^{i\theta}$, we observe 
    \begin{equation}\label{Eq-DotTheta}
        \dot \theta = \frac{\kappa \, w_\|}{1-\kappa h}\,.
    \end{equation}
    By \eqref{Eq-dLdH}, we interpret 
    \begin{equation} \label{Eq-DlDh}
        \partial_s l =\frac{\langle \tau , \dot q_n\rangle}{1-\kappa h} = \frac{w_\|}{1-\kappa h}\,, \hspace{1cm} \partial_s h = \langle i\tau , \dot q_n\rangle = w_\perp
    \end{equation}
    as velocities with respect to the tubular coordinates $(l,h)$, allowing us to compute
    \begin{equation*}
        \partial_s \left[\frac{\kappa}{1-\kappa h}\right] = \frac{\kappa'(l)\,\partial_s l +\kappa^2\, \partial_s h }{(1-\kappa h)^2} = \frac{\kappa'(l)}{(1-\kappa h)^3}\, w_\| + \left[\frac{\kappa}{1-\kappa h}\right]^2 w_\perp \,.
    \end{equation*}
    Evaluating 
    \begin{equation*}
        \dot v = (\dot w_\| + i\dot w_\perp)e^{i\theta} + (w_\| + iw_\perp)\,i\dot \theta \,e^{i\theta} = - T^2 f_\zeta'(\widetilde U)\nabla \widetilde U = T^2 f_\zeta'(\widetilde U) \,i e^{i\theta}
    \end{equation*}
    we see that $w=(w_\|, w_\perp)$ solves
    \begin{align}
        \dot w_\| &= \dot \theta \,w_\perp = \frac{\kappa}{1-\kappa h}\,w_\| \,w_\perp \label{Eq-DotWPar}\\[0.1cm]
        \dot w_\perp &= T^2 f_\zeta' (\widetilde U)- \dot \theta \, w_\| = T^2 f_\zeta'(\widetilde U) - \frac{\kappa}{1-\kappa h}\,w_\|^2  \label{Eq-DotWPerp} \,.
    \end{align}
    \begin{figure}
        \centering
        \resizebox{\linewidth}{!}{
       \begin{minipage}[b]{0.5\linewidth}
       \centering
            \vspace{0pt}
           \includegraphics{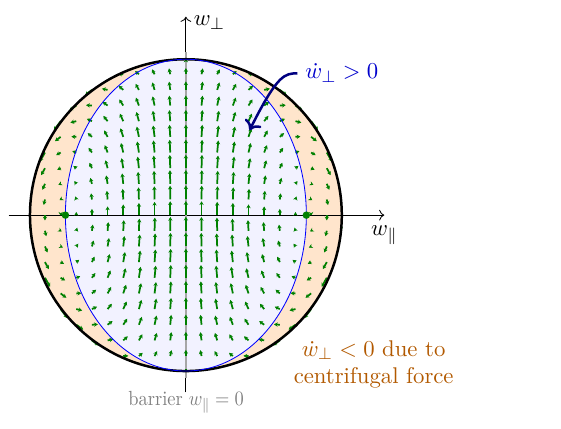}
           \small \textbf{(A)}
       \end{minipage}
       \hfill
       \begin{minipage}[b]{0.47\linewidth}
       \centering
           \vspace{0pt}
           \includegraphics{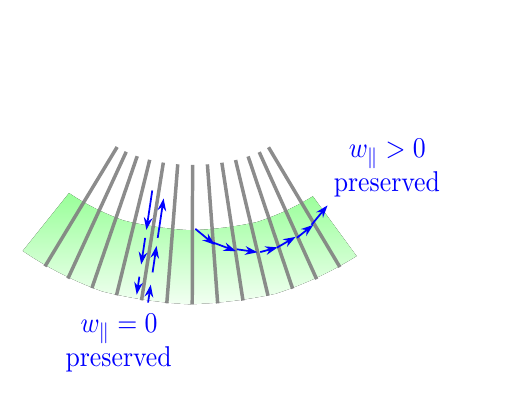}
           \small \textbf{(B)}
       \end{minipage}
       }
        \caption{\textbf{(A)} Equations \eqref{Eq-DotWPar} and \eqref{Eq-DotWPerp} define a vector field in the $(w_\|,w_\perp)$-plane, albeit with unknown time-dependent coefficients. Irrespective of these, '$w_\|=0\, \Longrightarrow\, \dot w_\|=0$', so $\{w_\|=0\}$ serves as a barrier between $\{\,\pm w_\|>0\}$ that cannot be crossed. On a rim along the boundary, $\dot w_\perp<0$ can become negative.
        \textbf{(B)} Due to the barrier $\{w_\|=0\}$, trajectories will either travel along the boundary normal or stay transverse to the field of boundary normals to $\partial \Omega$. This will be revisited in Section \ref{Sec-Linking}. }
        \label{fig:Wfield}
    \end{figure}
    By Section \ref{Sec-FDelta}, $F_\delta$ is invertible for $F_\delta(x)>0$. From the value of $E-\frac{\abs{w}^2}{2T^2}=f_\zeta(\widetilde U)= F_\delta(\widetilde U/\zeta)$, we can infer the values of
    $x=\widetilde U/\zeta$ and $T^2 f_\zeta'(\widetilde U)= \frac{T^2}{\zeta} F_\delta'(x)$. Therefore, the right hand side of \eqref{Eq-DotWPar}-\eqref{Eq-DotWPerp} represents a vector field on the interior of the $(w_\|, w_\perp)$-disk $\mathcal D= \{ \abs{w}^2 <2ET^2 \}$, albeit with time-dependent coefficients $\kappa(l)$ and $h$. Moreover, $w(s)_{s\in I_j(n)} \in \mathcal D$ is an integral curve with endpoints on the boundary circle $\partial \mathcal D= \{\abs{w}^2 =2E \,T^2 \}$. Unlike $\dot v_\perp$ from before, $\dot w_\perp$ can become negative in a slim neighborhood of $\partial \mathcal D$ if $\kappa>0$ is positive. This is because close to $\partial \mathcal D$ the 'physical' force $f_\zeta'(\widetilde U)$ becomes small, whereas the centrifugal force from the rotation of our coordinate system $(\tau,\mathfrak n)$ begins to dominate.\\[0.1cm]
    \textbf{\textit{Step 3: Harmonic oscillator estimates.}}\\
    With the dynamics expressed in a comoving frame, it remains to estimate the length of the interaction interval. The key observation is that $w_\perp$ satisfies a forced harmonic oscillator equation, as treated in Lemma \ref{Lem-HarmOscillator}:
    Differentiating \eqref{Eq-DotWPerp} we see that $w_\perp(s)$ solves
    \begin{align}
        \ddot w_\perp &= T^2 f_\zeta''(\widetilde U)\langle \nabla \widetilde U, \dot q_n\rangle - \partial_s \left[\frac{\kappa}{1-\kappa h}\, w_\|^2\right] \nonumber \\[0.1cm]
        &= - \left[ T^2 f_\zeta''(\widetilde U)+ 3\left[\frac{\kappa}{1-\kappa h}\right]^2 \hspace{-0.1cm}w_\|^2(s)\right]\cdot w_\perp - \frac{\kappa'(l)}{(1-\kappa h)^3}\,w_\|^3(s) \label{Eq-HO-DdotWPerp}
    \end{align}
    and therefore $\ddot w_\perp = - \Omega^2(s)\,w_\perp+ K(s)$ with time-dependent frequency $\Omega(s)$ and forcing $K(s)$. We restrict the area of the $(w_\|, w_\perp)$-plane in which $w(s)$ is allowed to travel: The constraint
    \begin{equation*}
        \abs{\nabla \widetilde U - \nabla \widetilde U(p_j)} = \abs{e^{i\theta}-1} =\abs{2\sin(\theta/2)} <\eta
    \end{equation*}
    implies a uniform bound on the tilting angle $\theta$. In particular, $\abs{v_\|}<\bar \epsilon$ translates to 
    \begin{equation*}
        \abs{w_\|} \leq \cos(\theta) \abs{v_\|}+ 2\sin\big(\frac{\theta}{2}\big)\cos\big(\frac{\theta}{2}\big) \abs{v_\perp} < \bar \epsilon + \sqrt{2E}\,T\, \eta \,.
    \end{equation*}
    Hence, for any $\epsilon>0$, we can adjust $\bar \epsilon$ and $\eta$ so that $\abs{w_\|(s)}<\epsilon$ stays in a strip of width $\epsilon$. Fix such an $\epsilon>0$ and divide the strip $\mathcal S_\epsilon = \{\abs{w_\|}<\epsilon\}$ into regions 
    \begin{align*}
         \mathcal R^\pm &= \big\{ \pm w_\perp >0 \, , \hspace{0.1cm} T^2 f_\zeta'(\widetilde U)\leq \bar \kappa\, \epsilon^2  \,\big\}\,\cap\, \{\,\abs{w_\|}<\epsilon\,\} \\[0.1cm]
        \text{and}\hspace{0.5cm} \mathcal R^0 &= \big\{\,T^2f_\zeta'(\widetilde U)> \bar  \kappa \, \epsilon^2\,\big\} \, \cap \, \{\, \abs{w_\|}<\epsilon\, \}
    \end{align*}
    as in Figure \ref{fig:Rsectors}A. Here $\bar \kappa:= 2 \max_{\partial \Omega}\abs{\kappa}>0$ is an upper bound on $\Abs{\frac{\kappa}{1-\kappa h}}$ as we are in a region with arbitrarily small $\abs{h}$. \\
    \begin{figure}
        \centering
        \begin{minipage}[b]{0.5\textwidth}\centering
            \vspace{0pt}
            \includegraphics{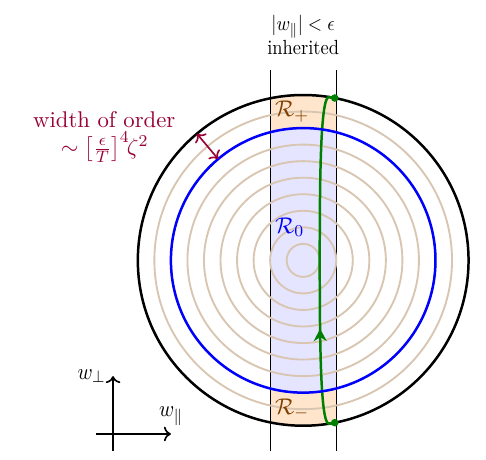}\vspace{0cm}\\
            \hspace*{2cm} \small \textbf{(A)} 
        \end{minipage}
        \hfill
        \begin{minipage}[b]{0.48\textwidth}\centering
            \vspace{0pt}
            \includegraphics{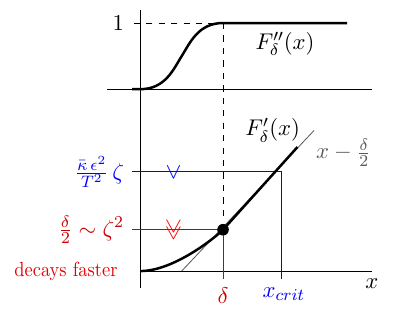}\vspace{0.8cm}\\
            \hspace*{2cm}\small \textbf{(B)}
        \end{minipage}
        \caption{\textbf{(A)} The sectors $w\in \mathcal R^{\pm,0}$ from Step 3. The annulus where $\dot w_\perp$ can possibly become negative has a width of order\\ $\Delta \abs{w}\sim \Delta \big[ET^2-\frac{1}{2}\abs{w}^2\big]_{\frac{1}{2}\abs{w}^2=ET^2} \sim \Delta F(x)\sim x_{crit}^2 \sim \big[\frac{\epsilon}{T}\big]^4\zeta^2$.\\
       For points in $\mathcal R^\pm$, comfortably $\abs{w}>\sqrt{E}\, T$. 
        \textbf{(B)} For any fixed $\epsilon>0$, $\delta \sim \zeta^2$ decays faster than $x_{crit}\sim \big[\frac{\epsilon}{T}\big]^2 \zeta$, so $F_\delta''(x)\equiv 1$ on $\mathcal R^0$.
        }
        \label{fig:Rsectors}
    \end{figure}
    \noindent
    Notice $\partial_s f_\zeta'(\widetilde U) =-f_\zeta''(\widetilde U)\langle -\nabla \widetilde U, \dot q_n\rangle = - f_\zeta''(\widetilde U)\, w_\perp$, so $f_\zeta'(\widetilde U)_{q_n(s)}$ is increasing on $w^{-1}(\mathcal R^-)$ and decreasing on $w^{-1}(\mathcal R^+)$.
    Points $s\in w^{-1}(\mathcal R^0)$ cannot appear before points of $w^{-1}(\mathcal R^-)$ or after points of $w^{-1}(\mathcal R^+)$. Hence $I_j(n)$ splits into a partition of consecutive intervals
    \begin{equation*}
        I_j(n) = \mathcal I^- \sqcup \mathcal I^0 \sqcup \mathcal I^+ = w^{-1}(\mathcal R^-) \sqcup w^{-1}(\mathcal R^0) \sqcup w ^{-1}(\mathcal R^+)\,.
    \end{equation*}
    It remains to bound the length of these intervals individually.
    On $\mathcal R^0$,
    \begin{equation*}
        \dot w_\perp = T^2 f_\zeta'(\widetilde U)-\frac{\kappa}{1-\kappa h}w_\|^2 \geq T^2f_\zeta'(\widetilde U)-\bar \kappa \epsilon^2 >0,
    \end{equation*}
    so $x:=\widetilde U /\zeta>x_{crit}$ where $\frac{T^2}{\zeta}F_\delta'(x_{crit})=\bar \kappa \epsilon^2$. For a fixed $\epsilon>0$, $\frac{\bar \kappa \epsilon^2}{T^2}\zeta$ decays slower in $\zeta=\zeta_n\rightarrow 0$ than $F_\delta'(\delta)=\delta/2 \sim\zeta^2$. Our construction from §\ref{Sec-FDelta} therefore implies $x_{crit}>\delta$ and
    \begin{equation*}
        T^2 f_\zeta''(\widetilde U) = \left[\frac{T}{\zeta}\right]^2\hspace{-0.2cm}\cdot F_\delta''(x) = \left[\frac{T}{\zeta}\right]^2 \hspace{0.7cm}
        \text{on $\mathcal R^0$.}
    \end{equation*}
    By Equation \eqref{Eq-HO-DdotWPerp} we regard $(q,p)=(w_\perp, \dot w_\perp)$ as a harmonic oscillator 
    \begin{equation*}
        \ddot w_\perp = -\Omega^2(s)\,w_\perp + K(s) 
    \end{equation*}
    with 
    \begin{align*}
        \Omega^2(s) &= \left[\frac{T}{\zeta}\right]^2 + 3 \left[\frac{\kappa \,w_\|}{1-\kappa h}\right]^2 \geq \left[\frac{T}{\zeta}\right]^2\,, \\[0.4cm]
        \frac{1}{2} \Abs{\frac{\dot \Omega}{\Omega}} &= \frac{1}{2\,\Omega}\,\partial_s \left[3 w_\|^2\left[\frac{\kappa}{1-\kappa h}\right]^2\,\right] \leq \frac{\zeta}{T}\times\epsilon\times const.(\sqrt{E}\,T, \kappa, \kappa')\,, \\[0.4cm]
        2H(q,p) &= (\dot w_\perp)^2 + \Omega^2(s)\,w_\perp^2 \\[0.05cm]
        &\geq \left[\frac{T^2}{\zeta}F_\delta'(x)\right]^2 - 2\frac{T^2}{\zeta}F_\delta'(x)\cdot \bar  \kappa \epsilon^2 + \left[\frac{T}{\zeta}\right]^2 w_\perp^2 \\[0.05cm]
        &\geq \left[\frac{T}{\zeta}\right]^2 \cdot \left[2ET^2 -\epsilon^2-\delta^2 T^2- 4 \sqrt{E}\, \bar \kappa \epsilon^2\zeta\right] \geq \left[\frac{T}{\zeta}\right]^2 \cdot ET^2
    \end{align*}
    where for the last line we have used that
    \begin{align*}
        \big[F_\delta'(x)\big]^2 =\left(x-\frac{\delta}{2}\right)^2
        &=2F_\delta(x)- 2F_\delta (\delta) +\left(\frac{\delta}{2}\right)^2  \\
        &= 2E - \frac{\abs{w}^2}{T^2}- 2F_\delta (\delta) +\left(\frac{\delta}{2}\right)^2  
        \in \left( 2E - \frac{\epsilon^2+w_\perp^2}{T^2} -\delta^2\; , \; 4E \right) \,.
    \end{align*}
    Moreover, 
    \begin{equation*}
        \sqrt{\frac{K^2(s)}{2H}} =\sqrt{\frac{1}{2H}\left[\frac{\kappa'(l)\, w_\|^3}{(1-\kappa h)^3}\right]^2} \leq \frac{\zeta}{T} \times \epsilon\times const.(\sqrt{E}\, T, \kappa, \kappa')\,.
    \end{equation*}
     Since $\dot w_\perp >0$ is not allowed to vanish within $\mathcal R^0$, Lemma \ref{Lem-HarmOscillator} implies $\Abs{\mathcal I^0} \leq \pi /c_1$ with
    \begin{equation*}
        c_1 = \frac{T}{\zeta} \left[1- \left[\frac{\zeta}{T}\right]^2 \times \epsilon\times const.(\sqrt{E}\,T, \kappa, \kappa')\,\right]
    \end{equation*}
    and therefore 
    \begin{equation}\label{Eq-I0-bound}
        \Abs{\mathcal I^0} \leq \frac{\zeta}{T} \left[\pi + \left[\frac{\zeta}{T}\right]^2\times \epsilon\times const.(\sqrt{E}\, T, \kappa, \kappa')\right] \,.
    \end{equation}
    It remains to estimate the time spent in the outer regions $\mathcal R^\pm$. Together with \eqref{Eq-I0-bound}, this will provide the desired bound on $\abs{I_j(n)}$.
    For $\mathcal R^\pm$, we have to cover a distance 
    $\widetilde U/ \zeta = x_{crit}= \frac{\bar \kappa \epsilon^2}{T^2}\zeta +\frac{\delta}{2}<\frac{2\bar \kappa\epsilon^2}{T^2}\zeta$ at
    speed $\abs{\partial_s \widetilde U}= \abs{\langle \nabla \widetilde U , \dot q_n\rangle}= \abs{w_\perp}>\sqrt{E}\,T$. This will not take longer than
    \begin{equation*}
        \abs{\mathcal I^\pm} < \frac{2\bar \kappa \epsilon^2}{\sqrt{E}\, T}\left[\frac{\zeta}{T}\right]^2\,.
    \end{equation*}
     Combining $\mathcal R^0$ and $\mathcal R^\pm$, we obtain
    \begin{equation}\label{Eq-IntervalEstimate}
        \Abs{I_j(n)}=\Abs{\mathcal I^-} + \Abs{\mathcal I^0}+\Abs{\mathcal I^+}  \leq 
        \frac{\zeta}{T} \left[\pi + \frac{\zeta}{T} \times \epsilon \times const.(\sqrt{E}\, T,\kappa,\kappa')\right]\,
    \end{equation}
    where $\zeta_n/T_n$ continues to decay after we have fixed $\epsilon$.
    In comparison with \eqref{Eq-I0-bound}, we get a subleading term $\frac{\zeta}{T}$ instead of $\frac{\zeta^2}{T^2}$. This is because $x_{crit }\sim \frac{\bar \kappa \epsilon^2}{T^2}\zeta$ has to decay slower than $\delta \sim \zeta^2$. \\[0.1cm]
    To control the subleading term in \eqref{Eq-IntervalEstimate} as a function of $n$, pass to $\epsilon=\epsilon_m$ such that
    \begin{equation*}
         \epsilon_m \times const.(\sqrt{E}\,T,\kappa,\kappa') \leq \frac{1}{m} \,.
    \end{equation*}
    Then choose an increasing sequence $N(m)$ such that for $n\geq N(m)$
    \begin{equation*}
       \abs{w_\|}\leq \epsilon_m \hspace{0.4cm} 
       \text{and}\hspace{0.4cm}
       \frac{\zeta_n}{T_n^2} \cdot \bar\kappa \epsilon_m^2 \geq \frac{\zeta_n^2}{2}\,.
    \end{equation*}
    For $N(m)\leq n<N(m+1)$, set $O_n=\frac{1}{m}$. Then $O_n\rightarrow 0$ and
    \begin{equation*}
        \Abs{I_j(n)}\leq \frac{\zeta}{T}\left[\pi + \frac{\zeta}{T}\,O_n\right] \,.
    \end{equation*}
    \end{proof}

   Modifying the proof of Proposition \ref{Prop-TimeBound}, we obtain the following result, needed in §\ref{Sec-DiagonalizeIndexForm}:

    \begin{lemma}\label{Lem-ThetaBound}
       In the setup of Proposition \ref{Prop-TimeBound}, for any $r>0$ and sufficiently large $n$, there exists a smooth function 
        $\Theta_n \in C^\infty(S^1=\mathbb R/2k\mathbb Z,\mathbb R)$ satisfying
        \begin{equation*}
            \norm{\Theta_n}{C^2} <r
        \end{equation*}
        and
        \begin{equation*}
            \big(\cos\Theta_n(s),\sin\Theta_n(s)\big) = \pm \dot \rho(l)\big\vert_{q_n(s)}
            \hspace{0.4cm}
            \text{for all $s\in q_n^{-1}\big(\{f_\zeta(\widetilde U)>0\}\big)$.}
        \end{equation*}
    \end{lemma}
    \begin{proof}
        In §\ref{Sect-SetupTable}, we constructed a tubular neighborhood 
            $(l,h)\in \mathbb R/\mathcal L\mathbb Z \times (-h_0,h_0)\overset{\sim}{\longrightarrow} \mathcal U$ of $\partial \Omega$. With $h_0$ being small, we get an upper bound $(1-\kappa h)^{-1}\leq \bar \kappa<\infty$.
           With the bounce points of $q_\infty$ denoted by $p_0,\,p_1\in \partial \Omega$, we fix neighborhoods 
           \begin{equation*}
               B_{2d}(p_{0,1})\subset \mathcal U \hspace{0.3cm}\text{and}\hspace{0.3cm} B_R(j)\subset q_\infty^{-1}\big(B_d(p_{j\,\text{mod}2})\big)\,.
           \end{equation*} 
           For sufficiently large $n$, $\norm{q_n-q_\infty}{C^0}<d$ implies $q_n\big(B_R(j)\big)\subset \mathcal U$, and $q_n$ restricted to the complement of $\bigsqcup_j B_R(j)$ consists of straight lines in $\{f_\zeta(\tilde U)=0\}$. The intersection $B_\epsilon\big(q_\infty(S^1)\big)\cap \mathcal U$ of $\mathcal U$ with a sufficiently small $\epsilon$-neighborhood has two components, one near each bounce point $p_i$. We use fixed coordinate axes $\tau_0 = \dot \rho(l)\vert_{p_0}$, $\mathfrak n_0 =J_0 \tau_0$ to identify $(a+ib)\in \mathbb C\overset{\sim}{\longrightarrow} (a+b J_0)\tau_0 \in \mathbb R^2$. For any choice of $r>0$, we adjust $\epsilon_0>0$ such that the function 
           $\theta:B_{\epsilon_0}\big(q_\infty(S^1)\big)\cap \mathcal U \longrightarrow \mathbb R$ satisfying 
           \begin{equation*}
               e^{i\theta(l,h)} = \dot \rho(l) \hspace{0.3cm}\text{around $p_0$}
               \hspace{0.5cm}\text{and}\hspace{0.5cm}
                e^{i\theta(l,h)} = -\dot \rho(l) \hspace{0.3cm}\text{around $p_1$}
           \end{equation*}
           can be chosen to take values $\abs{\theta}<r$ close to zero.
           Truncating our sequence so that $\norm{q_n-q_\infty}{C^0}<\epsilon_0$, we obtain functions 
           \begin{equation*}
               \theta\circ q_n:\bigsqcup B_R(j)\longrightarrow (-r,r)\,,
           \end{equation*}
            also denoted by $\theta$, with the desired property $e^{i\theta(s)}=\pm \dot \rho(l)\vert_{q_n(s)}$. Next we bound the derivatives $\dot \theta$, $\ddot \theta$: Since at all points $q_\infty(s)$ near $p_0,\,p_1$, $\nabla \tilde U_{q_n(s)}$ is arbitrarily close to $\nabla \tilde U_{q_\infty(s)}=\pm\mathfrak n_0$, the cone constraint \eqref{Eq-Cone} holds uniformly for all $s\in B_R(j)$, with $R$ fixed and $\eta$ arbitrarily small. Together with our control on the incoming and outgoing velocities $v^\pm\approx \pm L\mathfrak n_0$, this allows us bound $\abs{v_\|}< r$ and therefore 
            \begin{equation*}
                \abs{w_\|} = \abs{v_\| \cos\theta + v_\perp \sin\theta} \leq \abs{v_\|} + [L+0^+]\abs{\theta} \leq (L+1)\,r 
            \end{equation*}
            for sufficiently large $n$.
             By Equations \eqref{Eq-DotTheta}-\eqref{Eq-DotWPar} from Proposition \ref{Prop-TimeBound}, 
             \begin{equation*}
                 \dot \theta =\frac{\kappa}{1-\kappa h}w_\| 
                 \hspace{1cm}
                 \ddot \theta = \left[\frac{\kappa'(l)}{(1-\kappa h)^3}w_\| +2\left[\frac{\kappa}{1-\kappa h}\right]^2 w_\perp \right] w_\|\,,
             \end{equation*}
             so we obtain bounds
             \begin{equation*}
                 \abs{\dot \theta},\hspace{0.05cm}\abs{\ddot \theta}\lesssim \abs{w_\|} \lesssim r 
             \end{equation*}
             valid on $\bigsqcup B_R(j)$. Fix a smooth cutoff function $0\leq\Chi_R\leq 1$ supported in $(-R,R)$ such that $\Chi_R \equiv 1$ on $(-R/2,R/2)$. As we keep $R$ and therefore $\Chi_R$ fixed independent of $r$, the extended function 
             \begin{equation*}
                 \Theta := \sum_{j=1}^{2k} \theta \big\vert_{B_R(j)}\, \Chi_R(\bullet -j) \in C^\infty(S^1,\mathbb R)
             \end{equation*}
             satisfies bounds 
             \begin{align*}
                 \abs{\dot \Theta} &=\ABS{\sum_j \dot \theta \, \Chi_R(\bullet - j) + \theta \,\dot{\Chi}_R(\bullet-j)} 
                 \lesssim r + \sup \abs{\dot{\Chi}_R} \times r \\[0.3cm]
                 \abs{\ddot \Theta} &= \ABS{\sum_j \ddot \theta \,\Chi_R (\bullet-j) + 2\dot \theta\,\dot{\Chi}_R(\bullet-j)+ \theta \, \ddot{\Chi}_R(\bullet-j) } \lesssim r + \sup \abs{\dot{\Chi}_R}\times r + \sup \abs{\ddot{\Chi}_R} \times r
             \end{align*}
             where $r$ can be taken arbitrarily small in the limit $n\rightarrow \infty$. 
    \end{proof}

\subsection{Linking}\label{Sec-Linking}
We show that linkings in the approximating Reeb systems can be related to a geometrically defined linking of the limiting billiard orbits, in the case where one of them is a 2-bounce orbit.\\[0.2cm]
The Hamiltonians $H_n(q,p)=\frac{1}{2}\abs{p}^2+f_n(\tilde U)$ define 3-dimensional energy hypersurfaces $\Sigma_n=H_n^{-1}(E)$, all of which are diffeomorphic to $S^3$. Any $\Sigma_n$ can be covered by two coordinate charts as follows:
\begin{enumerate}
    \item Over the thickened billiard table $\Omega_{n,E}= \{ q \in \mathbb R^2 \,\vert\, f_n(\tilde U(q))<E\}$ we have coordinates
    \begin{equation*}
        \Omega_{n,E}\times \mathbb R/2\pi\mathbb Z \longrightarrow \Sigma_n \subset \mathbb R^4, \hspace{0.3cm} (q,\vartheta)\longmapsto \big(q, p= \eta(q)e^{i\vartheta}\big) 
    \end{equation*}
    with $\eta(q)=\sqrt{2[E-f_n(\tilde U)]}$.
    \item Using the tubular coordinates $\Psi(l,h)=\rho(l)+ J_0\dot \rho (l) h$ from Section \ref{Sect-SetupTable}, we can parametrize the boundary region by
    $ \mathbb R/\mathcal L\mathbb Z \times B_{\sqrt{2E}}(0) \longrightarrow  \Sigma_n\subset \mathbb R^4$,
    \begin{equation*}
        (l,p_1,p_2) \longmapsto \bigg(q=\Psi\Big(l,-f_n^{-1}\Big(E-\frac{1}{2}\abs{p}^2\Big)\Big), p\bigg)\,.
    \end{equation*}
\end{enumerate}
Given $\mathcal O$ a 2-bounce billiard orbit along the axis $\mathbb R\vec n$, say with $\vec n=(1,0)$, its canonical lift is the $X_{H_n}$-Hamiltonian orbit 
\begin{equation*}
    \gamma_n^{\mathcal O} =H_n^{-1}(E)\cap \{q_2=0, p_2=0\}\,.
\end{equation*}
It admits two spanning disks 
\begin{equation*}
    \mathcal D_- = \big\{(q,p)\in \Sigma_n\,\vert\, q_2=0, \,p_2<0\big\} 
    \hspace{0.2cm}\text{and}\hspace{0.2cm}
    \mathcal D_+ = \big\{(q,p)\in \Sigma_n\,\vert\, q_2=0, \,p_2>0\big\}\,.
\end{equation*}
In the coordinates (1) these are represented as 
\begin{equation*}
    \mathcal D_- = \big\{(q_1=\hat q,q_2=0,\vartheta) \,\vert \, \vartheta \in (-\pi,0)\big\}
    \hspace{0.2cm}\text{and} \hspace{0.2cm}
     \mathcal D_+ = \big\{(q_1=\hat q,q_2=0,\vartheta) \,\vert \, \vartheta \in (0,\pi)\big\}\,,
\end{equation*}
respectively.
Note that all interior points of $\mathcal D_\pm$ can be covered this way, whereas the only points of $\overline{\mathcal D_\pm}$ for which we need the coordinates (2) are the endpoints $(l=l_{0,1},p=0) \in \partial \Omega_{n,E}\cap \mathbb R \vec n$. 
\begin{figure}[t]
    \centering
    \includegraphics{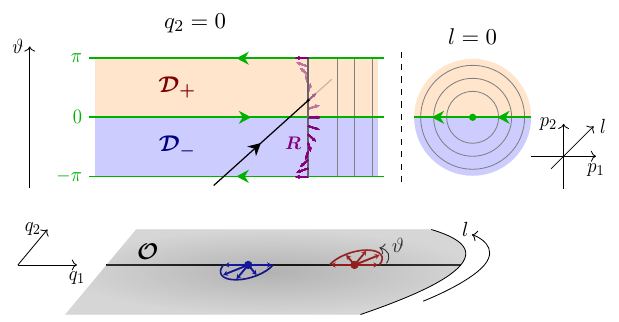}
    \caption{As explained in Section \ref{Sec-Linking}, the spanning disks $\mathcal D_\pm \subset \Sigma_n$ associated to a 2-bounce orbit $\mathcal O$ can be explicitly described in the complementary coordinate systems (1) and (2).}
    \label{fig:SpanningDisk}
\end{figure}
\\
A priori there are two different ways to orient the disks $\mathcal D_\pm$:
\begin{enumerate}[label=(\Roman*)]
    \item Since $(\Sigma_n,\alpha=\alpha_{\Sigma_n})$ is oriented by $\alpha\wedge\D\alpha >0$, the Reeb vector field
    \begin{equation*}
        R\sim X_H = p_2 \frac{\partial}{\partial q_2} +
        \Big(\text{terms in $\partial_{q_1}$, $\partial_{p_1}$ and $\partial_{p_2}$}\Big)
    \end{equation*}
    will be positively transverse to $\mathcal D_\pm$ if $\mathcal D_\pm $ is oriented by a frame $(e_1, e_2)$ with 
    \begin{equation*}
        \alpha\wedge \D \alpha(R, e_1,e_2) = \D\alpha (e_1,e_2) = \omega(e_1,e_2)>0 \,.
    \end{equation*}
    \item Since $\partial \mathcal D_\pm = \gamma_n^{\mathcal O}$ is naturally oriented as an orbit of the Reeb vector field, we may ask that the boundary orientation induced by a given frame $(e_1,e_2)$ on $\mathcal D_\pm$ agrees with the Reeb orientation of $\gamma_n^{\mathcal O}$. That is, after a rotation $e_1$ can be regarded as the outward-pointing normal to $\overline{\mathcal D_\pm}$ whereas $e_2$ points in the flow direction along $\gamma_n^{\mathcal O}$. 
    If $\mathcal D_\pm$ is oriented in this way, we can compute the \textit{linking number} between $\gamma_n^{\mathcal O}$ and another oriented curve $\gamma:S^1\longrightarrow \Sigma_n\setminus \gamma_n^{\mathcal O}$ as an intersection number
    \begin{equation*}
        \link_{\gamma_n^{\mathcal O}}(\gamma):= \INT(\gamma,\mathcal D_+) = \INT(\gamma, \mathcal D_-) \,.
    \end{equation*}
\end{enumerate}
In the coordinates (1) we have 
\begin{align*}
    &\partial_{\vartheta}= \eta(q)[-\sin (\vartheta) \,\partial_{p_1}+ \cos(\vartheta)\,\partial_{p_2}]\,, 
    \hspace{0.5cm}
    \partial_{\hat q} = \partial_{q_1}+\partial_{q_1}\eta\cdot[\cos(\vartheta)\,\partial_{p_1}+\sin(\vartheta)\,\partial_{p_2}] \\[0.15cm]
    &\hspace{3.2cm}\text{and}\hspace{0.5cm}
    \omega(\partial_\vartheta, \partial_{\hat q})= -\eta(q)\sin(\vartheta) \,,
\end{align*}
so to realize the orientation (I), we orient $\mathcal D_+$ and $\mathcal D_-$ by frames $(\partial_{\hat q},\partial_\vartheta)$ and $(\partial_\vartheta,\partial_{\hat q})$, respectively.
As the orientations (I) and (II) agree, we conclude that
\begin{equation*}
    \link_{\gamma_n^{\mathcal O}}(\gamma)\geq 0
\end{equation*}
 is non-negative for any Reeb orbit $\gamma:S^1\longrightarrow\Sigma_n\setminus\gamma_n^{\mathcal O}$.\\
A tangency-free 2-bounce orbit $\mathcal O=\mathbb R\vec n\cap \overline{\Omega}$ divides the table $\Omega$ into components
\begin{equation*}
    \Omega\setminus \mathcal O = \mathfrak L \sqcup \mathfrak R = \{q_2>0\} \sqcup \{q_2<0\}\,.
\end{equation*}
Given any billiard orbit $\mathcal Q:S^1\longrightarrow \overline{\Omega}$ with $\mathcal Q(S^1)\not\subset \mathcal O$, we define the linking number of $\mathcal Q$ with $\mathcal O$ as
\begin{align}
    \Link_{\mathcal O}(\mathcal Q)&:= \# \{\text{points $t\in S^1$ where $\mathcal Q$ transitions from $\mathfrak L$ to $\mathfrak R$} \} \nonumber \\
    &\phantom{:}= \# \{\text{points $t\in S^1$ where $\mathcal Q$ transitions from $\mathfrak R$ to $\mathfrak L$} \} \nonumber \\
    &\phantom{:}= {\textstyle \frac{1}{2}}\, \# \mathcal Q^{-1}(\mathcal O)\,.
    \label{Eq-GeomLinking}
\end{align}
Note that $\Link_{\mathcal O}(\mathcal Q)$ stays invariant under orientation reversal $\mathcal Q(\bullet)\longrightarrow \mathcal Q(-\,\bullet)$.

\begin{lemma}\label{Lem-Linking}
Whenever $\gamma_n$ is a sequence of Reeb orbits such that the underlying Newtonian orbits 
    \begin{align*}
        &(q_n,T_n)\in C^\infty(\mathbb R/\mathbb Z, \mathbb R^2)\times (0,\infty) \\[0.1cm]
        &\ddot q_n + T_n^2 f_n'(\tilde U)\nabla \tilde U\vert_{q_n} =0,
        \hspace{0.3cm} E={\textstyle \frac{1}{2}\frac{\dot q_n^2}{T_n^2}} + f_n(\tilde U)
    \end{align*}
     $C^0$-converge to a billiard orbit $\mathcal Q:S^1\longrightarrow \overline{\Omega}$ with $\mathcal Q(S^1)\not\subset \mathcal O$, we have
    \begin{equation} \label{Eq-Linklink}
        \link_{\gamma_n^{\mathcal O}}(\gamma_n) = \Link_{\mathcal O}(\mathcal Q)
    \end{equation}
    for sufficiently large $n$.
\end{lemma}

\begin{figure}
            \centering
            \includegraphics{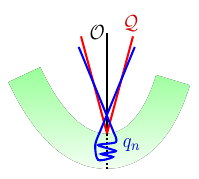}
            \caption{In our proof of Lemma \ref{Lem-Linking}, the hypothetical scenario where a shared bounce point of $\mathcal O$ and $\mathcal Q$ gets resolved by repeated intersections between $\mathcal O$ and $q_n$, is ruled out because, as shown in Figure \ref{fig:Wfield}B, $q_n$ has to stay transverse to the field of boundary normals to $\partial \Omega$, one of them being $\mathcal O$.}
            \label{fig:MultipleIntersectionsRuledOut}
        \end{figure}

\begin{proof}
    By the above discussion, we can compute $\link_{\gamma_n^{\mathcal O}}(\gamma_n)$ as the count of intersection points between $\gamma_n$ and $\mathcal D_+$ or $\gamma_n$ and $\mathcal D_-$. The preimage $\mathcal Q^{-1}(\mathcal O)$ consists of finitely many points $t\in S^1$, each of type $\mathfrak L/\mathfrak R$ if $\mathcal Q$ transitions from $\mathfrak L$ to $\mathfrak R$ or type $\mathfrak R/\mathfrak L$ if $\mathcal Q$ transitions from $\mathfrak R$ to $\mathfrak L$.
    We fix a small $\epsilon>0$ such that the balls $B_\epsilon(t_i)$ for $\mathcal Q^{-1}(\mathcal O)=\{t_i\}_{i=1,...,k}$ are mutually disjoint. Then for sufficiently large $n$, 
        $q_n\Big(S^1 \setminus B_\epsilon\big(\mathcal Q^{-1}(\mathcal O)\big)\Big)$
        stays away from $\mathcal O$, and we will argue that there is
        \begin{itemize}
            \item a unique intersection between $\gamma_n\big\vert_{B_\epsilon(t)}$ and $\mathcal D_+$ if $t\in \mathcal Q^{-1}(\mathcal O)$ is of type $\mathfrak R/\mathfrak L$,
            \item no intersection between $\gamma_n\big\vert_{B_\epsilon(t)}$ and $\mathcal D_+$ if $t\in \mathcal Q^{-1}(\mathcal O)$ is of type $\mathfrak L/\mathfrak R$,
        \end{itemize}
        all of which confirms the equality \eqref{Eq-Linklink}. Now $t\in \mathcal Q^{-1}(\mathcal O)$ can either correspond to an interior point $\mathcal Q(t)\in \Omega$ or a boundary point $\mathcal Q(t)\in \partial \Omega$. In the first case, $\gamma_n\big\vert_{B_\epsilon(t)}$, for a sufficiently small uniform choice of $\epsilon>0$, will be a straight line that either positively intersects or completely misses $\mathcal D_+$. 
        In the second case, $\gamma_n\big\vert_{B_\epsilon(t)}$, for a sufficiently small uniform choice of $\epsilon>0$, will map into the tubular neighborhood $\mathcal U$ from Section \ref{Sect-SetupTable} where, as in the proof of Proposition \ref{Prop-TimeBound}, $\dot q_n = w_\|\, \tau(q_n)+ w_\perp\,\mathfrak n(q_n)$ satisfies the ODEs \eqref{Eq-DotWPar} and \eqref{Eq-DotWPerp}. In particular, $w_\| \big\vert_{B_\epsilon(t)}$ solves 
        $\dot w_\|(t') = g(t')\,w_\|\, w_\perp$
        with a time-dependent prefactor $g(t')= \frac{\kappa}{1-\kappa h}\big\vert_{q_n(t')}$, so $\{w_\|=0\}$, corresponding to vertical reflection at the boundary, serves as a barrier between $\{w_\|<0\}$ and $\{w_\|>0\}$. 
        Therefore $q_n\big\vert_{B_\epsilon(t)}$ stays transverse to the foliation of $\mathcal U$ by the normals to $\partial \Omega$, allowing us to rule out a situation where, as shown in Figure \ref{fig:MultipleIntersectionsRuledOut}, $\gamma_n\big\vert_{B_\epsilon(t)}$ has repeated intersections with $\mathcal D_+$.
        \end{proof}

        \begin{notation}
            We synonymously write $\link(\gamma_1,\gamma_2)=\link_{\gamma_1}(\gamma_2)$ for any pair of Reeb orbits and 
            $\Link(\mathcal O,\mathcal Q)= \Link_{\mathcal O}(\mathcal Q)$
            for a pair of billiard orbits, with distinct images, respectively.
        \end{notation}

       \FloatBarrier

\section{Introducing the Schrödinger index}\label{SuperSec-IntroducingSchroedinger}
In this section, we reinterpret the Morse index of $Q:\mathbb R/T\mathbb Z\rightarrow \mathbb R^2$ as counting the negative-energy eigenstates of a stationary Schrödinger equation
\begin{equation}\label{Eq-SchrödingerHessian}
    [-\partial^2+V]\varphi =E \varphi, \hspace{0.3cm}
    V=-T^2\Hess[f_\zeta(\tilde U)]_{Q(T\cdot)}\,.
\end{equation}
The resulting \textit{Schrödinger index} is monotonic in the potential $V$ and well-behaved under limits $V_n\rightarrow V$, even if $V$ is very singular, say a sum of delta peaks. This allows us to approximate \eqref{Eq-SchrödingerHessian} in terms of computationally more accessible potentials $V$.\\[0.2cm]
Sections \ref{Sec-AbstractSchroedinger}-\ref{Sec-RSrelation} extend the more geometric discussion from \cite{Dui} and \cite{TW-MorseCZ} to cases of lower regularity for $V$, with emphasis on the invariance properties of the index.

\subsection{Definition and abstract properties of the Schrödinger index}\label{Sec-AbstractSchroedinger}
    In this section we consider $S^1=\mathbb R/\mathcal R\mathbb Z$ with an arbitrary but fixed $\mathcal R>0$ and pick $d\geq 1$. We study Schrödinger potentials $V$ of \textit{bounded type} 
    \begin{equation*}
        V_{bound} \in L^\infty((0,\mathcal R),Sym(\mathbb R^d))
    \end{equation*}
     and of \textit{singular type}
     \begin{equation*}
         V_{sing}(s)= \sum_{i=1}^m \hat V_i\, \delta(s-s_i)\,.
     \end{equation*}
      The $\hat V_i \in Sym(\mathbb R^d)$ are a finite collection of symmetric matrices positioned at points $s_i\in S^1$. 
      For any $V=V_{bound}+V_{sing}$,
      \begin{equation*}
          \mathcal V(\Psi,\varphi)=\int_{S^1}\langle V_{bound}\Psi,\varphi\rangle
          +\sum_{i=1}^m \langle\hat V_i \Psi(s_i),\varphi(s_i)\rangle 
          = \int_{S^1} \langle V\Psi,\varphi\rangle
      \end{equation*}
      is a bounded linear, symmetric map $\mathcal V: W^{1,2}(S^1,\mathbb R^d)\times W^{1,2}(S^1,\mathbb R^d)\rightarrow \mathbb R$, allowing us to define the \textit{index form}
      \begin{equation*}
          I_V:W^{1,2}(S^1,\mathbb R^d)\times W^{1,2}(S^1,\mathbb R^d)\longrightarrow \mathbb R, \hspace{0.5cm} I_V(\Psi,\varphi)= \int_{S^1}\langle \partial_s\Psi,\partial_s\varphi\rangle + \mathcal V(\Psi,\varphi)\,.
      \end{equation*}
      We claim that after adding a large multiple $q>0$ of $G=\langle\cdot,\cdot\rangle_{L^2}$, both $I_V +q \,G$ and $\langle \cdot, \cdot\rangle_{W^{1,2}}$ induce equivalent norms on $W^{1,2}(S^1,\mathbb R^d)$:  For $p>0$,
      \begin{equation*}
           \sum_{i=1}^m \Abs{\langle \hat V_i \varphi(s_i),\varphi(s_i)\rangle} \leq \sum_{i=1}^m \Abs{\hat V_i} \cdot \left[\left(\frac{1}{\mathcal R}+p^2\right)\int \abs{\varphi}^2+ \frac{1}{p^2}\int \abs{\dot\varphi}^2\right]
      \end{equation*}
       results in
      \begin{align*}
          I_V(\varphi,\varphi)&= \int \abs{\dot \varphi}^2 + \mathcal V(\varphi,\varphi) \\
          &\geq \left[1-\frac{\sum \abs{\hat V_i}}{p^2}\right] \norm{\dot \varphi}{L^2}^2 - \left[\norm{V_{bound}}{\infty}+\sum_{i=1}^m \abs{\hat V_i} \cdot \left[\frac{1}{\mathcal R}+p^2\right] \right]\norm{\varphi}{L^2}^2 \,.
      \end{align*}
       Choosing $p,q$ large enough to ensure $\frac{\sum\abs{\hat V_i}}{p^2}<1$ and $q>\sum \abs{\hat V_i}\cdot \left[\frac{1}{\mathcal R}+p^2\right]+\norm{V_{bound}}{\infty}$, we find a positive constant $c>0$ such that indeed
       \begin{equation*}
        (I_V + q \, G)(\varphi,\varphi) = I_V(\varphi,\varphi) + q\, \norm{\varphi}{L^2}^2 
        \geq c\, \norm{\varphi}{W^{1,2}}^2\,.
        \end{equation*}
    Now we define the \textit{Schrödinger indices} of $V$ as
    \begin{align*} \mu_-(V) &=\sup \,\big\{ \dim F \,\big\vert \, F \subset W^{1,2}(S^1,\mathbb R^d)\, \text{subspace with negative-definite $I_V\vert_{F\times F}<0$} \big\} \\
    \mu_{+}(V) &=\sup \,\big\{ \dim F \,\big\vert \, F \subset W^{1,2}(S^1,\mathbb R^d)\, \text{subspace with non-positive $I_V\vert_{F\times F}\leq 0$ } \big\}
    \,. \end{align*}
   Consider also the shifted indices
    $\mu_{<r}(V)=\mu_-(V-r)$ and $\mu_{\leq r}(V)=\mu_+(V-r)$, $r\in \mathbb R$ .
     \begin{remark}[Monotonicity]
   The Schrödinger indices $\mu=\mu_\pm$ satisfy
   \begin{equation*}
       V\geq W \hspace{0.2cm}\Longrightarrow \hspace{0.2cm} \mu(V)\leq \mu(W)\,.
   \end{equation*}
    Indeed, $V\geq W$ results in $I_V\geq I_W$, so any subspace $F$ on which $I_V\vert_{F\times F}$ is negative-definite is a negative-definite subspace for $I_W$ as well. 
    \end{remark}
    \begin{proposition}[Main characterisation of the Schrödinger index]\label{Prop-CharIndex}\hfill\\
        The indices $\mu_\pm(V)\in \mathbb N$ are finite. 
       For $V\in L^\infty$ of bounded type, they can be interpreted~as
        \begin{align*}
            \mu_-(V) &= \sum_{E<0} \dim \,\big\{ \Psi \in W^{2,2}(S^1,\mathbb R^d) \, \big\vert\, [-\partial_s^2 + V] \Psi = E \Psi  \big\} \\
            \mu_{+}(V) &= \mu_-(V)+\dim \,\big\{ \Psi \in W^{2,2}(S^1,\mathbb R^d) \, \big\vert\, [-\partial_s^2 + V] \Psi = 0 \big\}\, ,
        \end{align*}
        whereas in the mixed case $V=V_{bound}+V_{sing}$ we retain
        \begin{equation*}
            \mu_-(V)= \sum_{E<0} \dim K_E \hspace{0.7cm} \mu_{+}(V)= \sum_{E\leq0} \dim K_E
        \end{equation*}
        in terms of the weak eigenspaces
        \begin{equation*}
            K_E = \big\{ \Psi \in W^{1,2}(S^1,\mathbb R^d) \, \big\vert\, {\textstyle\int \langle \partial_s \Psi, \partial_s \cdot \rangle + \langle (V-E)\Psi, \cdot \rangle \Big\vert_{C^\infty(S^1,\mathbb R^d)} =0 }  \big\} \,.
        \end{equation*}
    \end{proposition}
    \begin{proof}
        Abbreviate $I=I_V$ and $G= \langle \cdot , \cdot \rangle_{L^2(S^1,\mathbb R^d)}$. We fix $q\gg0$ such that $I+q\,G$ and $\langle\cdot,\cdot\rangle_{W^{1,2}}$ define equivalent norms on $W^{1,2}=W^{1,2}(S^1,\mathbb R^d)$. Then $(W^{1,2},I+q\,G)$ is a Hilbert space and the Riesz representation theorem yields a bounded linear operator $L:L^2(S^1,\mathbb R^d)\rightarrow W^{1,2}(S^1,\mathbb R^d)$ with
        $(I+q\, G)(L\Psi,\cdot) = q \, G(\Psi,\cdot)\big\vert_{W^{1,2}}$.
       Its restriction $L:W^{1,2}\rightarrow W^{1,2}$ is compact, as well as symmetric and positive for both $G$ and $I+q\,G$. 
        Therefore, $L$ has positive eigenvalues $\lambda_n\rightarrow 0$, with finite-dimensional, $I_V$-orthogonal eigenspaces such that
        \begin{equation*}
            W^{1,2}= \overline{\bigoplus_{n\in\mathbb N}\ker(L-\lambda_n)} \,.
        \end{equation*}
        By the bijection $\lambda\in (0,\infty) \leftrightarrow E=q\,\frac{1-\lambda}{\lambda} \in (-q,\infty)$, we get for $\Psi\in W^{1,2}(S^1,\mathbb R^d)$, 
        \begin{equation*}
            L\Psi =\lambda \Psi \hspace{0.1cm}\Longleftrightarrow \hspace{0.1cm}
            (I+ q\, G)(\lambda\Psi, \cdot) = q\, G(\Psi,\cdot)\vert_{W^{1,2}} \hspace{0.1cm}\Longleftrightarrow \hspace{0.1cm}
            I(\Psi,\cdot )= E\cdot G(\Psi,\cdot)\vert_{W^{1,2}}\,.
        \end{equation*}
        For $V\in L^\infty$,
        \begin{equation*}
            0 \overset{!}{=} I(\Psi,\varphi)-E\cdot G(\Psi,\varphi)= \int_{S^1} \langle \partial_s \Psi, \partial_s \varphi \rangle + \langle (V-E)\Psi,\varphi\rangle, \hspace{0.5cm}\varphi \in C_c^\infty(S^1,\mathbb R^d)
        \end{equation*}
        defines the weak second derivative of $\Psi$, so that
        \begin{equation*}
             \ker (L-\lambda) = \{ \Psi \in W^{2,2}(S^1,\mathbb R^d)\,\vert\, [-\partial_s^2+V]\Psi = E \,\Psi \}\,. 
        \end{equation*}
        In either case, 
        $(\lambda >1,  \lambda=1 , \lambda<1) \longleftrightarrow(E<0, E=0, E>0)$ splits $W^{1,2}=\mathcal E_- \oplus \mathcal E_0 \oplus \mathcal E_+$ into $I_V$-negative, $I_V$-null, and $I_V$-positive subspaces. Any other negative (resp. non-positive) subspace has zero intersection with $\mathcal E_0\oplus \mathcal E_+$
        (resp. $\mathcal E_+$) and therefore projects injectively into $\mathcal E_-$ (resp. $\mathcal E_-\oplus \mathcal E_0$). Hence,
        \begin{equation*}
            \mu_-(V)= \dim \mathcal E_- <\infty\,, \hspace{0.7cm}
            \mu_+ (V) = \dim \mathcal E_- +\dim \mathcal E_0 <\infty\,,
        \end{equation*} 
        which gives the asserted formulas.
    \end{proof}

    \begin{remark}[Spectral gaps]
        By the discrete energy spectrum $E=q\,\frac{1-\lambda_n}{\lambda_n}$, there exist spectral gaps $\pm E_\pm(V)>0$,
        \begin{align*}
            I_V(\varphi,\varphi) &\geq E_+(V)\norm{\varphi}{L^2}^2 \hspace{0.5cm}\text{for $\varphi \in \mathcal E_+$} \\[0.1cm]
            I_V(\varphi,\varphi) &=0 \hspace{2.5cm}\text{for $\varphi \in \mathcal E_0$} \\[0.1cm]
            I_V(\varphi,\varphi) &\leq E_-(V)\norm{\varphi}{L^2}^2 \hspace{0.5cm}\text{for $\varphi \in \mathcal E_-$} \,.
        \end{align*}
       For $V\in L^\infty$, $E_\pm(V)$ are the lowest positive and highest negative eigenvalue of the stationary Schrödinger operator
        $-\partial_s^2 + V :W^{2,2}(S^1,\mathbb R^d)\longrightarrow L^2(S^1,\mathbb R^d)$.
    \end{remark}

    \begin{figure}[h]
        \centering
        \includegraphics{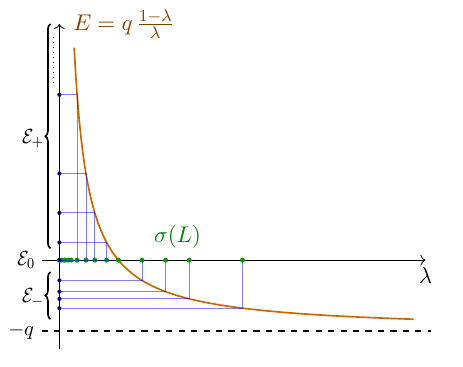}
        \caption{In the proof of Proposition \ref{Prop-CharIndex}, the operator $L$ and its spectrum $\sigma(L)=\{\lambda_n\}$ depend on our choice of admissible $q\gg 0$,
         whereas all choices yield the same energy spectrum $E=q \,\frac{1-\lambda_n}{\lambda_n}$.}
        \label{fig:spectrum}
    \end{figure}

    Schrödinger indices can be calculated from lower dimensional components:
    \begin{corollary}\label{Cor-Block}
        If $V=V_1\oplus V_2\in Sym(\mathbb R^{d_1}\oplus \mathbb R^{d_2})$ is a block-diagonal family of symmetric matrices, i.e. both its bounded part $V_{bound}\in L^\infty$ and the coefficients of its singular part respect the decomposition $\mathbb R^{d_1}\oplus \mathbb R^{d_2}$, then 
        \begin{equation*}
            \mu_\pm(V_1\oplus V_2)=\mu_\pm(V_1)+\mu_\pm (V_2) \,.
        \end{equation*}
    \end{corollary}

    \begin{proof}
        The weak eigenspaces $K_E$ decompose into 
        $K_E^1= W^{1,2}(S^1,\mathbb R^{d_1}\oplus 0) \cap K_E$ and
        $K_E^2=W^{1,2}(S^1,0\oplus \mathbb R^{d_2})\cap K_E$.
    \end{proof}

   The bounded and singular cases are related as follows:
    \begin{lemma}[Passing to the singular limit]\label{Lem-TransitionToLimitV} 
    \phantom{a}\\
    Fix $\{s_j\}_{j=1,..,k}\subset S^1$ and consider a sequence of functions 
    $ V_j(n)\in L^\infty(S^1,Sym(\mathbb R^d))$, $n\in \mathbb N$, so that $V_j(n)$ is supported in a ball $B_{r_n}(s_j)$ and in the limit $n\rightarrow \infty$,  
        \begin{itemize}[itemsep=0.2cm]
            \item \hspace{0.1cm}$r_n\rightarrow 0$
            \item $\int_{S^1}  V_j(n)\rightarrow \hat V_j \in Sym(\mathbb R^d)$
            \item $\sup_{n\in \mathbb N} \int_{S^1}\abs{V_j(n)} <\infty$ \,. \vspace{0.2cm}
        \end{itemize}
        Let $W\in L^\infty(S^1,Sym(\mathbb R^d))$ be an arbitrary background potential.
        We obtain two estimates, geared towards different applications: \\[0.1cm]
        a) Fix an arbitrary $\epsilon \in (0,1)$. Then for sufficiently large $n$,
        \begin{equation*}
           \mu_- \Big( (1-\epsilon)V_\infty\Big) \leq \mu_{\pm}\left(\sum_{j=1}^k  V_j(n) +W \right) \leq \mu_{+}\Big( (1+\epsilon)V_\infty\Big)
        \end{equation*}
        in terms of the singular potential
        \begin{equation*}
            V_\infty = \sum_{j=1}^k \hat V_j \;\delta(s-s_j) +W\,.
        \end{equation*}
   Restricted to $\mathcal E_+((1+\epsilon)V_\infty)$, the index form of $V(n)=\sum_{j=1}^k V_j(n) +W$ satisfies 
    \begin{equation*}
    I_{V(n)}(\varphi,\varphi) \geq \left[\frac{E_+\big((1+\epsilon)V_\infty\big)}{1+\epsilon}-B_n\right]\norm{\varphi}{L^2}^2
    \hspace{0.5cm}
    \text{ with $B_n\rightarrow 0$.}
    \end{equation*}
    b) Abbreviate $V(n)=\sum_{j=1}^k V_j(n)+W$ and consider for $l\geq 1$ the $l$-fold iterations $V(n)^{\ast l}$ and $V_\infty^{\ast l}$ defined over $S_l^1=\mathbb R/l\mathcal R \mathbb Z$ instead of $S^1=\mathbb R/\mathcal R \mathbb Z$. Then given any $\epsilon\in (0,1)$ we can pass to sufficiently large $n$ such that the bounds
    \begin{equation*}
   \mu_- \Big( (1-\epsilon)V_\infty^{\ast l}+\epsilon\Big) \leq \mu_{\pm}\left(V(n)^{\ast l}\,\right) \leq \mu_{+}\Big( (1+\epsilon)V_\infty^{\ast l}-\epsilon\Big)
    \end{equation*}
    hold simultaneously for all $l$.
    \end{lemma}
\begin{proof}
    \textbf{a)} Abbreviate $V(n)=\sum_{j=1}^k V_j(n)+W$ and consider as in Proposition \ref{Prop-CharIndex} the decompositions
    \begin{equation*}
        W^{1,2}(S^1,\mathbb R^d) = \mathcal E_-(V_\infty^{\pm\epsilon})\oplus \mathcal E_0(V_\infty^{\pm \epsilon})\oplus \mathcal E_+(V_\infty^{\pm\epsilon})
    \end{equation*}
    associated to $V_\infty^{\pm\epsilon}= (1\pm \epsilon)\big[\sum \hat V_j \, \delta(\cdot -s_j)+W\big]$. We show that, for sufficiently large $n$, $I_{V(n)}$ is
    \begin{enumerate}
        \item positive-definite on $\mathcal E_+(V_\infty^{+\epsilon})$, 
        \hspace{0.3cm} (2) negative-definite on $\mathcal E_-(V_\infty^{-\epsilon})$.
    \end{enumerate}
    By (1), a non-positive subspace for $I_{V(n)}$ will project injectively into $(\mathcal E_- \oplus \mathcal E_0)(V_\infty^{+\epsilon})$, yielding $\mu_{+}(V(n))\leq \mu_{+}(V_\infty^{+\epsilon})$.  Conversely, (2) implies 
    $\mu_-(V_\infty^{-\epsilon})=\dim \mathcal E_-(V_\infty^{-\epsilon})\leq \mu_-(V(n))$. We first quantify the deviation between the index forms of $V(n)$ and $V_\infty^{\pm \epsilon}$, for any $\varphi \in W^{1,2}(S^1,\mathbb R^d)$. At each $j \in \{1,...,k \}$,
    \begin{align}
        &D_j(n):=\Abs{\int \langle V_j(n)\varphi,\varphi\rangle \,\D s - \langle \hat V_j\, \varphi(s_j),\varphi(s_j)\rangle} \nonumber \\
        &\leq \hspace{-0.1cm} \int_{S^1}\hspace{-0.05cm}\Abs{V_j(n)} \,\D s \hspace{-0.05cm}\cdot 2 \norm{\varphi}{C^0}\norm{\varphi-\varphi(s_j)}{C^0(B_{r_n}(s_j))}
        + \ABS{\int_{S^1}  V_j(n)\,\D s - \hat V_j}\hspace{-0.05cm}\cdot\hspace{-0.05cm}\norm{\varphi}{C^0}^2 \label{Eq-DiffHatVjnVj}\,.
    \end{align}
    Hence, 
     \begin{align}
        D(n):=\sum_{j=1}^k D_j(n) \leq A_n \norm{\dot\varphi}{L^2([0,\mathcal R])}^2 +B_n \norm{\varphi}{L^2([0,\mathcal R])}^2 \label{Eq-ABbound}
    \end{align}
    in terms of 
    \begin{equation*}
        A_n, B_n \lesssim \hspace{0.1cm} \sqrt{r_n} \cdot \sum_{j=1}^k \int_{B_{r_n}(s_j)}\abs{ V_j(n)}\,\D s 
        + \sum_{j=1}^k\ABS{\int_{B_{r_n}(s_j)}  V_j(n) \, \D s -\hat V_j}
        \hspace{0.1cm} \longrightarrow 0\,.
    \end{equation*}
    Now fix $\epsilon>0$. Restricting to 
    $\varphi\in \mathcal E_+\big(V_\infty^{+\epsilon}\big)$, we get
    \begin{align*}
        I_{V(n)}(\varphi,\varphi)&= \int \Big[\, \abs{\dot\varphi}^2 + \big\langle \big[ \sum V_j(n)+W \big]\varphi,\varphi \big\rangle\Big] \D s \\
        &\geq \frac{\epsilon}{1+\epsilon} \int \abs{\dot \varphi}^2 +
        \frac{1}{1+\epsilon}\,I_{V_\infty^{+\epsilon}}(\varphi,\varphi) - D(n)\\
        &\geq \left[\frac{\epsilon}{1+\epsilon}-A_n\right]\norm{\dot \varphi}{L^2}^2 + 
        \left[ \frac{E_+(V_\infty^{+\epsilon})}{1+\epsilon}-B_n\right] \norm{\varphi}{L^2}^2\,.
    \end{align*}
     For $n$ sufficiently large, this guarantees that $I_{V(n)}$ is positive-definite on $\mathcal E_+\big(V_\infty^{+\epsilon} \big)$.
    An analogous calculation (replacing $\epsilon$ by $-\epsilon$ and $\geq$ by $\leq$) shows that for $\varphi\in\mathcal E_-\big(V_\infty^{-\epsilon}\big)$,
    \begin{equation*}
        I_{V_n}(\varphi,\varphi) \leq \left[\frac{E_-\big(V_\infty^{-\epsilon}\big)}{1-\epsilon}+B_n\right]\norm{\varphi}{L^2}^2.
    \end{equation*}
   For sufficiently large $n$, the prefactor is negative, so $I_{V(n)}$ is negative-definite on $\mathcal E_-\big(V_\infty^{-\epsilon}\big)$. \\[0.1cm]
    \textbf{b)} For any $l\geq 1$, consider the $l^{th}$ iterations $V(n)^{\ast l}$ and $V_\infty^{\ast l}$ defined on $S^1_l= \mathbb R/l\mathcal R\mathbb Z$. Working with $\varphi \in W^{1,2}(\mathbb R/l \mathcal R\mathbb Z,\mathbb R^d)$, we replace the defect $D(n)$ from part a) by
    \begin{align*}
        D(n,l)&= \sum_{m=0}^{l-1} D(n,l,m)  \hspace{0.5cm}\text{with}\\
        D(n,l,m) &= \sum_j \ABS{\int_{m\mathcal R+[0,\mathcal R]}\hspace{-0.1cm} \langle V_j(n)\varphi,\varphi\rangle \,\D s -\langle \hat V_j\,\varphi(s_j+m\mathcal R),\varphi (s_j+m\mathcal R)\rangle} \,.
    \end{align*}
   According to the decomposition $\norm{\phi}{L^2([0,\,l\mathcal R])}^2 = \sum_{m=0}^{l-1} \norm{\phi}{L^2(m\mathcal R+[0,\mathcal R])}^2$\,, 
    \begin{equation*}
        D(n,l,m)\leq A_n \norm{\dot\varphi}{L^2(m\mathcal R+[0,\mathcal R])}^2 + B_n \norm{\varphi}{L^2(m\mathcal R+[0,\mathcal R])}^2
    \end{equation*}
   implies
    \begin{equation*}
        D(n,l)\leq A_n \norm{\dot\varphi}{L^2([0,\,l\mathcal R])}^2 + B_n \norm{\varphi}{L^2([0,\,l\mathcal R])}^2
    \end{equation*}
    with the same prefactors $A_n,B_n\rightarrow 0$ as in \eqref{Eq-ABbound}, independent of the iteration $l$. Given $\epsilon\in (0,1)$, we pass to sufficiently large $n$ to ensure
    \begin{equation*}
         A_n, B_n \leq  \frac{\epsilon}{1+\epsilon}\leq  \frac{\epsilon}{1-\epsilon}
      \,.
    \end{equation*}
    As in part a), this implies bounds
    \begin{align*}
         I_{\,V(n)^{\ast l}}\,(\varphi,\varphi)
        &\geq \left[\frac{\epsilon}{1+\epsilon}-A_n\right]\norm{\dot \varphi}{L^2}^2
        + \frac{1}{1+\epsilon}\left[I_{V_\infty^{+\epsilon}}(\varphi,\varphi)- (1+\epsilon)B_n \norm{\varphi}{L^2}^2\right]
        \\[0.1cm]
        &\geq \hspace{0.1cm}\frac{1}{1+\epsilon}\; I_{(1+\epsilon)V_\infty^{\ast l}-\epsilon}(\varphi,\varphi)
    \end{align*}
    and 
    \begin{equation*}
        I_{\,V(n)^{\ast l}}\,(\varphi,\varphi) \leq \frac{1}{1-\epsilon}\; I_{(1-\epsilon)V_\infty^{\ast l}+\epsilon}(\varphi,\varphi)\hspace{6cm}
    \end{equation*}
    simultaneously for all $l$. On any subspace $F\subset W^{1,2}(\mathbb R/l\mathcal R\mathbb Z,\mathbb R^d)$ with non-positive $I_{V(n)^{\ast l}}\big\vert_{F\times F}$ the form
    $I_{(1+\epsilon)V_\infty^{\ast l}-\epsilon}\big\vert_{F\times F}$ will be non-positive, too. Therefore,
    \begin{equation*}
        \mu_{+}(V(n)^{\ast l})\leq \mu_{+}\big( (1+\epsilon)V_\infty^{\ast l}-\epsilon\big)\,.
    \end{equation*}
    Any negative subspace for $I_{(1-\epsilon)V_\infty^{\ast l}+\epsilon}$ will be a negative subspace for $I_{V(n)^{\ast l}}$, so
    \begin{equation*}
        \mu_-\big((1-\epsilon)V_\infty^{\ast l}+\epsilon\big) \leq \mu_- \big(V(n)^{\ast l}\big) \,.
    \end{equation*}
\end{proof}

\subsection{The transfer matrix method: Abstract justification}\label{Sec-AbstractTransfer}
The existence of periodic solutions $\varphi:\mathbb R/T\mathbb Z\rightarrow \mathbb R^d$ to $[-\partial^2+V]\varphi=E\varphi$ is controlled by $\ker[\Phi_E(T)-\id]$ where $\Phi_E(T)$ denotes the monodromy matrix of the fundamental solution. We rigorously justify this philosophy under the weakened regularity assumptions on our potentially singular $V$.\\[0.2cm]

Given a collection of points $s_0=0< s_1<...<s_k=\mathcal R$ in $S^1=\mathbb R/\mathcal R\mathbb Z$, we consider potentials $V=V_{cont}+V_{sing}$ arising as the superposition of a singular part
\begin{equation*}
    V_{sing}=\sum_{j=0}^{k-1} \hat V_j \,\delta(s-s_j)\hspace{0.5cm}\text{with $V_j \in Sym(\mathbb R^d)$}
\end{equation*}
and a piecewise continuous part 
\begin{equation*}
    V_{cont} \in \bigcap_{j=0}^{k-1} C^0\big([s_j,s_{j+1}], Sym(\mathbb R^d)\big)\label{Eq-continuousV}\,.
\end{equation*}
Here $V_{cont}$ is continuous on each $I_j=(s_j,s_{j+1})$ and admits left and right limits at every $s_j$, which need not agree. 
As in Section \ref{Sec-AbstractSchroedinger}, choose $q\gg0$ so that
there exists a bounded linear operator $L: L^2(S^1,\mathbb R^d) \longrightarrow W^{1,2}(S^1,\mathbb R^d)$ with $(I_V+q \, G)(L\varphi,\cdot)= q\, G(\varphi,\cdot)\big\vert_{W^{1,2}}$. For $\lambda>0$, the eigenspace $\ker(L-\lambda)$ consists of weak solutions $\varphi\in W^{1,2}(S^1,\mathbb R^d)$ to the stationary Schrödinger equation
\begin{equation}
    \int \langle \partial_s\varphi,\partial_s\phi\rangle+ \big\langle\,[V_{cont}+V_{sing}-E]\,\varphi,\phi\big\rangle =0 \hspace{0.3cm}\forall \phi \in C^\infty(S^1,\mathbb R^d)\label{Eq-WeakSchroedinger}
\end{equation}
at energy $E=q\,\frac{1-\lambda}{\lambda}$.
On $I_j=(s_j, s_{j+1})$ where $V_{sing}$ is absent, \eqref{Eq-WeakSchroedinger} and Lemma \ref{Lem-WeakStrongDer} imply that $\varphi\vert_{I_j}\in C^2(\bar I_j ,\mathbb R^d)$ satisfies the ODE
\begin{equation}
    \partial_s 
    \begin{bmatrix}
      \varphi \\ \partial_s\varphi 
    \end{bmatrix}
    = \begin{bmatrix}
          & \id \\ V_{cont}-E &
      \end{bmatrix} 
      \begin{bmatrix}
          \varphi \\
          \partial_s \varphi 
      \end{bmatrix} \,. \label{Eq-ODE}
\end{equation}
Let us rewrite
\begin{equation*}
    \begin{bmatrix}
          & \id \\ V_{cont}(s)-E &
      \end{bmatrix} 
      =
    \begin{bmatrix}
        & -\id \\ \id &
    \end{bmatrix}
    \begin{bmatrix}
        V_{cont}(s)-E & \\ & -\id
    \end{bmatrix}
    = J_0 S_E(s)\,.
\end{equation*}
By Lemma \ref{Lem-BanachFP} and Remark \ref{Rem-RegularityBanach},  \eqref{Eq-ODE} admits a fundamental solution 
\begin{equation*}
    \Phi_E(s,s_j) \in \mathbb R^{2d\times 2d},  \hspace{0.2cm}
    \partial_s \Phi_E = J_0 S_E \Phi_E, \hspace{0.2cm}
    \Phi_E(s_j,s_j)=\id\,,
\end{equation*}
$C^1$-smooth in both $s$ and $E$, and with mixed derivative
 \begin{equation*}
        \partial_s \partial_E \Phi_E(s,s_j)= 
        J_0 S_E(s)\,\partial_E \Phi_E(s,s_j)
        + J_0 \begin{bmatrix}
            - \id & \\ & 0
        \end{bmatrix}
        \Phi_E(s,s_j)\,.
\end{equation*}
Since $S$ takes values in the symmetric matrices $Sym(\mathbb R^{2d})$, 
\begin{equation*}
    \partial_s(\Phi^T J_0 \Phi)= \Phi^T[S^T-S]\Phi =0
\end{equation*}
shows that $\Phi_E(s,s_j)\in Sp(\mathbb R^{2d})$ is symplectic for all $(E,s)\in \mathbb R\times\bar{I_j}$. In particular,
\begin{equation}
   \partial_s(J_0 \Phi^{-1}\partial_E\Phi) = J_0 \Phi^{-1}[J_0S-\partial_s\Phi\cdot\Phi^{-1}]\partial_E\Phi 
   + J_0 \Phi^{-1}J_0\begin{bmatrix}
       -\id & \\ & 0
   \end{bmatrix} \Phi 
   = \Phi^T \begin{bmatrix}
       \id & \\ & 0
   \end{bmatrix} \Phi
   \label{Eq-CrossingFormE} \,.
\end{equation}
We will use this observation for Proposition \ref{Prop-MonodromyPath}. ODE uniqueness implies
\begin{equation*}
    \begin{bmatrix}
        \varphi \\ \partial_s\varphi
    \end{bmatrix} (s_{j+1}^-)
    = 
    \Phi_E(s_{j+1},s_j)
    \begin{bmatrix}
        \varphi \\ \partial_s\varphi
    \end{bmatrix} (s_{j}^+) \,.
\end{equation*}
At the $s_j$, we evaluate \eqref{Eq-WeakSchroedinger} against smooth approximations of $\chi_{(s_j-\epsilon,s_j+\epsilon)}$ and take $\epsilon\rightarrow 0$. This results in the jump condition 
\begin{equation*}
    \begin{bmatrix}
        \varphi \\ 
        \partial_s\varphi
    \end{bmatrix} 
    (s_j^+)
    = 
    \begin{bmatrix}
        \id & \\ \hat V_j & \id
    \end{bmatrix}
    \begin{bmatrix}
        \varphi \\
        \partial_s\varphi
    \end{bmatrix}
    (s_j^-)\, .
\end{equation*}
Combining the ODE evolution with the jump matrices gives
\begin{equation*}
    \begin{bmatrix}
        \varphi \\ \partial_s\varphi
    \end{bmatrix}(s_{j}^+) =
    M_E\big(V\big\vert_{[s_0,s_j]} \big) \cdot
    \begin{bmatrix}
     \varphi \\ \partial_s \varphi   
    \end{bmatrix} (s_0^+)
\end{equation*}
with a tranfer matrix
\begin{align}
    M_E\big(V\big\vert_{[s_0,s_j]} \big) = 
    \begin{bmatrix}
        \id & \\
        \hat V_j & \id
    \end{bmatrix}
    \Phi_E(s_j,s_{j-1})
    \, ...... \,
    \begin{bmatrix}
        \id & \\ \hat V_1 &\id
    \end{bmatrix}
    \Phi_E(s_1,s_0) \label{Eq-TransferWithVinjections}\,.
\end{align}
Hence $\varphi \in W^{1,2}(S^1,\mathbb R^d)$ solving the stationary Schrödinger equation \eqref{Eq-WeakSchroedinger} at energy $E$ produces an element
\begin{equation*}
    \begin{bmatrix}
        \varphi \\ \partial_s\varphi
    \end{bmatrix}(s_0^+)
    \in \ker\Big[M_E\big(V\big\vert_{[0,\mathcal R]} \big)-\id \Big]\,.
\end{equation*}
Conversely, associate to $w_0 \in \ker\big[M_E\big(V\big\vert_{[0,\mathcal R]}\big)-\id\big]$ the piecewise continuous loop 
\begin{equation}
    w(s)= \Phi_E(s,s_j)
    \begin{bmatrix}
        \id & \\  \hat V_j & \id
    \end{bmatrix}
    \Phi_E(s_j,s_{j-1}) \, ....\,
    \begin{bmatrix}
        \id & \\ \hat V_1 & \id 
    \end{bmatrix}
    \Phi_E(s_1,s_0)\,w_0 
    \hspace{0.5cm} \text{for $s\in [s_j,s_{j+1})$}
    \label{Eq-DefWLoop}\,.
\end{equation}
Writing $w=(u,v)$, the first component is continuous, whereas $v$ is piecewise continuous with jumps at the $s_j$. On every $I_j$, $\partial_s u =v$ and $\partial_s v=(V_{cont}-E)u$. Lemma \ref{Lem-WGap} therefore guarantees $\varphi:=u\in W^{1,2}(S^1,\mathbb R^d)$. Integration by parts, together with the jump behavior of $\partial_s \varphi =v$, confirms \eqref{Eq-WeakSchroedinger}. Thus, \eqref{Eq-DefWLoop} associates to every $w_0\in \ker[M_E(V)-\id]$ a unique weak solution with 1-jet $w_0$ at $s_0^+$. In summary, we get:

\begin{proposition}\label{Prop-MonodromyEigenspaces}
    At any $E\in \mathbb R$, the evaluation map $\varphi\longmapsto (\varphi,\partial_s\varphi)(s_0^+)$ serves as a vector space isomorphism
    between
    \begin{align*}
        K_E=&\Big\{ \varphi \in W^{1,2}(S^1,\mathbb R^d) \,\Big\vert\, \\
        &\hspace{0.2cm}\int \Big[\langle\partial_s \varphi,\partial_s\phi\rangle +\langle( V_{cont}-E) \,\varphi,\phi\rangle \Big]+\sum_{j=0}^{k-1}\langle\hat  V_j \,\varphi(s_j), \phi(s_j)\rangle =0 \hspace{0.3cm}\forall \phi\in C^\infty(S^1,\mathbb R^d)\Big\}
    \end{align*}
    and 
    \begin{equation*}
        \ker \big[M_E\big(V\big\vert_{[0,\mathcal R]}\big)-\id\big] \subset \mathbb R^{2d} \,.
    \end{equation*}
    Thus, by focussing on the finitely many values $E\leq0$ with $K_E\neq 0$, we can express the Schrödinger indices of $V=V_{cont}+V_{sing}$ as
    \begin{align*}
        \hspace{3cm}\mu_-(V) &= \sum_{E<0} \dim \ker \big[ M_E(V\big\vert_{[0,\mathcal R]})-\id \big]\,,  \\[0.15cm]
        \mu_{+}(V) &= \mu_-(V)+\dim\ker \big[ M_{E=0}(V\big\vert_{[0,\mathcal R]})-\id \big]\,. \hspace{3cm} \qed
    \end{align*}
\end{proposition}

\subsection{Robbin-Salamon index and deformation invariance}\label{Sec-RSrelation}
Robbin-Salamon indices provide a framework to study the behavior of $\mu_\pm$ under deformations. In the mechanical situation of \cite{TW-MorseCZ}, 
the Morse index equals $\mu_-(V)$ for $V$ the Hessian of the mechanical potential, evaluated along the Newtonian orbit $q(s)$, and can be computed as the Robbin-Salamon index of the \textit{time-parametrized} fundamental solution $\Phi_0(s)$.
In the presence of a singular part $V_{sing}$, $\Phi_0(s)$ is no longer continuous, so we instead use the \textit{energy-parametrized} path of monodromy matrices $M_E(V)$ (Proposition \ref{Prop-MonodromyPath}). The interpretation of $\mu_\pm$ as Robbin-Salamon indices implies their invariance under constant-stratum homotopies (Corollary \ref{Cor-Stability}). For one-dimensional potentials $V$, the constant-stratum condition is detected by the trace of $M_{E=0}(V)$ (Corollary \ref{Cor-TraceStability}).

For Schrödinger potentials $V=V_{sing}+V_{cont}\,$, the transfer matrix
\begin{equation*}
    E\longmapsto
      M_E\big(V\big\vert_{[0,\mathcal R]} \big) = 
    \begin{bmatrix}
        \id & \\
        \hat V_k & \id
    \end{bmatrix}
    \Phi_E(s_{k}=\mathcal R,s_{k-1})
    \, ...... \,
    \begin{bmatrix}
        \id & \\ \hat V_1 &\id
    \end{bmatrix}
    \Phi_E(s_1,s_0=0)
\end{equation*}
defines a continuously differentiable path $E\in \mathbb R\rightarrow Sp(\mathbb R^{2d})$. This allows for the following reinterpretation of $\mu_\pm$, inspired by \cite{Dui}:

\begin{proposition}[Energy-parametrized Robbin-Salamon index]\label{Prop-MonodromyPath}
\phantom{a}\\
    For $V=V_{sing}+V_{cont}$ and any $E_0<-q$ smaller than the number $-q$ from the proof of Proposition \ref{Prop-CharIndex}, one can express
    \begin{equation*}
        \mu_\pm(V)=RS\big(E\in [E_0,0]\longmapsto M_E(V)\big) 
        \pm \frac{1}{2}\dim \ker [M_{E=0}(V)-\id]
    \end{equation*}
    as Robbin-Salamon indices for the path of monodromy matrices $M_E(V)$.
\end{proposition}
\begin{proof}
    By Proposition \ref{Prop-MonodromyEigenspaces} and the proof of Proposition \ref{Prop-CharIndex}, there are finitely many values $E\leq 0$ with $\ker [M_E(V)-\id]\neq 0$. These are contained in the interval $(-q,0]$ because 
    \begin{equation*}
        I_{V-E_0}(\varphi,\varphi)\geq I_{V-(-q)}(\varphi,\varphi)= I_V(\varphi,\varphi)+q\,\norm{\varphi}{L^2}^2 \gtrsim \norm{\varphi}{W^{1,2}}^2
    \end{equation*}
    results in $\ker[M_{E_0}(V)-\id]=0$ for all $E_0\leq -q$.
    As we will see below, $E\longmapsto M_E:=M_E(V)\in Sp(\mathbb R^{2d})$ is a differentiable path with non-degenerate crossing forms
    \begin{equation*}
        \Gamma_E= J_0 \, \partial_EM_E\, M_E^{-1}\big\vert_{\ker[M_E-\id]\times \ker[M_E-\id]}
        = M_E^T \,J_0 \partial_EM_E \big\vert_{\ker[M_E-\id]\times \ker[M_E-\id]} \,,
    \end{equation*}
    so we can evaluate the Robbin-Salamon index
    \begin{equation*}
        RS\big(E\in[E_0,0]\longmapsto M_E(V) \big) = 
        \underbrace{\frac{1}{2} \sgn\, \Gamma_{E=E_0}}_{=0} 
        + \sum_{E\in (E_0,0)}\sgn\,\Gamma_E 
        +\frac{1}{2}\sgn\, \Gamma_{E=0} \,.
    \end{equation*}
    Now $\Phi_E(s_j,s_j)=\id$ and Equation \eqref{Eq-CrossingFormE} show that
    $\Phi_E^{j+1}:=\Phi_E(s_{j+1},s_j)$ satisfies 
    \begin{equation*}
        J_0 (\Phi_E^{j+1})^{-1}\partial_E \Phi_E^{j+1} 
        = \int_{s_j}^{s_{j+1}} \Phi_E(s,s_j)^T 
        \begin{bmatrix}
            \id & \\ & 0
        \end{bmatrix}
        \Phi_E(s,s_j) 
        \,\D s \,.
    \end{equation*}
    For $M_E(V)=M_E(V\vert_{[s_0=0,s_k=\mathcal R]})$ as the endpoint of the (potentially discontinuous) path 
    \begin{equation*}
         M_E\big(V\big\vert_{[0,s]} \big) = 
         \Phi_E(s,s_j)
    \begin{bmatrix}
        \id & \\
        \hat V_j & \id
    \end{bmatrix}
    \Phi_E^j
    \, ...... \,
    \begin{bmatrix}
        \id & \\ \hat V_1 &\id
    \end{bmatrix}
    \Phi_E^1
    \hspace{0.4cm}
    \text{for $s\in [s_j,s_{j+1})$}
    \end{equation*}
    we obtain
    \begin{align}
        \hat \Gamma_E&:= J_0\, M_E(V)^{-1}\partial_EM_E(V)\nonumber\\
        &= \sum_{j=1}^k M_E(V\big\vert_{[0,s_{j-1}]})^T J_0 \,
        (\Phi_E^j)^{-1} \partial_E \Phi_E^j \;
        M_E(V\vert_{[0,s_{j-1}]}) \nonumber\\
        &= \sum_{j=1}^k \int_{s_{j-1}}^{s_j} 
        \big[\Phi_E(s,s_{j-1})M_E(V\vert_{[0,s_{j-1}]})\big]^T 
        \begin{bmatrix}
            \id & \\ & 0
        \end{bmatrix} \,
        \Phi_E(s,s_{j-1})M_E(V\vert_{[0,s_{j-1}]}) \,\D s \nonumber \\
        &= \int_0^{s_k} M_E(V\big\vert_{[0,s]})^T 
        \begin{bmatrix}
            \id & \\ & 0
        \end{bmatrix}
        M_E(V\big\vert_{[0,s]}) \, \D s \,. \label{Eq-GammaHatIntegral}
    \end{align}
    To verify that $\hat \Gamma_E \in Sym(\mathbb R^{2d})$ is positive-definite, pick any $w_0=(u_0,v_0)\in \mathbb R^{2d}$ and write
    \begin{equation*}
        w(s)=
        \begin{bmatrix}
        u(s) \\ v(s)    
        \end{bmatrix}
        = 
        M_E(V\vert_{[0,s]}) 
        \begin{bmatrix}
            u_0 \\ v_0
        \end{bmatrix}
        \hspace{0.4cm}\text{whenever $s\in[0,\mathcal R]\setminus \{s_j\}_{j=1}^k$}\,.
    \end{equation*}
    Equation \eqref{Eq-GammaHatIntegral} translates to 
    \begin{equation*}
        \langle w_0,\hat \Gamma_E\, w_0\rangle 
        = \int_0^{\mathcal R} \abs{u(s)}^2 \,\D s \geq 0
    \end{equation*}
    and $0\overset{!}{=} \langle w_0 , \hat \Gamma_E\, w_0\rangle$ means that $u\vert_{[0,s_1)}\equiv 0$.
    Since for $s\in [0,s_1)$
    \begin{equation*}
        \begin{bmatrix}
            \partial_s u \\ \partial_s v
        \end{bmatrix}
        = \begin{bmatrix}
            & \id \\ V_{cont}(s)-E
        \end{bmatrix}
        \begin{bmatrix}
            u(s) \\ v(s)
        \end{bmatrix} \, ,
    \end{equation*}
    $v\vert_{[0,s_1)}\equiv 0$ must vanish as well, which confirms $w_0 = (u(0),v(0))=0$. \\
    Since all crossing forms $\Gamma_E =\hat \Gamma_E\vert_{\ker[M_E-\id]\times \ker[M_E-\id]}$ are positive-definite, we get
    $\sgn\,\Gamma_E = \dim \ker[M_E(V)-\id]$ and therefore by Proposition \ref{Prop-MonodromyEigenspaces}
    \begin{align*}
        RS\big(E\in [E_0,0]\longmapsto M_E(V)\big)
        &= \sum_{E<0}\dim \ker[M_E(V)-\id] +
        \frac{1}{2}\dim \ker [M_{E=0}(V)-\id] \\
        &= \mu_\pm (V)\mp  \frac{1}{2}\dim \ker [M_{E=0}(V)-\id] \, .
    \end{align*}
\end{proof}

Proposition \ref{Prop-MonodromyPath} allows us to study the stability of $\mu_\pm$ under homotopies.\\
We say that an assignment 
\begin{equation*}
    t\in [0,1] \longmapsto 
    V[t]\Big\vert_{s\in[0,\mathcal R]} = 
    \sum_{j=1}^k \hat V_j(t)\, \delta(s-s_j(t))+ \sum_{j=1}^k V_j(t,s)\Chi_{[s_{j-1}(t),\,s_j(t)]}(s)
\end{equation*}
is a \textit{homotopy of Schrödinger potentials} if the discontinuity points 
$0\equiv s_0(t)<s_1(t)<...<s_{k-1}(t)<s_k(t)\equiv \mathcal R$ as well as the coefficients $\hat V_j(t)\in Sym(\mathbb R^{2d})$ are continuous functions of $t\in[0,1]$ and the $V_j(t,s)$ belong to $C^0([0,1]\times[0,\mathcal R],Sym(\mathbb R^{2d}))$.

\begin{corollary}[Stability of Schrödinger indices under homotopy]\label{Cor-Stability}
\hspace{0.5cm}\\[-0.5cm]
    \begin{enumerate}[label=(\roman*)]
        \item Let $V[t]$, $t\in[0,1]$, be a homotopy of Schrödinger potentials. \\ Then the Schrödinger indices $\mu_\pm$ satisfy
        \begin{align*}
            \mu_\pm(V[1])-\mu_\pm(V[0])&=  RS\Big(t\in [0,1]\longmapsto M_{E=0}(V[t])\Big)\\
            &\hspace{0.5cm}
            \pm \frac{1}{2}\Big[\dim\ker\hspace{-0.1cm} \big[M_{E=0}(V[1])-\id\big] - 
             \dim \ker\hspace{-0.1cm} \big[M_{E=0}(V[0])-\id\big]\Big]\,.
        \end{align*}
        \item For homotopies $V[t]$, $t\in[0,1]$, with constant 
        $\dim \ker [M_{E=0}(V[t])-\id]$,\\ 
        \begin{equation*}
            \mu_\pm(V[1])= \mu_\pm(V[0])\,.
        \end{equation*}
        \end{enumerate}
\end{corollary}
\begin{proof}
    (i) The continuous potentials $V_j\in C^0([0,1]\times [0,\mathcal R],Sym(\mathbb R^{2d}))$ give rise to matrices 
    $\Phi_j\in C^0(\mathbb R\times[0,1]\times [0,\mathcal R],Sp(\mathbb R^{2d}))$ that are differentiable in $s\in[0,\mathcal R]$ and solve
    \begin{equation*}
        \begin{cases}
            \partial_s\Phi_j(E,t,s)= J_0 
            \begin{bmatrix}
                V_j(t,s)-E & \\ &\hspace{-0.2cm} -\id
            \end{bmatrix}
            \Phi_j(E,t,s) \\[0.1cm]
            \Phi_j(E,t,0) \equiv \id \hspace{6cm}\,.
        \end{cases}
    \end{equation*}
    This allows us to consider the matrices
    \begin{equation*}
        \Phi_j(E,t):= \Phi_j(E,t,s_j(t))\cdot\Phi_j(E,t,s_{j-1}(t))^{-1}\,,
    \end{equation*}
    continuous in $(E,t)$, and to recover the transfer matrices
    \begin{equation*}
        M_E(V[t]) =
        \begin{bmatrix}
            \id & \\ \hat V_k(t) &\id
        \end{bmatrix}
        \Phi_k(E,t)
        \begin{bmatrix}
            \id & \\ \hat V_{k-1}(t) & \id
        \end{bmatrix}
        \Phi_{k-1}(E,t) 
        ....
        \begin{bmatrix}
            \id & \\ \hat V_1(t) & \id
        \end{bmatrix}
        \Phi_1(E,t)\,.
    \end{equation*}
    Since $M_E(V[t])\in Sp(\mathbb R^{2d})$ is continuous in $(E,t)$, Proposition \ref{Prop-MonodromyPath}, together with the homotopy and catenation properties of the Robbin-Salamon index \cite{RS-Maslov}, yields
    \begin{align*}
        &\mu_\pm(V[1])\mp \frac{1}{2}\dim \ker[M_{E=0}(V[1])-\id]\\
        &= RS \Big( E\in [E_0,0]\longmapsto M_E(V[1])\Big)\\
        &=\underbrace{RS\Big(M_{E_0}(V[t])\Big\vert_{1\overset{t}{\longrightarrow}0}\Big)}_{=0}
        + RS\Big(M_E(V[0])\Big\vert_{E_0 \overset{E}{\longrightarrow}0}\Big)
        + RS\Big( M_{0}(V[t])\Big\vert_{0\overset{t}{\longrightarrow}1} \Big)
        \\ 
        &= \mu_\pm(V[0])\mp \frac{1}{2}\dim\ker [M_{E=0}(V[0])]
        + RS\Big(t\in[0,1]\longmapsto M_{E=0}(V[t])\Big)\,.
    \end{align*}
   We have used that it is possible to find a uniform lower bound $E_0<-q(t)$ for the number $q(t)=q(V[t])$ from Section 
    \ref{Sec-AbstractSchroedinger}, so that in particular
    $\ker[M_{E_0}(V[t])-\id]=0$ for all $t\in[0,1]$. \\
    (ii) The condition
    \begin{equation*}
        \dim\ker \big[M_{E=0}(V[t])-\id\big]=\const
    \end{equation*}
    makes $t\in [0,1]\longmapsto M_{E=0}(V[t])\in Sp(\mathbb R^{2d})$ a constant stratum path, which by \cite{RS-Maslov} Theorem 2.3 has vanishing Robbin-Salamon index 
    \begin{equation*}
        RS \Big( t\in[0,1]\longmapsto M_{E=0}(V[t])\Big)=0 \,.
    \end{equation*}
\end{proof}
\begin{corollary}[Trace criterion]\label{Cor-TraceStability}
    Suppose $d=1$. Then if $\tr (M_{E=0}(V[t]))$ is constant and $M_{E=0}(V[t])\neq \pm \id$ for all $t\in[0,1]$, the Schrödinger indices 
     $\mu_\pm (V[1]^{\ast k})=\mu_\pm(V[0]^{\ast k})$
    agree for all iterations $k\in\mathbb N$.
\end{corollary}
\begin{proof}
    Let us write
    \begin{equation*}
        M(t):=M_{E=0}(V[t])=
        \begin{bmatrix}
         a(t)+d(t) & b(t)+c(t) \\ b(t)-c(t) & a(t)-d(t)    
        \end{bmatrix}
        \in Sp(\mathbb R^2)\,.
    \end{equation*}
    The condition $M(t)\neq \pm \id$ can be rephrased as $(a,c)\neq (\pm 1,0)$, so Lemma \ref{Lem-Roots} below implies that
    \begin{equation*}
        \dim \ker(M^k(t)-\id) = \#\{\text{$k^{th}$ roots of unity with real part $a(t)$}  \}
    \end{equation*}
    is a function of $a(t)=\frac{1}{2}\tr(M(t))$ only. With $a(t)$ being constant, Corollary \ref{Cor-Stability} (b) guarantees $\mu_\pm (V[t]^{\ast k})=\const$ for all $t\in[0,1]$. 
\end{proof}

\begin{remark}
    In the absence of a singular part, a homotopy in the $(E,s)$-plane identifies the Robbin-Salamon indices of $E\longmapsto M_E(V)$ and the time-parametrized path 
    \begin{equation*}
    s\in [0,\mathcal R]\longmapsto 
    \hspace{0cm}
     M_{E=0}\big( V\big\vert_{[0,s]}\big)= \Phi_0(s,s_j)\, \Phi_0(s_j,s_{j-1})\,...\, \Phi_0(s_1,s_0) 
    \hspace{0.3cm} \text{for $s\in [s_j,s_{j+1}]$}. 
     \end{equation*}
     In the presence of a singular potential, $s\longmapsto M_{E=0}(V\vert_{[0,s]})$ becomes discontinuous and no longer admits a well-defined Robbin-Salamon index.
\end{remark}

\section{Computing the Schrödinger index}\label{SuperSec-ComputingSchroedinger}
Building on the abstract formalism from Section \ref{SuperSec-IntroducingSchroedinger}, we compute the Schrödinger index for two basic cases:
\begin{enumerate}
    \item For box potentials 
    \begin{equation}\label{Eq-CartoonBox}
        V= 
        \begin{tikzpicture}[baseline=(current bounding box.center),scale=0.9]
            \draw[densely dotted] (-0.5,0)--(3.5,0);
            \draw[line width=1pt, blue] (0,0)--(0,-1)--(1,-1)--(1,0)--(3,0);
        \end{tikzpicture}
    \end{equation}
     \item For weighted sums of delta peaks
      \begin{equation}\label{Eq-CartoonSingular}
        V= 
        \begin{tikzpicture}[baseline=(current bounding box.center),scale=0.8]
            \draw[densely dotted] (-0.5,0)--(4,0);
            \draw[line width=1pt, blue] (0,0)--(3.5,0);
            \draw[line width=1pt, blue,->](1,0)--(1,-1.5);
            \draw[line width=1pt, blue,->](2.5,0)--(2.5,-1.5);
        \end{tikzpicture}
        \end{equation}
\end{enumerate}
As suggested by Section \ref{Sec-AbstractTransfer}, the Schrödinger index is obtained from the energy-parametrized path of monodromy matrices $M_E$. Iterations of the potentials, 
\begin{equation*}
    \begin{tikzpicture}
        \begin{scope}[scale=0.7]
        \foreach \x in {0,1,2,3}{
        \begin{scope}[xshift={3*\x cm}]
            \draw[line width=1pt, blue] (0,0)--(0,-1)--(1,-1)--(1,0)--(3,0);
        \end{scope}
        }
         \end{scope}
         \begin{scope}[yshift=-1.5cm]
             \begin{scope}[scale=0.7,blue,line width=1pt]
                 \draw (0,0)--(12,0);
                 \foreach \x in {0,1,2,3}{
                 \draw[->,xshift={3*\x cm}] (0.5,0)--(0.5,-1.5);
                 }
             \end{scope}
         \end{scope}
    \end{tikzpicture}\hspace{0.5cm}\,,
\end{equation*}
correspond to powers of $M_E$. This allows us to infer the Schrödinger index of \textit{all higher iterations} from the basic building blocks \eqref{Eq-CartoonBox},  \eqref{Eq-CartoonSingular}.

\subsection{Conjugacy classes in \texorpdfstring{$SL(2,\mathbb R)$}{SL(2,R)} and Lorentz geometry}\label{Sec-SL}

In the one-dimensional case $d=1$, $V(s)\in \mathbb R$, $M_E(V)\in Sp(\mathbb R^2)$, index contributions $\ker(M_E(V)^k-\id)$ are controlled by the position of $\tr(M_E)$ relative to the $k^{th}$ roots of unity: \\
The identity $\Phi^T J_0 \Phi = \det (\Phi) J_0$, valid for any $\Phi \in \mathbb R^{2\times 2}$, reveals that $Sp(\mathbb R^{2})=SL(2,\mathbb R)$. In terms of the Pauli matrices
\begin{equation*}
\sigma_1= \begin{bmatrix} & 1 \\ 1 & \end{bmatrix} \hspace{0.5cm}
i\sigma_2 = \begin{bmatrix} & 1 \\ -1 & \end{bmatrix} \hspace{0.5cm}
\sigma_3= \begin{bmatrix} 1 & \\ & -1  \end{bmatrix}  \,,
\end{equation*}
one can express any real $2\times 2$-matrix $M$ as
\begin{equation*}
 M= \begin{bmatrix} a +d & b+c \\ b-c & a-d \end{bmatrix}
= a\, \id + b\,\sigma_1 + c\,i\sigma_2+ d \,\sigma_3
 \end{equation*}
and $M\in SL(2,\mathbb R)$ translates to the condition
\begin{equation*} 1 \overset{!}{=} \det (M) = a^2 + c^2 - [\,b^2+d^2\,] \,.\end{equation*}
Denote by $\mathcal P = \mathbb R \sigma_1 \oplus \mathbb R \,i\sigma_2 \oplus \mathbb R \sigma_3 = \{\tr(M)=0 \}$ the hyperplane inside $\mathbb R^{2\times 2}$ spanned by $\sigma_1$, $i\sigma_2$ and $\sigma_3$ and write $p: \mathbb R \,\id \oplus \mathcal P \rightarrow \mathcal P$ for the projection onto $\mathcal P$. The quantity 
\begin{equation*} c^2 - [\, b^2+ d^2 \,] = 1- a^2\end{equation*}
is invariant under conjugation $M \longmapsto A M A^{-1}$ by any $A \in GL(2,\mathbb R)$.
Thus, we can regard $\mathcal P= \mathbb R^{1,2}$ as Minkowski space with timelike direction $i\sigma_2$ and spacelike directions $\sigma_1$, $\sigma_3$, so that any conjugation $M \longmapsto A M A^{-1}$ acts in a fibre-respecting way as
\begin{align*}  
(\id ,\Lambda) : \mathbb R \oplus \mathbb R^{1,2} \longrightarrow \mathbb R \oplus \mathbb R^{1,2} \hspace{1cm}
\Big( a , \begin{bmatrix} c \vspace{-0.1cm}\\ b \vspace{-0.13cm} \\d \vspace{-0.05cm} \end{bmatrix} \Big) \longmapsto 
\Big( a ,  \Lambda \begin{bmatrix} c \vspace{-0.1cm}\\ b \vspace{-0.13cm} \\d \vspace{-0.05cm} \end{bmatrix} \Big) 
\end{align*}
with $\Lambda$ a Lorentz transformation on $\mathcal P$. For example, we can easily generate Lorentz boosts
\begin{equation*} e^{\frac{\eta}{2}\sigma_3} [c\, i\sigma_2+b\,\sigma_1] e^{-\frac{\eta}{2}\sigma_3} = (i\sigma_2, \sigma_1) \cdot \begin{bmatrix}\cosh(\eta) & \sinh(\eta) \\ \sinh(\eta) & \cosh(\eta) \end{bmatrix} \begin{bmatrix} c \\ b \end{bmatrix} \end{equation*}
and rotations
\begin{equation*} e^{\frac{\theta}{2} i\sigma_2} [b \,\sigma_1 + d \, \sigma_3] e^{-\frac{\theta}{2} i\sigma_2} =
(\sigma_1,\sigma_3) \cdot \begin{bmatrix}\cos \theta & - \sin \theta \\ \sin \theta & \cos \theta \end{bmatrix}
\begin{bmatrix} b \\ d \end{bmatrix}\,.
 \end{equation*}
 Since boosts and rotations generate the identity component of the Lorentz group, every element can be obtained from a conjugation $M\longmapsto A M A^{-1}$. \\[0.3cm]
The conjugacy class of $M= a\, \id + b \, \sigma_1 + c \, i\sigma_2 +d \,\sigma_3 \in SL(2,\mathbb R)$ and thus
$\dim\ker(M^k-\id)$ for given $k\geq 1$ is determined by the values of $a= \frac{1}{2}\tr(M)$ and~$c$: 

\begin{itemize}[itemsep=0.1cm]
\item \underline{Case $\abs{a}>1$} ($M$ hyperbolic) \\[0.1cm]
$c^2-[b^2+d^2]=1-a^2<0$ means that $p(M)= c \, i\sigma_2  + b \,\sigma_1 + d \,\sigma_3$ is spacelike,\\ so, by a rotation and a boost, $M$ is conjugate to 
\begin{equation*} a \, \id + \sqrt{a^2-1} \,\sigma_3
= \begin{bmatrix} a +\sqrt{a^2-1} & \\ & a- \sqrt{a^2-1} \end{bmatrix}\,.  \end{equation*}
Note that $(a+\sqrt{a^2-1})(a-\sqrt{a^2-1})=1$ and $(a+\sqrt{a^2-1})-(a-\sqrt{a^2-1})= 2 \,\sqrt{a^2-1}>0$, so neither of the eigenvalues $\lambda_\pm = a \pm \sqrt{a^2-1}$ is equal to $1$ or $-1$. In particular, $\ker(M^k-\id)=0$ for all $k\geq 1$.
\item \underline{Case $a=\pm 1$} ($M$ marginal)\\[0.1cm]
$c^2-[b^2+d^2]=1-a^2=0$ means that $p(M)= c \,i \sigma_2 + b \, \sigma_1 +d \sigma_3$ is lightlike,\\
so, by a rotation around the $i\sigma_2$-axis, $M$ is conjugate to
\begin{equation*} \pm \id + c\, i\sigma_2 +c\, \sigma_1 = \begin{bmatrix} \pm 1 & 2c \\ & \pm 1 \end{bmatrix}\,. \end{equation*}
For $a=+1$ we have
\begin{equation*}
\dim \ker (M^k-\id)= \begin{cases} 1 & \text{if $c\neq 0$} \\ 2 &\text{if $c=0$} \end{cases}
 \end{equation*}
whereas for $a=-1$ we get
\begin{equation*}
\dim \ker (M^k-\id)= \begin{cases} 0 & \text{if $k$ is odd} \\ 1 & \text{if $k$ is even and $c\neq 0$} \\ 2 & \text{if $k$ is even and $c=0$} \,. \end{cases}
\end{equation*}
\item \underline{Case $\abs{a}<1$} ($M$ elliptic) \\[0.1cm]
$c^2-[b^2+d^2]=1-a^2>0$ means that $p(M)= c\, i\sigma_2 + b\, \sigma_1 + d\,\sigma_3$ is timelike, \\
so, by a rotation and a boost, $M$ is conjugate to 
\begin{equation*} 
a \,\id + \sgn(c) \sqrt{1-a^2}\,i\sigma_2 = \begin{bmatrix} \cos \theta & \sin \theta \\ -\sin \theta & \cos \theta \end{bmatrix} = e^{\theta\,i\sigma_2}
\end{equation*}
with $\theta \in (-\pi,0) \sqcup (0,\pi)$ depending on whether $p(M)$ lies in the past or future lightcone.
We conclude that 
\begin{equation*} 
\dim \ker(M^k-\id)= \begin{cases} 2 & \text{if $(e^{i\theta})^k=1$} \\ 0 & \text{otherwise} \,.\end{cases}
\end{equation*}
\end{itemize}

\begin{figure}[htb]
    \centering
    \includegraphics{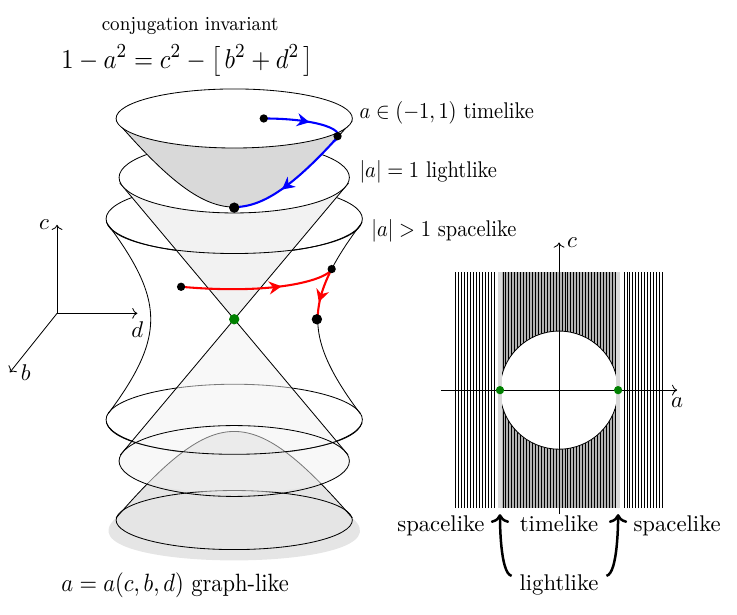}
    \caption{One can represent $SL(2,\mathbb R)$ as two copies of Minkowski space $\{(c,b,d)\}$ glued along the timelike shells $a=0$, and identify
    $S^1 \times \mathbb R^2 \overset{\sim}{\longrightarrow}SL(2,\mathbb R)$ 
     as the graph of $ (\theta,b,d)\longmapsto (a,c)=\sqrt{1+b^2+d^2}\cdot (\cos\theta,\sin\theta)$. Over each of the two copies, $a$ is a proxy for the Minkowski norm and matrix conjugation $M\longmapsto AMA^{-1}$ acts by Lorentz transformations on its level sets, so $M$ can be transformed into standard forms for the timelike, lightlike and spacelike sectors.}
    \label{fig:minkowski}
\end{figure}

\begin{figure}[htb]
    \centering
    \includegraphics{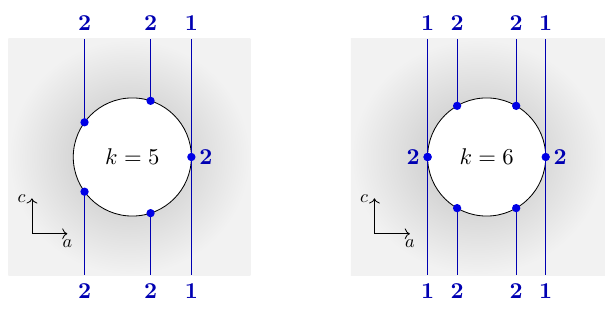}
    \caption{For any $M= a\id + b\,\sigma_1 + c\,i\sigma_2+ d\,\sigma_3 \in SL(2,\mathbb R)$ one has $a^2+c^2\geq 1$. Moreover, $\dim \ker[M^k-\id]=\#\{ \text{$k^{th}$ roots of unity with real part $=a$}\}$ provided that $(a,c)\neq(\pm 1,0)$.}
    \label{fig:roots}
\end{figure}

The set $\{z\in\mathbb C \, \vert\, z^k=1 \}$ of $k^{th}$ roots of unity is invariant under complex conjugation $z\mapsto \bar z$. Hence,
as in Figure \ref{fig:roots}, our discussion is summarized by the following mnemonic:

\begin{lemma}[Mnemonic for the degeneracy of iterated $SL(2,\mathbb R)$-matrices] \label{Lem-Roots}\phantom{a}\\
For $k\geq 1$ and $M=a\,\id + b\sigma_1 +c\,i\sigma_2+ d\,\sigma_3\neq \pm \id \in SL(2,\mathbb R)$,
\begin{equation*}\hspace{2cm}\dim \ker(M^k-\id) = \# \{ z\in \mathbb C \,\vert\, z^k=1 ,\hspace{0.1cm} \RE(z)=a \} \,.\hspace{2cm}\qed \end{equation*} 
\end{lemma}

\FloatBarrier

\subsection{Schrödinger index of symmetric box potentials}\label{Sec-BoxSym}
As a computationally accessible model, we study one-dimensional, piecewise constant potentials $V(s)\in \mathbb R$, arising as concatenations 
 \begin{equation*}
     V_1 = -\nu^2 \cdot \Chi_{(0,\tau)} \,\ast\, 0\cdot \Chi_{(0,R)} = 
     \hspace{0.2cm}
     \begin{tikzpicture}[baseline=(current bounding box.center)]
         \draw (0,0)node[left,scale=0.9,xscale=0.9]{$0$}--(0,-0.7)node[left,scale=0.9,xscale=0.9,yshift=0.05cm]{$-\nu^2$}--(0.5,-0.7)--(0.5,0)--(1.8,0);
         \draw[->] (2,-1.2)--++(-2.4,0)node[below,scale=0.9,xshift=0.1cm]{$s$};
         \draw[<->] (0,0.3)--node[above,scale=0.9]{$\tau$} ++(0.5,0);
         \draw[<->] (0.5,0.3)--node[above,scale=0.9]{$R$} ++(1.3,0);
     \end{tikzpicture}
     \hspace{0.5cm}.
 \end{equation*}
 For iterations $V_k=V_1^{\ast k}$, this setup is similar to the \textit{Kronig-Penney model} from condensed matter physics \cite{Kronig-Penney}, describing energy states of electrons in atomic lattices. Using Section \ref{Sec-SL}, we compute the index for all higher iterations $V_k$ from the transfer matrix of the first iteration $M_E(V_1)$.
 Over segments of constant $V$, we distinguish two cases:\\[0.2cm]
\underline{Case $E<V$}
\begin{align}
    \begin{bmatrix}
        & 1 \\ V-E &
    \end{bmatrix}
    &= \sqrt{V-E} \begin{bmatrix}
        \frac{1}{(V-E)^{1/4}} & \\ & \hspace{-0.2cm}(V-E)^{1/4}
    \end{bmatrix} 
    \begin{bmatrix}
        & 1 \\ 1 &
    \end{bmatrix}
    \begin{bmatrix}
        (V-E)^{1/4} & \\ &\hspace{-0.2cm}\frac{1}{(V-E)^{1/4}}
    \end{bmatrix} \nonumber
    \\[0.3cm] &= \sqrt{V-E}\; e^{-\frac{1}{2}\log \sqrt{V-E}\, \sigma_3} \;\sigma_1\; e^{\frac{1}{2} \log \sqrt{V-E}\, \sigma_3} \label{Eq-VEminus}
\end{align}
\underline{Case $E>V$}
\begin{align}
    \begin{bmatrix}
        & 1 \\ V-E &
    \end{bmatrix}
    &= \sqrt{E-V} \begin{bmatrix}
        \frac{1}{(E-V)^{1/4}} & \\ & \hspace{-0.2cm}(E-V)^{1/4}
    \end{bmatrix} 
    \begin{bmatrix}
        & 1 \\ -1 &
    \end{bmatrix}
    \begin{bmatrix}
        (E-V)^{1/4} & \\ &\hspace{-0.2cm}\frac{1}{(E-V)^{1/4}}
    \end{bmatrix}\nonumber
    \\[0.3cm] &= \sqrt{E-V}\; e^{-\frac{1}{2}\log \sqrt{E-V}\, \sigma_3} \;i\sigma_2\; e^{\frac{1}{2} \log \sqrt{E-V}\, \sigma_3} \label{Eq-VEplus}
\end{align}
For energies $E=-\nu^2\alpha^2$ with $\alpha\in(0,1)$ we abbreviate $\beta=\sqrt{1-\alpha^2}$ and apply an energy-dependent conjugation to express the transfer matrix of $V_1$ as
\begin{align*}
    \widetilde M_E (V_1) \;&=\; e^{\frac{1}{2}\log (\nu \beta) \sigma_3} \,M_E(V_1) \,\,e^{-\frac{1}{2}\log (\nu \beta) \sigma_3} \\[0.15cm]
    &=\; e^{\nu \tau\cdot \beta \,i\sigma_2} \;e^{\frac{1}{2}\log(\frac{\beta}{\alpha})\sigma_3}\; e^{\nu R\cdot \alpha \, \sigma_1}\;e^{-\frac{1}{2}\log(\frac{\beta}{\alpha})\sigma_3}\,.
\end{align*}
The $(a,c)$-coefficients of $\widetilde M_{E=-\nu^2\alpha^2\,}(V_0)= a\,\id+b\, \sigma_1+ c\,i\sigma_2 + d\, \sigma_3$ are \vspace{0.1cm}
\begin{equation}
     \begin{bmatrix}
        a \\ c
    \end{bmatrix}
    = \begin{bmatrix}
        \cos (\phi\beta) &\hspace{-0.2cm} -\sin(\phi\beta) \\
        \sin(\phi\beta) & \cos(\phi\beta)
    \end{bmatrix} 
    \begin{bmatrix}
        \cosh(N\alpha) \\[0.1cm]
        \frac{\beta^2-\alpha^2}{2\alpha \beta} \,\sinh(N\alpha)
     \end{bmatrix} \hspace{0.5cm} \text{with $\phi=\nu \tau$ and $N=\nu R$}\,.
\end{equation}

\begin{figure}[h]
    \centering
    \includegraphics{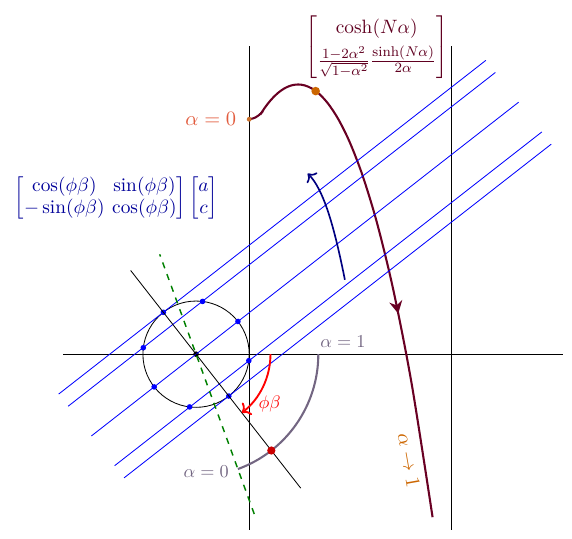}
    \caption{The iterated index arises from collisions between a point travelling along $P(\alpha)$ and the respective system of rotating lines. The measurements of the box are encoded in the starting angle $\phi$ which determines how many times the rotating lines sweep over $P(\alpha)$. Contributions to $\mu(V^{\ast k})$ come in packages of $k$ lines, which reflects the 'band structure' of the Kronig-Penney model.}
    \label{fig:sweepingcartoon}
\end{figure}

Now consider the $k$-fold concatenation 
\begin{equation*}
    V_k =
    \left[
    \begin{tikzpicture}[baseline=(current bounding box.center)]
    \draw (0,0) node{};
        \draw (0,0)--(0,-0.5)--(0.4,-0.5)--(0.4,0)--(1.5,0);
    \end{tikzpicture}
    \right]^{\ast\, k}
    = \begin{tikzpicture}[baseline=(current bounding box.center)]
     \draw (-0.1,0.1) node{};
    \foreach \s in {0,1.5,4.5}{
        \begin{scope}[xshift=\s cm]
            \draw (0,0)--(0,-0.5)--(0.4,-0.5)--(0.4,0)--(1.5,0);
        \end{scope}
        }
        \draw (3,0) node[right]{.........};
    \end{tikzpicture}
\end{equation*}
of the basic potential $V_1$. Its transfer matrix is the $k$-fold power $M_E(V_k)= M_E(V_1)^k$ of the basic transfer matrix. By Proposition \ref{Prop-MonodromyEigenspaces},
\begin{equation}
    \mu_-(V_k)= \sum_{E<0} \dim \ker \big[M_E(V_1)^k-\id \big] = \sum_{\alpha\in (0,1)} \dim \ker \big[\widetilde M_{E=-\nu^2\alpha^2}(V_1)^k -\id \big]
    \label{Eq-FormulaIteratedIndex}
\end{equation}
where for the second  equality we used that 
\begin{equation*}
    a(\alpha=1) = \lim_{\alpha\rightarrow 1} \Big[ \cos(\phi\beta)\cosh(N\alpha) - \frac{\sin(\phi\beta)}{\beta}\frac{\sinh(N\alpha)}{2\alpha} [1-2\alpha^2]\, \Big]
    = \cosh(N)+\frac{\phi}{2}\sinh(N) 
    \gg 1
\end{equation*}
and therefore $\ker[M_{E=-\nu^2}(V_1)^k-\id]=0$. By Lemma \ref{Lem-Roots}, $\dim \ker[M^k-\id]$ is the number of $k^{th}$ roots $z_l=e^{\frac{2\pi i}{k}l}$ with real part $\RE(z_l)=a(M)=\frac{1}{2}\tr(M)$. 
Hence, as in Figure \ref{fig:sweepingcartoon}, the index \eqref{Eq-FormulaIteratedIndex} counts collisions between a particle travelling along 
\begin{equation*}
    P: \alpha\in (0,1)\longmapsto 
    \begin{bmatrix}
        \cosh(N\alpha) \\ 
        \frac{1-2\alpha^2}{\sqrt{1-\alpha^2}} \frac{\sinh(N\alpha)}{2\alpha}
    \end{bmatrix}
\end{equation*}
and the rotating system of lines 
\begin{equation*}
    \mathcal L_l = 
    \begin{bmatrix}
        \cos(\phi\beta) & \sin(\phi \beta) \\
        -\sin(\phi \beta) & \cos(\phi\beta)
    \end{bmatrix}
    \begin{bmatrix}
        \RE(e^{\frac{2\pi i}{k}l}) \\
        \mathbb R
    \end{bmatrix}
    \hspace{0.5cm} l=1,..,k \,.
\end{equation*}

In Appendix \ref{App-SweepingEstimates}, we verify that, for sufficiently large $N$, the system of rotating lines $\mathcal L_l$ sweeps monotonically across $P$. 
Thus, whenever $\phi \beta =\phi\,\sqrt{1-\alpha^2}$ covers a full angle of 
$\pi$, every root of unity contributes to the index exactly one collision with the particle $P(\alpha)$. Near $\alpha=0$, part of the roots can miss $P(\alpha)$. 
To quantify this effect, denote by
\begin{equation*}
    a_{crit}= \cos(\phi)-\frac{N}{2}\sin(\phi)
\end{equation*}
the projection of $P(0)= (1,N/2)$ onto the rotated $a$-axis 
\begin{equation*}
    \begin{bmatrix}
        \cos(\phi) &\sin(\phi) \\
        -\sin(\phi) & \cos(\phi)
    \end{bmatrix}
    \begin{bmatrix}
        a \\ 0
    \end{bmatrix}
    = a \cdot 
    \begin{bmatrix}
        \cos(\phi) \\
        -\sin(\phi)
    \end{bmatrix}\,.
\end{equation*}
By conjugation invariance of $a=\frac{1}{2}\tr(M)$ and continuity of the transfer matrix $E\mapsto M_E$, 
\begin{align}\label{Eq-a-crit-Interpretation}
    a_{crit} = \lim_{\alpha\rightarrow 0}\,
    \begin{bmatrix}
        cos(\phi\beta) & \hspace{-0.1cm}-\sin(\phi \beta)
    \end{bmatrix}\cdot P(\alpha) 
    &= \lim_{E\rightarrow 0} {\textstyle\frac{1}{2}} \tr\, \widetilde M_E(V_1) \\[0.1cm]
    &={\textstyle\frac{1}{2}}\tr\, M_{E=0}(V_1)=a(M_{E=0}(V_1))\,.\nonumber
\end{align}
Partition the $k^{th}$ roots of unity into those with real part greater and real part less than $a=a_{crit}$. Denote the respective counts by
\begin{align*}
    \mathcal N_{k,-}^\pm(a) 
    &= \#\big\{ \text{ $k^{th}$ roots of unity $z_l =e^{\frac{2\pi i}{k}l},\, l=1,..,k$}
    \,\big\vert \, \pm \big[\RE (z_l)-a\big]>0\big\}\,, \\
    \mathcal N_{k,+}^\pm(a)
    &= \# \big\{ \text{$k^{th}$ roots of unity $z_l =e^{\frac{2\pi i}{k}l},\, l=1,..,k$}
    \,\big\vert \, \pm \big[\RE (z_l)-a\big]\geq 0 \big\} \,.
\end{align*}
Abbreviate $[\phi]=(-1)^{\floor{\phi/\pi}}$.
Depending on whether the starting angle $\phi$ ends in the upper or lower hemisphere, counting all collisions between the rotating system of $k^{th}$ roots and the particle $P(\alpha)$ results in a Schrödinger index
\begin{equation}
    \mu_\pm \left( \left[
    \begin{tikzpicture}[baseline=(current bounding box.center)]
        \draw (0,0)--(0,-0.4)--node[below,scale=0.6,yshift=0.05cm]{$-\nu^2$}(0.3,-0.4)--(0.3,0)--node[above,scale=0.6]{$R$}(1,0);
        \draw (0.15,0) node[above,scale=0.6]{$\tau$};
    \end{tikzpicture}
    \right]^{\ast k}\right)
    =
    k\cdot \floor{\frac{\phi}{\pi}} +\mathcal N^{[\phi]}_{k,\pm}(a_{crit}) 
    \label{Eq-FormulaBoxIndex}
\end{equation}
for the $k$-fold iteration of a box potential with $\phi =\nu \tau$ and sufficiently large $N=\nu R$.

\begin{remark}
Bott \cite{Bott} gives an iteration formula for the Morse index of closed geodesics on a Riemannian manifold: To a geodesic $\gamma$, one assigns a function $\Lambda_\gamma:S^1\rightarrow \mathbb Z$ so that
\begin{equation*}
    \Morse (\gamma^k)=\sum_{\omega^k=1} \Lambda_\gamma(\omega) 
\end{equation*}
is a sum over the $k^{th}$ roots of unity. The function $\Lambda_\gamma$ can only jump at elliptic eigenvalues of the monodromy matrix, and by the dimension of the respective eigenspace, so it is determined up to a constant shift. 
For geodesics one uses the Schrödinger potential $V=-\langle R(\cdot,\dot\gamma)\dot\gamma,\cdot\rangle$ where $R$ denotes the Riemann tensor along $\gamma$. For box potentials $V$, \eqref{Eq-FormulaBoxIndex} reveals an analogous behavior with $\Lambda_\gamma(z)=\floor{\phi/\pi}+ \Chi_{[\phi]\cdot(\RE(z)-a_{crit})>0}$. Indeed, for an elliptic monodromy matrix $M_{E=0}(V)$ with eigenvalues $z_\pm=e^{\pm i\theta}$, \eqref{Eq-a-crit-Interpretation} confirms $\RE (z_\pm)=a_{crit}$. 
\end{remark}

\subsection{Bounding the Morse index by box potentials}\label{Sec-BoxBoundsMorse}
Consider the billiard approximation scheme from Section \ref{Sec-CanLift} and focus on the regime of small $\zeta>0$ and $\delta=\zeta^2$. For a 2-bounce orbit, say along the $x$-axis as in Figure \ref{fig:Table2Bounce}, we estimate the Morse index of the canonical lift $Q_\zeta$ and its $k$-fold iterates $Q_\zeta^k$: Denote by $T=T_\zeta$ the transition time for $Q_\zeta$ to travel from $\min x(t)$ to $\max x(t)$, so that the minimal period of $Q_\zeta$ is $2T$. Reparametrizing $q_\zeta(s)=Q_\zeta(Ts)$, we express the Morse index as 
\begin{equation*}
    Morse(Q_\zeta^k) = \mu_- \left(-T^2 \,\Hess[f_\zeta(\widetilde U)]_{q_\zeta(\cdot) }: \mathbb R/2k\mathbb Z\longrightarrow Sym(\mathbb R^2)\right)\,.
\end{equation*}
In the tubular neighborhood $\mathcal U$ of $\partial \Omega$, Lemma \ref{Lem-ShapeFunction} yields the Hessian 
\begin{align*}
    \Hess[f_\zeta(\widetilde U)] 
    &= f_\zeta''(\widetilde U) \ket{\nabla \widetilde U}\bra{\nabla \widetilde U} + f_\zeta'(\widetilde U)\, \Hess[\widetilde U] \\[0.1cm]
    &= f_\zeta''(\widetilde U)\ket{J_0\dot \rho(l)}\bra{J_0 \dot \rho(l)}
    + \frac{\kappa}{1-\kappa h} f_\zeta'(\widetilde U) \ket{\dot\rho (l)}\bra{\dot \rho(l)} \,.
\end{align*}
Evaluated along the canonical lift $Q_\zeta$ of a 2-bounce orbit, this simplifies to 
\begin{equation*}
    -T^2 \,\Hess[f_\zeta(\widetilde U)]_{q(\cdot)} =
    \begin{bmatrix}
        -T^2 f_\zeta''(\widetilde U)_{q(\cdot)} & \\ & -\frac{\kappa T}{1-\kappa h}\cdot T \, f_\zeta'(\widetilde U)_{q(\cdot)}
    \end{bmatrix}
\end{equation*}
because $J_0\dot\rho(l)$ and $\dot \rho(l)$ point in $x$- and $y$-direction, respectively. Thus, the Morse index 
\begin{align}
    &Morse(Q_\zeta^k)= \mu_-\left( -T^2\,f_\zeta''(\widetilde U)_{q(\cdot)}:[0,2k]\rightarrow\mathbb R\,\right) \nonumber\\[0.1cm]
    & \hspace{3.5cm}+\hspace{0.2cm}\mu_-\left( -\,\frac{\kappa T}{1-\kappa h}\,T\,f_\zeta'(\widetilde U)_{q(\cdot)}:[0,2k]\rightarrow\mathbb R\,\right)
    \label{Eq-2BounceMorseSplits}
\end{align}
splits into a 'dominant' and 'subdominant' contribution, treated in Examples \ref{Example-Dom} and \ref{Example-Sub}. These illustrate different scaling regimes for the parameters $\nu, \tau$ from Section \ref{Sec-BoxSym}.

\begin{example}[Dominant contribution]\label{Example-Dom}
    In the first term of \eqref{Eq-2BounceMorseSplits},
    \begin{equation*}
        T^2 \,f_\zeta''(x_\zeta(T\cdot)) = \left[\frac{T}{\zeta}\right]^2 F_\delta''\Big(\bar x_{\delta}\Big(\frac{T}{\zeta}\cdot\Big)\Big)
    \end{equation*}
    is a rescaling of $F_\delta''(\bar x_\delta(...))$. Section \ref{Sec-FDelta} yields envelopes 
     \newcommand{\Drawbox}[3]{
   \begin{tikzpicture}[baseline=(current bounding box.center)]
    \draw[blue,thick] (-0.5,0)--(#3,0)--(#3,-0.6)--(1.5,-0.6)--(1.5,0);
    \draw[->, shorten >=0.05cm] (1.65,0)--node[right,scale=0.8]{$\nu^2$}++(0,-0.6);
    \draw[<->,shorten >=0.05cm] (-0.5,0.15)--node[above,scale=0.8]{$#2$}(#3,0.15);
    \draw[<->] (#3,0.15)--node[above,scale=0.8]{$#1$}(1.5,0.15);
    \end{tikzpicture}
    }
    \begin{equation*}
   \left[V=\hspace{0.1cm}\Drawbox{\tau}{1-\tau}{0.8}\right]^{\ast 2k}
   \leq - T^2 \, f_\zeta''(x_\zeta(T\bullet))  \leq
   \left[V_0=\hspace{0.1cm}\Drawbox{\tau_0}{1-\tau_0}{1.1}\right]^{\ast 2k}    
    \end{equation*}
    with
    \begin{equation*}
         \nu=\frac{T}{\zeta}, \hspace{0.4cm} 
         \tau = \frac{\zeta}{T}\left[\pi +\frac{2\delta}{\sqrt{E}}\right]
        = \frac{\zeta}{T}\left[\pi +\frac{2T^2}{\sqrt{E}}\left[\frac{\zeta}{T}\right]^2\right]  \hspace{0.4cm}
         \text{and}\hspace{0.2cm}
          \tau_0 = \frac{\zeta}{T}\frac{\pi}{2}\,.
    \end{equation*}
   In the notation from Section \ref{Sec-BoxSym}, the inter-box spacings of these envelopes are $R=1-(\tau \;\text{or}\;\tau_0)\longrightarrow 1$. Crucially,
    \begin{equation*}
        \phi = \nu\tau = \pi + \frac{2T^2}{\sqrt{E}}\left[\frac{\zeta}{T}\right]^2
    \end{equation*}
    is slightly above the threshold value $\pi$, so there will be at least $2k$ collisions of $P(\alpha)$ with the system of rotating lines $\mathcal L_l$, one for each root of unity. To estimate how many of these lines encounter an extra collision as $\phi \beta$ goes from $\phi$ to $\pi$, we compute 
    \begin{align*}
        a_{crit}= \cos(\phi)-\frac{N}{2}\sin(\phi)
       = -1+\frac{T^2}{\sqrt{E}}\frac{\zeta}{T} + O\left(\left[\frac{\zeta}{T}\right]^2\right)\,.
    \end{align*}
   Passing to sufficiently small $\zeta$ ensures $a_{crit}\leq -1 +\epsilon$, 
   and for small enough $\epsilon \in(0,1)$,
    \begin{align}
        \mu_{+}\Big(-T^2f_\zeta''(\widetilde U)_{q(\cdot)}\big\vert_{[0,2k]}\Big)
        &\leq \mu_{+}\left(V^{\ast 2k}\right) \nonumber \\[0.1cm]
        &\leq 2k + \# \{\,\text{$2k^{th}$ roots with real part $\leq -1 +\epsilon$}\,\} \nonumber \\[0.1cm] 
        &= 2k + 2 \floor{k \,\frac{\arccos(1-\epsilon)}{\pi}} +1 \,.
        \label{Eq-MuUpper}
    \end{align}
     Crucially $\delta=\zeta^2$ is chosen to decay in the limit $\zeta\rightarrow 0$. A fixed $\delta>0$ would have enforced
    $a_{crit}\rightarrow +\infty$, resulting in a weaker bound 
    $\mu_{+}\left(-T^2 f_\zeta''(\widetilde U)_{q(\cdot)}\right)\, \leq 4k$.
     \begin{figure}[htb]
        \centering
        \includegraphics{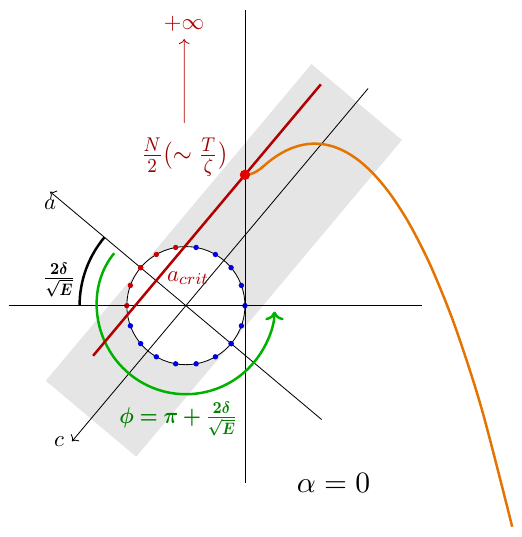}
        \caption{
        For $\phi=\pi +\frac{2\delta}{\sqrt{E}}$ slightly above the threshold value $\pi$, $\delta\rightarrow 0$ is in a competition with $N\sim \frac{T}{\zeta}\rightarrow +\infty$ to keep $a_{crit}$ below~$1$.
        }
        \label{fig:competition}
    \end{figure}
    The lower bound is easier to achieve because
        $\phi = \nu \tau_0 = \frac{\pi}{2} \in(0,\pi)$
        guarantees
    \begin{equation}\label{Eq-MuLower}
        \mu_-\Big(-T^2 f_\zeta''(\widetilde U)_{q(\cdot)}\Big\vert_{[0,2k]}\Big) \geq
        \mu_-\left(V_0^{\ast 2k}\right) \geq 2k \,.
    \end{equation}
    With \eqref{Eq-MuUpper} and \eqref{Eq-MuLower}, we obtain the asymptotics of the mean index for $\zeta\rightarrow 0$, by first taking $k\rightarrow\infty$ and then $\epsilon\rightarrow0$:
    By
    \begin{equation*}
        2k \leq \mu_-\left(-T^2 f_\zeta''(\tilde U)_{q(\cdot)}\Big\vert_{[0,2k]}\right)
        \leq 2k + 2 \floor{k\,\frac{\arccos(1-\epsilon)}{\pi}} +1\,,
    \end{equation*}
    the mean index
    \begin{equation*}
        \bar \mu_{dom} = \lim_{k\rightarrow \infty}\frac{1}{k}\,\mu_-\left(-T^2 f_\zeta''(\tilde U)_{q(\cdot)}\Big\vert_{[0,2k]}\right) 
        =\lim_{k\rightarrow \infty} \frac{1}{k}\,\mu_{+}\left(-T^2 f_\zeta''(\tilde U)_{q(\cdot)}\Big\vert_{[0,2k]}\right)
    \end{equation*}
    satisfies 
    \begin{equation*}
        2\leq \bar \mu_{dom} \leq 2 + 2\,\frac{\arccos(1-\epsilon)}{\pi}
    \end{equation*}
    and therefore $\lim_{\zeta\rightarrow 0}\,\bar\mu_{dom} =2$.
\end{example}
\FloatBarrier

\begin{example}[Subdominant contribution]\label{Example-Sub}
The second contribution in \eqref{Eq-2BounceMorseSplits} exhibids a scaling behavior
\begin{equation*}
     T f_\zeta'(\widetilde U)_{q(\cdot)} 
    = \frac{T}{\zeta} F_\delta'\left(\bar x_\delta \left(\frac{T}{\zeta}\bullet \right)\right) \,.
\end{equation*}
Denote by $L$ the endpoint distance and by $\bar \kappa$ the maximum of the endpoint curvatures for the given 2-bounce orbit. 
For an outer box envelope with 
\begin{equation*}
    \nu^2 = \frac{T}{\zeta} \max (F_\delta')\cdot [\bar \kappa +0^+]\,T \simeq \frac{T}{\zeta} \bar \kappa L 
    \hspace{0.3cm} \text{and} \hspace{0.3cm}
    \tau = \frac{\zeta}{T} \Abs{\supp F_\delta'\circ \bar x_\delta} =\frac{\zeta}{T}\pi + h.o.t. \,,
\end{equation*}
we find $\phi\lesssim \sqrt{\zeta/T}\rightarrow 0$ and
\begin{equation*}
    a_{crit}= \cos \phi - \frac{N\phi}{2} \frac{\sin \phi}{\phi} 
    \hspace{0.2cm}\longrightarrow  1 - \frac{\pi}{2}\bar \kappa L \,.
\end{equation*}
The area excess 
\begin{equation*}
    \frac{\text{ area\,(box)}}{\text{area\,(actual profile)}}
    =\frac{\nu^2 \tau}{\frac{\kappa T}{1-\kappa h}\int_{(-\tau,0)} Tf_\zeta'(\widetilde U)_{q(s)}\D s} \approx \frac{\pi}{\int_{(-\pi/2,\pi/2)} \cos(t)\D t} =\frac{\pi}{2}
\end{equation*}
results in an overestimate of 
\begin{equation*}
    \mu_-\left( -\,\frac{\kappa T}{1-\kappa h}\, T f_\zeta'(\widetilde U)_{q(\cdot)}\bigg\vert_{[0,2k]}\right) 
    \leq \# \big\{ \text{$2k^{th}$ roots of unity with real part $> a_{crit}$}\,\big\} \,,
\end{equation*}
whereas the actual asymptotics uses $a_{crit}=1-\bar \kappa L$ (cf.\ Section \ref{Sec-IndexSing}).

\begin{remark}
    Box potentials illustrate the behavior of the spectral gap $E_+(V^{\ast 2k})$ for $k\rightarrow \infty$. Figure \ref{fig:spectralgap-k} shows that
    $E_+(V^{\ast 2k})\rightarrow 0$ if $a_{crit}\in (-1,1)$. Thus, for iterated indices, as in Example \ref{Example-Dom} or Lemma \ref{Lem-TransitionToLimitV}(b), one cannot rely on uniform lower bounds on the spectral gap.
\end{remark}
    \begin{figure}[h]
        \centering
        \includegraphics{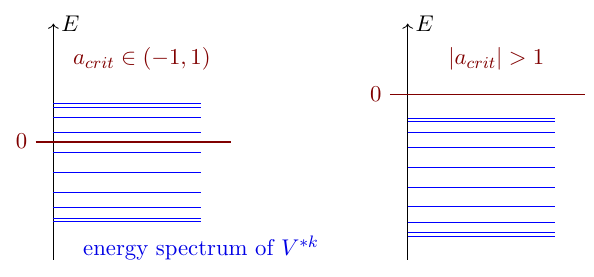}
        \caption{For $a_{crit}\in (-1,1)$, inserting more roots $z_l=e^{\frac{2\pi i}{k}l}$, $l=1,..,k$, $k\rightarrow \infty$, results in $E_+(V^{\ast k})\rightarrow 0$, whereas for $\abs{a_{crit}}>1$, $E_+(V^{\ast k})$ stays bounded below.}
        \label{fig:spectralgap-k}
    \end{figure}
\end{example}
\FloatBarrier

\subsection{Schrödinger index of singular potentials} \label{Sec-IndexSing}
As observed in Example \ref{Example-Sub}, box potentials will be insufficient to approximate the Schrödinger index of the subdominant contribution. Instead, by the scaling law for the subdominant contribution and Lemma \ref{Lem-IntF'},
\begin{equation*}
    V_\zeta = -{\textstyle\frac{\kappa T}{1-\kappa h}} \frac{T}{\zeta} F_\delta'\Big(\bar x_\delta\Big(\frac{T}{\zeta}\bullet\Big)\Big)
    \longrightarrow V_{sing} = -2\kappa_1L\cdot \delta(\bullet-1)-2\kappa_2L \cdot \delta(\bullet-2)
\end{equation*}
converges to a sum of delta peaks. By Lemma \ref{Lem-TransitionToLimitV}, we can relate the Schrödinger indices of $V_\zeta$ and $V_{sing}$.
In this section, we compute the mean index $\lim_{k\rightarrow \infty}\frac{1}{k}\mu(V_{sing}^{\ast k})$ as a function of $\kappa_1L$ and $\kappa_2L$. This will explain the quantitative fine structure of $\theta_{\mathcal O}$ from \eqref{Eq-Theta}.
We start with the case $\kappa_{j}L\leq 3$ (Lemma \ref{Lem-IndexSingular}a) and construct constant-trace homotopies as in Corollary \ref{Cor-TraceStability} to extend our result to general $\kappa_jL$. Our method naturally extends to the shifted indices $\mu(V-r)$ for small $r$ (Lemma \ref{Lem-IndexSingular}b), providing the stability needed for the singular limit in Section \ref{Sec-CalcMeanIndex}.

\begin{lemma}[Mean index of singular potentials: conditional version]\label{Lem-IndexSingular} \phantom{a}\\
    a) Given numbers $L>0$ and $\kappa_1,\kappa_2\in \mathbb R$, suppose $\kappa_jL\leq 3$ and consider the singular Schrödinger potential
\begin{equation*}
    V_{sing}\big\vert_{[0,2]} = \hat V_1\, \delta(\bullet-1) + \hat V_2\,\delta(\bullet-2)
\end{equation*}
with $\hat V_j=-2\kappa_jL$. The Schrödinger indices $\mu_\pm$ of the $k$-fold iteration 
\begin{equation*}
    V_{sing}^{\ast k} \big\vert_{[0,2k]}= \sum_{l=0}^{k-1}\,\hat V_1 \,\delta(\bullet-(2l+1)) + \hat V_2\,\delta(\bullet-(2l+2))
\end{equation*}
satisfy
\begin{equation*}
    \ABS{\,\mu_\pm\left(V_{sing}^{\ast k}\right) - k\cdot \bar \mu\,}\leq 1
\end{equation*}
where 
\begin{equation*}
    \bar \mu= 2\,\frac{\theta_{crit}}{2\pi} = 2\,\oacos\left(\sgn\left(1-\frac{\kappa_1 + \kappa_2}{2}L\right)\cdot
    \sqrt{\Big[(1-\kappa_1L)(1-\kappa_2L)\Big]^+}\,
    \right)\,.
\end{equation*}
Here $y^+=\max(y,0)$, and $\oacos(x)$ equals $1$ for $x\leq -1$, $\frac{1}{\pi}\arccos(x)$ for $x\in (-1,1)$, and $0$ for $x\geq 1$.
For $\kappa_1=\kappa_2=\kappa$,
\begin{equation*}
    \bar \mu = 2\; \oacos \big(1-\kappa L\big) \,.
\end{equation*}
b) Suppose $\kappa_jL\leq c$ for a given $c<3$. Then there exists a constant $\epsilon_0=\epsilon_0(c)>0$, depending only on $c$, such that for all $r\in (-\infty,\epsilon_0)$ 
\begin{equation*}
    \ABS{\,\mu_{\leq r}\big( V_{sing}^{\ast k}\big)-k\cdot \bar \mu_r\,} \leq 1 \hspace{0.7cm} \forall\, k\geq 1
\end{equation*}
with
\begin{equation*}
    \bar\mu_r = 2\, \oacos \left(\sgn(\hat X_1+\hat X_2)\cdot  \sqrt{\left[\hat X_1\,\hat X_2\right]^+}\,\right)\,,
\end{equation*}
\vspace{0.1cm}
\begin{equation*}
    \hat X_j = 
    \begin{cases}
        \cos(\sqrt{r}) -\kappa_j L \,\frac{\sin(\sqrt{r})}{\sqrt{r}}  & r>0 \\[0.1cm]
        1-\kappa_j L & r=0 \\[0.1cm]
        \cosh(\sqrt{\abs{r}}\,) - \kappa_j L \,\frac{\sinh(\sqrt{\abs{r}}\,)}{\sqrt
        {\abs{r}}} & r<0 \,.
    \end{cases}
\end{equation*}
\end{lemma}

\begin{proof}
    \textbf{a)} To compute the indices $\mu_\pm$ of a potential $V$ over $S^1=\mathbb R/2k\mathbb Z$, we count periodic solutions 
    $\varphi \in W^{1,2}(S^1,\mathbb R)$ to the weak Schrödinger equation 
    \begin{equation*}
        \int \langle \partial_s \varphi,\partial_s \cdot\, \rangle +\langle (V-E)\varphi ,\cdot\rangle \Big\vert_{C^\infty(S^1,\mathbb R)}=0
    \end{equation*}
    at non-positive energies $E=-\mathcal E\leq0$. The basic transfer matrices
    \begin{equation*}
        M_1 = M_{E=-\mathcal E}\Big(V_{sing}\big\vert_{[0,1]}\Big) \,,
        \hspace{0.8cm}
        M_2 = M_{E=-\mathcal E}\Big(V_{sing}\big\vert_{[1,2]}\Big)
    \end{equation*}
    relating $ (\varphi,\partial_s \varphi)(j-1)^+$
    to $(\varphi,\partial_s \varphi)(j)^+$ are given as
    \begin{equation}
        M_j= 
        \begin{bmatrix}
            1 & \\ \hat V_j &1
        \end{bmatrix}
        \begin{bmatrix}
            \cosh(\sqrt{\mathcal E}\,) &\frac{\sinh(\sqrt{\mathcal E}\,)}{\sqrt{\mathcal E}} \\
            \sqrt{\mathcal E}\cdot \sinh(\sqrt{\mathcal E}\,) & \cosh(\sqrt{\mathcal E}\,)
        \end{bmatrix} \label{Eq-TransferMatrixE-}\,.
    \end{equation}
    As in Section \ref{Sec-AbstractTransfer}, the first factor encodes a derivative jump
    \begin{equation*}
        \begin{bmatrix}
            \varphi \\ \partial_s \varphi
        \end{bmatrix}
        (j)^+
        =\begin{bmatrix}
            1 & \\\hat V_j &1
        \end{bmatrix}\,
        \begin{bmatrix}
            \varphi \\ \partial_s \varphi
        \end{bmatrix}
        (j)^-
    \end{equation*}
    whereas the second factor is from integrating \eqref{Eq-VEminus} with $V=0$ and $E=-\mathcal E$ over an interval of length $1$. We have
    \begin{equation*}
        X_j := \frac{1}{2}\tr(M_j) = \cosh(\sqrt{\mathcal E}\,) +\frac{\hat V_j}{2}\,\frac{\sinh(\sqrt{\mathcal E}\,)}{\sqrt{\mathcal E}}\,.
    \end{equation*}
   The composition $M_E\Big(V_{sing}\big\vert_{[0,2]}\Big)= M_2 \,M_1$ satisfies
    \begin{align*}
        a&= \frac{1}{2}\tr(M_2\,M_1) \\[0.1cm]
        &= \frac{1}{2}\tr \left[
         \begin{bmatrix}
            1 & \\ \hat V_2 &1
        \end{bmatrix}
        \begin{bmatrix}
            \cosh(\sqrt{\mathcal E}\,) &\frac{\sinh(\sqrt{\mathcal E}\,)}{\sqrt{\mathcal E}} \\
            \sqrt{\mathcal E}\cdot \sinh(\sqrt{\mathcal E}\,) & \cosh(\sqrt{\mathcal E}\,)
        \end{bmatrix}
         \begin{bmatrix}
            1 & \\ \hat V_1 &1
        \end{bmatrix}
        \begin{bmatrix}
            \cosh(\sqrt{\mathcal E}\,) &\frac{\sinh(\sqrt{\mathcal E}\,)}{\sqrt{\mathcal E}} \\
            \sqrt{\mathcal E}\cdot \sinh(\sqrt{\mathcal E}\,) & \cosh(\sqrt{\mathcal E}\,)
        \end{bmatrix}\right] \\[0.1cm]
        &= \cosh(2\sqrt{\mathcal E}\,) + (\hat V_1+\hat V_2)\,\frac{\sinh(2\sqrt{\mathcal E}\,)}{2\sqrt{\mathcal E}} + \frac{\hat V_1 \hat V_2}{2} \left(\frac{\sinh(\sqrt{\mathcal E}\,)}{\sqrt{\mathcal E}}\right)^2 \\[0.1cm]
        &= 2\, X_1 X_2 -1
    \end{align*}
    for every energy $-\mathcal E\leq 0$. 
    For any iteration $k\geq 1$,
    \begin{align*}
        \mu_-(V_{sing}^{\ast k}) &= \sum_{\mathcal E>0} \dim \ker\Big[\big(M_2M_1\big)^k(-\mathcal E)-\id\Big]\,, \\[0.1cm]
        \mu_{+}(V_{sing}^{\ast k}) &= \mu_-(V_{sing}^{\ast k}) +  \dim \ker\Big[\big(M_2M_1\big)^k(0)-\id\Big]\,.
    \end{align*}
    Since $SL(2,\mathbb R)$-matrices satisfy 
    $\big[a \,\id + b\,\sigma_1 + c\, i\sigma_2 + d\, \sigma_3\big]^{-1} 
    = a \,\id - b\,\sigma_1 - c\, i\sigma_2 - d\, \sigma_3$, one can verify that $M_2\,M_1$ is never conjugate to $\pm \id$ unless $(X_1,X_2)=(0,0)$, in which case we have $M_1=M_2=M$ and $M^2=-\id$. Therefore, as in Lemma \ref{Lem-Roots},
    \begin{equation*}
        \dim\ker\big[(M_2M_1)^k-\id \big]
        = \# \{\text{$k^{th}$ roots of unity with real part  $a=2X_1X_2 -1$}\}\,.
    \end{equation*}
    That is, whenever $X(\mathcal E)$ lies on one of the level sets
    \begin{equation*}
        \mathcal L_l =\big\{ (X_1,X_2)\in \mathbb R^2\,\big\vert\, 2X_1X_2-1 = \RE\big(e^{\frac{2\pi i}{k}l}\big)\big\}\,, \hspace{0.5cm}
        l=0,..,\floor{k/2}
    \end{equation*}
    we obtain a contribution to the index, of multiplicity $2$ for $l\neq 0,\frac{k}{2}$. As in Figure \ref{fig:timelevelsets}, these level sets $\mathcal L_l$ arise as hyperboloids in the timelike cone 
        $\mathcal C = \{ X_1X_2 >0 \}$,
    except for $\mathcal L_{k/2} = \{X_1X_2=0\}=\partial \mathcal C$
    if $k$ is even. With $\hat V_j/2 =-\kappa_j L$,
    the path $X(\mathcal E)$ starts at $(X_1,X_2)(0)= (1-\kappa_1 L, 1-\kappa_2L)$.
    \begin{figure}
        \centering
        \includegraphics{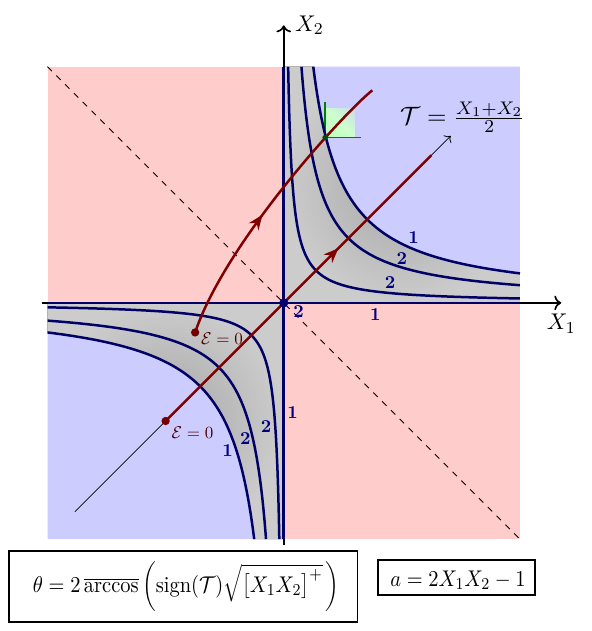}
        \caption{Illustration for the proof of Lemma \ref{Lem-IndexSingular}. The index counts weighted intersections of the 'future-directed timelike path'
        $X(\mathcal E)$ with the hyperboloids shadowing $\big\{a=\RE(e^{\frac{2\pi i}{k}l})\big\}$ and can be calculated in terms of the quantity $\theta$ evaluated at the starting point $X(\mathcal E=0)$.}
        \label{fig:timelevelsets}
    \end{figure}
   By the expansion
    \begin{equation*}
        X_j = 1-\kappa_j L +\sum_{n=1}^\infty \frac{\mathcal E^n}{(2n)!}\left[1-\frac{\kappa_j L}{2n+1}\right]\,,
    \end{equation*}
    our assumption $\kappa_j L \leq 3$ ensures that, for all $\mathcal E> 0$, $\dot X(\mathcal E)$ belongs to the future-directed timelike cone 
    $\big\{\dot X_1>0,\, \dot X_2>0\big\}$.
    As a timelike curve, $X(\mathcal E)$ is transverse to all hyperboloids
        $\big\{ 2X_1X_2-1=a\big\}, \hspace{0.1cm} a>-1$,
   and the light cone $\big\{ X_1X_2=0, \,(X_1,X_2)\neq 0\big\}$\,.
   Therefore, none of the level sets contributes to the index more than once. The axis $\{X_1=X_2\}$ is parametrized by
   $\mathcal T = \frac{1}{2}(X_1+X_2)$.
   Equality $'X_1(\mathcal E)= X_2(\mathcal E) \hspace{0.2cm}\text{for some $\mathcal E$}'$ is only possible if $\kappa_1=\kappa_2=\kappa$ and therefore 
        $'X_1(\mathcal E)=X_2(\mathcal E) \hspace{0.2cm}\text{for all $\mathcal E\geq 0$}'$.
    In this case, $\mathcal T=X_1(\mathcal E)$ is strictly increasing and the cone point $(X_1,X_2)=(0,0)$ contributes to the index with multiplicity 
    \begin{equation*}
        \dim \ker\big[M_1^{2k}-\id\big] =\# \{\text{$2k^{th}$ roots of unity with real part $=0$}\}= 
        \begin{cases}
            0 & \text{if $k$ odd} \\
            2 & \text{if $k$ even}\,.
        \end{cases}
    \end{equation*}
   In the case where $\kappa_1\neq \kappa_2$ $(\Longrightarrow X_1\neq X_2)$ and $X(\mathcal E=0)$ starts in the past light cone $\{X_1,X_2<0\}$, the same contribution is achieved by two distinct intersections of multiplicity $0$ or $1$. \\
   So far, $\mathcal T= \frac{1}{2}(X_1(0)+X_2(0))$ and $ a_{crit}= 2X_1(0)X_2(0)-1 = 2 (1-\kappa_1 L)(1-\kappa_2L)-1$ determine the Schrödinger indices of $V_{sing}^{\ast k}$ as follows:
    \begin{itemize}[label={},itemsep=0.2cm]
        \item Case $\mathcal T\geq 0$: \hspace{0.3cm}
        $\mu_- = \# \{\text{$k^{th}$ roots with real part $>a_{crit}$}\}$
         \item Case $\mathcal T< 0$: \hspace{0.3cm}
        $\mu_- = k+\# \{\text{$k^{th}$ roots with real part $<a_{crit}$}\}$\,.
    \end{itemize}
    Similar formulae hold for $\mu_+$ with $<$ replaced by $\leq$.
    For example, if $1-\kappa_1L$ and $1-\kappa_2 L$ have opposite sign, $X(0)$ belongs to the spacelike region $\{X_1X_2<0\}$, and
        $\mu_-\big(V_{sing}^{\ast k}\big)= \mu_{+}\big(V_{sing}^{\ast k}\big)=k$.
    To obtain a closed expression, focus on the regime $(1-\kappa_1L)(1-\kappa_2L)\in (0,1)$ where $a_{crit}\in(-1,1)$. Define
    \begin{equation}
       \cos (\theta_{crit}) =a_{crit} 
       \hspace{0.5cm} \text{ with}\hspace{0.2cm}
       \begin{cases}
           \theta_{crit}  \in (0,\pi) & \text{for $\mathcal T> 0$} \\[0.1cm]
           \theta_{crit} \in (\pi,2\pi) & \text{for $\mathcal T<0$}
       \end{cases} 
       \label{Eq-DefThetaCrit}
    \end{equation}
     and express the indices as
    \begin{equation}\label{Eq-IndexSingExplicit}
        \mu_- = 2 \ceil{\frac{\theta_{crit}}{2\pi/k}}-1 
        \hspace{0.8cm} \text{and}\hspace{0.8cm}
        \mu_+ = 2 \floor{\frac{\theta_{crit}}{2\pi/k}}+1 \,.
    \end{equation}
    In particular,
    \begin{equation}
        2k \,\frac{\theta_{crit}}{2\pi}-1 
        \leq \mu_-\big(V_{sing}^{\ast k}\big)
        \leq \mu_{+}\big(V_{sing}^{\ast k}\big)
        \leq  2k \,\frac{\theta_{crit}}{2\pi}+1 \label{Eq-EstMuThetaCrit} \,.
    \end{equation}
     Combining 
    \begin{equation*}
        \cos(\theta_{crit}) = 2 \cos\Big(\frac{\theta_{crit}}{2}\Big)^2-1 =2\,(1-\kappa_1L)(1-\kappa_2 L)-1
    \end{equation*}
    with $\mathcal T=1-\frac{\kappa_1+\kappa_2}{2}L$, we rephrase \eqref{Eq-DefThetaCrit} as
    \begin{equation}
        \theta_{crit}= 2 \arccos\left( \sgn\left(1-\frac{\kappa_1+\kappa_2}{2}L\right) \cdot \sqrt{(1-\kappa_1L)(1-\kappa_2 L)}\right)\label{Eq-FormulaThetaCrit}\,.
    \end{equation}
    To cover the case $(1-\kappa_1 L)(1-\kappa_2 L)\notin (0,1)$, we extend \eqref{Eq-FormulaThetaCrit} by
\begin{equation}\label{Eq-ExtThetaCrit}
        \frac{\theta_{crit}}{2\pi}
        =\oacos \left(\sgn \left(1-\frac{\kappa_1+\kappa_2}{2}L\right)\cdot \sqrt{\Big[(1-\kappa_1L)(1-\kappa_2L)\Big]^+}\,\right)\,,
\end{equation}
with $\oacos$ as defined above.
For $\theta_{crit}\equiv 0,\pi \text{ and } 2\pi$, the index can take the following values:
\begin{center}
\begin{tabular}{c|c|c|c}
   $\theta_{crit}$  & $2k\,\frac{\theta_{crit}}{2\pi}$ & $\mu_-$ & $\mu_+$   \vspace{0.1cm}  \\
    \hline $0$ & $0$ & $0$ & $0$, $1$ \\
     $\pi$ & $k$ & $k-1$, $k$ & $k$, $k+1$ \\
     $2\pi$ & $2k$ & $2k-1$, $2k$ & $2k$
 \end{tabular}
 \end{center}
Thus, \eqref{Eq-EstMuThetaCrit} remains valid for all values of the extension 
\eqref{Eq-ExtThetaCrit}. \\[0.1cm]
    \textbf{b)} At positive energies $E>0$ the basic transfer matrices \eqref{Eq-TransferMatrixE-} get replaced by
    \begin{equation*}
          M_j= 
        \begin{bmatrix}
            1 & \\ \hat V_j &1
        \end{bmatrix}
        \begin{bmatrix}
            \cos(\sqrt{ E}\,) &\frac{\sin(\sqrt{E}\,)}{\sqrt{E}} \\
            -\sqrt{E}\cdot \sin(\sqrt{E}\,) & \cos(\sqrt{E}\,)
        \end{bmatrix} \label{Eq-TransferMatrixE+}\,.
    \end{equation*}
    Comparing 
    \begin{equation*}
        X_j= \frac{1}{2}\tr(M_j)=\cos(\sqrt{E}) +\frac{\hat V_j}{2}\frac{\sin(\sqrt{E})}{\sqrt{E}}
    \end{equation*}
    with 
    \begin{equation*}
        \frac{1}{2}\tr(M_2M_1) =
        \cos(2\sqrt{E}) + (\hat V_1 + \hat V_2)\frac{\sin(2\sqrt{E})}{2\sqrt{E}} + \frac{\hat V_1 \hat V_2}{2}
        \left(\frac{\sin(\sqrt{E})}{\sqrt{E}}\right)^2\,,
    \end{equation*}
    we see that the relation
    \begin{equation*}
        a(M_2M_1)=\frac{1}{2}\tr(M_2M_1)= 2X_1X_2 -1
    \end{equation*}
    continues to hold for positive energies. By $\kappa_j L \leq c$, we have that for energies $\sqrt{E}<\pi$
    \begin{equation*}
        2\,\partial_E X_j  =-\frac{\sin(\sqrt{E})}{\sqrt{E}}+\kappa_j L \,\frac{\frac{\sin(\sqrt{E})}{\sqrt{E}}-\cos(\sqrt{E})}{E}
        \leq -\frac{\sin(\sqrt{E})}{\sqrt{E}} + c \cdot\frac{\frac{\sin(\sqrt{E})}{\sqrt{E}}-\cos(\sqrt{E})}{E}\,.
    \end{equation*}
    Since 
    \begin{equation*}
        \lim_{t\rightarrow 0} \left[-\frac{\sin(t)}{t}+c \cdot\frac{\frac{\sin(t)}{t}-\cos(t)}{t^2}\right] =-1+\frac{c}{3}<0\,,
    \end{equation*}
   we can fix a small $\epsilon_0>0$ such that 
    $ -\frac{\sin(\sqrt{E})}{\sqrt{E}} + c \cdot\frac{\frac{\sin(\sqrt{E})}{\sqrt{E}}-\cos(\sqrt{E})}{E}<0$ and therefore $\partial_E X_j<0$ for all $E\in[0,\epsilon_0]$. Hence the extended path $X=(X_1,X_2)$ with
    \begin{equation*}
        X_j(E=-\mathcal E) = 
        \begin{cases}
            \cos(\sqrt{-\mathcal E}) -\kappa_j L \,\frac{\sin(\sqrt{-\mathcal E})}{\sqrt{-\mathcal E}} & \mathcal E\in[-\epsilon_0,0] \\[0.1cm]
            \cosh(\sqrt{\mathcal E})-\kappa_jL \,\frac{\sinh(\sqrt{\mathcal E})}{\sqrt{\mathcal E}} & \mathcal E\geq 0
        \end{cases}
    \end{equation*}
    continues to be timelike and therefore tranverse to the level sets $\mathcal L_l$ from part (a). For $\epsilon\in[0,\epsilon_0]$, the shifted index
    \begin{equation*}
        \mu_{\leq \mathcal \epsilon} (V_{sing}^{\ast k}) =
        \mu_{+}(V_{sing}^{\ast k}-\epsilon) =
        \sum_{E\leq \epsilon} \dim \ker \Big[\big(M_2M_1(E)\big)^k-\id\Big]
    \end{equation*}
    satisfies 
    \begin{equation*}
        \ABS{\mu_{\leq \epsilon}(V_{sing}^{\ast k})-k\cdot \bar \mu(\epsilon)}\leq 1
    \end{equation*}
    with $\bar \mu = \theta_{crit}/\pi$ given by the same formula as in part (a) if we replace $\hat X =X(0)= (1-\kappa_1 L, 1-\kappa_2L)$ by 
    \begin{equation*}
        \hat X = X(\epsilon) = \left(\cos(\sqrt{\epsilon})-\kappa_1 L \, \frac{\sin(\sqrt{\epsilon})}{\sqrt{\epsilon}},\;
        \cos(\sqrt{\epsilon})-\kappa_2 L \, \frac{\sin(\sqrt{\epsilon})}{\sqrt{\epsilon}}
        \right) \,.
    \end{equation*}
    Similarly, for the shifted index $\mu_{\leq -r}(V_{sing}^{\ast k})$ with $-r<0$, we consider the truncated path  $X\big\vert_{\mathcal E\in[r,\infty)}$ and replace $\hat X =X(0)= (1-\kappa_1 L , 1-\kappa_2L)$ by 
    \begin{equation*}
        \hat X= X(-r)= 
        \left(\cosh(\sqrt{r})- \kappa_1 L\, \frac{\sinh(\sqrt{r})}{\sqrt{r}}, 
        \cosh(\sqrt{r})- \kappa_2 L\, \frac{\sinh(\sqrt{r})}{\sqrt{r}} \right)\,.
    \end{equation*}
\end{proof}

In the remainder of this section, we remove the assumption '$\kappa_j L\leq c$' required in Lemma \ref{Lem-IndexSingular}.
\begin{lemma}[Extension along the diagonal]\label{Lem-SingularDiagonal}
    In the case $\kappa_1=\kappa_2=\kappa$, but now without any assumption on $\kappa L$, one can find a uniform $\epsilon_1>0$ such that for all $k$ and $r\in [-\epsilon_1,\epsilon_1]$ one has 
    \begin{equation*}
        \Abs{\mu_\pm (V_{sing}^{\ast k}-r) -2k \oacos (X_r)}\leq 1
    \end{equation*}
    in terms of 
    \begin{equation*}
        X_r = 
        \begin{cases}
        \cos(\sqrt{r})-\kappa L \frac{\sin (\sqrt{r})}{\sqrt{r}} & r>0 \\
        1-\kappa L & r=0 \\
        \cosh (\sqrt{-r})- \kappa L \frac{\sinh(\sqrt{-r})}{\sqrt{-r}} & r<0 \, .
        \end{cases}
    \end{equation*}
\end{lemma}
\begin{proof}
   Write $V_{sing}= V_{\kappa L}^{\ast  2}$ where $V_{\kappa L}\big\vert_{[0,1]} := -2 \kappa L \,\delta(\bullet -1)$.
    Lemma \ref{Lem-IndexSingular} proves the claim for $\kappa L \leq c=2.8$. 
    Within a sufficiently small range $\abs{r}<\epsilon_1$, the monodromy matrix stays hyperbolic, $a=\frac{1}{2}\tr(M_{E=r}(V_{2.8}))\approx -1.8$. Hence, by Corollary \ref{Cor-Stability}(ii) and the monotonicity of the index,
\begin{equation*}
    \mu_\pm(V_{\kappa L}^{\ast l}-r)\geq \mu_\pm (V_{2.8}^{\ast l}-r)=\mu_-(V_{2.8}^{\ast l})=l
\end{equation*}
    for all iterations $l$ and $\kappa L\geq 2.8$. It remains to prove the reverse inequality. For this, we approximate $V_{\kappa L}$ by the box potentials 
     \begin{equation*}
         V(n)= -\hat \nu_n^2 \cdot \Chi_{1+[-\tau_n,0]}(\bullet)
     \end{equation*}
     with $\hat \nu_n =\sqrt{2\kappa L}\cdot n$ and $\tau_n=\frac{1}{n^2}$. For any $\epsilon \in (0,1)$ and with $W=\frac{\epsilon_1}{1-\epsilon}$, Lemma \ref{Lem-TransitionToLimitV} (a) implies
     \begin{equation*}
         \mu_-(V_{\kappa L}^{\ast l}-r) \leq \mu_- (V_{\kappa L}^{\ast l}-\epsilon_1) \leq \mu_-\left( \frac{1}{1-\epsilon} \big[V(n)^{\ast l} -\epsilon_1\big]\right)
     \end{equation*}
     provided that $n$ is sufficiently large as determined by $\epsilon$. At positive energies $E>0$, the trace of the transfer matrix for $\frac{V(n)}{1-\epsilon}$ satisfies 
     \begin{align*}
         \frac{1}{2}\tr \Big( M_E\Big(\frac{V(n)}{1-\epsilon}\Big)\Big) 
         &= \cos\big(\sqrt{E}\cdot[1-\tau_n]\big)\cos\left(\sqrt{1+\frac{E}{\nu_n^2}}\cdot \nu_n\tau_n\right) \\[0.1cm] 
         & \hspace{0cm}-
         \frac{1}{2}\left[\sqrt{\frac{E}{E+\nu_n^2}}+\sqrt{\frac{E+\nu_n^2}{E}}\,\right] \sin(\sqrt{E}\,[1-\tau_n])\sin\left(\sqrt{1+\frac{E}{\nu_n^2}}\nu_n\tau_n\right) \\[0.1cm]
         &\longrightarrow \cos(\sqrt{E})-\kappa L \frac{\sin(\sqrt{E})}{\sqrt{E}}
     \end{align*}
     in terms of $\nu_n = \hat \nu_n/\sqrt{1-\epsilon}$. For fixed $\kappa L$, the convergence is uniform in $E\in[0,\frac{\epsilon_1}{1-\epsilon}]$. Now $\kappa L \geq 2.8$ and $\frac{\sin(\sqrt{E})}{\sqrt{E}}\geq \frac{6}{7}$ guarantee 
     \begin{equation}\label{Eq-kappaEstimate}
         \cos(\sqrt{E})-\kappa L \frac{\sin(\sqrt{E})}{\sqrt{E}} \leq 
         \cos (\sqrt{E})- 2.8 \,\frac{\sin(\sqrt{E})}{\sqrt{E}} \leq -1.4\,,
     \end{equation}
     so for a sufficiently small $\frac{\epsilon_1}{1-\epsilon}$ and sufficiently large $n$, all transfer matrices 
         $M_E\left( \frac{V(n)}{1-\epsilon} \right)$, $E\in \left[0,\frac{\epsilon_1}{1-\epsilon}\right],$
     and their iterates, are hyperbolic. In particular, the energy window $\left[0,\frac{\epsilon_1}{1-\epsilon}\right]$ does not contribute to the index and we obtain 
     \begin{equation*}
         \mu_-\left[\frac{1}{1-\epsilon} V(n)^{\ast l}- \frac{\epsilon_1}{1-\epsilon}\right] = \mu_-\left[ \frac{1}{1-\epsilon}V(n)^{\ast l}\right]
         \hspace{0.3cm} \text{for all $l$.}
     \end{equation*}
     Now
     \begin{equation*}
         \mu_-(V_{\kappa L}^{\ast l}-r)\leq \mu_-\left[\left[\frac{V(n)}{1-\epsilon}\right]^{\ast l}\,\right] \leq l
     \end{equation*}
     is immediate from \eqref{Eq-FormulaBoxIndex} because
     \begin{equation*}
         \phi = \nu_n \tau _n =\sqrt{\frac{2\kappa L}{1-\epsilon}}\frac{1}{n}\longrightarrow 0 \,.
     \end{equation*}
    We can shrink $\abs{r}<\epsilon_1$ to achieve $X_r(\kappa L)\leq X_r(2.8)<-1$
    and therefore indeed
     \begin{equation*}
         2k \oacos(X_r(\kappa L))=2k = \mu_-(V_{sing}^{\ast k}-r)
     \end{equation*}
     for all $\kappa L \geq 2.8$.
\end{proof}

\begin{proposition}\label{Prop-IndexSingular}
    There exists $\epsilon_1>0$, independent of $\kappa_1,\kappa_2\in \mathbb R$, such that for all $k\geq 1$ and $r\in[-\epsilon_1,\epsilon_1]$, 
    the singular potential $V_{sing}= -2\kappa_2 L \, \delta(\bullet-2)-2\kappa_1 L \,\delta(\bullet-1)$ satisfies
    \begin{equation}\label{Eq-MuPmEstimate}
        \Abs{\mu_\pm(V_{sing}^{\ast k}-r)- 2k \,\oacos\Big(\sgn(\hat X_1+\hat X_2)\cdot\sqrt{\big[\hat X_1 \hat X_2\big]^+}\,\Big)\,}\leq 1
    \end{equation}
    in terms of 
    \begin{equation}\label{Eq-HatXj}
        \hat X_j = X\big(\kappa_j\big):=
        \begin{cases}
            \cos(\sqrt{r})-\kappa_j L \,\frac{\sin(\sqrt{r})}{\sqrt{r}} & r>0 \\
            1-\kappa_j L & r=0 \\
            \cosh(\sqrt{-r})-\kappa_j L \,\frac{\sinh(\sqrt{-r})}{\sqrt{-r}} & r<0 \,.
        \end{cases}
    \end{equation}
\end{proposition}

\begin{figure}
    \centering
    \includegraphics{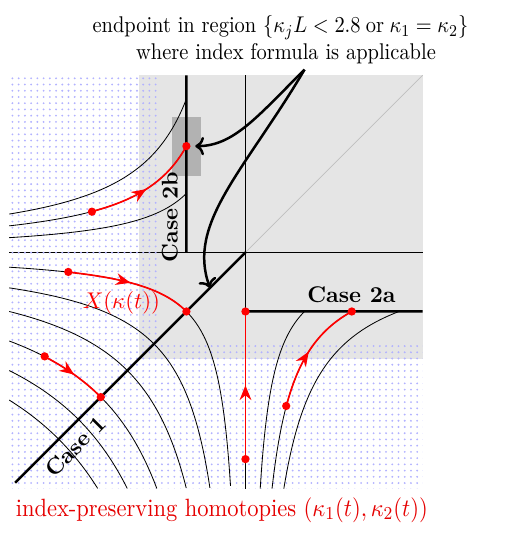}
    \caption{Illustration of the proof of Proposition \ref{Prop-IndexSingular}.
    By a trace- and therefore index-preserving homotopy of Schrödinger potentials, one deforms $(\kappa_1,\kappa_2)$ to a configuration where either Lemma \ref{Lem-IndexSingular} or Lemma \ref{Lem-SingularDiagonal} applies.}
    \label{fig:extension-singularindex}
\end{figure}
\begin{proof}
    We have verified the claim for $\kappa_j L \leq 2.8$ in Lemma \ref{Lem-IndexSingular} and, without any assumption on $\kappa L$, along the diagonal $\kappa_1=\kappa_2 =\kappa$ in Lemma \ref{Lem-SingularDiagonal}.
    To cover the remaining cases, we deform $V_{sing}$ through a constant-trace homotopy to one of these two regimes. By Corollary \ref{Cor-TraceStability}, the Schrödinger indices of all iterates remain unchanged under the deformation.
    Suppose $\kappa_1L > 2.8$ or $\kappa_2 L > 2.8$. As in Lemma \ref{Lem-IndexSingular}, the transfer matrix for $V_{sing}$ satisfies
    \begin{equation*}
        \frac{1}{2} \tr\big[M_{E=r}(V_{sing})\big] = 2 \hat X_1 \hat X_2 -1
    \end{equation*}
    with $\hat X_j$ as in \eqref{Eq-HatXj}.
    Restricting $\abs{r}<\epsilon_1$ ensures that $\hat X_j<0$ whenever $\kappa_jL>2.8$. With $r\in[-\epsilon_1,\epsilon_1]$ and $\epsilon_1>0$ to be further specified below, we distinguish the following cases: \\[0.1cm]
    \textbf{Case 1} $(\hat X_1, \hat X_2)\hspace{-0.02cm}\in\hspace{-0.02cm} (-\infty,0)\hspace{-0.02cm}\times\hspace{-0.02cm}(-\infty,0)$: Choose 
    $V[t]= -2\kappa_2(t)L\,\delta(\bullet-2)-2\kappa_1(t)L\,\delta(\bullet-1)$ 
    with $\kappa_j(0)=\kappa_j$ and $\kappa_1(1)=\kappa_2(1)=:\kappa$
    such that 
    \begin{equation*}
        \frac{1}{2}\tr \Big[M_{E=r}(V[t])\Big]= 2X\big(\kappa_1(t)\big)X\big(\kappa_2(t)\big)-1
    \end{equation*}
    stays fixed for all $t\in [0,1]$. Explicitly, we require
    \begin{equation}\label{Eq-ScaleX}
        X\big(\kappa_1(t)\big) =  \lambda(t)\hat X_1
        \hspace{0.5cm} X\big(\kappa_2(t)\big) =\lambda(t)^{-1} \hat X_2
    \end{equation}
    with $\lambda(t)=\exp\Big(t\cdot \frac{1}{2}\log\left(\frac{\hat X_2}{\hat X_1}\right)\Big)$. This homotopy will depend on $r$. For example, if $r>0$, 
    \begin{align*}
        \kappa_1(t)L &= \lambda(t)\cdot\kappa_1(0)L + [1-\lambda(t)]\cdot\frac{\sqrt{r}}{\tan(\sqrt{r})}\,, \\[0.1cm]
        \kappa_2(t)L &= \frac{1}{\lambda(t)}\cdot\kappa_2(0)L + \Big[1-\frac{1}{\lambda(t)}\Big]\cdot\frac{\sqrt{r}}{\tan(\sqrt{r})}\,.
    \end{align*}
    \\
    Since $M_{E=r}(V[t])$, as computed in the proof of Lemma \ref{Lem-IndexSingular}, is never $\pm \id $, Corollary \ref{Cor-TraceStability} guarantees 
    \begin{equation*}
        \mu_\pm \big(V[0]^{\ast k}-r\big) =  \mu_\pm \big(V[1]^{\ast k}-r\big)\,.
    \end{equation*}
    The right hand side is given by Lemma \ref{Lem-SingularDiagonal}, 
    for $r\in[-\epsilon_1,\epsilon_1]$ sufficiently close to $0$. 
    Since $\sgn(\hat X_1+\hat X_2)=-1$ and $\sqrt{\hat X_1\hat X_2}= -X(\kappa)$ are preserved during the homotopy, we recover \eqref{Eq-MuPmEstimate}. \\[0.1cm]
   \textbf{Case 2a} $\hat X_1 \geq 0$, $\hat X_2\in (-\infty,0)$:
    Consider a trace-preserving homotopy of the form \eqref{Eq-ScaleX}, now with $\lambda(t)=\exp(-t\cdot \log(-\hat X_2))$. Then $X(\kappa_1(t))\geq 0$ is preserved, while also $X(\kappa_2(1))=-1$. For $r\in[-\epsilon_1,\epsilon_1]$ close to $0$, 
    $X(\kappa_j(1))\geq -1$ ensures $\kappa_j(1)L <2.8$, as required for Lemma \ref{Lem-IndexSingular}. 
    Since $\sqrt{\big[\hat X_1 \hat X_2\big]^+}=0$ is preserved, we recover \eqref{Eq-MuPmEstimate}. \\[0.1cm]
    \textbf{Case 2b} $\hat X_1 \in (-\infty,0)$, $\hat X_2\geq 0$: 
    Analogous to Case 2a.
\end{proof}

\section{Computing the mean index and reduced rotation number of 2-bounce orbits}\label{Sec-CalcMeanIndex}

Given two intersecting 2-bounce orbits A and B, we have identified their canonical lifts with a Hopf link in $S^3$. To apply the results of \cite{HMS}, we have to control the \textit{asymptotic reduced rotation number} $\theta_{\mathcal O}= \lim_{\zeta\rightarrow 0} \theta(\mathcal O_\zeta)$ of a given 2-bounce orbit. We will show that the dominant contribution accounts for the $+2$-part in $\bar \mu=2+2\theta$, whereas the subdominant contribution captures the quantitative fine-structure of $\theta$. \\[0.2cm]

For small $\zeta >0$, $\delta=\zeta^2$, consider the canonical lifts $q_\zeta:\mathbb R/2\mathbb Z\longrightarrow \mathbb R^2$, which satisfy
\begin{equation*}
    \ddot q_\zeta + T_\zeta^2\, f_\zeta'(\widetilde U)\,\nabla \widetilde U \big\vert_{q_\zeta} = 0
\end{equation*}
at a fixed energy $E=\frac{\dot q_\zeta^2}{2T_\zeta^2}+ f_\zeta(\widetilde U)$ and stay on the axis $\mathbb R \,\mathcal O(S^1)$ defined by a tangency-free 2-bounce orbit $\mathcal O: S^1=\mathbb R/2\mathbb Z\longrightarrow \overline{\Omega}$ with bounce points $p_1=\mathcal O(1), \,p_2=\mathcal O(2)\in \partial \Omega$. 
For $k\geq 1$, we denote the $k$-fold iteration of $q_\zeta$ by $q_\zeta^k:\mathbb R/2k\mathbb Z\longrightarrow \mathbb R^2$ and study the mean index
\begin{equation*}
    \bar \mu (q_\zeta)= \lim_{k\rightarrow \infty} \frac{1}{k}\, \Morse(q_\zeta^k)
    =\lim_{k\rightarrow \infty} \frac{1}{k} \,
    \mu_- \left(-T_\zeta^2 \,\Hess\big[f_\zeta(\widetilde U)\big]_{q_\zeta^k(\cdot)}:\mathbb R/2k\mathbb Z \longrightarrow Sym(\mathbb R^2)\right)\,.
\end{equation*}
The reduced rotation number $\theta(q_\zeta)$ is defined by the relation
$\bar \mu =2 \,(\theta +1)$. Recall from Section \ref{Sec-CanLift} that 
\begin{equation*}
    \sqrt{2E}\, T_\zeta \longrightarrow L= \dist(p_1,p_2)
\end{equation*}
converges to the endpoint distance. We control $\theta(q_\zeta)$ in terms of $L$ and the endpoint curvatures $\kappa_j= \kappa(p_j)$ of $\partial \Omega$ at the $p_j$:
\begin{proposition}[Asymptotic reduced rotation number of a 2-bounce orbit $\mathcal O$]\label{Prop-CalcMeanIndex}\phantom{a}\\
   The reduced rotation number of the canonical lifts $q_\zeta$ satisfies
    \begin{equation*}
        \lim_{\zeta\rightarrow 0} \,\theta(q_\zeta)= \theta_{\mathcal O}=
        \oacos \left[\,\sgn\left(1-\frac{\kappa_1+\kappa_2}{2}L\right)\cdot\sqrt{\Big[(1-\kappa_1 L)(1-\kappa_2 L)\Big]^+}\;\right]
    \end{equation*}
   where $\oacos(x)$ equals $1$ for $x\leq -1$, $\frac{1}{\pi}\arccos(x)$ for $x\in (-1,1)$ and $0$ for $x\geq 1$.
\end{proposition}
\begin{proof}
   Abbreviate $T=T_\zeta$. The Morse index of $q_\zeta^k$ is by definition
    \begin{equation*}
        \Morse (q_\zeta^k)=\mu_-\left(-T^2\,\Hess[f_\zeta(\widetilde U)]_{q_\zeta^k(\cdot)}\right)\,.
    \end{equation*}
    As in Section \ref{Sec-BoxBoundsMorse}, the block-diagonal structure of the Hessian along $q_\zeta$ allows us to decompose
    \begin{equation*}
        \mu_- \left(-T^2 \, \Hess[f_\zeta(\widetilde U)]_{q_\zeta^k(\cdot)}\right) =
        \mu_-\left(- T^2 \, f_\zeta''(\widetilde U)\Big\vert_{q_\zeta^k(\cdot)}\right) +
        \mu_- \left(-\,\frac{\kappa\, T}{1-\kappa}\, T f_\zeta'(\widetilde U)\Big\vert_{q_\zeta^k(\cdot)}\right)
    \end{equation*}
    into a dominant and a subdominant part. Example \ref{Example-Dom} shows that, with our dynamical choice of the smoothing parameter $\delta=\zeta^2$, the dominant part always contributes 
    \begin{equation*}
        \lim_{\zeta\rightarrow 0} \,\bar \mu_{dom}(q_\zeta) =
        \lim_{\zeta\rightarrow 0} \left[\lim_{k\rightarrow \infty} \frac{1}{k}\,
        \mu_-\left(-T^2 \, f_\zeta''(\widetilde U)\Big\vert_{q_\zeta^k(\cdot)}\right)
        \right] =2\,.
    \end{equation*}
    This accounts for the "+2"-part in $\bar\mu=2\theta +2$. It remains to evaluate the subdominant contribution, for which Example \ref{Example-Sub} was insufficient. Since $q_\zeta$ interacts with the boundary on short time intervals of the form $\frac{\zeta}{T}(-2t_0,0)$, Lemma \ref{Lem-IntF'} ensures  
    \begin{equation*}
        \int_{\frac{\zeta}{T}(-2t_0,\,0)} \frac{\kappa \, T}{1-\kappa h} Tf_\zeta'(\widetilde U)_{q_\zeta(s-j)}\,\D s = 
         \int_{\frac{\zeta}{T}(-t_0,t_0)} \frac{\kappa \, T}{1-\kappa h} \,
         F_\delta'\left(\bar x_\delta\Big(\frac{T}{\zeta}s\Big)\right) \frac{T}{\zeta} \,\D s
         \longrightarrow 2\kappa(p_j)L
    \end{equation*}
    where $\kappa_j =\kappa(p_j)$ denotes the respective endpoint curvature, and we have used that $\abs{h}\rightarrow 0$ in the limit $\zeta\rightarrow 0$. 
    Thus, given $\epsilon\in (0,1)$, Lemma \ref{Lem-TransitionToLimitV}\,(b) yields for sufficiently small $\zeta>0$ the bounds
    \begin{equation}
        \mu_-\Big((1-\epsilon)V_\infty^{\ast k}+\epsilon\Big)
        \leq 
        \mu_- \left(
        -\frac{\kappa \, T}{1-\kappa h} \, T f_\zeta'(\widetilde U)\Big\vert_{q_\zeta^k}:\mathbb R /2k\mathbb Z\longrightarrow \mathbb R
        \right)
        \leq 
         \mu_{+}\Big((1+\epsilon)V_\infty^{\ast k}-\epsilon\Big)
         \label{Eq-MorseBoundsEveryK}
    \end{equation}
    in terms of the singular potential 
    \begin{equation*}
        V_\infty^{\ast k} = 
        \sum_{j=0}^{k-1} \hat V_1 \,\delta\big(\bullet-(2j+1)\big) + \hat V_2\,\delta\big(\bullet -(2j+2)\big)
    \end{equation*}
    with $\hat V_j =-2\kappa_j L$. Since \eqref{Eq-MorseBoundsEveryK} holds simultaneously for all iterations $k\geq 1$, the mean indices $\bar \mu(V)=\lim_{k\rightarrow \infty}\frac{1}{k}\mu_-(V^{\ast k}) = \lim_{k\rightarrow \infty}\frac{1}{k}\mu_{\leq 0}(V^{\ast k})$ satisfy
    \begin{equation*}
        \bar \mu\big((1-\epsilon)\,V_\infty +\epsilon \big)
        \leq 
        \bar \mu \left(
        -\frac{\kappa \, T}{1-\kappa h}\, T f_\zeta'(\widetilde U)\Big\vert_{q_\zeta}
        \right)
        \leq 
        \bar \mu \big( (1+\epsilon)V_\infty -\epsilon\big)\,.
    \end{equation*}
   Taking $\epsilon<\epsilon_1$, Proposition \ref{Prop-IndexSingular} allows us to evaluate
    \begin{equation}
        \bar \mu \big((1\pm \epsilon)V_\infty \mp\epsilon\big)
        =
        2 \,\oacos\bigg[\sgn(X_1^\pm + X_2^\pm)\cdot 
        \sqrt{ \max(X_1^\pm \cdot X_2^\pm,0)\,}\;\bigg]
        \label{Eq-FormulaEpsilonMeanIndex}
    \end{equation}
    in terms of 
    \begin{align*}
        X_j^+ &= \cos(\sqrt{\epsilon})-(1+\epsilon)\,\kappa_j L \,\frac{\sin(\sqrt{\epsilon})}{\sqrt{\epsilon}}  \\[0.1cm]
        \hspace{-1.5cm}\text{and} \hspace{1cm}
         X_j^- &= \cosh(\sqrt{\epsilon})-(1-\epsilon)\,\kappa_j L \,\frac{\sinh(\sqrt{\epsilon})}{\sqrt{\epsilon}} \,.
    \end{align*}
    Since $X_j^\pm\rightarrow 1-\kappa_j L$ as $\epsilon\rightarrow0$, and the right-hand side of \eqref{Eq-FormulaEpsilonMeanIndex} depends continuously on $X_1^\pm$, $X_2^\pm$, both bounds converge to the same limit. Therefore,
    \begin{align*}
        &\lim_{\zeta\rightarrow 0} \theta(q_\zeta) =
         \lim_{\zeta\rightarrow 0} \frac{1}{2}\,\bar \mu\left( -\frac{\kappa \, T}{1-\kappa h}\, Tf_\zeta'(\widetilde U)\Big\vert_{q_\zeta}\right)\\[0.2cm]
         & \hspace{2.5cm}=
         \oacos \left[\sgn\left(1-\frac{\kappa_1+\kappa_2}{2}L\right) \cdot 
         \sqrt{\Big[(1-\kappa_1L)(1-\kappa_2 L)\Big]^+}\;\right]\,.
    \end{align*}
\end{proof}
\section{Asymptotic semi-continuity of the Morse index}\label{Sec-AsympSemiCont}
In Section \ref{Sec-CalcMeanIndex}, we discussed the asymptotic reduced rotation number $\theta_{\mathcal O}=\lim_{\zeta\rightarrow 0} \theta(\mathcal O_\zeta)$ coming from the canonical lifts of a 2-bounce orbit $\mathcal O$. For orbits $q$ that are only $C^0$-close to a cover $\mathcal O^k$ of $\mathcal O$, we account for two additional effects:
\begin{enumerate}
    \item The time-separation between reflection events can vary. This is accounted for by Lemma \ref{Lem-BoxVar}.
    \item The Hessian along $q$ may contain off-diagonal terms, but can be diagonalized by a $C^2$-small rotation. Hence, by a careful decomposition of the index form, we can separate the dominant and subdominant contributions as before. See Section~\ref{Sec-DiagonalizeIndexForm}.
\end{enumerate}
Our estimate for the dominant contribution relies on the subleading interaction time bound from Proposition \ref{Prop-TimeBound}.

\subsection{Box potentials with variable spacing}\label{Sec-BoxVar}
\begin{figure}[b]
    \centering
    \includegraphics{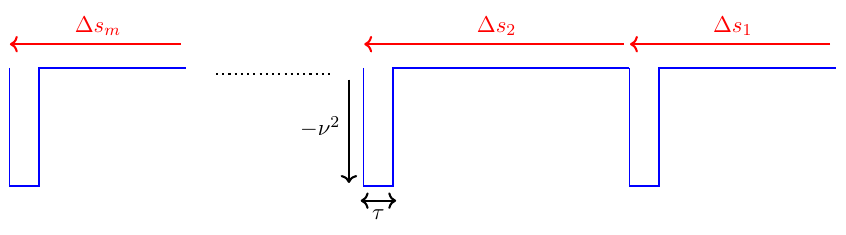}
    \caption{A box potential with slightly variable spacings close to $1$.}
    \label{fig:boxvar}
\end{figure}

We show that the Schrödinger index and spectral gap of a symmetric box potential persist under small variations of the inter-box spacings $\Delta s_i$:

\begin{lemma}[Box potentials with variable spacing in the dominant regime]\label{Lem-BoxVar}\phantom{a}\\
    Fix $m\geq 1$, pick a constant 
    \begin{equation*}
        0< \mathcal C < 2\cdot \min \{ \RE(z_l)-(-1) \,\vert \, z_l=e^{\frac{2\pi i}{m}l} \neq -1\}
    \end{equation*}
    and consider as in Figure \ref{fig:boxvar} the m-box potential
    \begin{equation*}
       V= V_{\zeta,\,\Delta s_1,..,\Delta s_{m-1}} = \sum_{j=1}^m -\nu^2 \,\Chi_{[s_j-\tau,s_j]}
    \end{equation*}
    with\vspace{-0.3cm} 
    \begin{equation*}
        \nu = \frac{T}{\zeta}\,, \hspace{0.5cm} \tau = \frac{\zeta}{T}\Big[\pi+ \frac{\zeta}{T}\,\mathcal C\,\Big]
        \hspace{0.5cm}
        \text{for a sufficiently small $\frac{\zeta}{T}\in (0,\epsilon)$}
    \end{equation*}
    and
    \begin{equation*}
      s_0=0\,, \hspace{0.5cm} s_j-s_{j-1}=\Delta s_j\,,
      \hspace{0.5cm} s_m= \Delta s_1 +...+\Delta s_m=m
    \end{equation*}
    such that all $\Delta s_j \in B_\epsilon(1)$, $j=1,..,m-1$ are sufficiently close to $1$.\\[0.05cm]
    Then with a uniform choice of $\epsilon>0$ one can achieve that \\
    for all $\big( \zeta, \Delta s_1, ..,\Delta s_{m-1}\big) \in (0,\epsilon)\times B_\epsilon(1)^{m-1}$
    \begin{itemize}
        \item the spectral gap
        \begin{equation*}
            E_+\big(V_{\zeta,\Delta s_1,..,\Delta s_{m-1}}\big) > E_+
        \end{equation*}
        is bounded below by a uniform constant $E_+>0$,
        \item the index is given as
        \begin{equation*}
            \mu_\pm \big(V_{\zeta,\Delta s_1,..,\Delta s_{m-1}}\big) =
            \begin{cases}
                m & \text{if $m$ is odd}\\
                m+1 &\text{if $m$ is even}\,.
            \end{cases}
        \end{equation*}
    \end{itemize}
\end{lemma}
\begin{proof}
    We claim that in a small neighborhood 
    \begin{equation}\label{Eq-ParamNeighborhood}
        B_{\epsilon}(1)^{m-1} \times [0,E_+]\times (0,\zeta_+) \ni (\Delta s_i,E,\zeta)
    \end{equation}
    of the symmetric configuration $\Delta s_1=...=\Delta s_{m-1}=1$, $E=0$, the matrix $M_E(V)-\id$ invertible. 
    Corollary \ref{Cor-Stability} then implies $\mu_\pm(V-E)=\mu_\pm (V_{sym})$. The symmetrized $V_{sym}=V_0^{\ast m}$ is an iteration of the basic potential $V_0\vert_{[0,1]}=-\nu^2 \Chi_{[1-\tau,1]}$. Since $\phi=\nu\tau=\pi+ \frac{\zeta}{T}\mathcal C$ and
     \begin{align*}
        a_{crit}&=\frac{1}{2} \tr M_{E=0}(V_0)=\frac{1}{2} \tr \left[\,
        \begin{bmatrix}
            \cos(\nu \tau) & \frac{\sin(\nu \tau)}{\nu} \\[0.1cm] -\nu \sin(\nu\tau) & \cos(\nu\tau)
        \end{bmatrix}
        \begin{bmatrix}
            1 & 1-\tau \\ &1
        \end{bmatrix}
       \, \right] \\[0.1cm]
       &= \cos(\nu\tau) -\frac{\nu\, (1-\tau)}{2}\sin(\nu\tau) 
       \longrightarrow \hspace{0.1cm}-1 + \frac{\mathcal C}{2} 
    \end{align*}
    is confined between $-1$ and the real parts of all other $m^{th}$ roots of unity, \eqref{Eq-FormulaBoxIndex} implies $\mu_\pm(V_{sym})\in\{m,m+1\}$ for odd and even $m$, respectively. To prove our initial claim, we extend the transfer matrix continuously in the limit $\zeta\rightarrow 0$: For energies $E\geq 0$, the transfer matrix of our potentially asymmetric configuration reads 
    \begin{equation}\label{Eq-TransferVariableSpacing}
        \Phi= M_E(V)= \Theta(E+\nu^2,\tau)\Theta(E,R_m)...\Theta(E+\nu^2,\tau)\Theta(E,R_1)
    \end{equation}
    with
    \begin{equation*}
        \Theta(a,b)= 
        \begin{bmatrix}
            \cos(\sqrt{a}\hspace{0.01cm} b) & \frac{\sin(\sqrt{a}\hspace{0.01cm} b)}{\sqrt{a}} \\ 
            -\sqrt{a} \sin (\sqrt{a}\hspace{0.01cm} b) & \cos(\sqrt{a}\hspace{0.01cm} b)
        \end{bmatrix}
    \end{equation*} 
    and $R_j=\Delta s_j-\tau$ close to $1$. Despite $\sqrt{E+\nu^2}\rightarrow +\infty$, we have
    \begin{equation*}
        \sqrt{E+\nu^2}\hspace{0.01cm}\tau =\sqrt{1+\Big(\frac{\zeta}{T}\Big)^2 E} \hspace{0.1cm}\Big[ \pi + \frac{\zeta}{T}\mathcal C\Big] 
        =\pi +\frac{\zeta}{T}\mathcal C + O(\zeta^2)
    \end{equation*}
    and 
    \begin{equation*}
        -\sqrt{E+\nu^2} \sin (\sqrt{E+\nu^2}\hspace{0.1cm}\tau) =
        \sqrt{1+\big(\frac{\zeta}{T}\big)^2 E} \hspace{0.1cm}\frac{\sin(\frac{\zeta}{T}\mathcal C+O(\zeta^2))}{\zeta/T} 
        \longrightarrow \mathcal C\,.
    \end{equation*}
    In particular, the transfer matrix \eqref{Eq-TransferVariableSpacing} extends to a continuous map
   \begin{equation*}
       \Phi: B_\epsilon(1)^{m-1}\times [0,\infty)_E\times [0,\infty)_\zeta \longrightarrow SL(2,\mathbb R).
   \end{equation*}
   Hence, we find a neighborhood \eqref{Eq-ParamNeighborhood} with sufficiently small $\epsilon$, $E_+$, and $\zeta_+$, so that, just like the symmetric $\Phi=M_{E=0}(V_0)^m$, $\Phi-\id$ is invertible.
\end{proof}

\subsection{Diagonalizing the index form}\label{Sec-DiagonalizeIndexForm}
We bound the Morse index for orbits $C^0$-close to a cover $\mathcal O^k$. We first diagonalize the Hessian $\Hess[f_\zeta(\tilde U)]_{q(\cdot)}$ by a time-dependent rotation along the orbit, at the cost of a slight rescaling, and evaluate the dominant and subdominant contributions separately. The dominant contribution is particularly sensitive, as its Schrödinger index can jump under the slightest rescaling. Hence, the entire rescaling must be absorbed by the subdominant contribution, whose index admits a bound continuous in the rescaling parameter. This is possible because Lemma \ref{Lem-ThetaBound} provides a $C^2$-small rotation angle.
For the dominant contribution, we use Lemma \ref{Lem-BoxVar} and the subleading interaction time bound from Proposition \ref{Prop-TimeBound}.
For the subdominant contribution, we invoke our results on singular Schrödinger potentials (§\,\ref{Sec-AbstractSchroedinger} and §\,\ref{Sec-IndexSing}). In both cases, the diagonalization introduces an additive shift $V\rightarrow V-\epsilon$ of the respective Schrödinger potential, to be absorbed by the spectral gap $E_+(V)$.\\[0.1cm]
Fix $k\geq 1$. Consider a sequence $\zeta=\zeta_n\rightarrow 0,\,\delta=\zeta^2$ with orbits 
$\hat q_n=(q_n,T_n)\in C^\infty(S^1=\mathbb R/2k\mathbb Z, \,\mathbb R^2)\times (0,\infty)$ so that
    \begin{equation}
    \ddot q_n + T_n^2f_\zeta'(\widetilde U)\nabla\widetilde U\big\vert_{q_n}=0
        \label{Eq-EOMqT}
    \end{equation}
     at the same energy 
    $E=\frac{\dot q_n^2}{2T_n^2}+f_\zeta(\widetilde U)\big\vert_{q_n}\,$, and
    the $q_n$ $C^0$-converge to the $k$-fold cover $\mathcal O^k :\mathbb R/2k\mathbb Z \longrightarrow \mathbb R^2$ of a tangency-free 2-bounce orbit 
    $\mathcal O:\mathbb R/2\mathbb Z\longrightarrow \overline{\Omega}$. Abbreviate $T=T_n$. The Morse index of $\hat q_n=(q_n,T_n)$ is the Schrödinger index
\begin{align}
    &\Morse(\hat q_n)=\mu_-\left(-T_n^2\Hess[f_\zeta(\widetilde U)]_{q_n(\cdot)}:\mathbb R/2k\mathbb Z \longrightarrow Sym(\mathbb R^2)\right)\nonumber \\[0.1cm]
    &\hspace{0.3cm}= \sup \big\{\dim F \,\big\vert\, F\subset W^{1,2}(\mathbb R/2k\mathbb Z,\mathbb R^2) \hspace{0.2cm}\text{such that $I\big\vert_{F\times F}<0\,$ negative-definite}\big\} \label{Eq-MorseSchroedinger}
\end{align}
where $I:W^{1,2}(S^1,\mathbb R^2)\times W^{1,2}(S^1,\mathbb R^2)\longrightarrow \mathbb R$ is the index form 
\begin{equation*}
    I(\varphi,\varphi)= \int_{\mathbb R/2k\mathbb Z} \Abs{\dot\varphi}^2 -\big\langle \varphi,\; T_n^2 \Hess[f_\zeta(\widetilde U)]_{q_n(\cdot)}\;\varphi\big\rangle \,.
\end{equation*}
Since $f_\zeta(\widetilde U)$ vanishes except in a tiny strip along $\partial \Omega$, Lemma \ref{Lem-ShapeFunction} shows
\begin{equation*}
    \Hess[f_\zeta(\widetilde U)] = f_\zeta''(\widetilde U) \ket{J_0 \dot \rho}\bra{J_0 \dot \rho} + \frac{\kappa}{1-\kappa h}\,f_\zeta'(\widetilde U)\ket{\dot \rho}\bra{\dot\rho} \,.
\end{equation*}
Lemma \ref{Lem-ThetaBound} yields a rotation angle $\Theta =\Theta_n \in C^\infty(\mathbb R/2k\mathbb Z,\mathbb R)$ satisfying 
\begin{equation*}
    \norm{\Theta_n}{C^0}+\norm{\dot \Theta_n}{C^0}+\norm{\ddot \Theta_n}{C^0} \longrightarrow 0
\end{equation*}
and 
\begin{equation*}
    \dot \rho(l)\big\vert_{q_n(s)}= \pm \Big(\cos \Theta(s), \, \sin \Theta(s)\Big)
    \hspace{0.3cm}
    \text{for all $s\in q_n^{-1}\big(\big\{f_\zeta(\widetilde U)>0\big\}\big)$.}
\end{equation*}
In particular, we can diagonalize
\begin{equation*}
    \begin{bmatrix}
        \cos \Theta & \sin \Theta \\ -\sin \Theta & \cos\Theta
    \end{bmatrix}
    \Hess[f_\zeta(\widetilde U)]
     \begin{bmatrix}
        \cos \Theta & -\sin \Theta \\ \sin \Theta & \cos\Theta
    \end{bmatrix}
    =
    \begin{bmatrix}
       \frac{\kappa}{1-\kappa h} \, f_\zeta'(\widetilde U) & \\ 
        & f_\zeta''(\widetilde U)
    \end{bmatrix}\,.
\end{equation*}
This comes at the cost of introducing a $\dot \Theta$-dependent term in
\begin{align*}
    I\left(e^{\Theta J_0}\varphi,\, e^{\Theta J_0}\varphi\right)
    &= 
    \int \Abs{\dot\varphi + \dot \Theta \,J_0 \varphi}^2 + \Big\langle \varphi , 
    \begin{bmatrix}
        -\frac{\kappa T}{1-\kappa h}\, Tf_\zeta'(\widetilde U) & \\
        & \hspace{-0.2cm}-T^2f_\zeta''(\widetilde U)
    \end{bmatrix}
    \varphi \Big\rangle \\[0.1cm] 
    &\geq \int \Abs{\dot \varphi}^2 + 2\, \dot\Theta \big\langle \dot\varphi, J_0 \varphi \big\rangle + 
    \Big\langle \varphi , 
    \begin{bmatrix}
        -\frac{\kappa T}{1-\kappa h}\, Tf_\zeta'(\widetilde U) & \\
        & \hspace{-0.2cm}-T^2f_\zeta''(\widetilde U)
    \end{bmatrix}
    \varphi \Big\rangle \,.
\end{align*}
For $\varphi=(\varphi_1,\varphi_2)\in W^{1,2}(\mathbb R/2k\mathbb Z,\mathbb R^2)$, we rearrange 
\begin{equation*}
    \int \dot\Theta\, \big\langle \dot \varphi, J_0 \varphi\big\rangle 
    = \int \dot\Theta\cdot \big[\dot \varphi_2 \,\varphi_1-\dot \varphi_1 \,\varphi_2\big]
    = - \int 2 \,\dot \Theta \,\dot\varphi_1 \,\varphi_2 - \int \ddot \Theta \, \varphi_1 \varphi_2
\end{equation*}
into an expression without $\dot \varphi_2$.
Since $\norm{\Theta_n}{C^2}\rightarrow 0$, we eventually get
\begin{align*}
    I\left(e^{\Theta J_0}\varphi\,,e^{\Theta J_0}\varphi\right)
    &\geq  \int \big[1-2\norm{\dot \Theta}{C^0}\big]\,\dot\varphi_1^2
    + \left[-\,\frac{\kappa T}{1-\kappa h}\, Tf_\zeta'(\widetilde U)- \norm{\ddot \Theta}{C^0}\right]\varphi_1^2 \\[0.1cm]
    & \hspace{0.8cm} + 
    \int \dot\varphi_2^2 + \left[-T^2 f_\zeta''(\widetilde U)-2\norm{\dot\Theta}{C^0}-\norm{\ddot \Theta}{C^0}\right]\varphi_2^2 \\[0.2cm]
    &\geq \frac{1}{1+\epsilon} \left[ \hspace{0.1cm}\int \dot\varphi_1^2 + \left[ -(1+\epsilon)\frac{\kappa T}{1-\kappa h}\, Tf_\zeta'(\widetilde U)-\epsilon\right]\varphi_1^2\hspace{0.1cm}\right] \\[0.1cm]
    & \hspace{0.8cm} + 
    \int \dot \varphi_2^2 +\left[-T^2 f_\zeta''(\widetilde U)-\epsilon\right]\varphi_2^2
\end{align*}
with an arbitrarily small $\epsilon>0$. The last expression splits into a $\varphi_1$-part with $\frac{\kappa T}{1-\kappa h}\, Tf_\zeta'(\widetilde U)$ and a $\varphi_2$-part with $T^2f_\zeta''(\widetilde U)$. Crucially, the dominant contribution $T^2f_\zeta''(\widetilde U)$ is not rescaled by a prefactor $(1+\epsilon)$. 
As in Example \ref{Example-Dom}, the parameters $\nu$, $\tau$ for the dominant sector are at the threshold where the index can jump by an additional $2k$. Rescaling by a $\zeta$-independent factor would result in a substantial overestimate of the index.
In the subdominant sector, the rescaling can be absorbed into the parameter $\kappa$. \\[0.1cm]
\textit{1. Dominant contribution.} By Proposition \ref{Prop-TimeBound}, 
\begin{equation*}
    q_n^{-1}\left(\big\{ f_\zeta(\widetilde U)>0\big\}\right) =
    \bigsqcup_{j=1}^{2k} I_j(n)
\end{equation*}
is a disjoint union of intervals $I_j(n)=B_{r_n}(s_j)$ converging to $j=1,..,2k \in \mathbb R/2k\mathbb Z$. Their lengths
\begin{equation}
    \ABS{I_j(n)}\leq 2\,\bar r_n := \frac{\zeta}{T} \Big[\pi + \frac{\zeta}{T}\cdot0^+\Big] \label{Eq-QuoteTimeBound}
\end{equation}
are bounded to subleading order in $\frac{\zeta}{T}$.
As an outer envelope for the dominant contribution, we use box potentials
\begin{equation*}
    V_{dom}(n)= \sum_{j=1}^{2k} -\left[\frac{T}{\zeta}\right]^2 \Chi_{(-\bar r_n,\bar r_n)}\big(\bullet- s_j(n)\big) \leq -T^2 f_\zeta''(\widetilde U)\big\vert_{q_n(\cdot)}
\end{equation*}
with slightly variable spacings $s_{j+1}(n)-s_j(n)\rightarrow 1$.  
For the component $\varphi_2\in W^{1,2}(\mathbb R/2k\mathbb Z,\mathbb R)$,
Proposition \ref{Prop-CharIndex} and Lemma \ref{Lem-BoxVar} give decompositions
\begin{equation*}
    W^{1,2}(\mathbb R/2k\mathbb Z,\mathbb R)= 
    \mathcal E_{\leq 0} \big(V_{dom}(n)\big)
    \oplus \mathcal E_+\big(V_{dom}(n)\big)
\end{equation*}
with
\begin{equation}
    \dim  \mathcal E_{\leq 0} \big(V_{dom}(n)\big) = 2k+1\,.
    \label{Eq-DimEleqDom}
\end{equation}
Restricted to $\varphi_2\in \mathcal E_+(V_{dom}(n))$, 
\begin{equation*}
    I_{V_{dom}(n)-\epsilon\;} (\varphi_2,\varphi_2) =
    \int \dot \varphi_2^2 + \big[V_{dom}(n)-\epsilon\big]\,\varphi_2^2 
    \geq \big[E_{dom}^+ -\epsilon\big]\norm{\varphi_2}{L^2}^2
\end{equation*}
becomes positive-definite, due to $E^+(V_{dom}(n))\geq E^+_{dom}>0$. As in Example \ref{Example-Dom}, \eqref{Eq-DimEleqDom} relies on the subleading decay in \eqref{Eq-QuoteTimeBound}. Otherwise, we would have $\dim \mathcal E_{\leq 0}(V_{dom})=4k$. \\
\textit{2. Subdominant contribution.}
For the subdominant potential
\begin{equation*}
    V_{sub}(n)=-\,\frac{\kappa T}{1-\kappa h} \, T f_\zeta'(\widetilde U)\,,
\end{equation*}
we observed in Proposition \ref{Prop-TimeBound} that 
\begin{equation*}
    (1+\epsilon)\int_{I_j(n)} V_{sub}(n)\longrightarrow (1+\epsilon)\hat V_j := - \,(1+\epsilon)\cdot 2\,\kappa_j L \,.
\end{equation*}
The singular potential 
\begin{equation*}
    V_{\infty}= \sum_{j=1}^{2k} \hat V_j \,\delta(\bullet -j)
\end{equation*}
produces a decomposition 
\begin{equation*}
    W^{1,2}(\mathbb R/2k\mathbb Z,\mathbb R) = \mathcal E_{\leq 0}\big((1+\epsilon)^2 \,V_\infty\big) \oplus \mathcal E_+ \big((1+\epsilon)^2\, V_\infty\big)\,.
\end{equation*}
Lemma \ref{Lem-TransitionToLimitV}\,(a), applied to $(1\hspace{-0.05cm}+\hspace{-0.05cm}\epsilon)V_{sub}(n)$ and $(1\hspace{-0.05cm}+\hspace{-0.05cm}\epsilon)V_\infty$, shows that for $\varphi_1\hspace{-0.05cm}\in\hspace{-0.05cm} \mathcal E_+\big((1\hspace{-0.05cm}+\hspace{-0.05cm}\epsilon)^2\, V_\infty\big)$ 
\begin{equation*}
    I_{(1+\epsilon)V_{sub}(n)-\epsilon\,}(\varphi_1,\varphi_1) \geq
    \left[\frac{E_+\big((1+\epsilon)^2\, V_\infty\big)}{1+\epsilon}-B_n-\epsilon\right] 
    \norm{\varphi_1}{L^2}^2
\end{equation*}
is positive-definite once $\epsilon$, bounding $\norm{\Theta}{C^2}$, and $B_n$, controlling the deviation between $V_{sub}$ and $V_\infty$, become sufficiently small.
In fact, $\lim_{\epsilon\rightarrow 0} E_+((1+\epsilon)^2V_\infty)=E(V_\infty)>0$ as the spectral gap $E_+(V_\infty)$ depends continuously on $\kappa_{1},\kappa_2$.
Proposition \ref{Prop-IndexSingular} bounds
\begin{equation*}
    \dim \mathcal E_{\leq 0}\big((1+\epsilon)^2\, V_\infty\big) = 
    \mu_{+}\big((1+\epsilon)^2\, V_\infty\big)
    \leq 2k \,\frac{\theta_{crit}(\epsilon)}{2\pi} +1
\end{equation*}
in terms of 
\begin{equation*}
    \frac{\theta_{crit}(\epsilon)}{2\pi} =
    \oacos \bigg[\sgn \Big(1-(1+\epsilon)^2\frac{\kappa_1+\kappa_2}{2} L\Big) 
    \sqrt{ \Big[\big(1-(1+\epsilon)^2\kappa_1 L\big)\big(1-(1+\epsilon)^2\,\kappa_2 L\big)\Big]^+\,}\;\bigg] \,.
    \label{Eq-ThetaCritEpsilon}
\end{equation*}
\\[0.1cm]
\textit{3. Positivity of the complement.}
Combining the components $\varphi_1, \varphi_2\in W^{1,2}(S^1,\mathbb R)$, we decompose $ W^{1,2}(S^1,\mathbb R^2) = \mathcal E_{\leq 0} \oplus \mathcal E_+$ into 
\begin{align*}
    &\mathcal E_{\leq 0} = \Big(\mathcal E_{\leq 0}\big((1+\epsilon)^2\, V_\infty\big),\;\mathcal E_{\leq 0}\big(V_{dom}(n)\big) \Big)
    \hspace{0.5cm} \text{and}
    \\[0.1cm]
   &\mathcal E_+ \,=
  \Big(\mathcal E_+\big((1+\epsilon)^2\, V_\infty\big),\; \mathcal E_+\big(V_{dom}(n)\big) \Big)\,.
\end{align*}
Then
\begin{equation*}
    I\left(e^{\Theta J_0}\varphi, e^{\Theta J_0}\varphi\right) \geq
    I_{(1+\epsilon)V_{sub}(n)-\epsilon\,}(\varphi_1,\varphi_1) +
    I_{V_{dom}(n)-\epsilon}(\varphi_2,\varphi_2)
\end{equation*}
becomes positive-definite if we restrict to $(\varphi_1,\varphi_2)\in \mathcal E_+$. \\[0.1cm]
As in the definition of the Morse index \eqref{Eq-MorseSchroedinger}, let $F\subset W^{1,2}(S^1,\mathbb R^2)$ be a subspace on which $I\big\vert_{F\times F}\leq 0$ is non-positive. Its preimage under $\varphi\mapsto e^{\Theta J_0}\varphi$ is a subspace $F' \subset W^{1,2}(S^1,\mathbb R^2)$ of the same dimension. With $\varphi\in F'$ and $e^{\Theta J_0}\varphi\in F$, we have
\begin{equation*}
    0 \geq I\left(e^{\Theta J_0}\varphi, e^{\Theta J_0} \varphi\right)
    \geq  I_{(1+\epsilon)V_{sub}(n)-\epsilon\,}(\varphi_1,\varphi_1)+ I_{V_{dom}(n)-\epsilon\,}(\varphi_2,\varphi_2)
\end{equation*}
non-positive on $F'$. As the right-hand side is positive for any non-zero $(\varphi_1,\varphi_2)\in \mathcal E_+$, we conclude $F'\cap \mathcal E_+ =0$. Hence the projection
$ F'\subset \mathcal E_{\leq 0}\oplus \mathcal E_+ \longrightarrow \mathcal E_{\leq 0}$
is injective and 
\begin{equation*}
    \dim F =\dim F' \leq \dim \mathcal E_{\leq 0} \leq 2k \Big[1+\frac{\theta_{crit}(\epsilon)}{2\pi}\Big] +2
\end{equation*}
for any such $F$. By continuity, $\theta_{crit}(\epsilon)$ tends to $\theta_{crit}(\epsilon=0)$ as we take $\epsilon\rightarrow 0$ in the limit $n\rightarrow\infty$.\\[0.2cm]

Our discussion is summarized by the following result, which provides a key ingredient for our non-collapsing argument in §\ref{Sec-NonCollapsing}:

\begin{proposition}[Asymptotic Semi-Continuity]\label{Prop-AsympSemiCont}
\phantom{a}\\
    Consider a tangency-free 2-bounce orbit $\mathcal O:\mathbb R/2\mathbb Z\longrightarrow \overline{\Omega}$ hitting the boundary $\partial \Omega$ in points $p_1=\mathcal O(1)$, $p_2=\mathcal O(2)$, of distance $L=\dist(p_1,p_2)$ and with boundary curvatures $\kappa_j=\kappa(p_j)$.
    Then for any sequence $\hat q_n=(q_n,T_n)$ of solutions to \eqref{Eq-EOMqT} such that $q_n$ $C^0$-converges to a fixed iterate $\mathcal O^k :\mathbb R/2k\mathbb Z\longrightarrow \mathbb R^2$, we get an upper bound
    \begin{equation*}
        \Morse(\hat q_n)\leq 2k \Big[1+\theta_{\mathcal O} + O_n\Big] +2
    \end{equation*}
    in terms of $O_n \longrightarrow 0$ and the number
    \begin{equation*}
        \theta_{\mathcal O} = \oacos \bigg[ \sgn\left(1-\frac{\kappa_1+\kappa_2}{2}L\right)\cdot \sqrt{\Big[(1-\kappa_1 L)(1-\kappa_2 L)\Big]^+}\;\bigg]\,.
    \end{equation*}
     from Proposition \ref{Prop-CalcMeanIndex}.
\end{proposition}

\section{Application of SFT methods}\label{SuperSec-SFT}
In Section \ref{Sec-CalcMeanIndex}, we calculated the asymptotic reduced rotation number $\theta_{\mathcal O}=\lim_{\zeta\rightarrow 0}\theta(\mathcal O_\zeta)$ for the canonical lifts of a 2-bounce orbit $\mathcal O$. Given two intersecting 2-bounce orbits A and B, the Hopf link $A_\zeta \sqcup B_\zeta$ will become non-resonant for $\zeta\rightarrow 0$ if $\theta_A\theta_B<1$.
In this case, Hryniewicz, Momin, and Salomão \cite{HMS} produce $\infty$-many periodic Reeb orbits $\gamma_{(p,q)}$, distinguished by their linkings with $A_\zeta$ and $B_\zeta$. Passing to the billiard limit requires additional control of the Conley-Zehnder index. \\[0.1cm]
In Section \ref{Sec-Model}, we recall the model contact forms from \cite{HMS} and compute $CZ(\gamma_{(p,q)})$ in terms of the linkings.
Hryniewicz, Momin, and Salomão use neck-stretching to translate orbits from their model system to orbits for the Reeb flow of interest.
In Section \ref{Sec-Neck}, we adapt their argument to keep track of the Conley-Zehnder index. This requires a cascade-like structure for the limiting holomorphic building and a careful choice of almost complex structures. As some of these almost complex structures do not provide a maximum principle for holomorphic curves, we include in Appendix \ref{App-NeckPartA} a self-contained proof of the neck stretching procedure, adapted to our setup.

\subsection{Model contact forms from toric domains}\label{Sec-Model}
Equip $\mathbb C^2=\mathbb R^4$ with the standard symplectic form 
$\omega = \D \lambda$ where $\lambda= \frac{1}{2}\sum_{j=0,1} x_j\D y_j -y_j\D x_j$ corresponds to the radial Liouville vector field $V=\frac{1}{2}\sum_{j=0,1}x_j\partial_{x_j}+y_j\partial_{y_j}$. 
Its flow is $\Psi^V_t(z) = e^{t/2}\, z$, which under the moment map
\begin{equation*}
    \pi : \mathbb C^2\longrightarrow \mathbb R^2\,, \hspace{0.2cm} z=(z_0,z_1)\longmapsto
    h= \left(\frac{\abs{z_0}^2}{2}, \frac{\abs{z_1}^2}{2}\right)\,,
\end{equation*}
projects to $h\longmapsto e^{t}\,h$. The image of $\pi$ is exactly the first quadrant $Q=[0,\infty)\times [0,\infty)$. 
Given irrational numbers $\vartheta_0,\vartheta_1 \in (0,1)$ we choose a curve $h(\cdot):(-0^+,1+0^+)\longrightarrow \mathbb R^2$ such that 
\begin{enumerate}[label=\roman*),itemsep=0.1cm]
    \item $h\big([0,1]\big)\subset Q$,
    \item $h(0)=(a,0)$ and $h(1)=(0,b)$ with $a,b>0$,
    \item $\langle \dot h , J_0h\rangle = h_0 \dot h_1 -h_1 \dot h_0 >0$, \label{Item-AngMomenth}
    \item $\langle \ddot h, J_0\dot h\rangle \neq 0$,  \label{Item-AngMomentDoth}
    \item $-J_0\dot h(0)\in \mathbb R^+ (1,\vartheta_1)$ and $-J_0\dot h(1)\in \mathbb R^+ (\vartheta_0,1)$.
\end{enumerate}
In polar coordinates $h = \mathcal R \,e^{i\varphi}$ on $\mathbb R^2=\mathbb C$, (iii) means that $h(\cdot)$ has positive angular momentum $\dot \varphi \mathcal R^2 = \langle \dot h,J_0h\rangle >0$.
Hence, we can reparametrize $h(\cdot)$ radially in the form $\mathcal R=\mathcal R(\varphi)$. The image of $h(\cdot)$ is a level set $\mathcal F^{-1}(1)$ of the homogeneous function $\mathcal F(h)=\abs{h}/\mathcal R(\varphi)$.
The level set $\Sigma := H^{-1}(1)$ of the 2-homogeneous function $H=\mathcal F\circ \pi:\mathbb R^4\rightarrow \mathbb R$
is a compact hypersurface tranverse to $V$.
It carries a contact form $\alpha= \lambda \big\vert_{T\Sigma}$,
which by radial Liouville flow-out $\Psi:S^3\overset{\sim}{\longrightarrow}\Sigma$ corresponds to a rescaling $\Psi^\ast \alpha=\mathfrak f\cdot \alpha_0$ of the standard contact form $\alpha_0=\lambda\vert_{TS^3}$.\\[0.1cm]
In the remainder of this subsection, we discuss periodic Reeb orbits in the complement of the Hopf link $L_j=\{z_j=0\}\cap \Sigma$, $j=0,1$, and compute their Conley-Zehnder indices in terms of the linkings with $L_0$ and $L_1$.
Writing $\big(x_0+iy_0,x_1+iy_1\big)=\big(r_0 \,e^{i\phi_0},\, r_1\, e^{i\phi_1}\big)$, we cover $\Sigma\subset \mathbb C^2$ by coordinate charts 
\begin{enumerate}[itemsep=0.25cm]
    \item $(x_0,y_0, \phi_1)\in B_{\sqrt{2a}}(0)\times \mathbb R/2\pi\mathbb Z \overset{\sim}{\longrightarrow} \mathcal V_+=\Sigma\setminus L_1$ 
    \\[0.1cm] 
    in the vicinity of
    $L_0= 0\times \mathbb R/2\pi \mathbb Z\cong\Sigma\cap (0\times \mathbb C)$,
    \item $(\phi_0,x_1,y_1)\in \mathbb R/2\pi\mathbb Z \times B_{\sqrt{2b}}(0)  \overset{\sim}{\longrightarrow} \mathcal V_-=\Sigma\setminus L_0$ 
    \\[0.1cm]
    in the vicinity of $L_1= \mathbb R/2\pi \mathbb Z \times 0\cong\Sigma\cap ( \mathbb C \times 0)$ and
    \item $\big(\varphi,\,\phi_0/2\pi,\,\phi_1/2\pi\big) \in (0,\pi/2)\times \Big(\mathbb T^2 =\mathbb R/\mathbb Z \times \mathbb R/\mathbb Z\Big) 
    \overset{\sim}{\longrightarrow} \mathcal V_0 = \Sigma \setminus (L_0\sqcup L_1)$
    in between.
\end{enumerate}
Since $h(\cdot)=\big(\frac{1}{2}r_0^2,\frac{1}{2}r_1^2\big)(\cdot)$ is graph-like over $r_0^2$, $r_1^2$ and $\varphi$, respectively, we can express $\alpha=\lambda\big\vert_{T\Sigma}$ in the above coordinates as
\begin{enumerate}[itemsep=0.25cm]
    \item $\displaystyle  \alpha=\frac{x_0\D y_0 -y_0 \D x_0}{2} +\frac{1}{2} \hspace{0.02cm}r_1^2\big(r_0^2\big)\hspace{0.01cm}\D \phi_1$\,,
    \item $\displaystyle  \alpha= \frac{1}{2} \hspace{0.02cm}r_0^2\big(r_1^2\big)\hspace{0.01cm}\D \phi_0 + \frac{x_1\D y_1 -y_1 \D x_1}{2}$\, ,
    \item $\displaystyle \alpha=\frac{1}{2}\hspace{0.02cm}r_0^2(\varphi)\hspace{0.01cm}\D\phi_0 +
    \frac{1}{2}\hspace{0.02cm}r_1^2(\varphi)\hspace{0.01cm}\D\phi_1
    = h_0 (\varphi) \D \phi_0 +h_1(\varphi)\D \phi_1$ \,.
\end{enumerate}
As $\D \alpha$-positive frames for the contact distribution $\xi=\ker \alpha$ we use
\begin{enumerate}[itemsep=0.2cm]
    \item $\displaystyle \Big\{ \mathcal N_+ e_+ = \partial_{x_0}+\frac{y_0}{r_1^2(r_0^2)}\,\partial_{\phi_1}\, ,\hspace{0.2cm} \partial_{y_0} -\frac{x_0}{r_1^2(r_0^2)}\partial_{\phi_1} \Big\}$ graph-like over $\big\{\partial_{x_0},\partial_{y_0}\big\}$,
    \item $\displaystyle \Big\{ \mathcal N_- e_- = \partial_{x_1}+\frac{y_1}{r_0^2(r_1^2)}\,\partial_{\phi_0}\, ,\hspace{0.2cm} \partial_{y_1} -\frac{x_1}{r_0^2(r_1^2)}\partial_{\phi_0} \Big\}$ graph-like over $\big\{\partial_{x_1},\partial_{y_1}\big\}$,
    \item $\displaystyle \Big\{\mathcal N_0 e_0 =\partial_\varphi \,, \hspace{0.2cm} -h_1(\varphi)\partial_{\phi_0}+h_0(\varphi)\partial_{\phi_1}\Big\}$\,.
\end{enumerate}
Let $J:\xi\longrightarrow\xi$ be an almost complex structure that turns $\Abs{\cdot}^2_\xi = \D \alpha (\cdot , J\cdot )\big\vert_{\xi\times \xi}$ into a bundle metric on $\xi$. Any frame of the form "$(e,Je)$" will be positively oriented with respect to $\D \alpha$. Now let $(e,Je)$ satisfying $\Abs{e}^2_\xi =\D \alpha(e,Je)=1$ be any background global trivialization for $\xi\longrightarrow \Sigma$ and adjust the constants $\mathcal N_{0,\pm}>0$ so that also $\Abs{e_{0,\pm}}^2_\xi=1$ are normalized. Then the relations 
\begin{equation*}
    (e_\bullet, Je_\bullet) = (e,Je) \cdot 
    \underbrace{\begin{bmatrix}
        a_\bullet & -b_\bullet \\
        b_\bullet & a_\bullet
    \end{bmatrix}}_{F_\bullet =a_\bullet +ib_\bullet \in \mathbb C^\times} 
    \hspace{0.4cm} \text{for $\bullet =0,+,-$}
\end{equation*}
encode our trivializations as functions $F_\bullet :\mathcal V_\bullet \longrightarrow U(1)\subset \mathbb C^\times$. Similarly, one has transition functions $\mathcal T_\pm :\mathcal V_0 \longrightarrow U(1)\subset \mathbb C^\times$ coming from 
\begin{equation*}
    (e_0, J e_0)= (e_\pm, J e_\pm) \cdot
    \underbrace{
    \begin{bmatrix}
        \alpha_\pm & -\beta_\pm \\ 
        \beta_\pm & \alpha_\pm
    \end{bmatrix}
    }_{\mathcal T_\pm=\alpha_\pm +i \beta_\pm \in \mathbb C^\times} \,.
\end{equation*}
Evaluating all frames along a common interface 
$\mathbb T^2_{\varphi_\ast}= \{\varphi_\ast\}\times \mathbb T^2_{(\phi_0/2\pi,\, \phi_1/2\pi)} \subset \mathcal V_0$ we get $F_0 = F_\pm \cdot \mathcal T_\pm$ by pointwise multiplication in $\mathbb C^\times$.\\[0.1cm]
We record the windings of a given $g:\mathbb T^2_{(\phi_0/2\pi, \,\phi_1/2\pi)}\longrightarrow \mathbb C^\times$ by
\begin{equation*}
    w(g)= \Big((g)_0,(g)_1\Big)= \Big(\;\parbox{3cm}{winding per turn in $\phi_0$-direction},\hspace{0.3cm} \parbox{3cm}{winding per turn in $\phi_1$-direction} \;\Big) 
    \in \mathbb Z\times \mathbb Z \,.
\end{equation*}
\begin{lemma}\label{Lem-Winding11}
    The function $F_0(\phi_0,\phi_1)\in U(1)\subset \mathbb C^\times$ representing our frame $(e_0,Je_0)$ in terms of an unspecified global trivialization $(e,Je)$ has winding 
    \begin{equation*}
        w(F_0)=(1,1)\,.
    \end{equation*}
\end{lemma}
\begin{proof}
    Since $F_+$ extends over a domain where $S^1_{\phi_0}=\partial D^2_{(x_0,\,y_0)}$ is fillable, we necessarily have
    $w(F_+)= \big(0,\,(F_+)_1\big)$. Similarly, since $F_-$ extends from $S^1_{\phi_1}$ to $D^2_{(x_1\,y_1)}$, we get $w(F_-)= \big((F_-)_0, \,0\big)$.
    By comparing 
    \begin{equation*}
        w(F_0) = w(F_+)+w(\mathcal T_+) = \Big((\mathcal T_+)_0, \, (F_+)_1 +(\mathcal T_+)_1\Big)
    \end{equation*}
    with 
    \begin{equation*}
        w(F_0)= w(F_-)+ w(\mathcal T_-) = \Big((F_-)_0+(\mathcal T_-)_0,\, (\mathcal T_-)_1\Big)\,,
    \end{equation*}
    we see that 
    \begin{equation*}
        w(F_0)= \Big((\mathcal T_+)_0,\, (\mathcal T_-)_1\Big)
    \end{equation*}
    can be inferred from the transition functions alone.
    By evaluating 
    \begin{equation*}
        \partial_\varphi = \frac{\partial_\varphi r_0}{r_0}\big[x_0\partial_{x_0}+y_0 \partial_{y_0}\big] 
        \hspace{0.4cm}
        \text{along a circle $\phi_0\longmapsto\big(r_0 e^{i\phi_0}, \; \phi_1=\const\big)$ in $\mathcal V_+$}
    \end{equation*}
    and 
    \begin{equation*}
        \partial_\varphi = \frac{\partial_\varphi r_1}{r_1}\big[x_1\partial_{x_1}+y_1 \partial_{y_1}\big] 
        \hspace{0.4cm}
        \text{along a circle $\phi_1\longmapsto\big(\phi_0=\const\,,\;r_1 e^{i\phi_1}\big)$ in $\mathcal V_-$}\,,
    \end{equation*}
    we observe that the relevant windings are
    $(\mathcal T_+)_0=1$ and $(\mathcal T_-)_1=1$.
\end{proof}
The Reeb vector field of $\alpha$ is
\begin{equation*}
    R= \sum_{j=0,1} \partial_j \mathcal F\Big\vert_{\pi(z)}\hspace{-0.15cm}\cdot \big[x_j \partial_{y_j}-y_j\partial_{x_j}\big] \in T_z\Sigma \,.
\end{equation*}
By $\nabla \mathcal F \perp \dot h$ and $\langle h, \nabla \mathcal F\rangle  =\mathcal F=1$, $\nabla \mathcal F = -J_0 \dot h /\langle \dot h, J_0 h\rangle$, independent of parametrization. In the three coordinate charts, we obtain:
\begin{enumerate}[topsep=0.1cm,itemsep=0.2cm]
    \item $\displaystyle R= \frac{\dot h_1}{\langle \dot h, J_0h\rangle}\big[x_0\partial_{y_0}-y_0\partial_{x_0}\big] -\frac{\dot h_0}{\langle \dot h, J_0h\rangle}\,\partial_{\phi_1}$ \hspace{0.3cm}
    on $\mathcal V_+$\,,
    \item $\displaystyle R=  \frac{\dot h_1}{\langle \dot h , J_0h\rangle}\,\partial_{\phi_0} -\frac{\dot h_0}{\langle \dot h, J_0h\rangle}\big[x_1\partial_{y_1}-y_1\partial_{x_1}\big] $ \hspace{0.3cm}
    on $\mathcal V_-$\,,
    \item $\displaystyle R= \frac{\dot h_1(\varphi)\partial_{\phi_0}-\dot h_0(\varphi)\partial_{\phi_1}}{\langle \dot h, J_0 h\rangle}$ \hspace{0.3cm}
    on $\mathcal V_0$\,.
\end{enumerate}
In particular, $L_0:\phi_1\longmapsto (x_0+iy_0=0,\phi_1)$ and $L_1:\phi_0\longmapsto (\phi_0,\,x_1+iy_1=0)$ are closed Reeb orbits, leaving us with a flow-invariant complement $\mathcal V_0 = \Sigma\setminus (L_0\sqcup L_1)\cong (0,\pi/2)\times \mathbb T^2$ that is foliated by invariant tori $\mathbb T^2_\varphi := \{\varphi\}\times \mathbb T^2_{(\phi_0/2\pi, \, \phi_1/2\pi)}$. Restricted to $\mathbb T^2_{\varphi}$, $R$ generates a linear flow in direction of the outward-pointing normal vector $-J_0\dot h$ to the curve $h(\cdot)$. Condition \ref{Item-AngMomentDoth} ensures that also $\dot h(\cdot)$ has angular momentum  $\langle \ddot h, J_0 \dot h\rangle \neq 0$, so $\dot h$ sweeps monotonically over the wedge from 
$-J_0\dot h(0)=(1,\vartheta_1)$ to $-J_0 \dot h(\pi/2)=(\vartheta_0,1)$. 
For $\vartheta_0,\vartheta_1 \in (0,1)$, the slope $1/\vartheta_0$ exceeds $\vartheta_1$. Hence, we use a convex curve $h(\cdot)$ with $\langle \ddot h,J_0 \dot h\rangle >0$. 
The torus $\mathbb T^2_\varphi$ is foliated by \textit{closed} Reeb orbits whenever the ray $t\longmapsto -J_0 \dot h(\varphi)\cdot t$ has rational slope $\frac{q}{p}\in \mathbb Q$, so that it hits an integer lattice point $(p,q)\in \mathbb N\times\mathbb N$ in the universal covering $\big(\phi_0/2\pi, \,\phi_1/2\pi\big)\in \mathbb R^2$. The first hit occurs when $(p,q)$ is coprime, in which case the minimal period of the orbits on $\mathbb T^2_\varphi$ is
\begin{equation*}
    T_\varphi = T_{(p,q)}= \frac{2\pi\sqrt{p^2+q^2}}{\Abs{\nabla \mathcal F\vert_{h(\varphi)}}} \,.
\end{equation*}
We claim that the linkings of $\gamma=\gamma_{(p,q)}$ with $L_0$ and $L_1$ agree with the number of turns in the $\phi_0$- and $\phi_1$-directions,
\begin{equation}
\link_{L_0}(\gamma)=p\,, \hspace{0.5cm} \link_{L_1}(\gamma)=q \,:
\label{Eq-LinkingsPQ}
\end{equation}
Use $\D\alpha$-positive spanning disks 
\begin{equation*}
    D_0 :(x_0,y_0)\longmapsto (x_0,y_0,\phi_1=0) 
    \hspace{0.4cm} \text{for $L_1 :\phi_0\longmapsto z_0=\sqrt{2h_0(0)}\,e^{i\phi_0}$}
\end{equation*}
and
\begin{equation*}
     D_1 :(x_1,y_1)\longmapsto (\phi_0=0,\,x_1,y_1) 
    \hspace{0.4cm} \text{for $L_0 :\phi_1\longmapsto z_1=\sqrt{2h_1(\pi/2)}\,e^{i\phi_1}$}
\end{equation*}
that
\begin{enumerate}[label=\arabic*.]
    \item reproduce the natural Reeb flow orientations on $L_0$, $L_1$ as boundary orientations for $L_j=\partial D_j$ and
    \item are positively transverse to the Reeb flow, by virtue of $\alpha\wedge \D\alpha [R,\cdot]=\D \alpha$.
\end{enumerate}
Loops of the form $\phi_0 \longmapsto \big(z_0=\const\times e^{i\phi_0},\, z_1(\phi_0)\big)\in \Sigma$ have $L_0$-linking $+1$ for each turn completed in $\phi_0$-direction, whereas loops of the form
$\phi_1 \longmapsto \big(z_0(\phi_1), \, z_1= \const\times e^{i\phi_1}\big)\in \Sigma$ have $L_1$-linking $+1$ for each turn in $\phi_1$-direction, verifying our identifications \eqref{Eq-LinkingsPQ}.

\begin{figure}
 \centering
\begin{minipage}[b]{0.4\linewidth}
 \centering
     \hspace*{0.5cm}\includegraphics{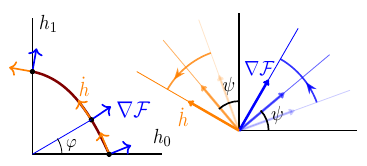}\\[0.6cm]
    \hspace*{0.8cm} (A)
\end{minipage}
\hfill
\begin{minipage}[b]{0.55\linewidth}
 \centering
    \includegraphics{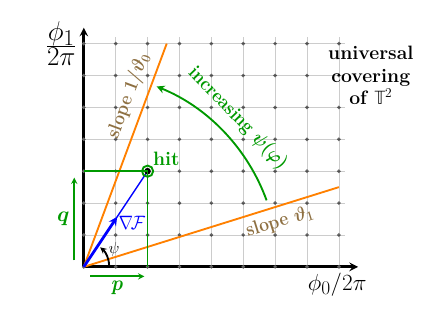}\\
    (B)
\end{minipage}
   \caption{(A) Any radially parametrized curve $h(\cdot)\in Q$ defines a contact form on $S^3$. 
   (B) $S^3\setminus L_0\sqcup L_1$ is foliated by Reeb-invariant tori $\mathbb T^2=S^1_{\phi_0}\times S^1_{\phi_1}$. The Reeb flow on $\mathbb T^2_{\varphi}$ is directed by $\nabla \mathcal F(h(\varphi))$, the normal vector to $h(\cdot)$. For convex $h(\cdot)$, $\nabla \mathcal F(h(\varphi))$ sweeps over a cone in the universal covering of $\mathbb T^2$, and closed Reeb orbits occur precisely when $\mathbb R_+\nabla \mathcal F$ hits a lattice point $(p,q)$. }
 \label{fig:ToricSweep}
\end{figure}

\begin{figure}
    \centering
    \includegraphics{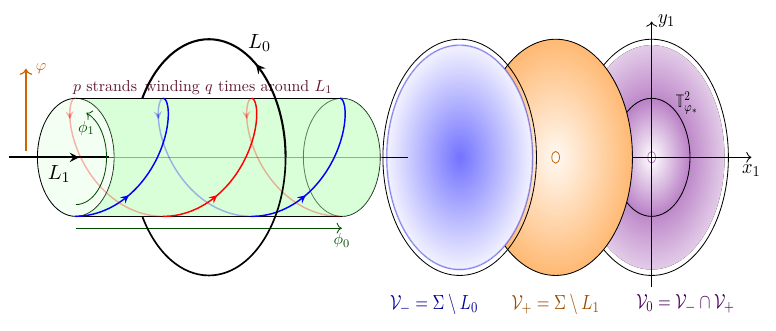}
    \caption{If $\mathbb R_+\nabla \mathcal F(h(\varphi))$ hits a coprime lattice point $(p,q)$, the torus $\mathbb T^2_{\varphi}\subset S^3\setminus L_0\sqcup L_1$ is foliated by simple closed Reeb orbits linking $p$ times with $L_0$ and $q$ times with $L_1$. It suffices to trivialize $\xi$ on tubular neighborhoods $\mathcal V_\pm$ of $L_0$ and $L_1$, as well as on $\mathcal V_0=S^3\setminus L_0\sqcup L_1$, to infer the Conley-Zehnder index in a non-explicit global trivialization of $\xi$ (cf. Lemma \ref{Lem-Winding11} and Proposition \ref{Prop-2(p+q)}).}
    \label{fig:SolidTorus}
\end{figure}

For any action cutoff $S>0$, there are only finitely many tori $\mathbb T^2_\varphi$ foliated by closed Reeb orbits of minimal period $T_\varphi<S$. Denoting the collection of such tori by $\big\{\varphi_1,...,\varphi_m\big\}\subset (0,\pi/2)$, we fix disjointly supported bump functions $\beta_j \in C_c^\infty\big((0,\pi/2)\big)$ such that $\beta_j\equiv 1$ in the vicinity of $\varphi_j$ and $\beta_j \equiv 0$ further away. 
In \cite{HMS} §4.2 the authors assign to each $\varphi_j$ a flow-invariant function $g_j :\mathbb T_{\varphi_j}^2\longrightarrow \mathbb R$ that serves as a Morse function on the orbit space $\mathbb T^2_{\varphi_j}/R \cong S^1$. This allows them to consider a rescaled contact form $\alpha_S= \mathfrak f_S \,\alpha$ with
\begin{equation*}
    \mathfrak f_S =1 + \epsilon \cdot\sum_{j=1}^m \beta_j(\varphi)g_j(\phi_0,\phi_1)\,.
\end{equation*}
Using this perturbed contact form $\alpha_S$, they collect the following observations:
\begin{lemma}[cf. \cite{HMS} Prop. 4.2]\label{Lem-PerturbedModelCont}
    For every choice of $S,\delta>0$, there exists a perturbed contact form $\alpha_S =\mathfrak f_S \, \alpha$, arbitrarily $C^\infty$-close to $\alpha$, such that:
    \begin{itemize}[itemsep=0.1cm]
        \item $\alpha_S$ and $\alpha$ agree in a neighborhood of $L_0\sqcup L_1$. All iterates $L_j^k$ are non-degenerate Reeb orbits whose Conley-Zehnder index in a global trivialization for $\xi$ is given by
            $CZ_{global}(L_j^k)= 2 \floor{k(1+\vartheta_j)}+1$.
        \item Apart from iterates of $L_0$ and $L_1$, all periodic Reeb orbits of action $<S$ lie on the tori $\mathbb T^2_{(p,q)}$ with $T_{(p,q)}<S$\,.
        \item On each such $\mathbb T^2_{(p,q)}$ there are exactly two (simple) periodic orbits $P_0$ and $P_1$. These have 
        \begin{itemize}
            \item action in $T_{(p,q)}+(-\delta,\delta)$, 
            \item linkings $\link_{L_0}=p$ and $\link_{L_1}=q$, 
            \item up to action $<S$ only non-degenerate iterates, and 
            \item index difference $CZ_\tau(P_1)-CZ_\tau(P_0)=1$ in any trivialization $\tau$ of $\xi$.
        \end{itemize}
    \end{itemize}
    In particular, all orbits of action $<S$ are non-degenerate and either iterates of $L_0$, $L_1$ or non-contractible in $\Sigma\setminus (L_0\sqcup L_1)$.   
\end{lemma}
\begin{proof}
    See \cite{HMS} Sections 4.1 and 4.2.1.
\end{proof}
In the proof of \cite{HMS} Prop. 4.2, the authors make the following more precise observation: 
\begin{lemma}[cf. \cite{HMS} p. 375]\label{Lem-CZ01}
    In a $\D \alpha$-positive trivialization $\tau$ that includes $\partial_\varphi$ and therefore is homotopic to our $(e_0,Je_0)$, the indices of $P_0$ and $P_1$ are
    \begin{itemize}[itemsep=0.1cm]
        \item $CZ_\tau=0,1$ if $h(\cdot)$ is convex, $\Delta_2''(\varphi):=-\langle \ddot h, J_0 \dot h\rangle / \langle \dot h,J_0h\rangle <0$,
        \item $CZ_\tau= -1,0$ if $h(\cdot)$ is concave, $\Delta_2''(\varphi)=-\langle \ddot h, J_0 \dot h\rangle / \langle \dot h,J_0h\rangle >0$.
    \end{itemize}
\end{lemma}

We are only interested in the convex case $\langle \ddot h, J_0\dot h\rangle >0$, so from now on we will work with $CZ_\tau=0,1$. 
Unlike \cite{HMS}, we need to determine the CZ-indices not only with respect to $(e_0,Je_0)$, but in a global frame:
\begin{proposition}\label{Prop-2(p+q)}
In a global trivialization of $\xi$, the simple $\alpha_S$-orbits $P_0, P_1 \subset \mathbb T^2_{(p,q)}$ linking $p$ times with $L_0$ and $q$ times with $L_1$ have Conley-Zehnder index
\begin{equation*}
    CZ = 2(p+q) + \eta\,, \hspace{0.3cm}\eta \in\{0,1\}\,.
\end{equation*}
\end{proposition}
\begin{proof}
    Since $\D (\mathfrak f_S \, \alpha)\vert_{\xi\times \xi}=\mathfrak f_S \,\D\alpha \vert_{\xi\times \xi}$\,, a pointwise rescaling turns the $\D \alpha$-symplectic bases $(e_0,Je_0)$ and $(e,Je)$ into $\D \alpha_S$-symplectic bases. These are related by the same unitary transition functions $F_0: \mathbb T^2_{(p,q)}\longrightarrow U(1)=SO(2)$. 
    By a constant rotation (which does not affect the winding of $F_0$), we arrange $(e_0,Je_0)\big\vert_{P(0)}= (e,Je)\big\vert_{P(0)}$ at the starting point of a given periodic orbit $P(t)\in \mathbb T^2_{(p,q)}$.
   The linearized Reeb flow 
    \begin{equation*}
        D\Psi_t\cdot (e,Je)_{P(0)} 
         =(e_0,J e_0)_{P(t)}\cdot \Phi^{(e_0)}(t)  
         = (e,J e)_{P(t)}\cdot F_0(P(t))\,\Phi^{(e_0)}(t)
    \end{equation*}
    can be trivialized in terms of symplectic matrices
        $\Phi_{global}(t)= F_0(P(t))\,\Phi^{(e_0)}(t)$.
    Since $F_0(P(t))$ is periodic, the 'loop property' (see \cite{SalamonLectures} §2.4) yields
    \begin{equation*}
        CZ(\Phi_{global})= CZ\big(\,F_0(P(\cdot))\Phi^{(e_0)}(\cdot)\,\big)
        = 2\, \Mas\big(F_0(P(\cdot))\big) + CZ (\Phi^{(e_0)}) \,,
    \end{equation*}
    in terms of the Maslov index. For the orbits under consideration, we homotope $P(\cdot)\in \mathbb T^2_{(p,q)}$ to a concatenation of paths 
    $\big(0,\frac{\phi_1}{2\pi}\in[0,q]\big)$ and $(\frac{\phi_0}{2\pi}\in[0,p],q)$. By Lemma \ref{Lem-Winding11}, $F_0 \in SO(2)$ winds once for each turn in $\phi_0$-direction and once for each turn in $\phi_1$-direction. Therefore, the Maslov index is
    \begin{equation*}
        \Mas\big(F_0(P(\cdot))\big) = \wind \,\Big[F_0(P(\cdot))\Big] =p+q\,.
    \end{equation*}
    Since by Lemma \ref{Lem-CZ01} one has 
    $CZ(\Phi^{(e_0)}) \in\{0,1\}$, 
    \begin{equation*}
        CZ_{global}(P)=CZ(\Phi_{global})= 2(p+q)+ \eta, \hspace{0.3cm}\eta \in \{0,1\}\,.
    \end{equation*}
\end{proof}

\subsection{Neck Stretching}\label{Sec-Neck}
We modify the neck stretching argument of Hryniewicz, Momin, and Salomão \cite{HMS} to ensure preservation of Conley-Zehnder indices.
First, we recall their existence argument for holomorphic cylinders, based on contact homology in the complement of a Hopf link. For contact homology in more general link complements, see \cite{Momin}. \\
 As in Section \ref{Sec-Model}, we use $\Psi:S^3\overset{\sim}{\longrightarrow}\Sigma$ to present 
$\Psi^\ast\big(\lambda\big\vert_{T\Sigma}\big)= \mathfrak f_\Sigma\cdot \alpha_0, \, \mathfrak f_\Sigma:S^3\longrightarrow (0,\infty),$ as a rescaling of the standard contact form 
$\alpha_0= \lambda\big\vert_{TS^3}$. Under $\Psi$, $L_0\sqcup L_1\subset \Sigma$ corresponds to the standard Hopf link, denoted by the same labels
\begin{equation*}
    K= L_0\sqcup L_1,\hspace{0.3cm} L_0= S^3\cap \{0\}\times \mathbb C, \hspace{0.3cm}
    L_1 =S^3 \cap \mathbb C \times \{0\}.
\end{equation*}
Note that $L_{0,1}$ are Reeb orbits for all of $\alpha_0$, $\mathfrak f_\Sigma \,\alpha_0$, and the perturbed $\mathfrak f_S \,\alpha_0$. In general, $L$ is a Reeb orbit for $\mathfrak f \alpha_0,\, \mathfrak f:S^3\longrightarrow (0,\infty)$ iff
\begin{equation}\label{Eq-LCondition}
    \D \mathfrak f(p)\big\vert_{\xi_p}=0 \hspace{0.3cm}\forall \,p \in L \,.
\end{equation}
Let $\mathcal F_K$ be the set of smooth $\mathfrak f:S^3\longrightarrow (0,\infty)$ satisfying \eqref{Eq-LCondition} for $L=L_{0,1}$, and $\mathcal F_K^{\leq T} \subset \mathcal F_K$ the subset for which all $\mathfrak f\alpha_0$-orbits up to action $\leq T$ are non-degenerate.
For $\mathfrak f\in \mathcal F_K^{\leq T}$, let $\mathcal P^{\leq  T,\,(p,q)}(\mathfrak f\alpha_0)$  be the set of closed $\mathfrak f\alpha_0$-orbits $\gamma$ in $S^3\setminus K$ with bounded action 
$\mathcal A(\gamma)=\int \gamma^\ast (\mathfrak f\alpha_0) \leq T $ and 
\begin{equation}\label{Eq-TypePQ}
    \link_{L_0}(\gamma)=p,\hspace{0.4cm} 
    \link_{L_1}(\gamma)=q \,.
\end{equation}
Orbits $\gamma:\mathbb R/T_\gamma \mathbb Z\longrightarrow S^3\setminus K $ satisfying \eqref{Eq-TypePQ} will be called of 'type $(p,q)$'.
For $P_0,P_1 \in \mathcal P^{\leq T,\,(p,q)}(\mathfrak f\alpha_0)$ with 
$CZ(P_1)-CZ(P_0)=1$ and a 'cylindrical' almost complex structure $J$ on $\mathbb R\times S^3$, Hryniewicz, Momin, and Salomão \cite{HMS} consider the set 
$\mathcal M_J^{\leq T,\,(p,q)}(P_1,P_0)$ of finite-energy $J$-holomorphic cylinders 
$\tilde u =(a,u):\mathbb R\times S^1\longrightarrow \mathbb R\times S^3\setminus K$ from 
$P_1 = \lim_{s\rightarrow+\infty} u(s,\cdot)$ to $P_0=\lim_{s\rightarrow -\infty}u(s,\cdot)$, up to reparametrization. A cylindrical $J$ is \textit{admissible} if all $(\mathbb R\times K)$-avoiding finite-energy cylinders with asymptotics in $\mathcal P_J^{\leq T,\, (p,q)}(\mathfrak f\alpha_0)$ are Fredholm regular. With $\mathbb R$-translations $(a,u)\longmapsto (a+\const\, ,\,u)$ quotiented out, the sets $\mathcal M_J^{\leq T,\,(p,q)}(P_1,P_0)/\,\mathbb R$ are finite for any admissible $J$ (\cite{HMS} Thm. 3.2). This allows to define a chain complex
\begin{equation}
    \big( C_\ast^{\leq T, \,(p,q)}(\mathfrak f\alpha_0),\,\partial\big) = 
    \Bigg(\hspace{0cm}
    \bigoplus_{\substack{P\in \mathcal P^{\leq T,(p,q)}(\mathfrak f\alpha_0), \\
    CZ(P)=\,\ast}} \hspace{-0.8cm}\mathbb Z_2\cdot P ,
    \hspace{0.3cm}\partial P = \hspace{-0.75cm}\sum_{CZ(Q)=CZ(P)-1} 
    \hspace{-0.65cm}
    \#_2 \Big(\mathcal M_J^{\leq T,(p,q)}(P,Q)/\,\mathbb R\Big)\hspace{0cm}\cdot\hspace{0cm} Q
    \hspace{0cm}
    \Bigg)
    \label{Eq-ChainComplex}
\end{equation}
with $\partial^2=0$ proved in \cite{HMS} Thm. 3.3. 
They also show that the homology
\begin{equation*}
    HC_\ast^{\leq T,(p,q)}(\mathfrak f\alpha_0) = \frac{\ker \partial\big\vert_{C_\ast^{\leq T,(p,q)}}}{\im  \partial\big\vert_{C_{\ast+1}^{\leq T,(p,q)}}}
\end{equation*}
is independent of the choice of admissible $J$, and compute 
\begin{equation*}
     HC_{\ast+s}^{\leq S,(p,q)}(\mathfrak f_S\,\alpha_0) \cong H_\ast (S^1)=
     \begin{cases}
         \mathbb Z_2 & \ast =0,1 \\
         0 & \text{else}
     \end{cases}
\end{equation*}
in terms of an unspecified grading shift (\cite{HMS} Prop. 4.2). 
\begin{proposition}[\cite{HMS}+$\epsilon$, Grading of $HC$] \label{Prop-HC}
    One has 
    \begin{equation*}
     HC_{\ast\,+\,2(p+q)}^{\,\leq S,\,(p,q)}\,(\mathfrak f_S\,\alpha_0) 
     \cong H_\ast (S^1)=
     \begin{cases}
         \mathbb Z_2 & \ast =0,1 \\
         0 & \text{else}
     \end{cases}
\end{equation*}
generated by the special orbits $P_0,P_1\subset \mathbb T_{(p,q)}^2$ from Lemma \ref{Lem-PerturbedModelCont}.
\end{proposition}
\begin{proof}
    In \cite{HMS} Lemma 4.5, Siefring's intersection theory \cite{Siefring-IntersectionTheory} is applied to show that, for a special $J$, there are modulo translation exactly two finite-energy cylinders connecting $P_1$ and $P_0$. The $\mathbb Z_2$-chain differential vanishes, so $HC^{\leq T,(p,q)}(\mathfrak f_S\alpha_0)$ is generated by $P_0$ and $P_1$.
    Our claim about the grading follows from Proposition \ref{Prop-2(p+q)}.
\end{proof}
For a closed Reeb orbit $P$ on $S^3$, the mean index $ \overline{CZ}(P) =\lim_{k\rightarrow \infty}\frac{CZ(P^k)}{k}$ and reduced rotation number $\theta(P)$ are related by $\overline{CZ}=2(\theta+1)$. 
Given a non-degenerate $\mathfrak f_0\alpha_0$, $\mathfrak f_0\in \mathcal F_K$, denote by $\theta_j = \theta(L_j)$ the rotation numbers of the Hopf link $K=L_0\sqcup L_1$, restrict to the case $\theta_j\in [0,1]$, and pick a coprime 
$(p,q)\in \mathbb N\times \mathbb N$ with $\theta_0<\frac{p}{q}<\theta_1^{-1}$.
Fix a convex $h(\varphi)\in Q\subset \mathbb R^2$ satisfying the conditions 
i)-v) from Section \ref{Sec-Model}, and calculate the period $T_{(p,q)}$ for the resulting $\mathfrak f_\Sigma \alpha_0$. 
Here $(\vartheta_0,\vartheta_1)$ have to satisfy $\vartheta_0<\frac{p}{q}<\vartheta_1^{-1}$, but need not agree with $(\theta_0,\theta_1)$.
Rescaling $h(\varphi)$ and choosing a sufficiently small $c\in(0,1)$, we arrange $c\,\mathfrak f_\Sigma<\mathfrak f_0<\mathfrak f_\Sigma$. We choose an action cutoff $S>T_{(p,q)}$ and to pass to a perturbed contact form 
\begin{equation*}
    \mathfrak f_{S/c} \;\alpha_0 = \Big(1+\epsilon\sum \beta_j g_j\Big) \mathfrak f_\Sigma\, \alpha_0 \in \mathcal F_K^{\leq S/c}\alpha_0
\end{equation*}
as in Lemma \ref{Lem-PerturbedModelCont}. For a sufficiently small $\epsilon>0$, we sandwich $\mathfrak f_-=c \,\mathfrak f_{S/c}<\mathfrak f_0<\mathfrak f_+=\mathfrak f_{S/c}$. The corresponding contact forms are all non-degenerate up to action $\leq S$. 
For the neck stretching, we rescale $\alpha_0\in \Omega^1(S^3)$ by $a$-dependent functions $\mathfrak f:\mathbb R\times S^3\longrightarrow (0,\infty)$ that interpolate between $\mathfrak f_-$, $\mathfrak f_0$, and $\mathfrak f_+$. Fix a smooth bump function $\Theta$ with $\int \Theta =1$, $\Theta>0$ on $(-2,2)$ and $\Theta\equiv 0$ on $\mathbb R\setminus (-2,2)$. This produces partitions of unity $ \beta_-(a)+\beta_+(a)=1$,
\begin{equation*} \textstyle
    \beta_-(a)=\int_a^\infty \Theta, \hspace{0.3cm}
    \beta_+(a)=\int_{-\infty}^a \Theta,
\end{equation*}
and $\beta_-^{n}(a)+\beta_0^n(a)+\beta_+^n(a)=1$,
\begin{equation*} \textstyle
    \beta_-^n(a)=\hspace{-0.1cm}\int_a^\infty\hspace{-0.1cm} \Theta(\cdot+A_n),\hspace{0.2cm}
    \beta_0^n(a)=\hspace{-0.1cm}\int_{-\infty}^a \hspace{-0.1cm}\Theta(\cdot +A_n)-\Theta(\cdot-A_n),\hspace{0.2cm}
    \beta_+^n(a)=\hspace{-0.1cm}\int_{-\infty}^a \hspace{-0.1cm}\Theta(\cdot -A_n), 
\end{equation*}
for a sequence $A_n=B_n+1\longrightarrow +\infty$.\\ 
We consider the following target spaces $\big(\mathbb R\times S^3, \mathfrak f(a,x)\alpha_0\big)$:
\begin{itemize}[itemsep=0.15cm, leftmargin=0.5cm]
    \item $\I_\pm =\mathbb R\times S^3$ with $\mathfrak f(a,x)=\mathfrak f_\pm(x)$, 
    \item $\III= \mathbb R\times S^3$ with $\mathfrak f(a,x)=\mathfrak f_0(x)$,
     \item $\I_-\vert \II_-\vert\III = 
    \Big[(-\infty,-1]\cup(-1,1)\cup[1,+\infty)\Big]\times S^3$ \\[0.1cm]
    with $\mathfrak f(a,x)=\beta_-(a)\mathfrak f_-(x)+\beta_+(a)\mathfrak f_0(x)$,
    \item $\III\vert \II_+\vert \I_+ =  
    \Big[(-\infty,-1]\cup(-1,1)\cup[1,+\infty)\Big]\times S^3$ \\[0.1cm]
    with  $\mathfrak f(a,x)=\beta_-(a)\mathfrak f_0(x)+\beta_+(a)\mathfrak f_+(x)$,
    \item $\I_-\vert\II_-\vert \III_n \vert\II_+ \vert\I_+=$\\
    \hspace*{-0.3cm}$\Big[(-\infty, -B_n-2] \cup (-B_n-2,-B_n)\cup [-B_n, +B_n] \cup (B_n,B_n+2) \cup [B_n+2,+\infty)\Big]\times S^3$ \\
    with $\mathfrak f(a,x)= \beta^n_-(a)\mathfrak f_-(x)+\beta^n_0(a)\mathfrak f_0(x)+\beta^n_+(a)\mathfrak f_+(x)$.
\end{itemize}
The last consists of two cobordisms with a neck $\III_n=[-B_n,B_n]$ in between.
In all cases, $\partial_a \mathfrak f\geq 0$. To any non-decreasing $\psi:\mathbb R\rightarrow (0,\infty)$, we assign an exact $2$-form
\begin{align}  \label{Eq-omegaPsi}
    \omega_\psi &= \D \big(\psi(a)\,\mathfrak f(a,x)\,\alpha_0(x)\big)\\
    &= \psi(a)\cdot \Big[\left[\frac{\partial_a \psi}{\psi}+\frac{\partial_a \mathfrak  f}{\mathfrak f}\right]\D a\wedge \mathfrak f(a,x)\alpha_0 + \D_x(\mathfrak f(a,x)\alpha_0(x))\Big] \nonumber
\end{align}
on $T(\mathbb R\times S^3)$, which is symplectic wherever $\partial_a \mathfrak f>0$ or $\partial_a\psi>0$.\\
An almost complex structure $J$ on a subset of $\mathbb R \times S^3$ is \textit{cylindrical} if:
\begin{itemize}[itemsep=0.1cm]
    \item $J\partial_a = R_a$ for the Reeb vector field $R_a$ of $\mathfrak f(a,\cdot)\alpha_0$,
    \item $J(\xi)=\xi$ with an $a$-independent $\D \alpha_0$-compatible $J\big\vert_\xi$.
\end{itemize}
In Sectors $\I_\pm$ and $\III$, we choose cylindrical almost complex structures for $\mathfrak f_{\pm,0}\alpha_0$.
In the transitional regimes $\II_\pm$, where $\partial_a \mathfrak f>0$, $J$ has to be compatible with the symplectic form $\omega_{\psi=1}$, but need not preserve the decomposition $\spn(\partial_a,R_a)\oplus \xi$.
Consider $J$-holomorphic curves
\begin{equation*}
    \tilde u=(a,u):S^2\setminus \Gamma \longrightarrow \mathbb R\times S^3, \hspace{0.4cm} J\circ D\tilde u = D\tilde u \circ j
\end{equation*}
where $j$ denotes the complex structure on $S^2=\mathbb CP^1$ and $\Gamma\subset S^2$ is a finite set of punctures. For a cylindrical $J$ and conformal coordinates $j\partial_s =\partial_t$, 
\begin{align*}
    \tilde u^\ast \big[\D a\wedge \mathfrak f(a,x)\alpha_0\big] &= \Big[(\partial_s a)^2+(\partial_t a)^2\Big] \D s \wedge \D t \geq 0 \\[0.1cm]
    \tilde u^\ast \D_x \big[\mathfrak f(a,x)\alpha_0(x)\big] &=
    \mathfrak f\, \D \alpha_0 \big(\pi_\xi \partial_s u, J \,\pi_\xi \partial_s u\big) \;
    \D s \wedge \D t \geq 0,
\end{align*}
where $\pi_\xi :TS^3 \longrightarrow \xi$ denotes the projection along $R_a$.
Likewise, for a $\omega_1$-compatible $J$ as in Sectors $\II_\pm$, we have
$\tilde u^\ast \omega_1 = \omega_1 (\partial_s \tilde u, J\,\partial_s \tilde u) \,\D s \wedge \D t \geq 0$. 
As in \cite{Hofer93}, consider $\Xi= \{\psi:\mathbb R\overset{C^\infty}{\longrightarrow}(0,1), \, \psi'\geq 0\}$.
Integrating pointwise non-negative quantities, we get
\begin{align*}
    E_\lambda &:= \sup_{\psi\in \Xi} \int_{S^2\setminus \Gamma} \tilde u^\ast \omega_\psi \hspace{0.1cm} \in [0,\infty] \\[0.1cm]
    E_\omega &:= \int_{S^2\setminus\Gamma} \tilde u^\ast \omega_{1}\hspace{0.1cm} \in [0,\infty] \,.
\end{align*}
We only use curves of finite \textit{Hofer energy} $E=E_\lambda+E_\omega <\infty$. At the punctures, these are asymptotic to Reeb orbits (cf. Appendix \ref{App-Asymptotics}).
For a finite-energy curve with a single positive puncture asymptotic to an orbit $\gamma^+$, and otherwise negative punctures, Stokes' theorem implies that the energies $E_\omega, E_\lambda \leq \mathcal A(\gamma^+)$ are uniformly bounded by the action of $\gamma^+$.

Since $\mathfrak f_{\pm,0}(x)$ belong to $\mathcal F_K$, so does their pointwise interpolation $\beta_-^n(a)\mathfrak f_-(x)+\beta_0^n(a)\mathfrak f_0(x)+\beta_+^n(a)\mathfrak f_+(x)$. Therefore $L_{0,1}$ are Reeb orbits of all levelwise Reeb vector fields $R_a$ and every $J$ with $J\partial_a=R_a$ will preserve the tangent space to $\mathbb R\times K$. On $\II_\pm$, where $J$ is only $\omega_1$-compatible, we impose this condition by hand.\\

To control the Conley-Zehnder indices of asymptotic orbits, we need Fredholm regularity of our holomorphic curves, so we supplement our conditions on $J$: \\[0.1cm]
\underline{Sectors $\I_\pm$ and $\III$:}
Working with a cylindrical $J$, we choose $J\vert_\xi$ such that every asymptotically cylindrical curve $\tilde u:S^2\setminus \Gamma\longrightarrow \big( \mathbb R\times S^3, J_{\pm, \,0}\big)$ with an injective point $p\in S^2\setminus \Gamma$, $\pi_\xi \,\D\tilde u(p) \neq 0 $, is Fredholm regular (cf. \cite{Wendl-SFT-lectures} Thm. 8.1).\\[0.1cm]
\underline{Sectors $\II_\pm$:}
We require $J$ to be cylindrical along $\mathbb R\times K$ and $\omega_1$-compatible on $\mathcal U_\pm =\II_\pm \setminus \mathbb R\times K$.
Using \cite{Wendl-SFT-lectures} Thm. 7.2, we proceed in two steps: 
\begin{enumerate}[itemsep=0.05cm]
    \item Fix $J_1=J\vert_{\mathcal U_-}$ so that every $\tilde u:S^2\setminus\Gamma\longrightarrow \mathbb R\times S^3=\I_-\vert \II_-\vert\III$ 
    with an injective point in $\mathcal U_-$ is Fredholm regular.
    \item Modify $J_2 =J\vert_{\mathcal U_+}$ so that every $ \tilde u:S^2\setminus  \Gamma \longrightarrow \mathbb R\times S^3 = \III\vert \II_+\vert \I_+$
    and every $\tilde u:S^2\setminus \Gamma \longrightarrow \mathbb R\times S^3 =
        \I_- \vert \II_- \vert \III_n \vert \II_+ \vert \I_+ ,
        \hspace{0.1cm} n\in \mathbb N$  with an injective point in $\mathcal U_+$ is Fredholm regular.
\end{enumerate}
This yields almost complex structures $J_-\vert J_1\vert J_0$, $J_0\vert J_2\vert J_+$ and $J_-\vert J_1\vert J_0^{\III_n}\vert J_2\vert J_+$, for which all $J$-holomorphic curves with non-degenerate asymptotics and an injective point in $\mathcal U_-$ for $\mathbb R\times S^3=\I_-\vert \II_-\vert \III$ and $\mathcal U_+$ else are Fredholm regular. Unlike for $\mathbb R\times S^3 =\I_\pm, \III$ where $J$ is required to be cylindrical, we do not need to control $\pi_\xi \,\D \tilde u(p)$. \\

For cylinders $\tilde u=(a,u):\mathbb R\times S^1 \longrightarrow \mathbb R\times S^3 = \big(\I_\pm \text{ or } \III\big)$ with only one positive and one negative puncture, asymptotic to orbits $P^\pm$ of coprime type $(p,q)$, we distinguish two cases: 
\begin{itemize}
    \item Either $\pi_\xi \,\D u \equiv 0$, in which case $\tilde u$ is a trivial cylinder over $P=P^\pm$ and automatically Fredholm regular by \cite{Wendl-SFT-lectures} Prop. 8.3, 
    \item or by the similarity principle $\pi_\xi \,\D u$ vanishes only in a finite number of points. With $(p,q)$ coprime, $\tilde u$ cannot be a multiple cover. Thus, by \cite{Wendl-SFT-lectures} Thm. 6.19, $\tilde u$ is simple (i.e. embedded except at a finite set of singularities and self-intersections) and we find an abundance of injective points $p\in\mathbb R\times S^1$ with $\pi_\xi \,\D u(p)\neq 0$.
\end{itemize}
In particular, $J_{\pm,0}$ are admissible and give rise to well-defined chain complexes \eqref{Eq-ChainComplex}. Each $J(n):= J_-\vert J_1 \vert J_0^{\III_n}\vert J_2 \vert J_+$ is admissible in the sense of 
\cite{HMS} §2.2.7 and §3.2, so by \cite{HMS} Thms. 3.4 and 3.5, there exist chain maps
\begin{align*}
    &\Phi(J(n))_\ast: C_\ast^{\leq S,\,(p,q)}(\mathfrak f_+\alpha_0)\longrightarrow C_\ast^{\leq S,\,(p,q)}(\mathfrak f_-\alpha_0)\\[0.5cm]
    & P_+\longmapsto \sum_{\vspace{0.1cm}
    \substack{ P_-\in \mathcal P^{\leq S, (p,q)}(\mathfrak f_-\alpha_0)\\[0.05cm]
    CZ(P_+)=CZ(P_-)}}\hspace{-0.2cm}
    \#_2\bigg( \mathcal M^{\leq S,\,(p,q)}_{J(n)}(P_+,P_-) \bigg)\cdot P_-
\end{align*}
counting $J(n)$-holomorphic finite-energy curves $ \tilde u:\mathbb R\times S^1 \longrightarrow \mathbb R\times S^3 \setminus \mathbb R\times K$ that connect $P_+$ and $P_-$. By \cite{HMS} Lemma 4.7, all $\Phi(J(n))_\ast$ are chain homotopic to the trivial chain isomorphism $\text{"}j_\ast\circ \iota_\ast \text{"}:C_\ast^{\leq S,(p,q)}(\mathfrak f_+\alpha_0) \longrightarrow C_\ast^{\leq S, (p,q)}(\mathfrak f_-\alpha_0)$
mapping
\begin{itemize}
    \item $P^0$ to $P^0$ in degree $\ast=2(p+q)$,
    \item $P^1$ to $P^1$ in degree $\ast =2(p+q)+1$.
\end{itemize}
Since $P^0$ and $P^1$ are the only chain generators in their respective degrees, and $\partial P^0=0$, $\partial P^1=0$, we conclude $ \Phi(J(n))_\ast\, P^0 = P^0$. 
Hence, we have the following:
\begin{lemma}(Neck stretching input, adapted from \cite{HMS})\label{Lem-NeckInput}
    For any $n\in \mathbb N$ there exists a $J(n)$-holomorphic cylinder 
    $\tilde u_n=(a_n,u_n):\mathbb R\times S^1\longrightarrow \mathbb R \times S^3 = \I_-\vert\II_-\vert\III_n\vert \II_+\vert \I_+$ that
    \begin{itemize}
        \item stays in the complement of $\mathbb R\times K$,
        \item is asymptotic to an orbit $P^\pm =P^0$ of CZ-index $2(p+q)$,
        \item  and has uniformly bounded Hofer energy
        \begin{equation*}
            \hspace{3cm}E(\tilde u_n)\leq 2 \,\mathcal A(P^+)\leq 2 \,(T_{(p,q)} +\delta)\,.
            \hspace{5cm}\qed
        \end{equation*}
    \end{itemize}
\end{lemma}
We now prove a refinement of the SFT compactness statement used in \cite{HMS} Lemma 5.3. As a key feature, all relevant levels of the limiting holomorphic building are Fredholm-regular curves with one positive and otherwise only negative punctures.
\begin{proposition}[Index-preserving SFT-compactness]\label{Prop-NeckStretching}\hspace{0.1cm}\vspace{-0.4cm}\\
\begin{enumerate}[label=\alph*),itemsep=0.2cm]
    \item A subsequence $\tilde u_n=(a_n,u_n)$ SFT-converges to a (truncated) holomorphic building consisting of the following data: 
    At every level $i\in\{1,..,m\}$, including the special levels $k'<k''$, one has a finite energy $J[i]$-holomorphic map 
    \begin{equation*}
       \tilde u_\infty^i =(a_\infty^i,u_\infty^i) : \mathbb R\times S^1 \setminus \Gamma_i \longrightarrow \mathbb R\times S^3
    \end{equation*}
    where 
    \begin{itemize}[itemsep=0.15cm]
        \item 
        \begin{equation*}
            \hspace{2cm}\big(\,\mathbb R\times S^3, J[i]\,\big) =
            \begin{cases}
                \big(\I_+, J_+\big) 
                & \text{for $i>k''$} \\[0.1cm]
                \big(\III\vert\II_+\vert\I_+,J_0\vert J_2\vert J_+\big) 
                & \text{for $i=k''$} \\[0.1cm]
                \big( \III, J_0\big) 
                & \text{for $k'<i<k''$} \\[0.1cm]
                \big( \I_-\vert \II_-\vert \III, J_-\vert J_1 \vert J_0 \big)
                &\text{for $i=k'$} \\[0.1cm]
                \big(\I_-,J_- \big) 
                & \text{for $i<k'$}\hspace{0.5cm},
            \end{cases}
        \end{equation*}
         \item $\Gamma_i \subset \mathbb R\times S^1$ is a finite set of \textbf{negative punctures},
        \item $\tilde u_\infty^i$ has a negative puncture at $\{-\infty\}\times S^1$ and a unique positive puncture at $\{+\infty\}\times S^1$, asymptotic to orbits $P_i^\pm$, respectively,
        \item adjacent orbits $P_i^+ = P_{i+1}^-$ coincide, and $P_i^\pm$ is a Reeb orbit for $\mathfrak f_0\alpha_0$ or $\mathfrak f_\pm \alpha_0$ depending on the respective cylindrical end of $\big(\mathbb R\times S^3, J[i]\big)$. 
    \end{itemize}
    Here $P_1^-=P_m^+=P^0$ are the asymptotic orbits of the original sequence~$\tilde u_n$. \\[0.1cm]
    SFT-convergence means that there exist sequences $z_n^i=(s_n^i,t')\in \mathbb R\times S^1$ with $s_n^{i+1}-s_n^i \longrightarrow +\infty$, $a_n(z_n^{i+1})-a_n(z_n^i)\longrightarrow +\infty$ so that the shifted maps
    \begin{equation*}
        \big(a_n-a_n(z_n^i),\,u_n\big)\big(\bullet +s_n^i, \bullet+t'\big)\longrightarrow \tilde u_\infty^i(\bullet, \bullet)
    \end{equation*}
    converge in $C_{loc}^\infty\big(\mathbb R\times S^1 \setminus \Gamma_i ,\; \mathbb R\times S^3\big)$.
    \item Abbreviate $P_-=P_1^-$, $P_+=P_m^+$ and $P_i=P^+_i=P_{i+1}^-$ for $i=1,..,m-1$. Then the collection $\{P_\pm, P_1,..,P_{m-1}\}$ satisfies:
    \begin{itemize}[itemsep=0.1cm,topsep=0.1cm]
        \item(Linking) Each $P_i$ is an orbit of type $(p,q)$,
        \item(Action monotonicity)\\[0.05cm]
        $\displaystyle \mathcal A(P_-)\leq ... \leq  \mathcal A(P_i)\leq \mathcal A(P_{i+1})\leq ...\leq \mathcal A(P_+)$,
        \item\textbf{(Index monotonicity)}\\[0.05cm]
        $\displaystyle CZ(P_-)\leq ... \leq CZ(P_i)\leq CZ(P_{i+1})\leq ... \leq CZ(P_+)$.
    \end{itemize}
    For the last property, we assume that, like $\mathfrak f_\pm\alpha_0$, $\mathfrak f_0\alpha_0$ satisfies very weak dynamical convexity up to action $\mathcal A(P_+)$ as in Definition \ref{Def-VWDynConv} below.
\end{enumerate}
\end{proposition}

\begin{definition}\label{Def-VWDynConv}
    A contact form $\mathfrak f\alpha_0$ on $S^3$ satisfies \textit{'(very) weak dynamical convexity up to action $T$'} if every closed Reeb orbit of action $\leq T$ has CZ-index $\geq 2$ ($\geq 1$) in a global trivialization of $\xi=\ker \alpha_0$. 
\end{definition}

With the orbit $P^\pm=P^0$ from Lemma \ref{Lem-NeckInput} as input, Proposition \ref{Prop-NeckStretching} yields: 

\begin{corollary}\label{Cor-NeckStretchOutput}
     Suppose $\mathfrak f_0\alpha_0$, $\mathfrak f_0\in \mathcal F^{\leq S}_K$, with
   \begin{equation*}
       \theta_0<\frac{p}{q}<\theta_1^{-1} \hspace{1cm}\text{ for some coprime $(p,q)\in \mathbb N\times \mathbb N$}
   \end{equation*}
   satisfies very weak dynamical convexity up to action $S$.
   Then $\mathfrak f_0 \alpha_0$ has a closed Reeb orbit $\gamma : \mathbb R/T_\gamma\mathbb Z\longrightarrow S^3 \setminus K$ of type $(p,q)$, index $CZ(\gamma)=2(p+q)$ and action $\mathcal A(\gamma)\leq T_{(p,q)}+0^+$.
\end{corollary}

\begin{proof}[Proof of Proposition \ref{Prop-NeckStretching}]
\textbf{a)} The results from part a) are stated and used in \cite{HMS} §5.2, except for the more specific choice of almost complex structures $J$ and the observation that, despite the absence of a maximum principle for some of these $J$'s, all punctures $\Gamma_i$ are \textit{negative}. See Appendix \ref{App-NeckPartA} for a self-contained proof of the SFT compactness statement. Negativity of the punctures is confirmed by their charge (cf.\ Lemma \ref{Lem-ClocConvergence}). \\[0.1cm]
\textbf{b)} Our specific choice of almost complex structures allows us to control the Conley-Zehnder indices across the building. First, however, we need information about the linking. Given the results from a), $\vartheta_0<\frac{p}{q}<\vartheta_1^{-1}$ and $\theta_0<\frac{p}{q}<\theta_1^{-1}$, Hryniewicz, Momin and Salomão show that all limit orbits $P_i$ stay in the complement of $K=L_0\sqcup L_1$ (see the proof of \cite{HMS} Lemma 5.3). 
Every $P_i$ is of the same type $(p,q)$ as $P_\pm$: Since $P_i=P_i^+$ lies in $S^3 \setminus K$, we find a nearby loop $u_\infty^i\big\vert_{\{ +L\}\times S^1}$, where $\Gamma_i \subset (-\infty,L)\times S^1$ and $u_\infty^i([L,\infty)\times S^1)\subset S^3\setminus K$. By the $C_{loc}^\infty$-convergence, 
$u_n(\bullet +s_n^i, \bullet + t')\big\vert_{\{L \}\times S^1}$ eventually lies in a tubular neighborhood $\mathcal N$ of this loop in $S^3\setminus K$. Therefore, $u_\infty^i\big\vert_{[L,\infty)\times S^1}$ and $u_n (\mathbb R\times S^1)\subset S^3 \setminus K$ provide homotopies
\begin{equation*}
    P_i = P_i^+ 
    \hspace{0.1cm}
    \underset{\vspace{0.1cm} \hspace{0.1cm}u_\infty^i}{\sim} 
    \hspace{0.1cm}
    u_\infty^i\big\vert_{\{L\}\times S^1}
    \hspace{0.1cm}
    \underset{\vspace{0.1cm} \hspace{0.1cm}\mathcal N}{\sim} 
    \hspace{0.1cm}
    u_n(\bullet+s_n^i, \bullet + t')\big\vert_{\{L\}\times S^1}
    \hspace{0.1cm}
    \underset{\vspace{0.1cm} \hspace{0.1cm}u_n}{\sim} 
     \hspace{0.1cm}
    P_\pm
    \hspace{1.5cm}
    \text{in}\hspace{0.2cm} S^3\setminus K \,.
\end{equation*}
Hence, $P_i$ and $P_\pm$ represent the same homotopy class $(p,q)\in \pi_1(S^3\setminus K)\cong \pi_1(S^1\times S^1)\cong \mathbb Z \oplus \mathbb Z$. 
By similar arguments, the asymptotic orbit $P_z$ at a puncture $z\in \Gamma_i$ is either contained in $K$ or contractible in $S^3\setminus K$. \\
With the action monotonicity
\begin{equation*}
    \mathcal A(P_-)\leq ... \leq  \mathcal A(P_i)\leq \mathcal A(P_{i+1})\leq ...\leq \mathcal A(P_+)
\end{equation*}
proved in Appendix \ref{App-NeckPartA}, it remains to verify the index monotonicity
\begin{equation*}
CZ(P_-)\leq ... \leq CZ(P_i)\leq CZ(P_{i+1})\leq ... \leq CZ(P_+) \,.
\end{equation*}
As a preparation, we confirm that all $u_\infty^i$ are Fredholm regular.
First of all,  $u_\infty^i$ cannot be multiply covered because at its unique positive puncture $u_\infty^i$ is asymptotic to an orbit of coprime type $(p,q)$. 
Therefore, $u_\infty^i$ is simple, i.e., embedded except at a finite set of singularities and self-intersections (\cite{Wendl-SFT-lectures} Thm.\ 6.19). All but finitely many points in $\mathbb R\times S^1\setminus \Gamma_i$ are injective points of $u_\infty^i$. For the curves $u_\infty^i$, $i=k',k''$ of type $\II_\pm$, the existence of an injective point mapped into $\II_\pm =(-1,1)\times S^3$ is enough to ensure Fredholm regularity. 
For $u_\infty^i$, $i\neq k',k''$ mapping into one of the symplectizations $\I_\pm$ or $\III$, we distinguish two cases:
\begin{itemize}
    \item[(1)]$\pi_\xi \,\D u_\infty^i \not\equiv 0$. Carleman's similarity principle (\cite{Wendl-SFT-lectures} Prop.\ 8.2), with the asymptotics of $u_\infty^i$ (\cite{HWZ-Asymptotics-FIM} Thm.\ 2.8(ii)), implies $\pi_\xi \, \D u_\infty^i \neq 0$ except at a finite set of points. Any injective point $p\in \mathbb R\times S^1 \setminus \Gamma_i$ with $\pi_\xi \,\D u_\infty^i (p)\neq 0$ guarantees that $u_\infty^i$ is Fredholm regular.
    \item[(2)] $\pi_\xi\, \D u_\infty^i \equiv 0$. Here $u_\infty^i(\mathbb R\times S^1 \setminus \Gamma_i)$ is contained in the image of $P_i$. Moreover, $\Gamma_i = \varnothing$ because, at any $z\in \Gamma_i$, $u_\infty^i$ would be asymptotic to an orbit that has the same image as $P_i$ but is contractible in $S^3\setminus K$. As a trivial orbit cylinder, $u_\infty^i$ is Fredholm regular (\cite{Wendl-SFT-lectures} Prop.\ 8.3).
\end{itemize}
 Case (2) does not occur in a holomorphic building coming from an admissible collection as in Appendix \ref{App-NeckPartA} because, for any fixed $R>0$, $\Gamma_i=\varnothing$ results in 
\begin{equation*}
    \int_{[-R,R]\times S^1} \tilde u_n(\bullet+s_n^i, \bullet +t')^\ast \,\D (\mathfrak f(a,\cdot)\alpha_0)  \longrightarrow \int_{[-R,R]\times S^1} \Abs{\pi_\xi \,\partial_s u_\infty^i}^2 =0 \,.
\end{equation*}
Having established Fredholm regularity, we are ready to prove the index monotonicity. Let $\tau$ be global trivialization of $\xi=\ker \alpha_0$.
By the Fredholm regularity, the index of $u_\infty^i$ (\cite{Wendl-SFT-lectures} §7.1, cf.\ \cite{HWZ-Properties3-FredholmTheory,Dragnev}) satisfies
\begin{align*}
    0\leq \ind(u_\infty^i)&= 
    \underbrace{\left[\frac{\dim(\mathbb R\times S^3)}{2}-3\right]\cdot\chi(\mathbb R\times S^1\setminus \Gamma_i)}_{\# \Gamma_i}
    + 
    \underbrace{2 \,c_1^\tau \Big((u_\infty^i)^\ast T(\mathbb R \times S^3),J[i]\Big)}_{=\,0} \\[0.2cm]
    & \hspace{1.3cm}+\, CZ_\tau(P_i^+) - CZ_\tau(P_i^-)
    -\sum_{z\in \Gamma_i} CZ_\tau(P_z) \\[0.2cm]
    &= \hspace{0.2cm} CZ(P_i^+)- CZ(P_i^-)- \sum_{z\in \Gamma_i}\big[CZ(P_z)-1\big]\,,
\end{align*}
so our assumption of 'very weak dynamical convexity' results in $CZ(P_i^+)\geq CZ(P_i^-)$. For the relative first Chern number $c_1^\tau$ (\cite{Wendl-BookHoloLowDim} §8.3.3) we argue as follows: 
For $\mathbb R\times S^3= \II_\pm$, $J$ need not preserve the contact structure. Yet, we can choose $J$ from the $C^0$-open subset
\begin{equation*}
    \mathfrak O = \Big\{ J \text{ cylindrical on $\mathbb R\times S^3\setminus \II_\pm$\,,\; $\omega_1$-compatible on $\II_\pm$ }\Big\vert \hspace{0.1cm} \alpha_0(J\partial_a)>0 \hspace{0cm}\text{ on $\overline{\II_\pm}$} \Big\}
\end{equation*}
and use a Riemannian metric $\omega_\psi(\cdot, J\cdot)$ to produce a $J$-invariant decomposition 
\begin{equation*}
    T(\mathbb R\times S^3)= \Big[\mathcal S =\spn(\partial_a,J\partial_a)\Big]\oplus \mathcal S^\perp
\end{equation*}
that coincides with $\spn(\partial_a, R_a)\oplus \xi$ outside of $\II_\pm$. For $J\in \mathfrak O$ one has $\mathcal S\cap\xi =0$, so the projection along $\mathcal S$ yields an isomorphism $\mathcal S^\perp\simeq \xi$ that lifts $\tau$ to a global trivialization of $\mathcal S^\perp$.
Since the complex line bundles $\mathcal S$ and $\mathcal S^\perp$ have global trivializations asymptotic to $(\partial_a, R_a)$ and $\tau$, respectively,
\begin{equation*}
    c_1^\tau\Big((u_\infty^i)^\ast T(\mathbb R\times S^3),J\Big) =
    c_1^\tau \big((u_\infty^i)^\ast \mathcal S, J\big) + c_1^\tau \big((u_\infty^i)^\ast \mathcal S^\perp, J\big) =0+0=0\,.
\end{equation*}
This completes the proof of Proposition \ref{Prop-NeckStretching}.
\end{proof}
\begin{remark}
    For Case (2) in the proof of Proposition \ref{Prop-NeckStretching}, there is an alternative argument to achieve index monotonicity without Fredholm regularity and $\Gamma_i =\varnothing$: By $\pi_\xi \,\D u_\infty^i \equiv 0$, $P_i^+=\gamma^{m_+}$ and $P_i^-=\gamma^{m_-}$ are iterations of the same Reeb orbit, and by the action monotonicity $m_+\geq m_-$. The iteration monotonicity of the Conley-Zehnder index (\cite{HWZ-FEF} Prop.\ 8.2) implies $CZ(\gamma^{m_+})\geq CZ(\gamma^{m_-})$. 
\end{remark}

\section{Non-collapsing and proof of the main theorem}\label{Sec-NonCollapsing}
Returning to our billiard table $\Omega$, we approximate the dynamics on $\Omega$ as follows: Use a sequence $\zeta=\zeta_n\rightarrow 0$, $\delta =\zeta^2$, of modulating functions $f_n:=f_{\zeta_n}= F_{\delta=\zeta_n^2}\big(\frac{\cdot}{\zeta_n}\big)$ to define Hamiltonians $H_n(q,p)=\frac{1}{2}\abs{p}^2+f_n(\widetilde U)$ and study the contact-type hypersurfaces $\Sigma_n=H_n^{-1}(E)$ at a fixed energy $E>0$. The CZ index of a Reeb orbit $\gamma$ on $\Sigma_n$ agrees with the Morse index of the underlying Newtonian orbit $(q,T)$, up to a shift of $0$ or $1$. Therefore, as we take iterations, the Morse and CZ indices define the same mean index 
\begin{equation*}
    \overline{CZ}(\gamma)=\overline{Morse}(q,T)=2\,\theta[\gamma]+2,
\end{equation*}
where $\theta[\gamma]$ denotes the reduced rotation number of $\gamma$.

Now suppose $\Omega$ admits a pair of intersecting 2-bounce orbits $A$ and $B$, both without boundary tangencies. Denote the endpoints of $A$ and $B$ by $p_{1,2}^{A,B}\in \partial \Omega$.
To prove Theorem \ref{Thm-Main}, we use two key ingredients:
\begin{itemize}[leftmargin=0.1cm,itemsep=0.1cm]
    \item[](\textit{Mean index of canonical lifts}. Prop. \ref{Prop-CalcMeanIndex})\\[0.1cm]
    The canonical lifts $\gamma_n^{j}$ of $j=A,B$ satisfy $\lim_{n\rightarrow \infty} \theta[\gamma_n^j]=\theta_j$ where
    \begin{equation*}
        \theta_j = \oacos \bigg(\sgn\Big(1-\frac{\kappa_1^j+\kappa_2^j}{2}D_j\Big)\cdot \sqrt{\Big[(1-\kappa_1^j D_j)(1-\kappa_2^j D_j)\Big]^+}\;\bigg) 
        \in [0,1]
    \end{equation*}
   depends on the table geometry via
    \begin{itemize}
        \item the endpoint curvatures $\kappa_{1,2}^j=\kappa(p_{1,2}^j)$,
        \item the endpoint distance $D_j=\dist (p_1^j,p_2^j)$.
    \end{itemize}
    \item[](\textit{Asymptotic Semicontinuity}. Prop. \ref{Prop-AsympSemiCont}) \\[0.1cm]
    Let $\gamma_n$ be a sequence of $\alpha_{\Sigma_n}$-orbits.
    Whenever the underlying Newtonian orbits
    $C^0$-converge to the $k$-fold cover of $j=A \text{ or } B$, one eventually has
    \begin{equation*}
        CZ(\gamma_n) \leq 2k\cdot [\theta_j+0^+ +1] +3 \,.
    \end{equation*}
\end{itemize}
These will be used in steps (1) and (2), respectively:
\begin{enumerate}[label=(\arabic*)]
    \item We produce approximating $\alpha_{\Sigma_n}$-orbits with prescribed linking behavior and controlled index.
    \item We prevent our sequence of approximating orbits from collapsing onto one of the 2-bounce orbits $A$ or $B$.
\end{enumerate}
Given $\theta_A\theta_B<1$, we can fix a coprime $(p,q)$ with $\theta_A < \frac{p}{q}< \theta_B^{-1}$.
Starting with (1), we prove:
\begin{lemma}\label{Lem-ApproxSeqEx}
    On each hypersurface $\Sigma_n$ we find a Reeb orbit $\gamma_n$ of type $(p,q)$, bounded action $\sup_n \mathcal A(\gamma_n)<\infty$ and index $CZ(\gamma_n)\in 2(p+q)+\{-2,-1,0\}$.
\end{lemma}
Here 'type (p,q)' refers to the linkings with $\gamma_n^A$ and $\gamma_n^B$.
\begin{proof}
    Lemma \ref{Lem-HopfLinkIdentification} yields diffeomorphisms $\Psi_n: S^3\overset{\sim}{\longrightarrow} \Sigma_n$ that represent 
    $\Psi_n^\ast \alpha_{\Sigma_n}= \mathfrak f_{(n)}\alpha_0$, $c_-< \mathfrak f_{(n)}<c_+$, as bounded rescalings of the standard contact form $\alpha_0=\lambda \vert_{T S^3}$ and identify $\gamma_n^A \sqcup \gamma_n^B$ with the standard Hopf link $L_0\sqcup L_1$. 
    Let $\alpha_{(n,m)}=\mathfrak f_{(n,m)}\alpha_0$, $\mathfrak f_{(n,m)}\overset{C^\infty}{\longrightarrow}\mathfrak f_{(n)}$, be an approximation by non-degenerate contact forms such that $L_{0,1}$ survive as Reeb orbits with reduced rotation numbers $\theta_{0,1}(n,m)$ close to $\theta_{A,B}$.
    Before initiating the neck stretching procedure of §\ref{Sec-Neck}, we verify:
    \begin{lemma}\label{Lem-WdynCon}
        For every $S>0$, there exist $n(S),m(S)\in\mathbb N$ such that every $\alpha_{(n,m)}$ with $n>n(S)$ and $m>m(S)$ satisfies weak dynamical convexity
        up to action $S$.
    \end{lemma}
    \begin{proof}
        We first prove weak dynamical convexity of $\alpha_{\Sigma_n}$: 
        Suppose there exists a subsequence of $\alpha_{\Sigma_n}$-orbits $\gamma_n$ with $\mathcal A(\gamma_n)\leq S$ and $CZ(\gamma_n)\leq 1$. By Proposition \ref{Prop-BilliardApprox}, we find a limiting billiard orbit $\mathcal Q$. Since $\mathcal Q$ has at least two bounce points, eventually $CZ(\gamma_n)\geq 2$ in contradiction to $CZ(\gamma_n)\leq 1$. 
        The weak dynamical convexity is inherited by $\alpha_{(n,m)}$ as follows:
        From any sequence of $\alpha_{(n,m)}$-orbits $\gamma(m)$ with action $\mathcal A(\gamma(m))\leq S$ we extract a limiting $\alpha_{\Sigma_n}$-orbit $\gamma$ of action $\leq S$. Now $\liminf_{m\rightarrow\infty} CZ(\gamma(m))\geq CZ(\gamma)\geq 2$ forbids $CZ(\gamma(m))\leq 1 \,\forall m$. 
    \end{proof}
    We continue with the neck stretching, thanks to Lemma \ref{Lem-WdynCon} in an index-preserving way. For sufficiently large $(n,m)$ we have
    \begin{equation*}
        \theta_0(n,m)<\frac{p}{q}<\theta_1(n,m)^{-1}\,.
    \end{equation*}
    As in §\ref{Sec-Model}, we fix a model contact form with
    \begin{equation*}
        \vartheta_0<\frac{p}{q}<\vartheta_1^{-1}
    \end{equation*}
    and use $c\in (0,1)$ to sandwich
    \begin{equation}\label{Eq-Sandwich}
        c \,\mathfrak f_{S/c} < \mathfrak f_{(n,m)}<\mathfrak f_{S/c} 
    \end{equation}
    in terms of a perturbation $\mathfrak f_{S/c}$ that satisfies the conditions from Lemma \ref{Lem-PerturbedModelCont} up to action $S/c>S>T_{(p,q)}$. 
    All prefactors from \eqref{Eq-Sandwich} produce contact forms that are non-degenerate up to action $<S$ and preserve $L_{0,1}$ as Reeb orbits.
    For each $(n,m)$, Corollary \ref{Cor-NeckStretchOutput} produces an $\alpha_{(n,m)}$-orbit $\gamma_{(m,n)}$ of type $(p,q)$, action $\leq T_{(p,q)}+0^+$ and $CZ(\gamma_{(n,m)})=2(p+q)$. The action bound allows us to extract a limiting $\alpha_{\Sigma_n}$-orbit $\gamma_n$ where for dimensional reasons $CZ(\gamma_n)\in 2(p+q)+\{-2,-1,0\}$ cannot drop by more than $2$.
    By \cite{HMS} §6.2, $\gamma_n$ is again contained in $S^3\setminus L_0\sqcup L_1$ and of type $(p,q)$. This completes the proof of Lemma \ref{Lem-ApproxSeqEx}.
\end{proof}

As in §\ref{Sec-Reeb}, the $\gamma_n$ correspond to Newtonian orbits $(q_n,T_n)$ of period $T_n\leq \frac{\mathcal A(\gamma_n)}{E} \leq \frac{T_{(p,q)}}{E}+0^+$
and $\Morse(q_n,T_n)\leq 2(p+q)$. By Proposition \ref{Prop-BilliardApprox} we can pass to a subsequence $q_n \longrightarrow \mathcal Q$ that $C^0$-converges to a billiard orbit $\mathcal Q$ with at most $2(p+q)$ bounce points and length $\leq \sqrt{\frac{2}{E}} T_{(p,q)}+ 0^+$.

For step (2), we impose the sharpened assumption that with a suitable $N>0$
the pair $(p,q)$ satisfies
\begin{equation}\label{Eq-SharpenedAssump}
    p,q>N, \hspace{0.3cm} \frac{p}{q}>\theta_A +\frac{3}{N} \hspace{0.4cm}
    \text{and}\hspace{0.4cm} 
    \frac{q}{p}>\theta_B + \frac{3}{N}\,.
\end{equation}
Under this assumption, we prove the following key result:
\begin{lemma}[Non-collapsing]\label{Lem-NonCollapsing}
    The billiard orbit $\mathcal Q$ cannot be cover of $A$ or $B$.
\end{lemma}
\begin{proof}
    Suppose by contradiction that $\mathcal Q=A^k$ is a $k$-fold cover of $A$. From the asymptotic semicontinuity (Proposition \ref{Prop-AsympSemiCont}) we get an upper bound
    \begin{equation}
        CZ(\gamma_n)\leq \Morse(q_n,T_n)+1 \leq 2k\big[\theta_A+1+0^+\big] +3\,, 
        \label{Eq-CZupperBound}
    \end{equation}
    where Lemma \ref{Lem-Linking} allows us to substitute
    \begin{equation*}
        k = \Link_{B}(A^k) = \link_{\gamma_n^B}(\gamma_n)=q \,.
    \end{equation*}
    On the other hand, the orbits $\gamma_n$ enjoy a lower bound
    \begin{equation}
        2(p+q)-2 \leq CZ(\gamma_n)\,.
        \label{Eq-CZlowerBound}
    \end{equation}
    By combining \eqref{Eq-CZupperBound} and \eqref{Eq-CZlowerBound}, we arrive at 
    \begin{equation*}
        2q\left(\frac{p}{q}+1\right) -2
        \hspace{0.1cm}\leq \hspace{0.1cm}
        2q \big[\theta_A+1+0^+\big]+3
    \end{equation*}
    and therefore
    \begin{equation*}
        \frac{p}{q}\leq \theta_A +\frac{5/2}{q}+0^+ < \theta_A + \frac{3}{N}
    \end{equation*}
    in contradiction to $\frac{p}{q}> \theta_A +\frac{3}{N}$. A symmetric argument rules out $\mathcal Q=B^k$.
\end{proof}

Now that $\mathcal Q$, $A$ and $B$ have distinct images, Lemma \ref{Lem-Linking} computes the 'geometric linkings'
\begin{equation*}
     \Link_A(\mathcal Q)= \link_{\gamma_n^A}(\gamma_n)=p 
     \hspace{1cm}
    \Link_B(\mathcal Q) = \link_{\gamma_n^B}(\gamma_n)=q
\end{equation*}
as defined in \eqref{Eq-GeomLinking}. 
This completes the proof of Theorem \ref{Thm-Main}.

Since $(p,q)$ is coprime, $\mathcal Q=\mathcal Q_{(p,q)}$ cannot be a multiple cover of another billiard orbit, and for different pairs $(p,q)$ we obtain different billiard orbits $\mathcal Q_{(p,q)}$.
Therefore, we get $\infty$-many geometrically distinct billiard orbits whose number grows quadratically in the number of bounce points (Corollary \ref{Cor-QuadGrowth}).

\appendix
\section{Recap: Asymptotics of finite-energy curves} \label{App-Asymptotics}
We recall general facts about the asymptotics of punctured finite-energy curves in completed symplectic cobordisms and relate them to our setting.
Suppose
\begin{itemize}[itemsep=0.1cm]
    \item $(M,\omega)$ is a compact symplectic manifold with boundary,
    \item  on a neighborhood of $\partial M$ we find a primitive $\D \lambda =\omega$ so that the corresponding Liouville vector field $\omega(V,\cdot) = \lambda$ is transverse to $\partial M$, turning $\big(\partial M, \alpha=\lambda\big\vert_{\partial M},\xi = \ker \alpha\big)$ into a contact manifold.
\end{itemize}
Split $\partial M = \partial_+M \sqcup \partial_- M$, $\alpha_\pm= \alpha\big\vert_{\partial_\pm M}\,$, into components where $V$ is outward- and inward-pointing, respectively. Equip the 'completion'
\begin{equation*}
    \widehat M\hspace{0.1cm} =\hspace{0.1cm}
    (-\infty,0]_a\times \partial_-M \;\sqcup\; M \;\sqcup\; [0,\infty)_a \times \partial_+ M
    \hspace{0.1cm}
    = \hspace{0.1cm}
    \mathcal M_- \,\sqcup\, M \,\sqcup\, \mathcal M_+
\end{equation*}
with a symplectic form $\hat \omega$ given by
\begin{equation*}
     \D(e^a \alpha_-) \hspace{0.15cm}\text{ on }  (-\infty,0]\times \partial_-M\,,
     \hspace{0.5cm}
      \omega \hspace{0.1cm} \text{ on }  M, 
      \hspace{0.5cm}
    \D (e^a \alpha_+) \hspace{0.15cm}\text{ on } [0,\infty) \times \partial_+ M \,.
\end{equation*}
For almost complex structures $J$ on $\widehat M$ we require that:
\begin{itemize}[itemsep=0.1cm]
    \item $J\big\vert_M$ is $\omega$-compatible, i.e.\ $\omega(\cdot, J\cdot)$ serves as a Riemannian metric on $M$.
    \item On the 'cylindrical ends' $\mathcal M_\pm$,
    \begin{equation*}
        J\partial_a = R_\pm ,\hspace{0.2cm} J(\xi_\pm)=\xi_\pm, \hspace{0.2cm} 
        J\big\vert_{\xi_\pm} \text{ $\D \alpha_\pm$-compatible}
    \end{equation*}
    with $R_\pm$, $\alpha_\pm$, $\xi_\pm$ the Reeb vector field, contact form and contact structure on $\partial_\pm M$.
\end{itemize}
Let $(S,j)$ be a Riemann surface. To a $J$-holomorphic map $v:(S,j)\longrightarrow (\widehat M, J)$, we assign the Hofer energy $\hat E(v)= \hat E_\lambda + \hat E_\omega \in [0,\infty]$, 
\begin{align} 
    &\hat E_\lambda := \sup_{
    \substack{\phi \in C^\infty(\mathbb R) \nonumber \\[0.05cm]
     \phi\geq 0,\;\int \phi =1}
    } \left[ \,
    \underset{v^{-1}((-\infty,0]\times \partial_- M)}{\int} \hspace{-0.4cm}
     v^\ast \big[\phi(a)\,\D a\wedge \alpha_-\big]
     \hspace{0.2cm} + \hspace{-0.4cm}
     \underset{v^{-1}([0,\infty)\times \partial_+ M)}{\int} \hspace{-0.4cm}
     v^\ast \big[\phi(a)\,\D a\wedge \alpha_+\big]
      \,\right] \,, \nonumber \\[0.05cm]
      & \hat E_\omega := \underset{v^{-1}(\mathcal M_-)}{\int} \hspace{-0.2cm}
      v^\ast \D \alpha_-
      + 
      \underset{v^{-1}(M)}{\int} v^\ast \omega 
      + 
      \underset{v^{-1}(\mathcal M_+)}{\int} \hspace{-0.2cm}
      v^\ast \D \alpha_+ \hspace{0.3cm}\,. \label{Eq-HoferNew}
\end{align}

\begin{theorem}[Asymptotics. \cite{Gromov-HoloCurves}, \cite{Hofer93}, \cite{HWZ-Properties-1-Asymptotics},\cite{HWZ-Asymptotics-Correction}, \cite{HWZ-Asymptotics-FIM}, \cite{HWZ-FEF}]
    \label{Thm-RefAsymptotics}
    Let $u:B_1(0)\setminus \{0\} \longrightarrow (\widehat M,J)$ be $J$-holomorphic map with $\hat E(u)<\infty$. Suppose all $\alpha_\pm$-Reeb orbits of action $\leq \hat E(u)$ are non-degenerate. Then exactly one of the following occurs:
    \begin{enumerate}[leftmargin=0.5cm, label= \arabic*.]
        \item (Removable puncture) $u$ extends to a $J$-holomorphic $\bar u: B_1(0)\longrightarrow \widehat M$.\\ For any primitive $\bar u^\ast \hat \omega =\D \lambda$, one has 
        \begin{equation*}
            \lim_{r\rightarrow 0} \int_{\partial B_r(0)} \lambda =0\,.
        \end{equation*}
        \item (Positive puncture) Parametrize $v=u\circ \iota_+$ by $(s,t)\overset{\iota_+\phantom{\vert}}{\mapsto} e^{-2\pi (s+it) }$. Take~$s_0\gg 0$.\\
        Then $v([s_0,\infty)\times S^1)\subset \mathcal M_+$ and we find an $\alpha_+$-orbit $\gamma$ of action $T$ so that 
        \begin{equation*}
            v(s,\cdot) \longrightarrow \big(T s +\const\, , \gamma(T\cdot) \big)
        \end{equation*}
        converges in $C^\infty(S^1)$ as $s\rightarrow +\infty$. In particular,
        \begin{equation*}
              \lim_{r\rightarrow 0} \int_{\partial B_r(0)} u^\ast \alpha_+ =
              - \lim_{s\rightarrow +\infty} \int_{\{s\}\times S^1} v^\ast \alpha_+ = - T <0 \,
        \end{equation*}
        if $\partial B_r(0)$ carries the counterclockwise orientation.
        \item (Negative puncture) Parametrize $v=u\circ \iota_-$ by $(s,t)\overset{\iota_-\phantom{\vert}}{\mapsto} e^{2\pi (s+it) }$. Take $s_0\ll0$.\\
        Then $v((-\infty,s_0]\hspace{-0.05cm}\times\hspace{0.05cm} S^1)\hspace{-0.05cm}\subset\hspace{-0.05cm} \mathcal M_-$ and we find an $\alpha_-$-orbit $\gamma$ of action $T$ so that 
        \begin{equation*}
            v(s,\cdot) \longrightarrow \big(T s +\const\, , \gamma(T\cdot) \big)
        \end{equation*}
        converges in $C^\infty(S^1)$ as $s\rightarrow -\infty$. In particular,
        \begin{equation*}
              \lim_{r\rightarrow 0} \int_{\partial B_r(0)} u^\ast \alpha_- =
              \lim_{s\rightarrow -\infty} \int_{\{s\}\times S^1} v^\ast \alpha_- = + \,T >0 \,.
        \end{equation*}
    \end{enumerate}
\end{theorem}

\begin{custom}[Remarks on the proof]
By \cite{HWZ-FEF} Prop.\ 2.11 (cf.\ \cite{Wendl-SFT-lectures} Lem.\ 9.14 and Thm.\ 9.2), either $u$ maps into a compact set, in which case the puncture is removable, or a neighborhood of the puncture maps to one of $\mathcal M_\pm$ and stays unbounded. 
In the latter case (\cite{Hofer93}, \cite{AbbasHofer} Thm 4.4.1), every $s_n\rightarrow +\infty$ admits a subsequence for which 
\begin{equation*}
    w(s_n,\bullet)=u(e^{-2\pi (s_n+i\cdot\bullet)})\longrightarrow \big(\pm T s_n +const.\,, \gamma(\pm T  \bullet)\big)
\end{equation*}
converges to the cylinder over a $\alpha_\pm$-orbit $\gamma$ of period $T$. There are examples where $\gamma$ depends on the choice of sequence $s_n$ (cf. \cite{Siefring-MultipleLimits}).
We claim that even without an assumption of non-degeneracy all limit orbits at the puncture have the same period $T\leq \hat E(u)$. Therefore, assuming non-degeneracy up to action $\leq \hat E(u)$ guarantees the uniqueness of $\gamma$ (cf. \cite{HWZ-Asymptotics-FIM}). For the proof, pick $\varphi\in C^\infty(\mathbb R)$,
\begin{equation*}
    \varphi\equiv -1 \hspace{0.2cm}\text{on } (-\infty,-2c]\,,
    \hspace{0.4cm}
    \varphi \equiv 0 \hspace{0.2cm}\text{on } [-c,c]\,,
    \hspace{0.4cm}
    \varphi \equiv +1 \hspace{0.2cm}\text{on } [2c,+\infty)\, ,
    \hspace{0.4cm}
    c\gg 0
\end{equation*}
and regard $\varphi(a)$ as a function on $\widehat M = (-\infty,0]_a \times \partial_- M\sqcup M_{a\equiv0} \sqcup [0,\infty)_a \times \partial_+ M$. Our claim follows from
\begin{align*}
     \hat E(u) &\geq  \int \hspace{0cm} u^\ast [\varphi'(a)
    \D a \wedge \alpha_\pm] + \int_{u^{-1}(\mathcal M_\pm)} \hspace{-0.2cm} u^\ast [\D \alpha_\pm] \\[0.1cm]
    &\geq  \int \hspace{0cm} u^\ast \D(\varphi(a)\alpha_\pm) 
    = \lim_{n\rightarrow\infty} \int_{[0,s_n]\times S^1} \hspace{-0.7cm}
    w^\ast \, \D (\varphi(a)\alpha_\pm)
    = \lim_{n\rightarrow \infty} \left[ \pm \int_{\{s_n\}\times S^1}
    \hspace{-0.7cm}w^\ast \alpha_\pm\right] = T\,.
\end{align*}
\end{custom}

\begin{custom}[Relation to our setup from §\,\ref{Sec-Neck}]
For the cobordisms $\I_-\vert \II_-\vert \III$ and $\III\vert \II_+ \vert \I_+$ 
\begin{align*}
    \text{with }\hspace{0.2cm}
    \mathfrak f:\mathbb R\times S^3 \longrightarrow (0,\infty), \hspace{0.3cm}\partial_a \mathfrak f \geq 0,
    \hspace{0.3cm}\mathfrak f^\pm:= f\big\vert_{\{\pm2\}\times S^3}\,,
\end{align*}
we choose $M=[-2,2]\times S^3$ and 
\begin{itemize}[itemsep=0.1cm]
    \item $\omega = \D(\varphi(a)\mathfrak f(a,\cdot)\alpha_0)$ where $\varphi:\mathbb R\rightarrow (0,\infty)$ satisfies $\varphi'\equiv 0$ on $[-1,1]$,\\[0.1cm]
    $\varphi'>0$ everywhere else and $\varphi= c_\pm e^{a-(\pm 2)}$ on $[-2,-2+\epsilon]\sqcup [2-\epsilon, 2]$,
    \item $\alpha_\pm = c_\pm \cdot \mathfrak f^\pm \alpha_0$.
\end{itemize}
Since $J\partial_a =R_a$ and $J\vert_\xi$ is $\D\alpha_0$-compatible outside of $[-1,1]\times S^3$, finiteness of the Hofer energy \eqref{Eq-HoferNew} is equivalent to finiteness of the Hofer energy from §\ref{Sec-Neck}.
\end{custom}

\section{Proof of Proposition \ref{Prop-NeckStretching}(a): Neck Stretching}
\label{App-NeckPartA}
Classical accounts of SFT compactness include \cite{BEHWZ-Compactness} and \cite{CieliebakMohnke}. We present a self-contained and elementary proof of SFT neck stretching, tailored to our setup from Section \ref{Sec-Neck}. In particular, we deal with the absence of a maximum principle in the sectors $\II_\pm$.\\[0.2cm]
 We use the standard embedding $\mathbb R\times S^3\subset \mathbb R\times \mathbb R^4$ to fix a metric on $\mathbb R\times S^3$ and regard our holomorphic curves as maps into a Euclidean space. 
 \begin{definition}
Given a sequence of finite-energy cylinders 
\begin{equation*}
    \tilde u_n=(a_n,u_n) : \mathbb R\times S^1 \longrightarrow \mathbb R\times S^3 =
    \I_-\vert\II_-\vert \III_n \vert \II_+ \vert \I_+\,,
\end{equation*}
we call $z_n \in \mathbb R\times S^1$ a
\begin{itemize}[itemsep=0.1cm]
    \item \textit{(pre-)bubble sequence} if there exist $w_n\in \mathbb R\times S^1$, $\dist(w_n,z_n)\longrightarrow 0$ with
    \begin{equation*}
          \displaystyle \lim_{n\rightarrow \infty} \Abs{\nabla\tilde u_n(w_n)}=+\infty 
          \hspace{0.5cm}
         \Big(\hspace{0.2cm}\displaystyle \sup_{n\in \mathbb N} \Abs{\nabla\tilde u_n(w_n)}=+\infty\hspace{0.2cm}\Big)\,,
    \end{equation*}
    \item \textit{non-bubble sequence} if 
    \begin{equation*}
        \sup_{B_\epsilon(z_n)} \Abs{\nabla \tilde u_n}\leq \const <\infty
    \end{equation*}
    stays bounded for a fixed choice of $\epsilon>0$.
\end{itemize}
We call $z\in \mathbb R\times S^1$ a \textit{(pre-/non-)bubble point} if $z_n=z$ is a (pre-/non-)bubble sequence. 
\end{definition}
Any sequence $z_n \in \mathbb R\times S^1$ is either 'pre-bubble' or 'non-bubble'. Passing to a subsequence, we can turn any pre-bubble into a bubble sequence. \\
Bubble sequences cost a discrete amount of energy $\gamma$:

\begin{lemma}\label{Lem-BubbleCost}
    Let $z_n\in \mathbb R\times S^1$ be a bubble sequence for $\tilde u_n$ and suppose $E(\tilde u_n)\leq E_+<\infty$. Then for $\gamma>0$ smaller than the smallest action of any closed Reeb orbit of $\mathfrak f_{\pm,0}\, \alpha_0$ and any fixed $\epsilon>0$,
    \begin{equation*}
        \liminf_{n\rightarrow\infty} \int_{B_\epsilon(z_n)} \tilde u_n^\ast\,\D(\mathfrak f(a,\cdot)\alpha_0) > \gamma \,.
    \end{equation*}
\end{lemma}
\begin{proof} This follows from a standard bubbling analysis (cf. \cite{HWZ-FEF}): 
Since $z_n$ is a bubble sequence, Hofer's lemma (\cite{BEHWZ-Compactness} Lem. 5.12) and standard compactness arguments yield a non-constant finite-energy plane $\tilde v_\infty:\mathbb C\longrightarrow \mathbb R\times S^3$ in $\I_\pm$, $\III$, $\I_-\vert \II_- \vert \III$ or $\III\vert \II_+\vert\I_+$. This $\tilde v_\infty$ is obtained by rescaling infinitesimal disks near $z_n$ to exhaust the entire plane $\mathbb C$. The target almost complex structure is tamed by an exact symplectic form $\omega_\psi$ as in \eqref{Eq-omegaPsi} if $\psi\equiv \const$ on $\II_\pm$ and $\psi'(a)>0$ wherever $\partial_a\mathfrak f=0$. We additionally require $\lim_{a\rightarrow \pm\infty}\psi(a)=c_\pm \in(0,\infty)$. Then 
\begin{equation*}
    \int_{\mathbb C=S^2\setminus\{+\infty\}} 
    \tilde v_\infty^\ast \, \D \big(\psi(a)\mathfrak f\,\alpha_0\big)= \int_{\mathbb C}\tilde v_\infty^\ast \omega_\psi>0
\end{equation*}
prevents $+\infty$ from being a negative or removable puncture. Hence, $\tilde v_\infty$ is positively asymptotic to an orbit $P^+$. By fixing a sufficiently large $L>0$ we get 
\begin{equation*}
    \int_{B_\epsilon(z_n)}\hspace{-0.4cm} \tilde u_n^\ast \, \D (\mathfrak f(a,\cdot)\alpha_0) 
    \geq \int_{B_L(0)} \hspace{-0.3cm} \tilde v_\infty^\ast 
    \,\D \big( \mathfrak f_{(\pm,\, 0 , \,\II_\pm) }(a,\cdot) \alpha_0\big) - 0^+
    \geq  \mathcal A(P_+)- 0^+ > \gamma \,.
\end{equation*}
\end{proof}

\begin{corollary}\label{Cor-BubbleCardinality}
    A sequence of holomorphic cylinders $\tilde u_n$ with $E(\tilde u_n)\leq E_+$ admits no more than $E_+/\gamma$ bubble points.
    More generally, if $z_n^1,..,z_n^k$ is a collection of bubble sequences with 
    \begin{equation*}
        \liminf_{n\rightarrow \infty}\, \dist(z_n^i,z_n^j)>0 \hspace{0.5cm}
        \forall\, i\neq j\in \{1,..,k \},
    \end{equation*}
    then $k\leq E_+/\gamma$. \hfill $\qed$
\end{corollary}

\begin{corollary}\label{Cor-BubbleLayer}
    Any sequence $s_n\in \mathbb R$ has a refinement so that  $(s_n,t')\in \mathbb R\times S^1$ is a non-bubble sequence for all but finitely many $t'\in S^1$. 
\end{corollary}
\begin{proof}
  Use $\dist\big((s_n,t),(s_n,t')\big)\geq \dist(t,t')$ and Corollary \ref{Cor-BubbleCardinality}.
\end{proof}

\begin{definition}
    A sequence $z_n\in \mathbb R\times S^1$ is of type 
    \begin{itemize}[itemsep=0.1cm,topsep=0.2cm]
    \item $\I_+$ if $a_n(z_n)-B_n \longrightarrow +\infty$,
    \item $\II_+$ if $\abs{a_n(z_n)-B_n}$ stays bounded,
    \item $\III$ if $-B_n<a_n(z_n)<B_n$ and $\abs{a_n(z_n)\pm B_n}\longrightarrow +\infty$,
    \item $\II_-$ if $\abs{a_n(z_n)+B_n}$ stays bounded,
    \item $\I_-$ if $a_n(z_n)+B_n \longrightarrow -\infty$\,.
\end{itemize}
\end{definition}
Every $z_n$ has a subsequence belonging to one of these types.\\
For $E(\tilde u_n)\leq E_+$ uniformly bounded, we arrive at the following result:
\begin{lemma}\label{Lem-ClocConvergence}
    Let $z_n$ be a non-bubble sequence. Passing to a subsequence, we find a finite set $\Gamma\subset \mathbb R\times S^1$ and a finite-energy curve 
    \begin{equation}
       \tilde u_\infty: \mathbb R\times S^1\setminus \Gamma \longrightarrow \mathbb R\times S^3 =
        \begin{cases}
            \I_\pm & \text{if $z_n$ if of type $\I_\pm$} \\[0.1cm]
            \III & \text{if $z_n$ is of type $\III$} \\[0.1cm]
            \III \vert \II_+ \vert \I_+ &\text{if $z_n$ is of type $\II_+$}\\[0.1cm]
            \I_-\vert \II_- \vert \III &\text{if $z_n$ is of type $\II_-$}
        \end{cases}
        \label{Eq-SetupTargetCases}
    \end{equation}
    with negative punctures at $\{-\infty\}\times S^1\cup\Gamma$ and a unique positive puncture at $\{+\infty\}\times S^1$ such that 
    \begin{equation*}
        \tilde v_n:=\big(a_n -a_n(z_n) \,, u_n\big)\big(\bullet +z_n\big)
        \longrightarrow  \tilde u_\infty(\bullet)
    \end{equation*}
    converges in $C_{loc}^\infty\big(\mathbb R\times S^1 \setminus \Gamma,\, \mathbb R\times S^3\big)$.
\end{lemma}
\begin{proof}
For a suitable subsequence, all pre-bubble points $\Gamma\subset \mathbb R\times S^1$ of $\tilde v_n$ are actual bubble points, so by Corollary \ref{Cor-BubbleCardinality} $\Gamma$ is finite. Since there are no further bubble points, we obtain a uniform gradient bound
\begin{equation*}
     \sup_{z\in K} \Abs{\nabla \tilde u_n(z)} \leq C(K)
\end{equation*}
for every compact $K\subset \mathbb R\times S^1\setminus \Gamma$. 
Integrating along a path that connects $(0,0)$ and $p=(s_\ast,t_\ast)$ in $K$, we see that every $\tilde u_n(p+z_n)$ stays at a bounded distance from $\tilde u_n(z_n)$.
Elliptic bootstrapping and an iterative Arzelà-Ascoli argument yield a subsequence $\tilde v_n$, $C^\infty_{loc}$-convergent to a finite-energy curve $\tilde u_\infty:\mathbb R\times S^1\setminus \Gamma \longrightarrow (\mathbb R\times S^3 , J_\infty)$ with $J_\infty$ specified by \eqref{Eq-SetupTargetCases}. Abbreviate $\mathfrak f_\infty= \mathfrak f_{\pm,0,\II_\pm}$ accordingly.
To analyze the asymptotics at a given puncture $z\in\Gamma$, we consider its charge
\begin{equation}
    m_z = \lim_{\epsilon \rightarrow 0} \int_{S_\epsilon(z)} \tilde u_\infty^\ast (\mathfrak f_\infty\alpha_0) 
    \label{Eq-ChargeBound}
\end{equation}
where $S_\epsilon(z)=\partial B_\epsilon(z)$ carries the boundary (i.e. counterclockwise) orientation. In our setup\footnote{See the discussion after \eqref{Eq-omegaPsi}.}, $\tilde u_n^\ast \D(\mathfrak f\alpha_0)\geq 0$. Hence,
\begin{equation*}
    m_z(\epsilon) = \int_{S_\epsilon(z)} \hspace{-0.2cm}
    \tilde u_\infty^\ast (\mathfrak f_\infty\alpha_0) 
    =\lim_{n\rightarrow \infty} \int_{S_\epsilon(z)} \hspace{-0.2cm}
    \tilde u_n^\ast (\mathfrak f\,\alpha_0)  
     =\lim_{n\rightarrow \infty} \int_{B_\epsilon(z)} \hspace{-0.2cm}
    \tilde u_n^\ast \,\D(\mathfrak f\,\alpha_0)   \geq 0
\end{equation*}
is monotonic in $\epsilon$, the limit $m_z$ exists, and $m_z$ is non-negative. Lemma \ref{Lem-BubbleCost} ensures $m_z\geq \gamma>0$, so every $z\in \Gamma$ is a negative puncture. 
For $\{s\}\times S^1$ away from $\Gamma$, one has 
\begin{equation*}
    \int_{\{s\}\times S^1} \tilde u_\infty^\ast (\mathfrak f_\infty \alpha_0) 
    = \lim_{n\rightarrow \infty}
    \int_{\{s+s_n\}\times S^1} \tilde u_n^\ast (\mathfrak f(a,\cdot) \alpha_0) \geq \gamma,
\end{equation*}
so $\{+\infty\}\times S^1$ is a positive and $\{-\infty\}\times S^1$ a negative puncture of $\tilde u_\infty$.
\end{proof}

To prevent unwanted bubbling, we use the following technical condition:
\begin{definition} \label{Def-Neighboring}
   Two sequences $z_n=(s_n,t_n),\,z_n'=(s_n',t_n') \in \mathbb R\times S^1$ with $s_n<s_n'$ are \textit{neighboring} if
    \begin{enumerate}[itemsep=0.1cm]
        \item  $\liminf_{n\rightarrow \infty} \Abs{s_n'-s_n}<\infty$, or
        \item   $\Abs{s_n'-s_n}\longrightarrow +\infty$ and there exists $R>0$ such that for every sequence \\[0.1cm] $\hat s_n \in [s_n+R,s_n'-R]$  we can find a fixed $r>0$ to ensure
        \begin{equation*}
        \int_{[\hat s_n-r,\hat s_n+r]\times S^1}\tilde u_n^\ast \, \D (\mathfrak f(a,\cdot)\alpha_0) <\gamma
        \end{equation*}
        for the constant from Lemma \ref{Lem-BubbleCost}.
    \end{enumerate}
\end{definition}

\begin{lemma}\label{Lem-ASep}
    For neighboring non-bubble sequences $z_n=(s_n,t_n)$ and $z_n'=(s_n',t_n')$, we have $a_n(z_n')-a_n(z_n)\longrightarrow +\infty$ if and only if $ s_n'-s_n\longrightarrow +\infty$.
\end{lemma}
\begin{proof}
"$\Longleftarrow$": Suppose that $s_n'-s_n\longrightarrow +\infty$, but $ a_n(z_n')- a_n(z_n) \leq \mathcal B$ stays bounded above. By Lemma \ref{Lem-ClocConvergence}, we find a subsequence for which
\begin{equation*}
    \tilde v_n' = \big(a_n-a_n(z_n'),u_n\big)(\bullet+z_n')\,, \hspace{1cm}
    \tilde v_n = \big(a_n-a_n(z_n),u_n\big)(\bullet +z_n)
\end{equation*}
$C_{loc}^\infty$-converge to punctured finite-energy cylinders $\tilde v_\infty'$ and $\tilde v_\infty$. This allows us to construct cylinders $\mathcal C_n= [s_n+R,s_n'-R]\times S^1$ so that $a_n\vert_{\mathcal C_n}$ has an interior maximum at $\hat z_n=(\hat s_n,\hat t_n)$, strict in the sense that $a_n(\hat z_n)>\max a_n(\partial \mathcal C_n)$. 
Here $\tilde u_n(\mathcal C_n)$ is of the 'S-shape' shown in Figure \ref{fig:s-shape}.
The case $\tilde u_n(\hat z_n)\in \mathbb R\times S^3\setminus \overline{\II}_-\sqcup \overline{\II}_+$ is easily excluded by the maximum principle
because $J \partial_a=R_a$ and $J(\xi)=\xi$ result in
\begin{equation*}
    \partial_s^2 a + \partial_t^2 a =
    \frac{\partial_a \mathfrak f}{\mathfrak f}\big[(\partial_s a)^2 +(\partial_t a)^2\big] + \mathfrak f \ABS{\pi_\xi \partial_s u}_{\xi}^2 \geq 0\,.
\end{equation*}
To deal with the absence of a maximum principle for $\tilde u_n(\hat z_n)\in \overline{\II}_\pm$, we assume that $R>0$ is as in Definition \ref{Def-Neighboring}(2). Then by Lemma \ref{Lem-BubbleCost}, $\hat z_n$ is a non-bubble sequence. Therefore Lemma \ref{Lem-ClocConvergence} allows us to find a $C_{loc}^\infty$-convergent subsequence 
\begin{equation} \label{Eq-AuxiliaryLimitCylinder}
    \tilde w_n =\big(a_n- a_n(\hat z_n)\,, u_n\big)(\bullet +\hat z_n)
    \longrightarrow \tilde w_\infty
\end{equation}
where $\tilde w_\infty$ is a punctured finite-energy cylinder in $\I_-\vert \II_-\vert \III$ or
$\III \vert \II_+ \vert \I_+$.
The convergences $\tilde v_n'\rightarrow \tilde v_\infty'$, $\tilde v_n\rightarrow\tilde v_\infty$ used in the construction of $\mathcal C_n$ guarantee
\begin{equation*}
    s_n'-\hat s_n \,, \; \hat s_n -s_n \longrightarrow +\infty \,.
\end{equation*}
Hence the convergence \eqref{Eq-AuxiliaryLimitCylinder} implies that $a_n(\hat z_n)$ cannot be the maximum of $a_n(\mathcal C_n )$, a contradiction.

\begin{figure}
    \centering
    \includegraphics{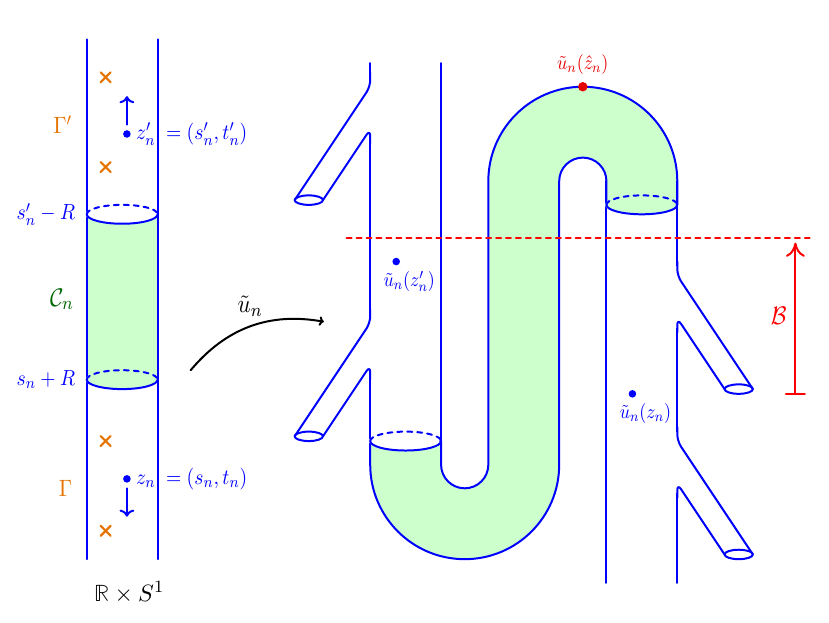}
    \caption{Illustrating the proof of Lemma \ref{Lem-ASep} "$\Leftarrow$". Any pair of non-bubble sequences $z_n, z_n'$ that diverges in the domain but stays at a bounded distance in the target produces an S-shaped annulus $\tilde u_n(\mathcal C_n)$ with a strict local maximum $a_n(\hat z_n)$, $\hat z_n \in \mathcal C_n$.}
    \label{fig:s-shape}
\end{figure}

"$\Longrightarrow$": Suppose we find a subsequence with $\Abs{s_n'-s_n}\leq \mathcal R$. For a suitable refinement, the bubble points of $\tilde v_n=\tilde u_n(\bullet +z_n)$ form  a finite set $\Gamma \subset \mathbb R\times S^1$. As a non-bubble sequence, $z_n'-z_n$ will be contained in $K=[-\mathcal R,\mathcal R]\times S^1 \setminus B_{\epsilon}(\Gamma)$ for some $\epsilon>0$. Using the uniform bound on $\abs{\nabla \tilde u_n}(K)$, we obtain an uniform bound on $\Abs{a_n(z_n')-a_n(z_n)}$, contradicting our hypothesis.
Therefore, $\abs{s_n'-s_n}\rightarrow\infty$.
To determine the sign, suppose a subsequence satisfies $s_n-s_n'\rightarrow +\infty$. 
Then, with exchanged roles of $z_n$ and $z_n'$, the "$\Longleftarrow$"-part implies 
$a_n(z_n)-a_n(z_n')\rightarrow +\infty$, again contradicting the hypothesis.
\end{proof}

At every $t\in S^1$, the intermediate value theorem yields sequences
\begin{itemize}[itemsep=0.1cm]
    \item[] $z_n^+(t)=(s_n^+(t),t)$ with $\tilde u_n(z_n^+(t))\in \II_+$, as well as
    \item[] $z_n^-(t)=(s_n^-(t),t)$ with $s_n^-(t)<s_n^+(t)$ and $\tilde u_n(z_n^-(t))\in \II_-$.
\end{itemize}
By Corollary \ref{Cor-BubbleCardinality}, we can pick $t'\in S^1$ such that both $z_n^\pm =z_n^\pm(t')=(s_n^\pm,t')$ are non-bubble sequences. Even if $z_n^\pm$ are not neighboring, the "$\Longrightarrow$"-part of Lemma \ref{Lem-ASep} implies $s_n^+-s_n^- \longrightarrow +\infty$. 
We study collections
\begin{align}
    &\hspace{0.5cm}s_n^1 \leq ...\leq s_n^{k'}\leq ... \leq s_n^{k''}\leq ...\leq s_n^m \nonumber\\[0.1cm]
    &\text{with\hspace{0.1cm} $s_n^{k'}=s_n^-$,\hspace{0.1cm} $s_n^{k''}=s_n^+$ \hspace{0.1cm} and $s_n^{i+1}-s_n^i\longrightarrow+\infty$.} \label{Eq-Collection}
\end{align}
By Corollary \ref{Cor-BubbleLayer}, we can choose $t'\in S^1$ so that all $z_n^i=(s_n^i, t')$ are non-bubble sequences. Lemma \ref{Lem-ClocConvergence} produces a subsequence so that the shifted cylinders 
\begin{equation}\label{Eq-ShiftSequence}
    \tilde u_n^i = \big(a_n- a_n(z_n^i), u_n\big)\big(\bullet+z_n^i\big)
\end{equation}
$C_{loc}^\infty$-converge to punctured cylinders
\begin{equation*}
    \tilde u_\infty^i=(a_\infty^i, u_\infty^i) :\mathbb R\times S^1\setminus \Gamma_i\longrightarrow \mathbb R\times S^3
\end{equation*}
of type $\I_\pm, \II_\pm$ or $\III$, with exclusively negative punctures $\Gamma_i$.
Denote the respective target data by $J_i$ and $\mathfrak f^i = \mathfrak f_{0,\pm,\II_\pm}$.
To prove Proposition \ref{Prop-NeckStretching}(a), it remains to discuss the level structure and the asymptotic orbits $P_i^\pm := \lim_{s\rightarrow \pm \infty} u_\infty^i(s,\cdot)$.

\begin{lemma}
    One has 
\begin{equation}\label{Eq-ProtoActionMono}
    \mathcal A (P_-)\leq ...\leq \mathcal A(P_i^-)\leq \mathcal A(P_{i}^+)\leq
    \mathcal A(P_{i+1}^-)\leq \mathcal A(P_{i+1}^+)\leq ...\leq \mathcal A(P_+)
\end{equation}
where $P_\pm$ are the common limit orbits of all $\tilde u_n$. 
\end{lemma}
\begin{proof}
    Consider the non-decreasing function 
    \begin{equation*}
     \mathfrak m_n(s)= \int_{S^1}\tilde u_n(s,\cdot)^\ast \big(\mathfrak f(a,\cdot)\alpha_0\big)\,.
    \end{equation*}
    The asymptotics of $\tilde u_n$ and $\tilde u_\infty^i$ imply 
    $\lim_{s\rightarrow \pm\infty} \mathfrak m_n(s)=\mathcal A(P_\pm)$ and
    \begin{equation*}
     \mathfrak m_\infty^i(s):=  \int_{S^1}\tilde u_\infty^i(s,\cdot)^\ast \big(\mathfrak f^i\alpha_0\big) \longrightarrow \mathcal A(P_i^\pm)\,,
    \end{equation*}
    respectively. We can fix $R>0$ so that $\mathfrak m_n(s_n^i\pm R)\longrightarrow \mathfrak m_\infty^i(\pm R)$ gets arbitrarily close to $\mathcal A(P_i^\pm)$. 
    Since $s_n^{i+1}-s_n^i\longrightarrow +\infty$ results in $s_n^{i+1}-R> s_n^{i}+R$ and therefore $\mathfrak m_n(s_n^{i+1}-R)\geq \mathfrak m_n(s_n^i+R)$, we obtain \eqref{Eq-ProtoActionMono}.
\end{proof}

\begin{lemma}\label{Lem-StretchingGoal}
    Suppose $s_n^1\leq ....\leq s_n^m$ is an admissible collection of maximal size, in a sense specified below. Then $z_n^i$ is of type 
\begin{itemize}[itemsep=0.05cm]
    \item $\I_+$ for $i>k''$,
    \item $\II_+$ for $i=k''$,
    \item $\III$ for $k'<i<k''$,
    \item $\II_-$ for $i=k'$,
    \item $\I_+$ for $i<k'$ \,,
\end{itemize} 
and the asymptotic orbits satisfy
\begin{equation}\label{Eq-AimOrbitsAgree}
    P_1^- =P_-\, ,\hspace{0.2cm} P_m^+=P_+ \hspace{0.2cm}\text{and}\hspace{0.2cm}
    P_i^+=P_{i+1}^- \hspace{0.2cm}\text{for all}\hspace{0.2cm} i=1,..,m-1\,,
\end{equation}
\end{lemma}
The proof of Lemma \ref{Lem-StretchingGoal} splits into three steps:
First, we show that 'admissible collections of maximal size' exist (Lemma \ref{Lem-EnergyThreshold} and Corollary \ref{Cor-AdmissLimit}). Then, we verify the level structure (Lemma \ref{Lem-Neighboring}) and that adjacent limit orbits coincide (Lemma \ref{Lem-OrbitsConnect}).

\begin{definition}
    A collection \eqref{Eq-Collection} is \textit{admissible} if for all $i\neq k', k''$ there exist constants $R,c>0$ such that in the limit $n\longrightarrow\infty $
\begin{equation*}
     \underset{\big(s_n^i+[-R,R]\big)\times S^1}{\int} \hspace{-0.4cm}\tilde u_n^\ast \,\D \big(\mathfrak f(a,\cdot)\alpha_0\big) \geq c\,.
\end{equation*}
\end{definition}

\begin{remark}
    In \cite{Wendl-SFT-lectures} Lecture 10, admissibility is defined as the requirement 
\begin{equation*}
    \int (\tilde u_\infty^i)^\ast \D (\mathfrak f^i\alpha_0) \overset{!}{>}0\hspace{0.5cm}\forall \,i 
\end{equation*}
which is insufficient in our case due to the occurrence of bubble points $\Gamma_i\subset\mathbb R\times S^1$. In the setup of \cite{Wendl-SFT-lectures} Lecture 10.2.2 these are prevented by the absence of contractible orbits.
\end{remark}
 
Since
\begin{equation*}
    \mathcal S_{E_+} := 
    \hspace{0cm}\Big\{{\textstyle \sum'}\, m_l\, T_l \,\Big\vert\,
    m_l\in\mathbb N,\; T_l=\mathcal A(P)
    \text{ for a Reeb orbit $P$ of $\mathfrak f_{\pm,0}\, \alpha_0$}\Big\}
    \cap \big[0,E_+\big]
\end{equation*}
is finite, we can find a positive constant $\gamma_{E_+}$ such that any pair $x,x' \in \mathcal S_{E_+}$ satisfies either $x=x'$ or $\abs{x-x'}>\gamma_{E_+}$. 
We take this $\gamma_{E_+}$ smaller than the smallest action of a closed Reeb orbit. \\[0.1cm]
From now on, let \eqref{Eq-Collection} be an admissible collection.
Then we have the following energy threshold:
\begin{lemma}\label{Lem-EnergyThreshold}
    At any $i\neq k',k''$ we can pick a constant $L>0$ so that 
    \begin{equation*}
        \liminf_{n\rightarrow \infty} \hspace{-0.3cm}\underset{\big(s_n^i+[-L,L]\big)\times S^1}{\int} \hspace{-0.2cm} 
        \tilde u_n^\ast \, \D \big(\mathfrak f (a,\cdot)\alpha_0\big) > \gamma_{E_+} \,.
    \end{equation*}
\end{lemma}
\begin{proof}
    The admissibility condition allows us to find constants $R,c>0$ such that
    \begin{equation*}
        \underset{\big(s_n^i+[-R,R]\big)\times S^1}{\int}\hspace{-0.3cm} \tilde u_n^\ast \,\D(\mathfrak f(a,\cdot)\alpha_0)\geq c
    \end{equation*}
    stays bounded below and $\{\pm R\}\times S^1$ does not contain bubble points of 
    $\big(a_n-a_n(z_n^i),u_n\big)(\bullet+z_n^i)$. 
     We distinguish two cases: 
     \begin{enumerate}[label=(\arabic*), leftmargin=0.7cm]
         \item There exists an interior bubble point $z_\ast \in (-R,R)\times S^1$. Rescaling infinitesimal disks near $z_\ast$, we obtain a finite-energy plane 
         $\tilde v_\infty$ with asymptotic orbit $P_\infty$. Therefore eventually
         \begin{equation*}
         \underset{\big[s_n^i +(-R,R)\big]\times S^1}{\int} \hspace{-0.3cm}
         \tilde u_n^\ast \,\D (\mathfrak f(a,\cdot)\alpha_0)
         \geq \mathcal A(P_\infty)-0^+ >\gamma_{E_+}\,.
         \end{equation*}
         \item  There are no bubble points in $[-R,R]\times S^1$. Then the $C_{loc}^\infty$-convergence yields
        \begin{equation*}
         \underset{[-R,R]\times S^1}{\int}\hspace{-0.2cm} (u_\infty^i)^\ast\, \,\D(\mathfrak f_{\pm,0}\alpha_0)
         \geq \underset{\big(s_n^i+[-R,R]\big)\times S^1}{\int}\hspace{-0.3cm}
         \tilde u_n^\ast \,\D(\mathfrak f(a,\cdot)\alpha_0) - 0^+ 
         \geq c-0^+>0 \,.
        \end{equation*}
        By monotone convergence and the asymptotics of $u_\infty^i$,
        \begin{equation*}
         \mathcal A(P_i^+)-\mathcal A(P_i^-)- \sum_{z\in \Gamma_i}\mathcal A(P_z) =
         \underset{\mathbb R\times S^1 \setminus \Gamma_i}{\int} \hspace{-0.1cm}
         (u_\infty^i)^\ast \, \D (\mathfrak f_{\pm,0}\alpha_0) >0
        \end{equation*}
         where $P_z$ denotes the asymptotic orbit at $z\in \Gamma_i$. The left hand side being of the form $x-x'>0$ for $x,x'\in \mathcal S_{E_+}$ must be larger than $\gamma_{E_+}$. Hence, 
         \begin{equation*}
         \underset{\big(s_n^i+[-L,L]\big)\times S^1}{\int} \hspace{-0.2cm}
         \tilde u_n^\ast \, \D (\mathfrak f(a,\cdot)\alpha_0)
         \geq \underset{[-L,L]\times S^1\setminus B_\epsilon(\Gamma_i)}{\int}
         \hspace{-0.4cm} \tilde u_\infty^\ast \, \D (\mathfrak f_{\pm,0}\,\alpha_0)-0^+
         >\gamma_{E_+}\,.
     \end{equation*}
     for suitable $L,\epsilon>0$ and sufficiently large $n$.
     \end{enumerate}
     \vspace*{-0.5cm}
\end{proof}

Since the sets $s_n^i+[-L,L]$ from Lemma \ref{Lem-EnergyThreshold} will become mutually disjoint and the overall available energy 
\begin{equation*}
    E_\omega (\tilde u_n) =\int_{\mathbb R \times S^1} \hspace{-0.2cm} \tilde u_n^\ast \, \D (\mathfrak f(a,\cdot)\alpha_0) \leq \mathcal A(P_+) =E_+
\end{equation*}
is limited, we arrive at the following conclusion:

\begin{corollary}\label{Cor-AdmissLimit}
    The size of admissible collections $s_n^1\; ..\leq s_n^{k'}\;..\leq s_n^{k''}\; ..\leq s_n^m$ is uniformly bounded by $ m-2\leq E_+/\gamma_{E_+}$.
     \qed
\end{corollary}

Using Corollary \ref{Cor-AdmissLimit}, we will now fix an admissible collection $s_n^1\leq... \leq s_n^m$ that has the maximal size $m\in 2+[0,E_+/\gamma_{E_+}]$ realized by any admissible collection, and verify the claimed level structure as well as \eqref{Eq-AimOrbitsAgree} for this 'maximal' collection:

\begin{lemma}\label{Lem-Neighboring}
    Consecutive sequences $z_n^{i+1}=(s_n^{i+1},t')$, $z_n^i=(s_n^i,t')$ are neighboring in the sense of Definition \ref{Def-Neighboring}, so Lemma \ref{Lem-ASep} implies $a_n(z_n^{i+1})-a_n(z_n^i)\rightarrow~+\infty$.
\end{lemma}
\begin{proof}
So far, $\big(a_n-a_n(z_n^{i+1})\,,u_n\big)(\bullet+z_n^{i+1})$ and $\big(a_n-a_n(z_n^{i})\,,u_n\big)(\bullet+z_n^i)$ converge to punctured cylinders $\tilde u_\infty^{i+1}$, $\tilde u_\infty^i$. Choose $(-D,D)\times S^1\supset \Gamma_i,\,\Gamma_{i+1}$ with 
\begin{equation*}
    \int_{[+D,\infty)\times S^1} (\tilde u_\infty^i)^\ast \, \D(\mathfrak f^i \alpha_0) < \gamma
    \hspace{0.4cm} \text{and} \hspace{0.4cm}
     \int_{(-\infty,-D]\times S^1}(\tilde u_\infty^{i+1})^\ast \, \D(\mathfrak f^{i+1} \alpha_0) < \gamma\,,
\end{equation*}
and consider any sequence $\hat s_n \in [s_n^i+2D, s_n^{i+1}-2D]$. Given a subsequence with
\begin{equation}
        \int_{[\hat s_n -D , \hat s_n +D]\times S^1} \tilde u_n^\ast \,\D(\mathfrak f(a,\cdot)\alpha_0)\geq \gamma\,,
        \label{Eq-GammaContr}
\end{equation}
we rule out three scenarios:
\begin{itemize}[leftmargin=1cm,itemsep=0.2cm]
    \item[(1a)\;] $\hat s_n \leq s_n^{i}+\mathcal R$ stays at a bounded distance from $s_n^{i}$. Then
    \begin{equation*}
        \underset{\hspace*{0.3cm}[\hat s_n-D,\,\hat s_n+D]\times S^1\hspace*{-0.8cm}}{\int} \hspace{-0.8cm}
        \tilde u_n^\ast \,\D (\mathfrak f(a,\cdot)\alpha_0) 
        \leq \hspace{-0.8cm}\underset{[ s_n^i+D,\,s_n^i+\mathcal R +D]\times S^1\hspace{-0.8cm}}{\int} \hspace{-0.8cm}
        \tilde u_n^\ast \,\D (\mathfrak f(a,\cdot)\alpha_0)
        \leq \hspace{-0.4cm}\underset{[+D,\infty) \times S^1}{\int}\hspace{-0.5cm} (\tilde u_\infty^i)^\ast \,\D (\mathfrak f^i\alpha_0) + 0^+ < \gamma \,,
    \end{equation*}
    in contradiction to \eqref{Eq-GammaContr}.
    \item[(1b)\;] $\hat s_n \geq s_n^{i+1}-\mathcal R$ stays at a bounded distance from $s_n^{i+1}$. Analogous to (1a).
    \item[(2)\;] $s_n^{i+1}-\hat s_n \, , \; \hat s_n-s_n^i\; \longrightarrow +\infty$ turns $\{s_n^1 \leq ...\leq s_n^m\}\cup \{\hat s_n\}$ into an admissible collection, in contradiction to $\{s_n^1 \leq ...\leq s_n^m\}$ being of maximal size.
\end{itemize}
With all scenarios ruled out, the condition from Definition \ref{Def-Neighboring} is satisfied for $R=2D$ and a suitable $r\leq D$. Therefore, $z_n^{i}$, $z_n^{i+1}$ are neighboring sequences.
\end{proof}

Lemma \ref{Lem-Neighboring} confirms our assertion about the level structure of the $z_n^i$. It remains to verify that adjacent limit orbits coincide:

\begin{lemma}\label{Lem-OrbitsConnect}
    One has $P_1^-=P_-$, $P_m^+=P_+$, and $P_i^+\hspace{-0.1cm}=\hspace{-0.1cm}P_{i+1}^-$ for all $i=1,..,m-1$.
\end{lemma}

\begin{proof}
    Abbreviate $P_0^+:=P_-$, $P_{m+1}^-:=P_+$, $s_n^0 =-\infty$ and $s_n^{m+1}= +\infty$. We show:
    \begin{enumerate}
        \item $P_i^+$ and $P_{i+1}^-$ have the same image.
        \item $P_i^+$ and $P_{i+1}^-$ have the same period.
    \end{enumerate}
    $\bm{1)}$ We argue as in \cite{Wendl-SFT-lectures} Lecture 10.2.2, while taking care of the special targets $\II_\pm$ where $J$ is not cylindrical, and possible bubbling.
    For every orbit, we fix nested neighborhoods $ B_\epsilon(P_i^\pm)\subset \overline{B_{2\epsilon}(P_i^\pm)}$ in $S^3$, disjoint from any other (action~$\leq E_+$)-orbit of the respective contact form. We also fix $(-R,R)\times S^1 \supset \bigsqcup \Gamma_i$ with 
    \begin{equation*}
       u_\infty^i \big(\,[R,+\infty)\times S^1\big)\subset B_\epsilon(P_i^+)
        \hspace{0.3cm} \text{and} \hspace{0.4cm}
        u_\infty^{i+1}\big(\,(-\infty,R]\times S^1\big)\subset B_\epsilon(P_{i+1}^-)\,.
    \end{equation*}
    Suppose a pair of orbits $P_i^+$ and $P_{i+1}^-$ have disjoint images.
    Then for every $t\in S^1$ we find $z_n(t)=\big(s_n(t),t\big)$ with $s_n(t)\in (s_n^i+R,s_n^{i+1}-R)$ and $u_n(z_n(t))\in B_{2\epsilon}(P_i^+)\setminus B_{\epsilon}(P_i^+)$. One has $s_n^{i+1}-s_n(t), \,s_n(t)-s_n^i\,\longrightarrow +\infty$ because otherwise the $C_{loc}^\infty$-convergence would force $u_n(z_n(t))$ into $B_\epsilon(P_i^+)$ or $B_\epsilon(P_{i+1}^-)$. 
    By Corollary \ref{Cor-BubbleCardinality}, we can choose $t'\in S^1$ so that $z_n'=(s_n',t')=z_n(t')$ is a non-bubble sequence. Hence by Lemma \ref{Lem-ClocConvergence}, a subsequence of $\big(a_n-a_n(z_n'),u_n\big)(\bullet+z_n')$ converges to a punctured cylinder $\tilde v_\infty=(a_\infty,v_\infty):\mathbb R\times S^1\setminus \Gamma\longrightarrow \mathbb R\times S^3$. Lemma \ref{Lem-ASep} ensures $a_n(z_n^{i+1})-a_n(z_n'),\, a_n(z_n')-a_n(z_n^i)\,\longrightarrow +\infty$, so $z_n'$ cannot be of type $\II_\pm$ because these levels are already occupied by $z_n^{k'},\,z_n^{k''}$. Therefore $\tilde v_\infty$ maps into one of the symplectizations $\I_\pm$ or $\III$. Since $\{s_n^1< ...< s_n^m\}\cup\{s_n'\}$ cannot be an admissible collection, we conclude that
    \begin{equation*}
         E_\omega(\tilde v_\infty)=\underset{\mathbb R\times S^1\setminus \Gamma}{\int} v_\infty^\ast \,\D (\mathfrak f_{(\pm \text{ or } 0)}\alpha_0) = 
         \underset{\mathbb R\times S^1\setminus \Gamma}{\int} \Abs{\pi_\xi\, \partial_s v_\infty}^2_\xi=0
    \end{equation*}
    and hence $\pi_\xi \,\D v_\infty\equiv0$. After a shift $r>0$ to avoid the punctures, $v_\infty(r,\cdot)$ is a closed Reeb orbit with $v_\infty(r,0)\in \overline{B_{2\epsilon}(P_i^+)} \setminus B_\epsilon(P_i^+)$. By contradiction, we~get~(1).\\
    $\bm{2)}$ Suppose $T_-:=\mathcal A(P_i^+) < T_+:= \mathcal A(P_{i+1}^-)$ disagree.
    Since the truncated action spectrum 
   ${\mathcal S}_{E_+}' = \big\{ \mathcal A(P) \,\big\vert \, 
    P \text{ Reeb orbit of } \mathfrak f_{\pm,0}\,\alpha_0\big\}\cap [0,E_+]$
    is finite, we find $T_0\in (T_-,T_+)\setminus \mathcal S_{E_+}'$.
    Consider once more the non-decreasing continuous function 
    \begin{equation*}
        \mathfrak m_n(s) = \underset{\{s\}\times S^1}{\int} \tilde u_n^\ast (\mathfrak f(a,\cdot)\alpha_0)\,.
    \end{equation*}
    The convergence $\tilde u_n^j\longrightarrow \tilde u_\infty^j$ guarantees 
    \begin{equation}\label{Eq-PeriodSpanning}
        \mathfrak m_n(s_n^i+R)\leq T_-+0^+ \hspace{0.3cm}\text{and}\hspace{0.4cm}
        \mathfrak m_n(s_n^{i+1}-R)\geq T_+-0^+
    \end{equation}
    for any fixed $R>0$ and sufficiently large $n$. 
    In particular, we find $s_n' \in (s_n^i,s_n^{i+1})$ with $\mathfrak m_n(s_n')=T_0$ and necessarily have $s_n^{i+1}-s_n'\,,\; s_n'-s_n^i \,\longrightarrow +\infty$.
    By Corollary \ref{Cor-BubbleLayer}, we can pick a non-bubble sequence $z_n'=(s_n',t')$ for which $\big(a_n-a_n(z_n'),u_n\big)(\bullet +z_n')$ converges to a punctured finite-energy cylinder $\tilde v_\infty=(a_\infty,v_\infty)$ in $\I_\pm$ or $\III$. The same argument as for (1) yields a closed Reeb orbit $\gamma_r^\infty= v_\infty(r,\cdot)$. The $C^\infty_{loc}$-convergence ensures
    \begin{equation*}
        \mathfrak m_n(s_n'+r)=\int_{S^1} \tilde u_n(s_n'+r,\cdot )^\ast (\mathfrak f(a,\cdot)\alpha_0)
        \longrightarrow \mathcal A(\gamma_r^\infty)\,.
    \end{equation*}
    By the non-admissibility of $\{s_n^1<...<s_n^m\}\cup \{s_n'\}$, we also have
    \begin{equation*}
        \mathfrak m_n(s_n'+r)-T_0 = \mathfrak m_n(s_n'+r)-\mathfrak m_n(s_n') = \underset{[0,r]\times S^1}{\int}
        \tilde u_n(\cdot +s_n',\cdot)^\ast\, \D(\mathfrak f(a,\cdot)\alpha_0) \longrightarrow 0\,.
    \end{equation*}
    This implies $\mathcal A(\gamma_r^\infty)=T_0$ in contradiction to $T_0\notin \mathcal S_{E_+}$ and proves (2).
\end{proof}

\section{Regularity results used for transfer matrices}
\subsection{\texorpdfstring{$W^{1,2}$}{W¹˒²}-functions over one-dimensional domains}
Let $\mathbb B$ be a Banach space.

\begin{lemma}\label{Lem-WeakStrongDer}
 Consider $\Psi \in W^{1,2}(I,\mathbb B)$ on a bounded interval $I=(a,b)\subset \mathbb R$. 
\begin{itemize}
\item[a)] $\Psi$ has an absolutely continuous representative satisfying
\begin{equation}\label{Eq-AbsCont} \Psi(x')-\Psi(x) = \int_{(x,x')} \partial\Psi
\hspace{0.5cm}\text{for all $x'>x$ in $[a,b]$. }
\end{equation}
\item[b)] If $\partial \Psi \in C^0(\bar I,\mathbb B)$ is continuous, then it is the strong derivative of $\Psi\in C^1 (\bar I ,\mathbb B)$.
\end{itemize}
  \end{lemma}

  \begin{proof}
\textit{a)} Morrey's inequality, combined with Sobolev extension, gives a continuous representative $\Psi \in C^{0,\, 1/2}(\bar I, \mathbb B)$. Testing the weak derivative against smooth approximations of $\chi_{(x,x')}$ yields \eqref{Eq-AbsCont}, and hence absolute continuity. \textit{b)} Use \eqref{Eq-AbsCont} to evaluate the difference quotient~of~$\Psi$.
 \end{proof}

 \begin{lemma}\label{Lem-WGap}
Given $a<b<c$ suppose $\Psi \in C^0\big( (a,c),\mathbb B\big)$ is differentiable on $(a,c)\setminus\{b\}$, its derivative $(\partial \Psi)_- \sqcup (\partial \Psi)_+$ consisting of continuous functions $(\partial \Psi)_- \in C^0\big((a,b],\mathbb B \big)$ and $(\partial \Psi)_+ \in C^0 \big( [b,c),\mathbb B \big)$ that are allowed to disagree at $b$. Then $\Psi \in W^{1,2}\big( (a,c),\mathbb B\big)$ with weak derivative  $(\partial \Psi)_- \sqcup (\partial \Psi)_+ \in L^2\big( (a,c),\mathbb B\big)$. 
 \end{lemma}

 \begin{proof} 
For $\phi\in C_c^\infty((a,c))$,
\begin{align*}
    \int \Psi \,\partial \phi + \int  (\partial\Psi)_- \sqcup (\partial \Psi)_+ \; \phi &= \int_{(a,b)} \Psi \partial \phi + (\partial\Psi)_- \,\phi\hspace{0.2cm} +\int_{(b,c)} \Psi \partial \phi + (\partial\Psi)_+ \phi \\[0.1cm]
    &=
    (\Psi \phi) (b) -  (\Psi \phi) (b) =0\,.
\end{align*}
\end{proof}

\subsection{Banach-space-valued linear ODEs}\hspace{1cm}\\
Again, let $\mathbb B$ be an arbitrary Banach space.
\begin{lemma}\label{Lem-BanachFP}
Let $I=[a,b]$ be a compact interval. Given $M\in  C^0(I,\mathcal L(\mathbb B))$ and a fixed $A\in \mathbb B$ 
there exists a unique 
 \begin{equation*}
 \text{$\Phi \in C^0(I,\mathbb B)$ \hspace{0.1cm} such that}\hspace{0.3cm}\Phi(s) = A+ \int_a^s  M(s') \Phi(s') \D s' \hspace{0.1cm}. \end{equation*}
This condition is equivalent to $\Phi \in C^1(I,\mathbb B)$ with derivative $\partial_s \Phi = M \Phi$ and $\Phi(a)=A$.
 \end{lemma}

 \begin{proof}
Local existence and uniqueness follow from the Banach fixed-point theorem applied to the integral equation. The local solutions concatenate uniquely.
 \end{proof}
 \begin{remark} \label{Rem-RegularityBanach}
The preceding result also covers the parameter-dependent situation $\Phi_E(s)$ required in Section \ref{Sec-AbstractTransfer}:
For $D \geq 1$, we regard $\mathbb B = C^1(\mathbb R,\mathbb R^{D \times D})$ as a Banach algebra and consider $M\in C^0(I, \mathbb B)$. Lemma \ref{Lem-BanachFP} produces a solution $\Phi \in C^1(I,\mathbb B)$, $\partial_s \Phi = M\Phi$. 
Since the projection $\partial_E :C^1(\mathbb R,\mathbb R^{D\times D})\rightarrow \mathbb B_0 := C^0(\mathbb R,\mathbb R^{D\times D})$ commutes with the Bochner integral, $\partial_E \Phi \in C^1(I, \mathbb B_0)$ with
\begin{equation*}
    \partial_s \partial_E \Phi = \partial_E M \cdot \Phi + M \cdot \partial_E\Phi = \partial_E \partial_s \Phi \,.
\end{equation*}
\end{remark}

 \section{Monotonic sweeping estimates}\label{App-SweepingEstimates}
 Working at a fixed $r\in[-1,1]$, we argue that
 \begin{equation*}
     l_r(\theta)= 
     \begin{bmatrix}
     \cos \theta & \sin \theta \\ -\sin \theta & \cos \theta    
     \end{bmatrix}
     \begin{bmatrix}
         r \\ \mathbb R
     \end{bmatrix},
     \hspace{0.5cm}
     \theta =\phi \,\sqrt{1-\alpha^2}
 \end{equation*}
 sweeps monotonically across the path
 \begin{equation*}
     \begin{bmatrix}
         x \\ y 
     \end{bmatrix}
     = 
     \begin{bmatrix}
         \cosh(N\alpha)\\
         H(\alpha)\sinh(N\alpha)
     \end{bmatrix} \,,
     \hspace{0.5cm}
     \alpha\in(0,1)
 \end{equation*}
 with $H(\alpha)=\frac{1-2\alpha^2}{2\alpha \sqrt{1-\alpha^2}}$. 
 In our calculations we will use the identities
 \begin{equation*}
     H'(\alpha)= \frac{-1}{2 \alpha^2 (1-\alpha^2)^{3/2}} \,, \hspace{0.3cm}
     \frac{H(\alpha)}{H'(\alpha)} = -\alpha (1-\alpha^2)(1-2\alpha^2) \hspace{0.3cm}
     \text{and}\hspace{0.3cm}
     H(\alpha)^2+1 = \frac{1}{4\alpha^2(1-\alpha^2)}\,.
 \end{equation*}
 We can think of $l_r(\theta)$ as the tangent line attached to the circle $\partial B_{\abs{r}}(0)$ at an angle 
 \begin{equation*}
     \bar \theta = \begin{cases}
         \theta & r\geq 0 \\ \theta+\pi & r<0
     \end{cases}
 \end{equation*}
 measured clockwise against the $x$-axis. Note that a given point $P=(x,y)\in [1,\infty) \times \mathbb R \setminus \{(1,0)\}$ lies on the line $l_r(\theta)$ if
 \begin{equation*}
     \bar \theta = \rho_\mp + 2\pi q \,, \hspace{0.4cm}q \in \mathbb Z
 \end{equation*}
 coincides mod $2\pi$ with one of the angles
 \begin{equation*}
     \rho_\mp =\rho \mp \Delta_r \in 
     \begin{cases}
    (-\pi,0) \\ (0,\pi)     
    \end{cases}
 \end{equation*}
 determined by
 \begin{equation*}
     \tan(-\rho)= \frac{y}{x} \,,\hspace{0.2cm}\rho\in \Big(-\frac{\pi}{2},\frac{\pi}{2}\Big) \hspace{0.4cm}
     \text{and} \hspace{0.4cm}
     \cos(\Delta_r)= \frac{\abs{r}}{R} \,, \hspace{0.2cm} \Delta_r\in \Big(0,\frac{\pi}{2}\Big]\,.
 \end{equation*}
 \begin{figure}
     \centering
     \includegraphics{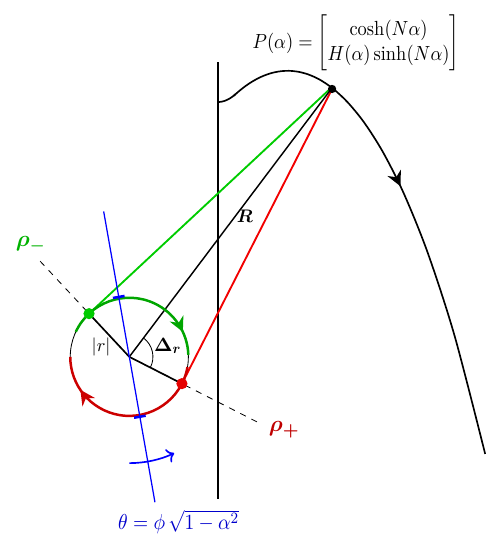}
     \caption{Angles and distances used in Appendix \ref{App-SweepingEstimates}.}
     \label{fig:monosweeping}
 \end{figure}
 Here $R=\sqrt{x^2+y^2}$ and $-\rho$ are polar coordinates for $(x,y)$ and $\Delta_r$ encodes the tangential projection of $P$ onto the circle $\partial B_{\abs{r}}(0)$.
 We will verify that
 \begin{equation} \label{Eq-RhoMono}
     \partial_\alpha \rho_\pm = \partial_\alpha \rho \pm \partial_\alpha \Delta_r \geq \partial _\alpha \rho -\abs{\partial_\alpha\Delta_r}>0
 \end{equation}
 is strictly positive. Thus, the 'shadowing angles' $\rho_\pm+2\pi q$, which describe the position of our 'particle' $P$, are monotonically increasing, whereas the angle
 $\bar \theta =\phi \,\sqrt{1-\alpha^2} +\const$, which describes the position of the rotating tangent line $l_r(\theta)$, is monotonically decreasing. 
 In particular, there cannot be more than one collision between $l_r(\theta)$ and $P$ per interval $(-\pi,0)+2\pi q$ or $(0,\pi)+2\pi q$. \\[0.1cm]
 \begin{figure}
     \centering
     \includegraphics{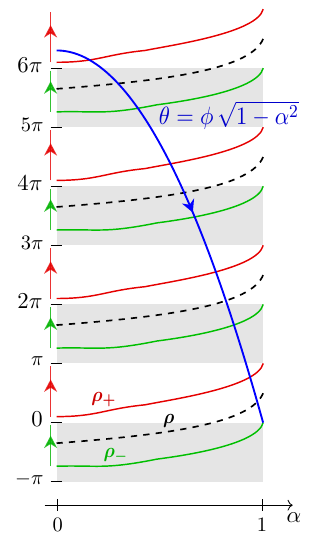}
     \caption{Upshot of Appendix \ref{App-SweepingEstimates}: In each \textit{full} interval $(0,\pi)+\pi\mathbb Z$, $\bar\theta = \phi\,\sqrt{1-\alpha^2} + (0\text{ or }1)$ has exactly one collision with a branch of the 'shadowing angles' $\rho_\pm +2\pi\mathbb Z$. Note that $\rho_\pm=\rho_\pm(r)$ depends on $r\in [-1,1]$ and a 'collision' means that $\frac{1}{2}\tr\big(M_{E=-\nu^2\alpha^2}\big)=r$.}
     \label{fig:branches}
 \end{figure}
 Turning towards the proof of \eqref{Eq-RhoMono}, we calculate
 \begin{align*}
     \partial_\alpha\rho &= -\cos^2(\rho)\cdot\partial_\alpha \left[\frac{y}{x}\right] =
     -\left[\frac{\cosh(N\alpha)}{R}\right]^2\partial_\alpha [H(\alpha)\tanh(N\alpha)] \\[0.1cm]
     &= \frac{N}{2\alpha (1-\alpha^2)^{3/2}}\frac{1}{R^2} 
     \left[\frac{\sinh(2N\alpha)}{2N\alpha} -(1-\alpha^2)(1-2\alpha^2)\right]
 \end{align*}
 where
 \begin{align*}
     \frac{\sinh(2N\alpha)}{2N\alpha} -(1-\alpha^2)(1-2\alpha^2)
     \geq  \frac{\sinh(2N\alpha)}{2N\alpha} -1 
     =\sum_{n=1}^\infty \frac{(N\alpha)^{2n}}{(2n+1)!}\cdot4^n \,.
 \end{align*}
 We would like to compare this to
 \begin{align*}
     \abs{\partial_\alpha \Delta_r} = \frac{\abs{r}}{\sqrt{R^2-r^2}} \Abs{\frac{\partial_\alpha R}{R}} \leq \frac{1}{\sqrt{R^2-1}}\Abs{\frac{\partial_\alpha R}{R}} = \frac{1}{R^2} \Abs{\partial_\alpha\sqrt{R^2-1}}
 \end{align*}
 where 
 \begin{align*}
     R=\sqrt{\cosh^2(N\alpha)+H(\alpha)^2 \sinh^2(N\alpha)} =
     \sqrt{1+\frac{\sinh^2(N\alpha)}{4\alpha^2(1-\alpha^2)}}\, ,
     \hspace{0.2cm}
     \sqrt{R^2-1}= \frac{\sinh(N\alpha)}{2\alpha\sqrt{1-\alpha^2}}
 \end{align*}
 and therefore
 \begin{equation*}
     \abs{\partial_\alpha \Delta_r} \leq
     \frac{N}{2\alpha (1-\alpha^2)^{3/2}} \frac{1}{R^2}
     \left[ (1-\alpha^2)\cosh(N\alpha)
     -(1-2\alpha^2)\frac{\sinh(N\alpha)}{N\alpha}\right] \,.
 \end{equation*}
 As before, we can express
 \begin{equation*}
     (1-\alpha^2)\cosh(N\alpha)-(1-2\alpha^2)\frac{\sinh(N\alpha)}{N\alpha}
     =\sum_{n=1}^\infty \frac{(N\alpha)^{2n}}{(2n+1)!} 
     \left[2n-\frac{(2n+1)2n(2n-3)}{N^2}\right]
 \end{equation*}
 as a power series. We simplify
 \begin{equation*}
     \Abs{2n-\frac{(2n+1)2n(2n-3)}{N^2}} \leq \frac{22}{N^2}n^3+2n
 \end{equation*}
 and observe that 
 \begin{equation*}
     a_n:= 4^n -\frac{22}{N^2}n^3-2n \geq 2^n -\frac{22}{N^2}n^3 \geq 1+\left[\frac{\log(2)^3}{3!}-\frac{22}{N^2}\right]n^3 \geq 1+\left[\frac{1}{20}-\frac{22}{N^2}\right]n^3
 \end{equation*}
 is strictly positive if we assume $N\geq 22$. This verifies that for $N\geq 22$ we have
 \begin{equation*}
     \partial_\alpha \rho_\pm \geq \partial_\alpha \rho -\abs{\partial_\alpha \Delta_r}
     \geq \frac{N}{2\alpha (1-\alpha^2)^{3/2}}\frac{1}{R^2}\sum_{n=1}^\infty \frac{(N\alpha)^{2n}}{(2n+1)!}\cdot a_n >0 \,.
 \end{equation*}

 \section{The Schoenflies problem and a special defining function for \texorpdfstring{$\Omega$}{Ω}}\label{App-Schoenflies}
\begin{figure}
    \centering
    \hspace*{-0.5cm}
    \includegraphics{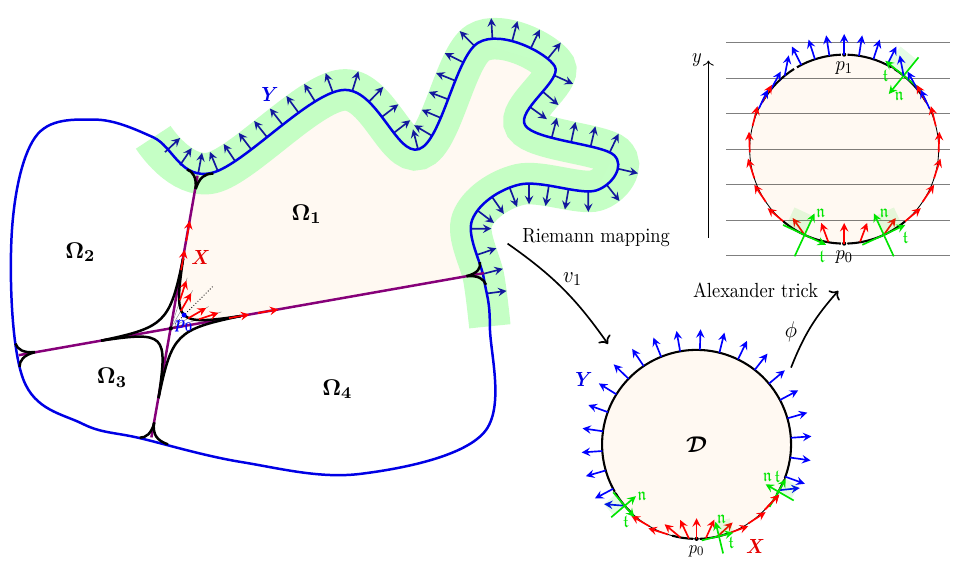}
    \caption{The two 2-bounce orbits divide $\Omega$ into four sectors which, after rounding the corners, are each diffeomorphic to the closed unit disk. 
    The diffeomorphisms $v_j$, obtained via the Riemann mapping theorem, are 
    \textit{angle-preserving} and map the test vector fields $X$ and $Y$
    to prescribed directions relative to the boundary tangent $\mathfrak t$ and inward-pointing normal $\mathfrak n$. A subsequent self-diffeomorphism of the disk, \textit{preserving quadrants} in the $(\mathfrak t,\mathfrak n)$-frame, ensures that $X$ and $Y$ are everywhere upward-pointing with respect to the standard height function. Its pullback yields functions $u_j:\bar \Omega_j \longrightarrow \mathbb R$ with nowhere vanishing gradient and the desired transversality to $X$ and $Y$ near the boundary. }
    \label{fig:TableRiemannAlexander}
\end{figure}

 In this appendix, we construct the defining function $\widehat U$ for $\Omega$ required in Section \ref{Sec-HopfLink}. The author thanks Tom Stalljohann for his suggestion to consider the Jordan-Schoenflies theorem for this purpose. \\[0.1cm]
 Our pair of 2-bounce orbits A and B, along axes $\vec n_{A,B}\in S^1$, divides the billiard table $\Omega$ into four quadrants $\hat \Omega_1$ to $\hat \Omega_4$. Rounding the corners as in Figure \ref{fig:TableRiemannAlexander}, we obtain simply-connected open domains $\Omega_{j}\subset \mathbb R^2$ with smooth boundary. Focus on a fixed $j=1,..,4$. The Riemann mapping theorem (\cite{Taylor-PDE1} Theorem 5.4.1, cf. \cite{GilbargTrudinger} Theorems 6.14 and 6.19) produces a holomorphic map
 $v_j:\bar {\Omega}_j\longrightarrow \mathbb C$ that serves as a diffeomorphism between $\bar{\Omega}_j$ and the closed unit ball $\bar{\mathcal D}\subset \mathbb C$.
To probe functions on $\bar{\Omega}_j$, we use the radial vector field
$X= x^i \partial_{x^i}= r\partial_r$, defined on all of $\mathbb R^2$, and the outward-pointing normal vector field $Y=-\partial_h = -\big[J_0\dot \rho(l)\big]^i\partial_{x^i}$, defined on a tubular neighborhood of $\partial \Omega$.
As a holomorphic map, $v_j$ preserves the angles between the boundary tangent $\mathfrak t$, the inward normal $\mathfrak n$, and the test vector fields $X,Y$. Thus, their images along $\partial \mathcal D$ lie in prescribed quadrants relative to $\mathfrak t$, $\mathfrak n$. As in Figure \ref{fig:TableRiemannAlexander}, we adjust the various boundary segments by a diffeomorphism $\partial \phi:\vartheta \longmapsto e^{i\varphi(\vartheta)}$ of $\partial \mathcal D$. By the Alexander trick with a radial cutoff function $\rho(r)\in [0,1]$ satisfying
$\rho(r)\equiv 1$ for $r<\frac{1}{3}$ and $\rho(r)\equiv 0$ for $r>\frac{2}{3}$, $\partial \phi$ extends to a self-diffeomorphism 
$\phi: (r,\vartheta)\longmapsto r e^{i \big[\rho(r)\vartheta + (1-\rho(r))\varphi(\vartheta)\big]}$ of the entire unit disk $\bar{\mathcal D}$.
Near $\partial \mathcal D$ we have $\Phi(r,\vartheta)=r e^{i\varphi(\vartheta)}$, so 
\begin{equation*}
    \Phi_\ast \big(\partial_r\big\vert_{x}\big)= \partial_r\big\vert_{\Phi(x)}
    \hspace{0.5cm}
    \Phi_\ast\big(\partial_\theta\big\vert_x \big)= \varphi'(\theta)\,\partial_\theta\big\vert_{\Phi(x)}
\end{equation*}
preserves our quadrants in the frame $\big(\mathfrak n=-\partial_r\,,\mathfrak t =\frac{1}{r}\partial_\theta\big)$.
Consider the pullback $u_j:=y \circ \Phi\circ v_j \in C^\infty(\bar{\Omega}_j, \mathbb R)$ of the standard height function $y= r \sin(\theta):\bar{\mathcal D}\subset \mathbb R^2 \longrightarrow \mathbb R$. Figure \ref{fig:TableRiemannAlexander} shows 
$X[u_j]>0$ and $Y[u_j]>0$ along the respective boundary segments.

\begin{figure}
    \centering
    \begin{minipage}[b]{0.3\linewidth}
         \includegraphics{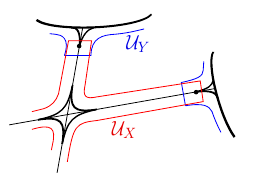}
         \vspace*{0.5cm}\\
         \centering
         (A)
    \end{minipage}
    \begin{minipage}[b]{0.45\linewidth}
         \includegraphics{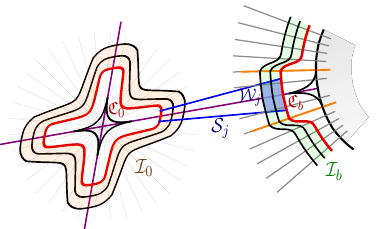}
          \vspace*{0cm}\\
          \centering
         (B)
    \end{minipage}
    \begin{minipage}[b]{0.2\linewidth}
         \includegraphics{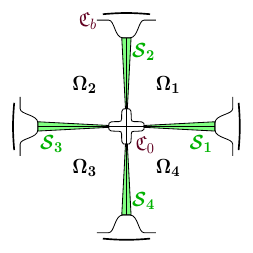}
          \vspace*{-0.4cm} \\
          \centering
         \hspace*{1cm}(C)
    \end{minipage}
    \caption{(A) The overlapping boundary neighborhoods $\mathcal U_X$ and $\mathcal U_Y$ where $u$ satisfies $X[u]>0$ and $Y[u]>0$, respectively. 
    (B) To interpolate between $u$ and explicit model functions near $\{0\}=A\cap B$ and $\partial \Omega$, one defines strips $\mathcal I_0$ and $\mathcal I_b$ in $\mathcal U_X$ and $\mathcal U_Y$, respectively.
    The segment $\mathcal W_j=\mathcal S_j \cap \mathcal I_b$ lies in a region where $\mathcal I_b$ is parametrized by a constant $h(l)$.
    (C) In Step 1, $u_1\sqcup u_2\sqcup u_3\sqcup u_4$ are glued along cone-like thickenings $\mathcal S_j$ of the axes $A$ and $B$ to obtain a function $u_I:\Omega_I\longrightarrow \mathbb R$ on the domain enclosed by $\mathfrak C_0$ and $\mathfrak C_b$.}
    \label{fig:FunctionGluing}
\end{figure}

As open conditions, these inequalities persist on sufficiently slim interior strips along the boundary of $\Omega_j$. Hence, we have proved the following:

\begin{lemma}
    There exist smooth functions $u_j:\bar{\Omega}_j \longrightarrow \mathbb R$ with nowhere vanishing gradient $\nabla u_j \neq 0$, and overlapping boundary neighborhoods $\mathcal U_X,\mathcal U_Y$ as in Figure \ref{fig:FunctionGluing}A, such that
    $X=r\partial_r$ and $Y=-\partial_h$ satisfy $X[u_j]>0$ on $\mathcal U_X$ and $Y[u_j]>0$ on $\mathcal U_Y$.
\end{lemma}

Next we glue the $u_{j=1,...,4}$ into $\widehat U:\bar \Omega \longrightarrow\mathbb R$ as required for Sections \ref{Sec-Reeb} and \ref{Sec-HopfLink}. We will achieve this by explicit surgeries, while using the test vector fields $X$ and $Y$ to confirm that the interpolated function has non-vanishing gradient.\\
In polar coordinates $(r,\phi)$ around $\{0\}=A \cap B$, consider a starfish-like domain 
\begin{equation*}
    \mathcal I_0 = \{(r,\phi)\,\vert\, \Abs{r-r(\phi)}\leq \mathfrak a\},
    \hspace{0.4cm}
    \text{as in Figure \ref{fig:FunctionGluing}B,}
\end{equation*}
that is fully contained in the union of neighborhoods $\mathcal U_X$ for the sectors $j=1,..,4$. Denote its inner contour by 
$\mathfrak C_0=\{r=r(\phi)-\mathfrak a\}$. 
Similarly, consider an $(l,h)$-parametrized strip 
\begin{equation*}
    \mathcal I_b = \{(l,h) \,\big\vert\, \Abs{h-h(l)}\leq \mathfrak b\}
    \hspace{0.4cm}
    \text{along $\partial \Omega$}
\end{equation*}
that stays in the neighborhoods $\mathcal U_Y$ from $j=1,..,4$. Denote its outer contour by
$\mathfrak C_b = \{h=h(l)-\mathfrak b\}$. 
We assemble $\widehat U$ in three steps:\\[0.1cm]
\underline{Step 1:} Consider the open subset $\Omega_I \subset \Omega$ bounded by the contours $\mathfrak C_0$ and $\mathfrak C_b$. 
To define a function $u_I$ on $\Omega_I$, we cut along the axes $\vec n_A=e^{i\phi_1}$, $-\vec n_B =e^{i\phi_2}$, $-\vec n_A=e^{i\phi_3}$, $\vec n_B=e^{i\phi_4}$, abbreviate $u=u_1 \sqcup u_2 \sqcup u_3 \sqcup u_4:(\Omega_1 \sqcup \Omega_2 \sqcup \Omega_3 \sqcup \Omega_4)\cap \Omega_I\longrightarrow\mathbb R$
and consider the cone-like strips 
\begin{equation*}
    \mathcal S_j =\{ re^{i\phi}\in \Omega_I \,\vert\, \Abs{\phi-\phi_j}\leq \mathfrak c \}\,.
\end{equation*}
Here $\mathfrak c>0$ is taken sufficiently small so that $\mathcal S_j\setminus \{\phi=\phi_j\}$ lies in the union of domains $\mathcal U_X$ where $X[u]>0$.
For Step 2 we will need the boundary strip $\mathcal I_b$ to satisfy $h'(l)=0$, $h(l)\equiv h_\ast$ on an interval $\mathcal L_j=(l_j-\epsilon,l_j+\epsilon)$ around each bounce point $l=l_{j}$, $j=1,..,4$, where $\mathbb R_+ e^{i\phi_j}$ hits $\partial \Omega$. Shrinking $\mathfrak c>0$, we ensure that
\begin{equation*}
    \mathcal W_j:= \mathcal S_j \cap \{h\in [h_\ast -\mathfrak b, h_\ast +\mathfrak b]\}
\end{equation*}
is contained in the set $\{ l\in \mathcal L_j\}$. Fix an interpolating function $\varrho(\phi)\in [0,1]$, $\varrho\equiv 1$ near $\phi_j$, $\varrho \equiv 0$ near $\phi_j \pm \mathfrak c$, and define 
\begin{equation*}
    u_I\left( x=r e^{i\phi}\right)=
    [1-\varrho(\phi)]\,u(x) + \varrho(\phi)r^2.
\end{equation*}
By $X[u_I]=[1-\varrho(\phi)] \, X[u] +\varrho(\phi) r\partial_r(r^2) >0$,
$u_I$ has non-vanishing gradient on the strips $\mathcal S_j$ and therefore nowhere vanishing gradient on all of $\Omega_I$.\\[0.1cm]
\underline{Step 2:} To obtain a function $u_{II}$ that extends up to $\partial \Omega$, we interpolate $u_I$ with the boundary-defining function $\tilde U =-h$ defined in the vicinity of $\partial \Omega$. The interpolation takes place on $\mathcal I_b$ and is of the form
\begin{equation*}
    u_{II}(x)= [1-\varrho(h-h(l))\,]\,\tilde U(x) + \varrho(h-h(l))\,[u_I(x)-c_{II}]
\end{equation*}
with a cutoff function $\varrho(\cdot)\in [0,1]$, $\varrho'\geq 0$, $\varrho(\cdot) \equiv 0$ near $-\mathfrak b$, $\varrho \equiv 1$ near $+ \mathfrak b$. \\
On $\mathcal I_b \setminus \sqcup\, \mathcal W_j$ we test against $Y=-\partial_h$ and obtain 
\begin{equation}
    Y[u_{II}] =[1-\varrho] \,\underbrace{Y[\tilde U]}_{=1} + \varrho \cdot \underbrace{Y[u]}_{>0} + \underbrace{\varrho'(h-h(l))}_{\geq 0}
    \cdot[\tilde U-u(x)+c_{II}]\,,
    \label{Eq-YuII}
\end{equation}
whereas on each $\mathcal W_j$ we test against $X=r\partial_r$ and find
\begin{align}
    X[u_{II}] &=[1-\varrho] \hspace{-0.2cm} \underbrace{X[\tilde U]}_{=\,r\partial_r(-h)>0}
    +\varrho \cdot \underbrace{X[u_I]}_{>0} \nonumber\\[0.1cm]
    &\hspace{0.5cm}+ \varrho'(h-h(l)) \big[\,\underbrace{-r\partial_r h}_{>0} 
    + \underbrace{h'(l)\cdot r\partial_r l}_{=0}\,\big][\tilde U-u_I(x)+c_{II}]\,.
    \label{Eq-XuII}
\end{align}
Since the $\mathcal W_j$ are sufficiently close to our axes $A$ and $B$, respectively, we have invoked $-r\partial_r h = \langle -J_0 \dot \rho(l), x\rangle>0$ and $h'(l)=0$. By a large 'subsidence constant' $c_{II}\gg 0$, we ensure that both \eqref{Eq-YuII} and \eqref{Eq-XuII} are positive, so $u_{II}$ has non-vanishing gradient.\\[0.1cm]
\underline{Step 3:}
On the starfish-like domain $\mathcal I_0$ near the origin, we interpolate 
\begin{equation*}
    u_{III}(x)=[1-\varrho(r-r(\phi))\,]\left[\frac{1}{2}r^2 - c_\infty\right] +
    \varrho(r-r(\phi))\cdot u_{II}(x)
\end{equation*}
in terms of a cutoff function $\varrho(\cdot)\in[0,1]$ with $\varrho'\geq 0$, $\varrho\equiv 0$ near $-\mathfrak a$ and $\varrho\equiv 1$ near $+\mathfrak a$. Testing against the radial vector field $X=r\partial_r$, we get 
\begin{equation*}
    X[u_{III}]=[1-\varrho]\cdot r^2 +\varrho\cdot \underbrace{X[u_{II}]}_{>0} +
    \varrho' \cdot [u_{II}-\frac{1}{2}r^2+c_\infty]\,,
\end{equation*}
so with a sufficiently large subsidence constant $c_\infty \gg 0$, 
$u_{III}\big\vert_{\Omega\setminus\{0\}}$ has nowhere vanishing gradient. 
This completes the construction of $\widehat U := u_{III}$. \\[0.1cm]
It remains to analyze the gradient and Hessian of $\widehat U$ along the axes 
$\mathbb R\vec n_{A,B}$. We focus on points $x= r\cdot \vec n$ in direction of
$\vec n =e^{i\phi_j}\in\{\pm \vec n_{A,B}\}$ and denote the cutoff functions from Steps 2 and 3 by $\varrho_1(r-r(\phi))$ and $\varrho_2(h-h(\phi))$ for clarity.
Since $r(\phi)$ and $h(l)$ are constant in the vicinity of $\phi_j$ and $l_j$, respectively, the gradients read 
\begin{align*}
    \nabla \varrho_1(r-r(\phi)) &= \varrho_1'(r-r(\phi))\cdot [\nabla r-r'(\phi)\nabla \phi]
    = \varrho_1'(r-r(\phi))\partial_r \\[0.1cm]
    \nabla \varrho_2(h-h(l)) &= \varrho_2'(h-h(l))\cdot [\nabla h-h'(l)\nabla l]
    = \varrho_2'(h-h(l))\, \ket{J_0\dot\rho(l)}
\end{align*}
and the Hessians are given as
\begin{align*}
    \nabla^2 \varrho_1(r-r(\phi))&= \varrho_1'' \cdot \ket{\nabla r}\bra{\nabla r}
    +\varrho_1' \cdot \nabla^2 r 
    = \left[ \varrho_1'' -\frac{\varrho_1'}{r}\right] \ket{\nabla r}\bra{\nabla r}
    +\frac{\varrho_1'}{r} \cdot\id  \\[0.1cm]
    \nabla^2 \varrho_2 (h-h(l)) &= 
    \varrho_2'' \cdot\ket{\nabla h}\bra{\nabla h} + \varrho_2'\cdot \nabla^2 h \,.
\end{align*}
At $x= r\cdot \vec n$, this simplifies to
\begin{align*}
    &\hspace{0.15cm}\nabla \varrho_1(r-r(\phi))=\varrho_1' \cdot \vec n \hspace{1cm}
    \nabla \varrho_2 (h-h(l)) = -\varrho_2' \cdot \vec n \\[0.1cm]
    &\nabla^2 \varrho_1(r-r(\phi)) = \left[\varrho_1'' - \frac{\varrho_1'}{r}\right]
    \ket{\vec n}\bra{\vec n} + \frac{\varrho_1'}{r}\cdot \id \\[0.1cm]
    &\nabla^2 \varrho_2(h-h(l)) =
    \varrho_2'' \,\ket{\vec n}\bra{\vec n} - \varrho_2' \cdot \frac{\kappa}{1-\kappa h}
    \ket{J_0\vec n}\bra{J_0\vec n}\,,
\end{align*}
so both functions $\varrho=\varrho_{1,2}$ satisfy 
$\nabla \varrho\big\vert_{r\cdot\vec n}\sim \vec n$ and $\nabla^2 \varrho \big\vert_{r\cdot \vec n}\cdot \vec n\sim \vec n$. 
The same property holds for $r^2$ and also $h$. In fact, 
\begin{equation*}
    \nabla h =\ket{J_0 \dot\rho(l)}=-\vec n\,, \hspace{0.5cm}
    \nabla^2h \cdot \vec n =-\frac{\kappa}{1-\kappa h} \ket{\dot\rho(l)}\bra{\dot\rho(l)}\vec n\big\rangle =0\,.
\end{equation*}
For $\widehat U$ we use the following general observation:
If all of $\mathcal F=\varrho, F_{1,2}$ satisfy 
$\nabla \mathcal F,\,\nabla^2 \mathcal F \cdot \vec n \sim \vec n $, then so does the interpolated
$\hat F= \varrho F_1 +[1-\varrho]F_2$. Indeed,
\begin{equation*}
    \nabla \hat F = \varrho \nabla F_1 +[1-\varrho]\nabla F_2 + [F_1-F_2]\nabla \varrho \sim \vec n
\end{equation*}
and
\begin{align*}
    \nabla^2 \hat F\cdot \vec n &=
    \varrho \nabla^2F_1 \cdot \vec n + [1-\varrho]\nabla^2 F_2 \cdot \vec n
    +[F_1-F_2]\nabla^2 \varrho \cdot \vec n \\[0.1cm]
     &\hspace{0.5cm}+ \ket{\nabla \varrho}\bra{\nabla F_1-\nabla F_2 }\vec n\big\rangle +
    \ket{\nabla F_1-\nabla F_2}\bra{\nabla \varrho}\vec n\big\rangle 
    \hspace{0.1cm}\sim \vec n\,.
 \end{align*}
 To summarize this appendix, we have proved the following:
 \begin{lemma}\label{Lem-SummarySchoenflies}
     The table $\Omega$ admits a smooth defining function $\widehat U\in C^\infty(\mathbb R^2)$ that 
     \begin{itemize}
         \item  agrees with $\tilde U$ on a neighborhood $\tilde U^{-1}([-h_0,h_0])$ of $\partial \Omega$ and satisfies $\widehat U<-h_0$ on $\{\tilde U<-h_0\}$, 
         \item has a unique minimum $\widehat U(0)=-c_\infty$ and otherwise non-vanishing gradient 
         $\nabla \widehat U \neq 0$ on $\Omega\setminus\{0\}$, 
         \item has the explicit form $\widehat U(q)=\frac{1}{2}\abs{q}^2-c_\infty$ on a ball 
         $B=B_{\sqrt{4\rho_\infty}}(0)$ and satisfies $\widehat U\big\vert_{\mathbb R^2\setminus \overline B}>-c_\infty+2\rho_\infty$ on its complement,
     \end{itemize}
     all while satisfying the following constraints along our 2-bounce axes $\vec n=\vec n_A,\vec n_B$:
    \begin{itemize}
        \item $\nabla \widehat U (t \vec n) \sim \vec n$ is tangential to the axis, and 
        \item $\vec n$ is an eigenvector of $\Hess[\widehat U]_{t\vec n}$
    \end{itemize}
    at every point $t\vec n\in \Omega$, $t\in \mathbb R$.
 \end{lemma}

\bibliographystyle{abbrv}
\bibliography{bibliography/ref}

\end{document}